\documentclass[9pt]{amsart}
\usepackage{amsmath}
\usepackage{amsxtra}
\usepackage{amscd}
\usepackage{amsthm}
\usepackage{amsfonts}
\usepackage{amssymb}
\usepackage{eucal}
\usepackage[all]{xy}
\usepackage{graphicx}
\usepackage[hidelinks]{hyperref}
\usepackage{MnSymbol}

\newtheorem{cor}[subsubsection]{Corollary}
\newtheorem{lem}[subsubsection]{Lemma}
\newtheorem{prop}[subsubsection]{Proposition}

\newtheorem{conj}[subsubsection]{Conjecture}
\newtheorem{thm}[subsubsection]{Theorem}

\theoremstyle{definition}

\theoremstyle{remark}
\newtheorem{rem}[subsubsection]{Remark}

\newcommand{\thmref}[1]{Theorem~\ref{#1}}

\newcommand{\secref}[1]{Sect.~\ref{#1}}
\newcommand{\lemref}[1]{Lemma~\ref{#1}}
\newcommand{\propref}[1]{Proposition~\ref{#1}}
\newcommand{\corref}[1]{Corollary~\ref{#1}}
\newcommand{\conjref}[1]{Conjecture~\ref{#1}}

\numberwithin{equation}{section}

\newcommand{\nc}{\newcommand}
\nc{\renc}{\renewcommand}
\nc{\ssec}{\subsection}
\nc{\sssec}{\subsubsection}
\nc{\on}{\operatorname}

\nc\ol{\overline}
\nc\wt{\widetilde}
\nc\tboxtimes{\wt{\boxtimes}}
\nc\tstar{\wt{\star}}
\nc{\alp}{\alpha}

\nc{\ZZ}{{\mathbb Z}}
\nc{\NN}{{\mathbb N}}
\nc{\OO}{{\mathbb O}}
\renc{\SS}{{\mathbb S}}
\nc{\DD}{{\mathbb D}}
\nc{\GG}{{\mathbb G}}

\nc{\Fq}{{\mathbb F}_q}
\nc{\Fqb}{\ol{{\mathbb F}_q}}
\nc{\Ql}{\ol{{\mathbb Q}_\ell}}
\nc{\id}{\text{id}}
\nc\X{\mathcal X}

\nc{\Hom}{\on{Hom}}
\nc{\Lie}{\on{Lie}}
\nc{\Loc}{\on{Loc}}
\nc{\Pic}{\on{Pic}}
\nc{\Bun}{\on{Bun}}
\nc{\IC}{\on{IC}}
\nc{\Aut}{\on{Aut}}
\nc{\rk}{\on{rk}}
\nc{\Sh}{\on{Sh}}
\nc{\Perv}{\on{Perv}}
\nc{\pos}{{\on{pos}}}
\nc{\Conv}{\on{Conv}}
\nc{\Sph}{\on{Sph}}
\nc{\Sym}{\on{Sym}}
\nc{\BunBb}{\overline{\Bun}_B}
\nc{\BunNb}{\overline{\Bun}_N}
\nc{\BunTb}{\overline{\Bun}_T}
\nc{\BunBbm}{\overline{\Bun}_{B^-}}
\nc{\BunBbel}{\overline{\Bun}_{B,el}}
\nc{\BunBbmel}{\overline{\Bun}_{B^-,el}}
\nc{\Buno}{\overset{o}{\Bun}}
\nc{\BunPb}{{\overline{\Bun}_P}}
\nc{\BunBM}{\Bun_{B(M)}}
\nc{\BunBMb}{\overline{\Bun}_{B(M)}}
\nc{\BunPbw}{{\widetilde{\Bun}_P}}
\nc{\BunBP}{\widetilde{\Bun}_{B,P}}
\nc{\GUb}{\overline{G/U}}
\nc{\GUPb}{\overline{G/U(P)}}

\nc{\Hhom}{\underline{\on{Hom}}}
\nc\syminfty{\on{Sym}^{\infty}}
\nc\lal{\ol{\lambda}}
\nc\xl{\ol{x}}
\nc\thl{\ol{\theta}}
\nc\nul{\ol{\nu}}
\nc\mul{\ol{\mu}}
\nc\Sum\Sigma
\nc{\oX}{\overset{o}{X}{}}
\nc{\hl}{\overset{\leftarrow}h{}}
\nc{\hr}{\overset{\rightarrow}h{}}
\nc{\M}{{\mathcal M}}
\nc{\N}{{\mathcal N}}
\nc{\F}{{\mathcal F}}
\nc{\D}{{\mathcal D}}
\nc{\Q}{{\mathcal Q}}
\nc{\Y}{{\mathcal Y}}
\nc{\G}{{\mathcal G}}
\nc{\E}{{\mathcal E}}
\nc{\CalC}{{\mathcal C}}
\nc\Dh{\widehat{\D}}

\nc{\C}{{\mathcal C}}
\nc{\K}{{\mathcal K}}
\renewcommand{\H}{{\mathcal H}}

\nc{\T}{{\mathcal T}}
\nc{\V}{{\mathcal V}}
\renc{\P}{{\mathcal P}}
\nc{\A}{{\mathcal A}}
\nc{\B}{{\mathcal B}}
\nc{\U}{{\mathcal U}}

\nc{\Gr}{{\on{Gr}}}

\nc{\frn}{{\check{\mathfrak u}(P)}}

\nc{\fC}{\mathfrak C}
\nc{\p}{\mathfrak p}
\nc{\q}{\mathfrak q}
\nc\f{{\mathfrak f}}

\nc{\qo}{{\mathfrak q}}
\nc{\po}{{\mathfrak p}}
\nc{\s}{{\mathfrak s}}
\nc\w{\text{w}}

\renewcommand{\mod}{{\on{-mod}}}

\nc\mathi\iota
\nc\Spec{\on{Spec}}
\nc\Mod{\on{Mod}}
\nc{\tw}{\widetilde{\mathfrak t}}
\nc{\pw}{\widetilde{\mathfrak p}}
\nc{\qw}{\widetilde{\mathfrak q}}
\nc{\jw}{\widetilde j}

\nc{\grb}{\overline{\Gr}}
\nc{\I}{\mathcal I}

\nc{\lambdach}{{\check\lambda}}
\nc{\Lambdach}{{\check\Lambda}{}}
\nc{\much}{{\check\mu}}
\nc{\omegach}{{\check\omega}}
\nc{\nuch}{{\check\nu}}
\nc{\etach}{{\check\eta}}
\nc{\alphach}{{\check\alpha}}
\nc{\oblvtach}{{\check\oblvta}}
\nc{\rhoch}{{\check\rho}}
\nc{\ch}{{\check h}}

\nc{\Hb}{\overline{\H}}

\nc{\BA}{{\mathbb{A}}}
\nc{\BC}{{\mathbb{C}}}
\nc{\BE}{{\mathbb{E}}}
\nc{\BF}{{\mathbb{F}}}
\nc{\BG}{{\mathbb{G}}}
\nc{\BM}{{\mathbb{M}}}
\nc{\BO}{{\mathbb{O}}}
\nc{\BD}{{\mathbb{D}}}
\nc{\BL}{{\mathbb{L}}}
\nc{\Bl}{{\mathbb{l}}}
\nc{\BN}{{\mathbb{N}}}
\nc{\BP}{{\mathbb{P}}}
\nc{\BQ}{{\mathbb{Q}}}
\nc{\BR}{{\mathbb{R}}}
\nc{\BZ}{{\mathbb{Z}}}
\nc{\BS}{{\mathbb{S}}}
\nc{\BT}{{\mathbb{T}}}

\nc{\CA}{{\mathcal{A}}}
\nc{\CB}{{\mathcal{B}}}

\nc{\CE}{{\mathcal{E}}}
\nc{\CF}{{\mathcal{F}}}
\nc{\CH}{{\mathcal{H}}}

\nc{\CL}{{\mathcal{L}}}
\nc{\CC}{{\mathcal{C}}}
\nc{\CG}{{\mathcal{G}}}
\nc{\CM}{{\mathcal{M}}}
\nc{\CN}{{\mathcal{N}}}
\nc{\CK}{{\mathcal{K}}}
\nc{\CO}{{\mathcal{O}}}
\nc{\CP}{{\mathcal{P}}}
\nc{\CQ}{{\mathcal{Q}}}
\nc{\CR}{{\mathcal{R}}}
\nc{\CS}{{\mathcal{S}}}
\nc{\CT}{{\mathcal{T}}}
\nc{\CU}{{\mathcal{U}}}
\nc{\CV}{{\mathcal{V}}}
\nc{\CW}{{\mathcal{W}}}
\nc{\CX}{{\mathcal{X}}}
\nc{\CY}{{\mathcal{Y}}}
\nc{\CZ}{{\mathcal{Z}}}
\nc{\CI}{{\mathcal{I}}}
\nc{\cD}{{\mathcal{D}}}
\nc{\ocD}{\overset{\circ}{\mathcal{D}}}

\nc{\csM}{{\check{\mathcal A}}{}}
\nc{\oM}{{\overset{\circ}{\mathcal M}}{}}
\nc{\obM}{{\overset{\circ}{\mathbf M}}{}}
\nc{\oCA}{{\overset{\circ}{\mathcal A}}{}}
\nc{\obA}{{\overset{\circ}{\mathbf A}}{}}
\nc{\ooM}{{\overset{\circ}{M}}{}}
\nc{\osM}{{\overset{\circ}{\mathsf M}}{}}
\nc{\vM}{{\overset{\bullet}{\mathcal M}}{}}
\nc{\nM}{{\underset{\bullet}{\mathcal M}}{}}
\nc{\oD}{{\overset{\circ}{\mathcal D}}{}}
\nc{\obD}{{\overset{\circ}{\mathbf D}}{}}
\nc{\oA}{{\overset{\circ}{\mathbb A}}{}}
\nc{\op}{{\overset{\bullet}{\mathbf p}}{}}
\nc{\cp}{{\overset{\circ}{\mathbf p}}{}}
\nc{\oU}{{\overset{\bullet}{\mathcal U}}{}}
\nc{\oZ}{{\overset{\circ}{\mathcal Z}}{}}
\nc{\ofZ}{{\overset{\circ}{\mathfrak Z}}{}}
\nc{\oF}{{\overset{\circ}{\fF}}}

\nc{\fa}{{\mathfrak{a}}}
\nc{\fb}{{\mathfrak{b}}}
\nc{\fc}{{\mathfrak{c}}}
\nc{\fch}{{\mathfrak{ch}}}
\nc{\fd}{{\mathfrak{d}}}
\nc{\ff}{{\mathfrak{f}}}
\nc{\fg}{{\mathfrak{g}}}
\nc{\fgl}{{\mathfrak{gl}}}
\nc{\fh}{{\mathfrak{h}}}
\nc{\fj}{{\mathfrak{j}}}
\nc{\fl}{{\mathfrak{l}}}
\nc{\fm}{{\mathfrak{m}}}
\nc{\fn}{{\mathfrak{n}}}
\nc{\fu}{{\mathfrak{u}}}
\nc{\fp}{{\mathfrak{p}}}
\nc{\fr}{{\mathfrak{r}}}
\nc{\fs}{{\mathfrak{s}}}
\nc{\ft}{{\mathfrak{t}}}
\nc{\fT}{{\mathfrak{T}}}
\nc{\fz}{{\mathfrak{z}}}
\nc{\fsl}{{\mathfrak{sl}}}
\nc{\hsl}{{\widehat{\mathfrak{sl}}}}
\nc{\hgl}{{\widehat{\mathfrak{gl}}}}
\nc{\hg}{{\widehat{\mathfrak{g}}}}
\nc{\htt}{{\widehat{\mathfrak{t}}}}
\nc{\chg}{{\widehat{\mathfrak{g}}}{}^\vee}
\nc{\hn}{{\widehat{\mathfrak{n}}}}
\nc{\chn}{{\widehat{\mathfrak{n}}}{}^\vee}

\nc{\fA}{{\mathfrak{A}}}
\nc{\fB}{{\mathfrak{B}}}
\nc{\fD}{{\mathfrak{D}}}
\nc{\fE}{{\mathfrak{E}}}
\nc{\fF}{{\mathfrak{F}}}
\nc{\fG}{{\mathfrak{G}}}
\nc{\fK}{{\mathfrak{K}}}
\nc{\fL}{{\mathfrak{L}}}
\nc{\fM}{{\mathfrak{M}}}
\nc{\fN}{{\mathfrak{N}}}
\nc{\fP}{{\mathfrak{P}}}
\nc{\fU}{{\mathfrak{U}}}
\nc{\fV}{{\mathfrak{V}}}
\nc{\fZ}{{\mathfrak{Z}}}

\nc{\bb}{{\mathbf{b}}}
\nc{\bc}{{\mathbf{c}}}
\nc{\bd}{{\mathbf{d}}}
\nc{\bbf}{{\mathbf{f}}}
\nc{\be}{{\mathbf{e}}}
\nc{\bg}{{\mathbf{g}}}
\nc{\bi}{{\mathbf{i}}}
\nc{\bj}{{\mathbf{j}}}
\nc{\bn}{{\mathbf{n}}}
\nc{\bp}{{\mathbf{p}}}
\nc{\bq}{{\mathbf{q}}}
\nc{\bu}{{\mathbf{u}}}
\nc{\bv}{{\mathbf{v}}}
\nc{\bx}{{\mathbf{x}}}
\nc{\bs}{{\mathbf{s}}}
\nc{\by}{{\mathbf{y}}}
\nc{\bw}{{\mathbf{w}}}
\nc{\bA}{{\mathbf{A}}}
\nc{\bK}{{\mathbf{K}}}
\nc{\bB}{{\mathbf{B}}}
\nc{\bC}{{\mathbf{C}}}
\nc{\bG}{{\mathbf{G}}}
\nc{\bD}{{\mathbf{D}}}
\nc{\bH}{{\mathbf{He}}}
\nc{\bM}{{\mathbf{M}}}
\nc{\bN}{{\mathbf{N}}}
\nc{\bO}{{\mathbf{O}}}
\nc{\bP}{{\mathbf{P}}}
\nc{\bV}{{\mathbf{V}}}
\nc{\bW}{{\mathbf{Wh}}}
\nc{\bX}{{\mathbf{X}}}
\nc{\bY}{{\mathbf{Y}}}
\nc{\bZ}{{\mathbf{Z}}}
\nc{\bS}{{\mathbf{S}}}
\nc{\bT}{{\mathbf{T}}}

\nc{\sA}{{\mathsf{A}}}
\nc{\sB}{{\mathsf{B}}}
\nc{\sC}{{\mathsf{C}}}
\nc{\sD}{{\mathsf{D}}}
\nc{\sF}{{\mathsf{F}}}
\nc{\sG}{{\mathsf{G}}}
\nc{\sH}{{\mathsf{H}}}
\nc{\sh}{{\mathsf{h}}}
\nc{\sK}{{\mathsf{K}}}
\nc{\sL}{{\mathsf{L}}}
\nc{\sM}{{\mathsf{M}}}
\nc{\sm}{{\mathsf{m}}}
\nc{\sN}{{\mathsf{N}}}
\nc{\sO}{{\mathsf{O}}}
\nc{\sR}{{\mathsf{R}}}
\nc{\sU}{{\mathsf{U}}}
\nc{\sW}{{\mathsf{W}}}
\nc{\sQ}{{\mathsf{Q}}}
\nc{\sP}{{\mathsf{P}}}
\nc{\sY}{{\mathsf{Y}}}
\nc{\sZ}{{\mathsf{Z}}}
\nc{\sn}{{\mathsf{n}}}
\nc{\sfp}{{\mathsf{p}}}
\nc{\sfq}{{\mathsf{q}}}
\nc{\sr}{{\mathsf{r}}}
\nc{\sk}{{\mathsf{k}}}
\nc{\sfh}{{\mathsf{h}}}
\nc{\su}{{\mathsf{u}}}
\nc{\sv}{{\mathsf{v}}}
\nc{\sg}{{\mathsf{g}}}
\nc{\sff}{{\mathsf{f}}}
\nc{\sfb}{{\mathsf{b}}}
\nc{\sfc}{{\mathsf{c}}}
\nc{\sd}{{\mathsf{d}}}

\nc{\BK}{{\bar{K}}}

\nc{\tA}{{\widetilde{\mathbf{A}}}}
\nc{\tB}{{\widetilde{\mathcal{B}}}}
\nc{\tg}{{\widetilde{\mathfrak{g}}}}
\nc{\tG}{{\widetilde{G}}}
\nc{\TM}{{\widetilde{\mathbb{M}}}{}}
\nc{\tO}{{\widetilde{\mathsf{O}}}{}}
\nc{\tU}{{\widetilde{\mathfrak{U}}}{}}
\nc{\TZ}{{\tilde{Z}}}
\nc{\tx}{{\tilde{x}}}
\nc{\tbv}{{\tilde{\bv}}}
\nc{\tfP}{{\widetilde{\mathfrak{P}}}{}}
\nc{\tz}{{\tilde{\zeta}}}
\nc{\tmu}{{\tilde{\mu}}}

\nc{\urho}{\underline{\rho}}
\nc{\uB}{\underline{B}}
\nc{\uC}{{\underline{\mathbb{C}}}}
\nc{\ui}{\underline{i}}
\nc{\uj}{\underline{j}}
\nc{\ofP}{{\overline{\mathfrak{P}}}}
\nc{\oB}{{\overline{\mathcal{B}}}}
\nc{\og}{{\overline{\mathfrak{g}}}}
\nc{\oI}{{\overline{I}}}

\nc{\eps}{\varepsilon}
\nc{\hrho}{{\hat{\rho}}}

\nc{\one}{{\mathbf{1}}}
\nc{\two}{{\mathbf{t}}}

\nc{\Rep}{{\mathop{\operatorname{\rm Rep}}}}
\nc{\Tot}{{\mathop{\operatorname{\rm Tot}}}}
\nc{\Ker}{{\mathop{\operatorname{\rm Ker}}}}
\nc{\Hilb}{{\mathop{\operatorname{\rm Hilb}}}}
\nc{\End}{{\mathop{\operatorname{\rm End}}}}
\nc{\Ext}{{\mathop{\operatorname{\rm Ext}}}}
\renc{\Hom}{{\mathop{\operatorname{{\mathcal{H}}\it om}}}}
\nc{\GL}{{\mathop{\operatorname{\rm GL}}}}
\nc{\gr}{{\mathop{\operatorname{\rm gr}}}}
\nc{\Id}{{\mathop{\operatorname{\rm Id}}}}
\nc{\de}{{\mathop{\operatorname{\rm def}}}}
\nc{\length}{{\mathop{\operatorname{\rm length}}}}
\nc{\supp}{{\mathop{\operatorname{\rm supp}}}}

\nc{\Cliff}{{\mathsf{Cliff}}}
\nc{\Fl}{\on{Fl}}
\nc{\Fib}{{\mathsf{Fib}}}
\nc{\Coh}{{\on{Coh}}}
\nc{\QCoh}{{\on{QCoh}}}
\nc{\sQCoh}{{\on{QCoh}_s}}
\nc{\mQCoh}{{\on{QCoh}_t}}
\nc{\IndCoh}{{\on{IndCoh}}}
\nc{\FCoh}{{\mathsf{FCoh}}}

\nc{\reg}{{\text{\rm reg}}}

\nc{\cplus}{{\mathbf{C}_+}}
\nc{\cminus}{{\mathbf{C}_-}}
\nc{\cthree}{{\mathbf{C}_*}}
\nc{\Qbar}{{\bar{Q}}}
\nc\Eis{{\on{Eis}}}
\nc\Eisb{\ol\Eis{}}
\nc\Eisr{\on{Eis}^{rat}{}}
\nc\wh{\widehat}
\nc{\Def}{\on{Def_{\check{\fb}}(E)}}
\nc{\barZ}{\overline{Z}{}}
\nc{\barbarZ}{\overline{\barZ}{}}
\nc{\barpi}{\overline\pi}
\nc{\barbarpi}{\overline\barpi}
\nc{\barpip}{\overline\pi{}^+}
\nc{\barpim}{\overline\pi{}^-}

\nc{\fq}{\mathfrak q}

\nc{\fqb}{\ol{\fq}{}}
\nc{\fpb}{\ol{\fp}{}}
\nc{\fpr}{{\fp^{rat}}{}}
\nc{\fqr}{{\fq^{rat}}{}}

\nc{\hattimes}{\wh\otimes}

\nc{\bh}{{{\mathbf h}}}
\nc{\bk}{{{\mathbf k}}}
\nc{\bOmega}{{\overline{\Omega(\check \fn)}}}

\nc{\seq}[1]{\stackrel{#1}{\sim}}

\nc{\cT}{{\check{T}}}
\nc{\cG}{{\check{G}}}
\nc{\cM}{{\check{M}}}
\nc{\cB}{{\check{B}}}
\nc{\cN}{{\check{N}}}
\nc{\cP}{{\check{P}}}

\nc{\ct}{{\check{\mathfrak t}}}
\nc{\cg}{{\check{\fg}}}
\nc{\cb}{{\check{\fb}}}
\nc{\cn}{{\check{\fn}}}

\nc{\cLambda}{{\check\Lambda}}

\nc{\cla}{{\check\lambda}}
\nc{\cmu}{{\check\mu}}
\nc{\cnu}{{\check\nu}}
\nc{\ceta}{{\check\eta}}

\nc{\DefbE}{{\on{Def}_{\cB}(E_\cT)}}

\nc{\imathb}{{\ol{\imath}}}
\nc{\rlr}{\overset{\longrightarrow}{\underset{\longrightarrow}\longleftarrow}}

\nc{\oBun}{\overset{\circ}\Bun}
\nc{\oSht}{\overset{\circ}\Sht}
\nc{\LocSys}{\on{LocSys}}
\nc{\BunBbb}{\ol{\ol{Bun}}_B}
\nc{\BunBr}{\Bun_B^{rat}}
\nc{\BunBrp}{\Bun_B^{rat,polar}}
\nc{\BunTrp}{\Bun_T^{rat,polar}}
\nc{\BunNr}{\Bun_N^{rat}}
\nc{\BunNre}{\Bun_N^{enh,rat}}
\nc{\BunTr}{\Bun_T^{rat}}
\nc{\Vect}{\on{Vect}}
\nc{\sVect}{\on{Vect}_s}
\nc{\mVect}{\on{Vect}_{\mu_2}}
\nc{\Whit}{\on{Whit}}
\nc{\CTb}{\ol{\on{CT}}}
\nc{\Ran}{\on{Ran}}
\nc{\CTr}{\on{CT}^{rat}{}}
\nc\jmathr{\jmath^{rat}{}}
\nc{\ux}{\underline{x}}
\nc{\clambda}{{\check\lambda}}
\nc{\calpha}{{\check\alpha}}
\nc{\ind}{{\mathbf{ind}}}
\nc{\oblv}{{\mathbf{oblv}}}
\nc{\coeff}{\on{W-coeff}}
\nc{\Poinc}{\on{Poinc}}
\nc{\Dmod}{\on{D-mod}}
\nc{\dr}{{\on{dR}}}
\nc{\oCZ}{\overset{\circ}\CZ}
\nc{\KL}{\on{KL}}
\nc{\triv}{{\mathbf{triv}}}

\nc{\dgSch}{\on{DGSch}}
\nc{\Sch}{\on{Sch}}
\nc{\affdgSch}{\on{DGSch}^{\on{aff}}}
\nc{\affSch}{\on{Sch}^{\on{aff}}}
\nc{\Sing}{\on{Sing}}
\nc{\inftygroup}{\infty\on{-Grpd}}
\nc\Maps{\on{Maps}}
\nc\Res{\on{Res}}
\nc\bMaps{\mathbf{Maps}}
\nc{\ul}{\underline}
\nc{\bNP}{\mathbf{N(P)}}
\nc{\ofc}{\overset{\circ}\fch}
\nc{\ppart}{(\!(t)\!)}
\nc{\qqart}{[\![t]\!]}
\nc{\crit}{\on{crit}}
\nc{\DGCat}{\on{DGCat}}
\nc{\Shv}{\on{Shv}}
\nc{\bDelta}{\mathbf{\Delta}}
\nc{\genB}{{\overset{\on{gen}}\to B}}
\nc{\genP}{{\underset{\on{gen}}\longrightarrow P}}
\nc{\genN}{{\underset{\on{gen}}\longrightarrow N}}
\nc{\semiinf}{{\frac{\infty}{2}+\bullet}}
\nc{\mmod}{\on{-}\mathbf{mod}}
\nc{\AdFr}{\on{Ad}_{\on{Frob}}}
\nc{\Frob}{\on{Frob}}
\nc{\Tr}{\on{Tr}}
\nc{\Sht}{\on{Sht}}
\nc{\sfe}{\mathsf{e}}
\nc{\tCat}{{2\on{-Cat}}}
\nc{\tIndCoh}{{2\on{-IndCoh}}}
\nc{\tQCoh}{{2\on{-QCoh}}}
\nc{\uShv}{\underline{\Shv}}
\nc{\qLisse}{\on{QLisse}}
\nc{\Nilp}{{\on{Nilp}}}
\nc{\sotimes}{\overset{!}\otimes} 
\nc{\AGCat}{\on{AGCat}}
\nc{\LS}{\on{LS}}
\nc{\Cat}{\on{-Cat}}
\nc{\bo}{\mathbf o}
\nc{\poinc}{\mathsf{poinc}}
\nc{\funct}{\mathsf{funct}}
\nc{\sFunct}{\mathsf{Funct}}
\nc{\ofn}{\overset{\circ}{\sn}}
\nc{\osg}{\overset{\circ}{\sg}}
\nc{\tDGCat}{2\on{-DGCat}} 

\begin{document}

\title[The unramified Arthur-Ramanujan conjecture]{The unramified Arthur-Ramanujan conjecture}

\author{Dennis Gaitsgory, Vincent Lafforgue, and Sam Raskin} 

\date{\today}

\begin{abstract}
In this paper we prove the unramified case of the Arthur-Ramanujan conjecture over function fields. 
Namely, given a cuspidal eigenfunction,
we associate to it an \emph{Arthur parameter}, and we show that it is irreducible, which implies
the expected estimates on Hecke eigenvalues. Using recent advances 
on the geometric Langlands conjecture over function 
fields, we translate the problem to
the spectral side and then prove the necessary results there.
\end{abstract} 

\maketitle

\tableofcontents

\section*{Introduction}

In \cite{Ar}, Arthur proposed refining the Langlands parameters of cuspidal \textemdash{} and
more generally, discrete \textemdash{} automorphic representations to 
\emph{Arthur parameters},
which incorporate an additional $SL_2$, or equivalently, a suitably invariant nilpotent element of the
adjoint representation. His formalism was designed to understand certain analytic phenomena 
for automorphic functions, particularly beyond the case of $GL_n$.

\medskip 

Arthur's proposal found a geometric counterpart in the theory of coherent singular support of \cite{AG1}, 
which explained how to interpret the phrase \emph{nilpotent element of the adjoint representation} as 
specifying an enlargement of the category of quasi-coherent sheaves on $\LS_\cG$. 
The geometric theory of \cite{AG1} encodes various subtle points of homological algebra, which
experts have long considered the analogue in geometric representation theory of the
subtleties of functional analysis in ordinary representation theory.

\medskip 

Despite the various formal similarities between the frameworks of \cite{Ar} and \cite{AG1}, it has
not been clear what the precise relationship between the two is. This paper is an attempt to remedy
the situation.

\medskip 

More precisely, the restricted geometric Langlands conjecture of \cite{AGKRRV1} is a framework that
(\emph{i}) has \cite{AG1}'s $\IndCoh_{\Nilp}$ on one side, and (\emph{ii}) recovers
automorphic functions\footnote{More precisely, compactly supported, everywhere unramified automorphic
functions.} by a mechanical procedure applied to the other side. The important point is that
this framework simultaneously interacts with the settings of \cite{Ar} and \cite{AG1}, and it 
is with this perspective that we pass between category theory and analytic estimates. 

\medskip 

The technical core of this paper is a close study of $\IndCoh_{\Nilp}(\LS^{\on{restr}}_\cG)$ with respect 
to the decomposition of $\Nilp$ according to nilpotent orbits, and focusing on the behavior of the 
Frobenius automorphism. As consequences, we refine the construction of \cite{VLaf} by 
(\emph{i}) constructing Arthur parameters for unramified cusp forms; (\emph{ii}) proving their
irreducibility; and (\emph{iii}) proving the Arthur-Ramanujan conjecture in this setting.
We highlight from the outset that the analytic estimates ultimately come from \cite{De}
and \cite{LLaf}. These results were announced in \cite{Ras}, which also gives an overview of the main 
ideas of the proof.

\ssec{The Arthur-Ramanujan conjecture} \label{ss:AR Intro}

In this subsection, we recall the statement of the Arthur-Ramanujan conjecture for function fields
(specialized to the everywhere unramified case). 

\sssec{}

Let $X$ be a smooth projective curve and $G$ a connected reductive group defined over a finite field $\BF_q$,
but viewed as algebro-geometric objects over $\ol\BF_q$. 
We study the stack of principal $G$-bundles on $X$, denoted $\Bun_G$. 

\medskip

The space of (compactly supported) automorphic functions is by definition 
\begin{equation} \label{e:Autom Intro}
\sFunct_c(\Bun_G(\BF_q),\sk),
\end{equation} 
where $\sk$ is an algebraically closed 
field of characteristic zero.\footnote{To avoid confusion: in 
related previous papers,
we have used $\be$ for this ``coefficient" field and have left $k$
for the field the curve is defined over. This paper often works with 
a nilpotent $e$ and takes place almost entirely over the spectral side, so we have
opted to use $\sk$ for the coefficient field instead of $\be$.}

\medskip

For a closed point $x$, let $\Sph(G)_{x,\sk}$ denote the spherical Hecke algebra, which acts on \eqref{e:Autom Intro}.
The classical Satake isomorphism identifies $\Sph(G)_{x,\sk}$ with $\on{Sph}^{\on{spec}}(\cG)_{x,\sk}$, where
$$\on{Sph}^{\on{spec}}(\cG)_x:=\Gamma(\cG/\on{Ad}(\cG),\CO_{\cG/\on{Ad}(\cG)}).$$

Thus, we can identify
\begin{equation} \label{e:specm Sph}
\on{Specm}(\Sph(G)_{x,\sk})\simeq (\cG/\!/\on{Ad}(\cG))(\sk).
\end{equation} 

\sssec{}

We will be particularly interested in the subspace 
\begin{equation} \label{e:cusp Intro}
\sFunct_{\on{cusp}}(\Bun_G(\BF_q),\sk)\subset \sFunct_c(\Bun_G(\BF_q),\sk)
\end{equation} 
consisting of cuspidal functions. 

\medskip

This subspace is preserved by the action(s) of $\Sph(G)_{x,\sk}$, $x\in X$. 

\sssec{}

For the duration of this subsection we will assume that $G$ is semi-simple. In this case, by \cite[Proposition 9.7(c)]{VLaf}, 
the subspace \eqref{e:cusp Intro} equals the subspace 
$$\sFunct(\Bun_G(\BF_q),\sk)_{\on{Hecke-finite}}\subset \sFunct_c(\Bun_G(\BF_q),\sk)$$
consisting of elements that are locally finite with respect to $\Sph(G)_{x,\sk}$ for some/any $x\in X$. 

\medskip

Thus, to \eqref{e:cusp Intro} there corresponds its support
\begin{equation} \label{e:cusp supp}
\on{Supp}_{\Sph(G)_{x,\sk}}\Bigl(\sFunct_{\on{cusp}}(\Bun_G(\BF_q),\sk)\Bigr)\subset \on{Specm}(\Sph(G)_{x,\sk}),\,\, \forall x\in X.
\end{equation}

The Arthur-Ramanujan conjecture gives an upper bound on the subset \eqref{e:cusp supp}.
In order to state it, we need to introduce some notation.

\sssec{} \label{sss:q O}

Let $\bO\subset \cG$ be a nilpotent orbit. Choose the corresponding Jacobson-Morozov
homomorphism
$$\phi_\bO:SL(2)\to \cG;$$
it is well-defined up to conjugacy.

\medskip

Denote 
$$q_\bO:=\phi_\bO(q^{\frac{1}{2}})\in \cG(\sk),$$
where $q^{\frac{1}{2}}\in \BG_m(\sk)\subset SL_2(\sk)$. 

\medskip

Denote
$$H_\bO:=Z_{\cG}(\phi_\bO)\subset \cG;$$
this is a reductive, but possibly disconnected, group. 

\medskip

Note that if we change $q^{\frac{1}{2}}$ by $-1$, the element $q_\bO$ changes by $\phi_\bO(-1)$, which belongs to $Z(H_\bO)$. 
This implies that the subset 
$$q_\bO\cdot Y_\bO$$
is independent of the choice of $q^{\frac{1}{2}}$ for any $\phi_\bO(-1)$-invariant subset $Y_\bO\subset H_\bO(\sk)$. 

\sssec{} \label{sss:subset R C}

Let us first take $\sk=\BC$. Let 
\begin{equation} \label{e:subset R C}
\sR_{q,\bO,\BC}\subset (\cG/\!/\on{Ad}(\cG))(\BC)
\end{equation} 
be the subset equal to the image of
$$q_\bO\cdot (H_\bO(\BC))^c\subset \cG(\BC)$$
under the projection
$$\cG(\BC)\to (\cG/\!/\on{Ad}(\cG))(\BC),$$
where $(H_\bO(\BC))^c\subset H_\bO(\BC)$ is the subset of \emph{compact elements} (i.e., elements that can be conjugated into a maximal compact 
subgroup). 

\medskip

It is easy to see that the subset \eqref{e:subset R C} is independent of any choices. It is also clear that the subsets \eqref{e:subset R C}
for different orbits are pairwise disjoint (see, e.g., \cite[Lemma 3.1.3]{GLR}).

\sssec{}

For $\bO$ as above, let 
\begin{equation} \label{e:cusp O C}
\sFunct_{\on{cusp}}(\Bun_G(\BF_q),\BC)_\bO\subset \sFunct_{\on{cusp}}(\Bun_G(\BF_q),\BC)
\end{equation} 
be the direct summand singled out by the following condition: 

\medskip 

Elements of \eqref{e:cusp O C} have support in 
$$\sR_{q_x,\bO,\BC}\subset (\cG/\!/\on{Ad}(\cG))(\BC)\simeq \on{Specm}(\Sph(G)_{x,\BC})$$
for all closed points $x$, where $q_x$ is the cardinality of the residue field at $x$. 

\medskip

By the last observation in \secref{sss:subset R C}, the map
\begin{equation} \label{e:Rama map C}
\underset{\bO}\oplus\, \sFunct_{\on{cusp}}(\Bun_G(\BF_q),\BC)_\bO\to \sFunct_{\on{cusp}}(\Bun_G(\BF_q),\BC)
\end{equation} 
is injective.

\sssec{}

The complex-valued Arthur-Ramanujan conjecture reads:

\begin{conj} \label{c:Ramanu Intro}
The map \eqref{e:Rama map C} is an isomorphism.
\end{conj} 

In other words, \conjref{c:Ramanu Intro} says that given a common eigenvector of the algebras $\Sph(G)_{x,\BC}$
acting on $\sFunct_{\on{cusp}}(\Bun_G(\BF_q),\BC)$, there exists a (unique) nilpotent orbit $\bO$, such that the corresponding
eigenvalues belong to $\sR_{q_x,\bO,\BC}$, $\forall x\in X$.

\begin{rem}

When $G = PGL_n$, this result is due to \cite{LLaf}, who also proved (\emph{i}) the ramified
case, and (\emph{ii}) that in this special case of $PGL_n$, 
only the zero nilpotent orbit contributes (cf. \secref{sss:intro-existence}).

\end{rem}

\sssec{}

The goal of this paper is to prove (a refinement of) \conjref{c:Ramanu Intro} given by \conjref{c:Ramanu Intro strong}. 

\sssec{}

A proof of the ramified generalization of \conjref{c:Ramanu Intro}
has been claimed in \cite{GPT1}, which was part of OpenAI's 
Oct.~6th release. We do not purport to fully understand 
the argument in \emph{loc. cit}. at this point, but we can remark
on some differences:

\medskip

The present paper (\emph{i}) constructs 
Arthur parameters for unramified cuspidal eigenforms, (\emph{ii}) 
proves they are irreducible, (\emph{iii}) deduces Arthur-Ramanujan
from this irreducibility, and (\emph{iv}) shows that for a given an irreducible
Arthur parameter, the space of cusp forms corresponding to it
is at most one-dimensional.\footnote{And it is one dimensional if instead of cusp
forms we consider \emph{algebraic discrete series} (see \secref{r:fake} for what this means),
see \corref{c:discr series} and Remark \ref{r:Arth ell}.}

\medskip

By contrast, \cite{GPT1} does not construct an Arthur parameter (yet, its companion paper
\cite{GPT2} does, but does not prove its irreducibility), and the proof in {\it loc. cit.} proceeds by a different route. 
Neither of the cited papers prove multiplicity $\leq 1$ results.

%Furthermore, the proof presented in this paper has been obtained in 2025, and a mathematically
%complete draft has existed since June 2026. 
%
%\medskip
%
%So in this case, the primacy at proving \conjref{c:Ramanu Intro} is claimed by us (humans) over 
%them (machines). 

\ssec{A slight refinement} \label{ss:AR Intro bis}

In this subsection we will state a slightly more precise version of \conjref{c:Ramanu Intro}, by further restricting 
\eqref{e:cusp supp}. 

\sssec{}

For a reductive group $H$ over $\ol\BQ$,
let 
\begin{equation} \label{e:Weil elts Intro}
H^{\on{Weil}}\subset H(\ol\BQ)
\end{equation} 
be the subset consisting of elements $h$ such that: 

\medskip

\begin{itemize}

\item For every embedding $\ol\BQ\hookrightarrow \BC$, the image of $h$ in $H(\BC)$ is compact; 

\medskip

\item For every $\ell\neq p$ and every embedding $\ol\BQ\hookrightarrow \ol\BQ_\ell$, the image of $h$ in $H(\ol\BQ_\ell)$ is
compact (i.e., for any/some finite extension $\BQ_\ell \subset \sk_0$ such that $h\in H(\sk_0)$, it is compact as an element
of that locally compact group).

\end{itemize}

\bigskip

Note that for $H=\BG_m$, the above two conditions by definition mean that $h\in \ol\BQ$ is a Weil number of weight $0$. 

\bigskip

For a general $H$, the above condition can be reformulated as follows: 

\medskip

\begin{itemize}

\item The element $h$ is semi-simple and for every/some faithful representation $H\to GL_n$,
the eigenvalues of its image are Weil numbers of weight $0$.

\end{itemize}

\sssec{}

Assume now that $H$ is defined over $\BQ$. It is clear that the subset \eqref{e:Weil elts Intro} is invariant 
under the action of $\on{Gal}(\ol\BQ/\BQ)$ on $H(\ol\BQ)$.

\medskip

In particular, the subset
$$H^{\on{Weil}}\subset H(\sk)$$
makes sense for any algebraically closed field $\sk$ of characteristic zero. By definition,
$$H^{\on{Weil}}\subset H(\ol\BQ)$$
for any embedding $\ol\BQ\hookrightarrow \sk$. 

\sssec{} \label{sss:R Weil}

For $\sk$ as above, define 
\begin{equation} \label{e:subset R k}
\sR^{\on{Weil}}_{q,\bO,\sk}\subset (\cG/\!/\on{Ad}(\cG))(\sk)
\end{equation} 
to be the subset equal to the image of
$$q_\bO\cdot H_\bO^{\on{Weil}}\subset \cG(\sk)$$
under the projection
$$\cG(\sk)\to (\cG/\!/\on{Ad}(\cG))(\sk).$$

It is easy to see that the subset \eqref{e:subset R k} is canonically defined, i.e., is independent of any choices. 

\sssec{}

For the duration of this subsection we reimpose the assumption that $G$ is semi-simple. 

\medskip

Let 
\begin{equation} \label{e:cusp O k}
\sFunct_{\on{cusp}}(\Bun_G(\BF_q),\sk)^{\on{Weil},x}_\bO\subset \sFunct_{\on{cusp}}(\Bun_G(\BF_q),\sk)
\end{equation} 
be the subspace defined as in \eqref{e:cusp O C}, replacing the subset $\sR_{q_x,\bO,\BC}$ by $\sR^{\on{Weil}}_{q_x,\bO,\sk}$. 
Let
$$\sFunct_{\on{cusp}}(\Bun_G(\BF_q),\sk)^{\on{Weil}}_\bO:=\underset{x\in |X|}\cap\, \sFunct_{\on{cusp}}(\Bun_G(\BF_q),\sk)^{\on{Weil},x}_\bO.$$

\medskip

As in \eqref{e:Rama map C}, we have a map, which is a priori injective: 
\begin{equation} \label{e:Rama map k}
\underset{\bO}\oplus\, \sFunct_{\on{cusp}}(\Bun_G(\BF_q),\sk)^{\on{Weil}}_\bO\to \sFunct_{\on{cusp}}(\Bun_G(\BF_q),\sk).
\end{equation} 

\sssec{}

The strengthened form of the Arthur-Ramanujan conjecture reads:

\begin{conj} \label{c:Ramanu Intro strong}
The map \eqref{e:Rama map k} is an isomorphism (for any $\sk$, equivalently, for $\ol\BQ$). 
\end{conj} 

In this paper we will prove this conjecture, see \corref{c:Ramanu}(b). 

\sssec{}

Note that for $\sk=\BC$ we have
$$\sR^{\on{Weil}}_{q,\bO,\BC}\subset \sR_{q,\bO,\BC}$$ and hence
$$\sFunct_{\on{cusp}}(\Bun_G(\BF_q),\BC)^{\on{Weil}}_\bO\subset \sFunct_{\on{cusp}}(\Bun_G(\BF_q),\BC)_\bO.$$

\medskip

Hence, \conjref{c:Ramanu Intro strong} implies \conjref{c:Ramanu Intro}. 

\sssec{The existence of non-tempered, unramified cusp forms}\label{sss:intro-existence}

As far as we are aware, there are no examples
of non-tempered, everywhere unramified cusp forms in the literature.
The fact \cite{Be2} that every cuspidal \emph{sheaf}
is tempered \emph{in the categorical meaning} has contributed to the
confusion.

\medskip 

In Appendix \ref{s:so5} we somewhat remedy this by providing a single
example of a non-tempered, everywhere unramified cusp form. As is 
typical for such examples, it is for the group $SO_5$ and is constructed
via the $\theta$-correspondence.

\ssec{The stack of local systems and the excursion algebra} \label{ss:Exc Intro}

In this subsection we explain how to translate \conjref{c:Ramanu Intro strong} to a statement on the 
\emph{spectral side} of the Langlands correspondence. The fact of doing so is the reason why we 
could only treat the everywhere unramified case of the Arthur-Ramanujan conjecture.

\sssec{} \label{sss:GL Intro} 

By the same logic as above, in order to prove \conjref{c:Ramanu Intro strong}, it suffices to do so for $\sk=\ol\BQ_\ell$.

\medskip

The point of departure is the isomorphism 
\begin{equation} \label{e:GL Intro}
\sFunct_c(\Bun_G(\BF_q),\ol\BQ_\ell) \simeq\Tr(\Frob,\IndCoh_{\Nilp}(\LS^{\on{restr}}_\cG)),
\end{equation}
established in \cite[Corollary 1.5.6]{GR} (complemented by \cite{GPT3}, see Remark \ref{r:GPT2}), where:

\medskip

\begin{itemize}

\item $\LS^{\on{restr}}_\cG$ is the moduli space of $\cG$-local systems on $X$ \emph{with restricted variation}, as introduced
in \cite[Sect. 1.4]{AGKRRV1}, which is a quasi-smooth formal algebraic stack over $\ol\BQ_\ell$; 

\medskip

\item $\IndCoh_\Nilp(\LS^{\on{restr}}_\cG)$ is the full subcategory of $\IndCoh(\LS^{\on{restr}}_\cG)$ obtained by restricting
\emph{coherent singular support} to $\Nilp\subset \Sing(\LS^{\on{restr}}_\cG)$, see \cite[Sect. 21.2]{AGKRRV1};

\medskip

\item $\Frob$ denotes the automorphism of $\IndCoh_\Nilp(\LS^{\on{restr}}_\cG)$ given by pullback along the same-named 
automorphism of $\LS^{\on{restr}}_\cG$, induced by the automorphism of the \'etale site of $X$, given by pullback along 
the geometric Frobenius acting on $X$. 

\end{itemize}

\medskip

%Thus, the isomorphism \eqref{e:GL Intro} realizes $\sFunct_c(\Bun_G(\BF_q),\ol\BQ_\ell)$ as a direct summand of 
%\begin{equation} \label{e:Autom as Tr Frob Intro}
%\Tr(\Frob,\IndCoh_{\Nilp}(\LS^{\on{restr}}_\cG)).
%\end{equation} 

%\begin{rem}
%In the paper \cite{GR} it was conjectured that the inclusion 
%$$'\!\LS^{\on{restr}}_\cG\hookrightarrow \LS^{\on{restr}}_\cG$$
%is an equality.
%
%\medskip
%
%A proof of this conjecture is claimed in the paper \cite{GPT3}, which 
%was also part of the Oct.~6th release. 
%Two of us (D.G. and S.R.) intend to write an exposition of the argument. 
%
%\end{rem} 

\sssec{}

The monoidal action of $\QCoh(\LS^{\on{restr}}_\cG)$ on $\IndCoh_{\Nilp}(\LS^{\on{restr}}_\cG)$ gives rise to an action 
of the (commutative) algebra 
\begin{equation} \label{e:Exc as Tr Intro}
\Tr(\Frob,\QCoh(\LS^{\on{restr}}_\cG))
\end{equation}
on 
\begin{equation} \label{e:Autom as Tr Frob Intro}
\Tr(\Frob,\IndCoh_{\Nilp}(\LS^{\on{restr}}_\cG)).
\end{equation} 

\medskip

A standard calculation identifies
$$\Tr(\Frob,\QCoh(\LS^{\on{restr}}_\cG))\simeq \Gamma(\LS^{\on{arithm}}_\cG,\CO_{\LS^{\on{arithm}}_\cG})=:\on{Exc}(X,\cG),$$
where
$$\LS^{\on{arithm}}_\cG:=(\LS^{\on{restr}}_\cG)^{\Frob}.$$

\sssec{}

Under this identification, for a given closed point $x\in X$, the action of $\Sph(G)_{x,\ol\BQ_\ell}$ on $\sFunct_c(\Bun_G(\BF_q),\ol\BQ_\ell)$ corresponds to the action of 
$$\Sph^{\on{spec}}(\cG)_{x,\ol\BQ_\ell}\simeq \Gamma(\cG/\on{Ad}(\cG),\CO_{\cG/\on{Ad}(\cG)})$$
on \eqref{e:Autom as Tr Frob Intro} via the homomorphism
\begin{equation} \label{e:ev Intro}
\Gamma(\cG/\on{Ad}(\cG),\CO_{\cG/\on{Ad}(\cG)})\overset{\on{ev}^*_x}\to \Gamma(\LS^{\on{arithm}}_\cG,\CO_{\LS^{\on{arithm}}_\cG}),
\end{equation}
where $\on{ev}_x$ is the natural evaluation map
$$\LS^{\on{arithm}}_\cG\to \cG/\on{Ad}(\cG)$$
obtained by taking $(-)^{\Frob}$ from the same-named map
$$\LS^{\on{restr}}_\cG\to (\on{pt}/\cG)^{\on{deg}_x},$$
obtained by restricting local systems to $x$, where $\Frob$ acts on $(\on{pt}/\cG)^{\on{deg}_x}$ by the cyclic permutation. 

\sssec{}

An important feature of the homomorphism \eqref{e:ev Intro} is that it is \emph{finite} (see  \cite[Theorem 4.4.2(a)]{GaLiRe}), 
so the local finiteness condition with respect to $\Sph^{\on{spec}}(\cG)_{x,\ol\BQ_\ell}$ is
equivalent to that with respect to $\on{Exc}(X,\cG)$. 

\medskip

Hence, for $G$ semi-simple, we can identify $\sFunct_{\on{cusp}}(\Bun_G(\BF_q),\ol\BQ_\ell)$ with 
the subspace\footnote{The results of this paper imply that \eqref{e:Autom as Tr Frob Intro} is concentrated in cohomological degree $0$, which we will assume for the rest of the introduction in order to streamline the exposition.}
of \eqref{e:Autom as Tr Frob Intro}
that consists of vectors that are locally finite with respect to the action of $\on{Exc}(X,\cG)$. 

\medskip

From this point on, we move over to the spectral side, and our goal will be to describe the support of the corresponding subspace 
$$\Tr(\Frob,\IndCoh_{\Nilp}(\LS^{\on{restr}}_\cG))_{\on{Exc-finite}}\subset \Tr(\Frob,\IndCoh_{\Nilp}(\LS^{\on{restr}}_\cG))$$
inside 
$$\on{Specm}(\on{Exc}(X,\cG))=:\LS^{\on{arithm,coarse}}_\cG(\ol\BQ_\ell),$$
where
$$\Spec(\on{Exc}(X,\cG))=:\LS^{\on{arithm,coarse}}_\cG.$$

\sssec{}

Let $\bO$ be a nilpotent orbit. In \secref{sss:shifted action} we define a map
$$i_{\on{LS}}:\LS^{\on{arithm}}_{H_\bO}\to \LS^{\on{arithm}}_\cG;$$
this map is essentially the shift of the tautological map induced by the embedding $H_\bO\to \cG$ by the element $q_\bO$.

\medskip

Let 
\begin{equation} \label{e:i coarse Intro}
i^{\on{coarse}}_{\on{LS}}:\LS^{\on{arithm,coarse}}_{H_\bO}\to \LS^{\on{arithm,coarse}}_\cG
\end{equation} 
denote the induced map of the underlying coarse moduli spaces. This map is also finite, see \lemref{e:finite map}. 

\sssec{}

In addition, for $H_\bO$, as for any reductive group, we let
$$\LS^{\on{arithm,ell,coarse}}_{H_\bO}\subset \LS^{\on{arithm,coarse}}_{H_\bO}$$
be the union of connected components that are isomorphic to the point-scheme (note that it is empty unless $H_\bO$ has no connected center). 

\medskip

Let
$$\Tr(\Frob,\IndCoh_{\Nilp}(\LS^{\on{restr}}_\cG))_{\on{ell-}\!\bO}\subset \Tr(\Frob,\IndCoh_{\Nilp}(\LS^{\on{restr}}_\cG))$$
be the subspace consisting of vectors that are set-theoretically supported over the closed subscheme equal to the image of $\LS^{\on{arithm,ell,coarse}}_{H_\bO}$ under the map
$i^{\on{coarse}}_{\on{LS}}$. 

\medskip

It is not difficult to show that the above images for different orbits are pairwise disjoint. Thus, we obtain a map that is a priori injective:
\begin{equation} \label{e:Rama map ell}
\underset{\bO}\oplus\, \Tr(\Frob,\IndCoh_{\Nilp}(\LS^{\on{restr}}_\cG))_{\on{ell-}\!\bO}\to
\Tr(\Frob,\IndCoh_{\Nilp}(\LS^{\on{restr}}_\cG))_{\on{Exc-finite}}.
\end{equation}

\sssec{}

We will prove:

\begin{thm} \label{t:Rama ell}
The map \eqref{e:Rama map ell} is an isomorphism.
\end{thm}

\sssec{}

Note that \thmref{t:Rama ell} implies the assertion of \conjref{c:Ramanu Intro strong} for $\sk=\ol\BQ_\ell$. Indeed, this 
follows from the fact that for a reductive group $H$, a point of $\LS^{\on{arithm,ell,coarse}}_H$ corresponds to
a (unique, up to isomorphism) elliptic $H$-local system (see \propref{p:elliptic new}), which is automatically pure of 
weight $0$ (see \propref{p:Weil irred}). 

\medskip

Thus, from now on we will focus on the proof of \thmref{t:Rama ell}. 

\ssec{Method of proof} \label{ss:filtr Intro}

\sssec{}

Following \cite[Sect. 2.1]{GLR}, we introduce a filtration on the category $\IndCoh_{\Nilp}(\LS^{\on{restr}}_\cG)$, indexed 
by the poset of Ad-invariant closed subsets of the nilpotent cone of $\cg$, stable under the action of $\Frob$
$$Y\rightsquigarrow \IndCoh_Y(\LS^{\on{restr}}_\cG).$$

Taking $\Tr(\Frob,-)$ we obtain a filtration
$$Y \rightsquigarrow \Tr(\Frob,\IndCoh_Y(\LS^{\on{restr}}_\cG))$$
on $\Tr(\Frob,\IndCoh_{\Nilp}(\LS^{\on{restr}}_\cG))$, compatible with the action of $\on{Exc}(X,\cG)$. 

\medskip

Note that at this stage we do not know that the terms of the filtration, i.e. the objects
\begin{equation} \label{e:filtr Intro}
\Tr(\Frob,\IndCoh_Y(\LS^{\on{restr}}_\cG))\in \Vect
\end{equation} 
are classical (i.e., concentrated in cohomological degree $0$), nor that the transition maps (for $Y_1\subset Y_2$) are injective. 

\sssec{}

For a nilpotent orbit $\bO$, consider the corresponding subquotient
\begin{equation} \label{e:O subquot Intro}
\Tr(\Frob,\IndCoh_\bO(\LS^{\on{restr}}_\cG)).
\end{equation} 

We deduce the assertion of \thmref{t:Rama ell} from the combination of the following two:

\begin{thm} \label{t:subquotient Intro}
There exists an isomorphism
\begin{equation} \label{e:subquotient Intro}
\Tr(\Frob,\IndCoh_\bO(\LS^{\on{restr}}_\cG))\simeq \Gamma(\LS^{\on{arithm}}_{H_\bO},\CL_\bO),
\end{equation} 
where $\CL_\bO$ is a line bundle\footnote{This line bundle turns out to be (non-canonically) trivial
\emph{over the elliptic locus} (i.e., one that is relevant for cuspidal functions).} 
on $\LS^{\on{arithm}}_{H_\bO}$. Under this isomorphism, the action 
of $\on{Exc}(X,\cG)$ on the left-hand side corresponds to the action on the right-hand side via pullback
along $i^{\on{coarse}}_{\LS}$.
\end{thm}

This theorem appears in the main body of the paper as \thmref{t:main}.

\medskip

The second theorem is:

\begin{thm} \label{t:Exc Intro}
For every connected component $\CZ$ of $\LS^{\on{arithm}}_{H_\bO}$ we have:

\smallskip

\noindent{\em(a)} The algebra $\on{Exc}(X,H_\bO)_\CZ:=\Gamma(\CZ,\CO_\CZ)$ is classical and integral;

\smallskip

\noindent{\em(b)} The $\on{Exc}(X,H_\bO)_\CZ$-module 
$\Gamma(\CZ,\CL_\bO)$ is classical and torsion-free.

\end{thm}

This theorem appears as \thmref{t:torsion-free} in the main body of the paper. 

\sssec{}

Note that Theorems \ref{t:subquotient Intro} and \ref{t:Exc Intro} imply that: 

\medskip

\noindent{(i)} The subquotients \eqref{e:O subquot Intro} are classical, and hence so are the terms \eqref{e:filtr Intro},
and the transition maps are injective; 

\medskip

\noindent{(ii)} The subspace
$$\Tr(\Frob,\IndCoh_\bO(\LS^{\on{restr}}_\cG))_{\on{Exc-finite}}\subset \Tr(\Frob,\IndCoh_\bO(\LS^{\on{restr}}_\cG))$$
equals 
$$\Tr(\Frob,\IndCoh_\bO(\LS^{\on{restr}}_\cG))_{\on{ell-}\!\bO} \subset \Tr(\Frob,\IndCoh_\bO(\LS^{\on{restr}}_\cG)).$$

\medskip

The above points (i) and (ii) immediately imply the assertion of \thmref{t:Rama ell}. 

\begin{rem} \label{r:temp}
 
Note that the proof of \conjref{c:Ramanu Intro strong} indicated above shows that, under the isomorphism of \eqref{e:GL Intro}, 
the subspace
$$\sFunct_{\on{cusp}}(\Bun_G(\BF_q),\ol\BQ_\ell)^{\on{Weil},x}_\bO\subset \sFunct_{\on{cusp}}(\Bun_G(\BF_q),\ol\BQ_\ell)\subset 
\sFunct(\Bun_G(\BF_q),\ol\BQ_\ell)$$
goes over to the subspace of $\Tr(\Frob,\IndCoh_\Nilp(\LS^{\on{restr}}_\cG))$ 
contained in the filtration term
$$\Tr(\Frob,\IndCoh_{\ol\bO}(\LS^{\on{restr}}_\cG))$$ (where $\ol\bO$ is the closure of $\bO$) and projects injectively to 
$\Tr(\Frob,\IndCoh_{\bO}(\LS^{\on{restr}}_\cG))$. 

\medskip

We can interpret this as saying that the decomposition of $\sFunct_{\on{cusp}}(\Bun_G(\BF_q),\BC)$ according to
nilpotent orbits in $\cg$, which is of \emph{analytic} nature (in that it measures the degree of non-temperedness of 
a given cuspidal function) is related to the filtration on the category $\IndCoh_\Nilp(\LS^{\on{restr}}_\cG)$ according
to coherent singular support.

\medskip

The fact that these two phenomena are related has been expected since the inception of the theory of coherent singular
support in \cite{AG1}. So finally this expectation has received a concrete articulation. 

\end{rem}

\sssec{}

In fact, \thmref{t:Exc Intro} (=\thmref{t:torsion-free}) is almost known: point (a) is contained in \cite[Corollary 3.7.3]{GaLiRe}, and point (b)
is a small variation thereof.

\sssec{}

By contrast, \thmref{t:subquotient Intro} says something quite unexpected: it identifies a subquotient of 
the automorphic space for the group $G$ with the tempered part of the (twisted) automorphic space of a smaller
(but potentially disconnected) reductive group. We are not aware of any statement along these lines that had been known previously. 

\sssec{}

Finally, let us note that our proof of the Arthur-Ramanujan conjecture does \emph{not} involve any attempts to
deal with residues of Eisenstein series. An algebro-geometric interpretation of the latter remains a very
interesting open problem. 

\sssec{}

In the rest of the introduction we will outline the proof of \thmref{t:subquotient Intro}. 

\ssec{The functor of coefficient}

\sssec{}

The isomorphism \eqref{e:subquotient Intro} is obtained by applying the operation $\Tr(\Frob,-)$ to a certain functor
(which is \emph{not} an equivalence!), called the functor of coefficient, and denoted $\on{coeff}_{\bO,\on{micro}}^{\on{spec}}$. 

\medskip

The construction of this functor is substantially simpler when $\bO$ consists of \emph{even} nilpotent elements,
and this is the case that we will consider first.

\sssec{} \label{sss:steps Intro}

For even nilpotents, the line bundle $\CL_\bO$ is trivial, and the functor of coefficient, described in detail in 
\secref{s:microloc coeff even}, consists of the following steps:

\medskip

\begin{itemize}

\item An identification 
$$\IndCoh_{\bO}(\LS^{\on{restr}}_\cG)\simeq \IndCoh_{0,e}\left((\LS^{\on{restr}}_\cG)^\wedge_{\LS^{\on{restr}}_{P_e}}\right)$$
(see \propref{p:orbit functor}), where:

\medskip

\begin{itemize}

\item $e\in \bO$ is an element, and $\cP_e\subset \cG$ is the corresponding parabolic (the attractor locus of $\BG_m\subset SL_2$ 
that maps to $\cG$ via $\phi_e=\phi_\bO$);

\medskip

\item  For $\CY\to \CZ$, the notation $\CZ^\wedge_\CY$ stands for $\CY_\dr\underset{\CZ_\dr}\times \CZ$;

\medskip

\item $\IndCoh_0(\CZ^\wedge_\CY)$ is the full subcategory of $\IndCoh(\CZ^\wedge_\CY)$ that consists of objects whose pullback to $\CY$ lands
in $\QCoh(\CY)\subset \IndCoh(\CY)$;

\medskip

\item $\IndCoh_{0,e}\left((\LS^{\on{restr}}_\cG)^\wedge_{\LS^{\on{restr}}_{\cP_e}}\right)$ is a subcategory of 
$\IndCoh_{0}\left((\LS^{\on{restr}}_\cG)^\wedge_{\LS^{\on{restr}}_{\cP_e}}\right)$, singled out by a particular singular support condition,
see \secref{sss:Sing e};

\end{itemize}

\bigskip

\item A pull-push functor 
\begin{multline*}
\IndCoh_{0}\left((\LS^{\on{restr}}_\cG)^\wedge_{\LS^{\on{restr}}_{\cP_e}}\right)\to 
\IndCoh_0((\LS^{\on{restr}}_{H_\bO}\times \BG_a[-1])^\wedge_{\LS^{\on{restr}}_{H_\bO}})/\BG'_m)\simeq \\
\simeq \left(\QCoh(\LS^{\on{restr}}_{H_\bO})\otimes \IndCoh(\BG_a[-1])\right)^{\BG'_m},
\end{multline*}
which induces a functor
$$\IndCoh_{0,e}\left((\LS^{\on{restr}}_\cG)^\wedge_{\LS^{\on{restr}}_{\cP_e}}\right)\to 
\left(\QCoh(\LS^{\on{restr}}_{H_\bO})\otimes \IndCoh_{\BA^1-0}(\BG_a[-1])\right)^{\BG'_m},$$
where:

\medskip

\begin{itemize}

\item $\BG'_m$ is a copy of the multiplicative group, but thought of as the quotient of $\BG_m\subset SL_2$ by $\mu_2$, which acts \emph{non-trivially}
on $\LS^{\on{restr}}_{H_\bO}$ via the map $\mu_2\to Z(H_\bO)$;

\medskip

\item $\IndCoh_{\BA^1-0}(\BG_a[-1])$ is the localization of $\IndCoh(\BG_a[-1])$ corresponding to $$\BA^1-0\subset \BA^1\simeq \Sing(\BA^1);$$

\end{itemize}

\bigskip

\item An identification $\left(\QCoh(\LS^{\on{restr}}_{H_\bO})\otimes \IndCoh_{\BA^1-0}(\BG_a[-1])\right)^{\BG'_m}\simeq \QCoh(\LS^{\on{restr}}_{H_\bO})$.

\end{itemize} 

\sssec{}

The functor $\on{coeff}_{\bO,\on{micro}}^{\on{spec}}$ preserves compactness and is compatible with the action of $\Frob$. Hence, it induces a map
\begin{equation} \label{e:Tr coeff Intro}
\Tr(\Frob,\IndCoh_{\bO}(\LS^{\on{restr}}_\cG))\simeq \Tr(\Frob,\QCoh(\LS^{\on{restr}}_{H_\bO}))\simeq \Gamma(\LS^{\on{arithm}}_{H_\bO},\CO_{\LS^{\on{arithm}}_{H_\bO}}).
\end{equation}

A more precise version of \thmref{t:subquotient Intro} (which appears in the main body of the paper as \thmref{t:coeff e Frob new}) says that the map
\eqref{e:Tr coeff Intro} is an isomorphism (and satisfies the required linearity property).

\sssec{}

Let us indicate the strategy of how the fact that \eqref{e:Tr coeff Intro} is an isomorphism is proved. Stacks of the form $\CZ^\wedge_\CY$
admit a \emph{deformation to the normal cone}, see \cite[Chapter 8, Sect. 2.4]{GaRo2} with the special fiber being the total space of the $[1]$-shifted relative 
tangent bundle\footnote{I.e., normal bundle.} $T(\CY/\CZ)[1]$. 
(In the special case when $\CZ=\on{pt}$, this is the usual Hodge-to-de Rham deformation.)

\medskip

We apply this to  
$$(\LS^{\on{restr}}_\cG)^\wedge_{\LS^{\on{restr}}_{\cP_e}}.$$

This defines on $\Tr\left(\Frob,\IndCoh_{0,e}\Bigl((\LS^{\on{restr}}_\cG)^\wedge_{\LS^{\on{restr}}_{\cP_e}}\Bigr)\right)$ a structure of \emph{filtered} object of $\Vect$,
with associated graded being
\begin{equation} \label{e:gr Intro}
\Gamma((\LS^{'\!\on{arithm}}_{Z_\cG(e)})^\Rightarrow,\CO_{(\LS^{'\!\on{arithm}}_{Z_\cG(e)}})^\Rightarrow),
\end{equation} 
where:

\medskip

\begin{itemize}

\item $\LS^{'\!\on{arithm}}_{Z_\cG(e)}:=(\LS^{\on{restr}}_{Z_\cG(e)})^{'\!\Frob}$;

\medskip

\item $'\!\Frob$ is the product of $\Frob$ and the action of the element $q^{\frac{1}{2}}\in \BG_m\subset SL_2$, which acts on $Z_\cG(e)$ via $\phi_e$;

\medskip

\item The notation $(-)^\Rightarrow$ is the \emph{shearing operation} introduced in \secref{sss:shearing}, 
with respect to the natural $\BG'_m$-action on $\LS^{'\!\on{arithm}}_{Z_\cG(e)}$. 

\end{itemize}

\sssec{}

The functor $\on{coeff}_{\bO,\on{micro}}^{\on{spec}}$ deforms along with $(\LS^{\on{restr}}_\cG)^\wedge_{\LS^{\on{restr}}_{\cP_e}}$, and thus defines an 
upgrade of \eqref{e:Tr coeff Intro} to a map of filtered objects of $\Vect$. 

\medskip

The resulting map of associated graded is the (shearing of the) map
\begin{equation} \label{e:glob sect Intro}
\Gamma(\LS^{'\!\on{arithm}}_{Z_\cG(e)},\CO_{\LS^{'\!\on{arithm}}_{Z_\cG(e)}}) \to \Gamma(\LS^{\on{arithm}}_{H_\bO},\CO_{\LS^{\on{arithm}}_{H_\bO}}),
\end{equation}
given by pullback along
$$\LS^{\on{arithm}}_{H_\bO}\to \LS^{'\!\on{arithm}}_{Z_\cG(e)},$$
corresponding to 
$$H_e=Z_\cG(\phi_e)\hookrightarrow Z_\cG(e).$$

\sssec{}

If the objects involved were \emph{positively} filtered, in order to show that \eqref{e:Tr coeff Intro} is an isomorphism, it would be enough to show that
\eqref{e:glob sect Intro} is an isomorphism.

\medskip

However, these objects are \emph{not} positively filtered. In fact, the associated graded \eqref{e:gr Intro} is a priori concentrated in \emph{non-positive} degrees
(even though we ultimately show that only degree $0$ survives). 

\medskip

So an additional argument is needed to show that an isomorphism at the associated graded level implies an isomorphism at the filtered level.
The device for doing this is the notion of \emph{completeness}. It is introduced in \secref{ss:compl}, where a general assertion that guarantees completeness
is proved (this is our \thmref{t:completeness}).

\medskip

Here we should emphasize that the proof of the completeness statement is based on estimating cohomological degrees,
and its validity relies on the fact that we have performed the shearing operation mentioned above. 

\sssec{}

Once completeness is established, in order to prove that \eqref{e:Tr coeff Intro} is an isomorphism, it remains to show that the map
\eqref{e:glob sect Intro} is an isomorphism.

\medskip

This is done by a \emph{contraction-type} argument, which is a variation of one in the proof of \cite[Theorem 3.7.2]{GaLiRe}.

\medskip

This finishes the proof of the isomorphism part of \thmref{t:subquotient Intro}. The linearity part is proved by a direct calculation,
see \secref{ss:linearity}. 

\ssec{The odd case}

\sssec{}

We now consider the case when $e$ is an odd nilpotent. Let $\cg^1\subset \cg^{\geq 0}=\check\sfp_e\subset \cg$ be the subspace of elements that have weight $1$
with respect to $\BG_m\subset SL_2$. 

\medskip

Set $W:=\cg^{-1}\simeq (\cg^1)^*$, where we once and for all choose an invariant form $(-,-)$ in order to
identify $\cg$ with $\cg^*$. 

\medskip

We regard $W$ as a vector space equipped with an $H_\bO$-invariant symplectic form, given by $(e,[-,-])$. 

\sssec{}

Prior to describing the functor $\on{coeff}_{\bO,\on{micro}}^{\on{spec}}$ in the odd case, we need to explain what its target is. That
target is the category
$$\QCoh(\LS^{\on{restr}}_{H_\bO})_{\CG_\bO},$$
where $\CG_\bO$ is a certain canonically defined $\BG_m$-gerbe (in fact it is a $\mu_2$-gerbe) on $\LS^{\on{restr}}_{H_\bO}$, constructed
out of the symplectic vector space $W$. 

\medskip

Once the gerbe $\CG_\bO$ is constructed (and is endowed with a $\Frob$-equivariant structure), it gives rise to a line bundle on
$$(\LS^{\on{restr}}_{H_\bO})^{\Frob}\simeq \LS^{\on{arithm}}_{H_\bO},$$
and that is the line bundle $\CL_\bO$ that appears in \thmref{t:subquotient Intro}. 

\sssec{}

The assignment
$$\sigma\mapsto \on{C}^\cdot_{\on{et}}(X,W_\sigma)$$ 
is a \emph{generalized vector bundle} on $\LS^{\on{restr}}_{H_\bO}$, see \secref{sss:ampltd -1,1} for what this means;
we denote it by
$$\on{C}^\cdot_{\on{et}}(X,W)_{\LS^{\on{restr}}_{H_\bO}}.$$

The symplectic structure on $W$ gives rise to a \emph{non-degenerate quadratic form}, denoted $Q_{\LS^{\on{restr}}_{H_\bO}}$ on 
$\on{C}^\cdot_{\on{et}}(X,W)_{\LS^{\on{restr}}_{H_\bO}}[1]$ (see \secref{sss:orth}). A variant of the \emph{spin gerbe} construction
attaches to the above situation a $\mu_2$-gerbe on 
$\LS^{\on{restr}}_{H_\bO}$, see \secref{sss:spin gerbe stack}. This is the sought-for gerbe $\CG_\bO$.

\sssec{}

We now explain the construction of the functor $\on{coeff}_{\bO,\on{micro}}^{\on{spec}}$. It follows the steps parallel to those
in \secref{sss:steps Intro} with the following modifications:

\medskip

\begin{itemize}

\item $\IndCoh_{0,e}\left((\LS^{\on{restr}}_\cG)^\wedge_{\LS^{\on{restr}}_{\cP_e}}\right)$ is no longer a localization of
$\IndCoh_{0}\left((\LS^{\on{restr}}_\cG)^\wedge_{\LS^{\on{restr}}_{\cP_e}}\right)$, but rather a localization of a colocalization;

\medskip

\item The pull-push functor goes from $\IndCoh_{0}\left((\LS^{\on{restr}}_\cG)^\wedge_{\LS^{\on{restr}}_{\cP_e}}\right)$ to
$$\IndCoh_0\left((\on{Fib}(Q_{\LS^{\on{restr}}_{H_\bO}}))^\wedge_{\LS^{\on{restr}}_{H_\bO}}/\BG'_m\right),$$
where $\on{Fib}(Q_{\LS^{\on{restr}}_{H_\bO}})$ is the locus of zeros of the quadratic form $Q_{\LS^{\on{restr}}_{H_\bO}}$;

\medskip

\item The above pull-push functor restricts to a functor from $\IndCoh_{0,e}\left((\LS^{\on{restr}}_\cG)^\wedge_{\LS^{\on{restr}}_{\cP_e}}\right)$ to 
an appropriate subcategory\footnote{A variant of this category is usually referred to as the \emph{category of matrix factorizations}.} 
$$\IndCoh_{0,e}\left((\on{Fib}(Q_{\LS^{\on{restr}}_{H_\bO}}))^\wedge_{\LS^{\on{restr}}_{H_\bO}}/\BG'_m\right)\subset
\IndCoh_{0}\left((\on{Fib}(Q_{\LS^{\on{restr}}_{H_\bO}}))^\wedge_{\LS^{\on{restr}}_{H_\bO}}/\BG'_m\right),$$
which is also a localization of a colocalization;

\medskip

\item There is a canonical identification
$$\IndCoh_{0,e}\left((\on{Fib}(Q_{\LS^{\on{restr}}_{H_\bO}}))^\wedge_{\LS^{\on{restr}}_{H_\bO}}/\BG'_m\right)\simeq \QCoh(\LS^{\on{restr}}_{H_\bO})_{\CG_\bO}$$
(see \corref{c:mf formal mu 2 bis}(b)), constructed by identifying both sides with the category of Clifford modules. 

\end{itemize} 

\sssec{}

The functor
$$\on{coeff}_{\bO,\on{micro}}^{\on{spec}}:\IndCoh_{\bO}(\LS^{\on{restr}}_\cG)\to \QCoh(\LS^{\on{restr}}_{H_\bO})_{\CG_\bO}$$ preserves
compactness and is compatible with $\Frob$, and thus induces a map
\begin{equation} \label{e:Tr coeff Intro odd}
\Tr(\Frob,\IndCoh_{\bO}(\LS^{\on{restr}}_\cG))\to \Tr(\Frob,\QCoh(\LS^{\on{restr}}_{H_\bO})_{\CG_\bO})\simeq 
\Gamma(\LS^{\on{arithm}}_{H_\bO},\CL_\bO).
\end{equation}

A more precise form of \thmref{t:subquotient Intro} in the odd case says that the map \eqref{e:Tr coeff Intro odd} is an isomorphism;
this is \thmref{t:coeff e Frob odd new}(b) in the main body of the paper (the linearity assertion is proved in the same way as in the even case).

\sssec{}

The proof that \eqref{e:Tr coeff Intro odd} is an isomorphism follows the same strategy as in the even case, using the deformation to the normal cone
and a completeness argument. 

\medskip

Thus, one is reduced to showing that a certain map at the associated graded level is an isomorphism. However, the situation here is again
more complicated than in the even case, and a more elaborate argument involving weights is used to handle it, see 
Sect. \ref{ss:trace calc odd}-\ref{ss:proof of Claim}. 

\ssec{What else is (not) done in this paper?}

\sssec{}

In \secref{s:coeff dir} we give an alternative construction of the functor $\on{coeff}_{\bO,\on{micro}}^{\on{spec}}$. Namely,
we introduce a functor
$$\on{coeff}_{\bO}^{\on{spec}}:\IndCoh(\LS^{\on{restr}}_\cG)\to \QCoh(\LS^{\on{restr}}_{H_\bO})_{\CG_\bO}$$
by an explicit pull-push construction.  

\medskip

We show that it vanishes when restricted to the full subcategory 
$$\IndCoh_{\ol\bO-\bO}(\LS^{\on{restr}}_\cG)\subset \IndCoh_{\ol\bO}(\LS^{\on{restr}}_\cG)\subset \IndCoh_{\Nilp}(\LS^{\on{restr}}_\cG)
\subset \IndCoh(\LS^{\on{restr}}_\cG)$$
and that the induced functor
$$\IndCoh_{\bO}(\LS^{\on{restr}}_\cG)\simeq \IndCoh_{\ol\bO}(\LS^{\on{restr}}_\cG)/\IndCoh_{\ol\bO-\bO}(\LS^{\on{restr}}_\cG)\to 
\QCoh(\LS^{\on{restr}}_{H_\bO})_{\CG_\bO}$$
identifies with $\on{coeff}_{\bO,\on{micro}}^{\on{spec}}$. This is \thmref{t:two functors} in the main body of the paper
(for $e$ even) and \thmref{t:two functors odd} (for a general $e$). 

\sssec{}

Here is, however, a question that is \emph{not} answered in this paper, but which is of keen interest to us:

\medskip

Let us restrict the functor $\on{coeff}_{\bO}^{\on{spec}}$ to $\IndCoh_{\Nilp}(\LS^{\on{restr}}_\cG)$. We would like to know 
what this functor corresponds to on the automorphic side of the geometric Langlands equivalence.

\medskip

I.e., we would like to have an explicit description of the functor 
\begin{equation} \label{e:coeff autom}
\Shv_\Nilp(\Bun_G)\to \Shv_\Nilp(\Bun_{\check{H}_\bO})_{\on{temp}},
\end{equation}
where:

\medskip

If $H_\bO$ is connected, 

\medskip

\begin{itemize}

\item $\check{H}_\bO$ is the Langlands-dual of $H_\bO$;

\medskip

\item $\Shv_\Nilp(-)_{\on{temp}}\subset \Shv_\Nilp(-)$ is the tempered automorphic subcategory (see \cite[Sect. 1.7.5]{GR}). 

\end{itemize}

\medskip

If $H_\bO$ is disconnected, $\Shv_\Nilp(\Bun_{\check{H}_\bO})_{\on{temp}}$ is a category of unknown nature. 

\medskip

Note that the functors $\on{coeff}_{\bO,\on{micro}}^{\on{spec}}$ and $\on{coeff}_{\bO}^{\on{spec}}$ make sense in any
sheaf-theoretic context, in particular that of D-modules, so that above question applies also in this more general situation.

\sssec{}

The answer to the above question is known in the following cases:

\medskip

\begin{itemize}

\item When $\bO$ is the zero orbit. In this case, $H_\bO=\cG$, and the functor \eqref{e:coeff autom} is the projection
$$\Shv_\Nilp(\Bun_G)\to \Shv_\Nilp(\Bun_G)_{\on{temp}}.$$

\medskip

\item When $\bO$ is the regular nilpotent orbit. Assume for simplicity that $G$ is semi-simple and simply-connected; in this case $H_\bO=\{1\}$
and \eqref{e:coeff autom} is the functor
$$\on{C}_c^\cdot(\Bun_G,-):\Shv_\Nilp(\Bun_G)\to \Vect,$$
see \cite{Su}. 

\end{itemize}

\medskip

Presumably, one can combine the above cases and describe the functor \eqref{e:coeff autom} for any $\bO$ when $G=GL_n$.
However, the general case remains mysterious. An insight into this question is offered in \cite{Lys}. 

\sssec{}

The Arthur-Ramanujan conjecture in the case of function fields makes sense beyond the everywhere unramified 
situation. In this more general situation, we do have a \emph{conjectural} description of the automorphic space as categorical
trace (see \cite[Conjecture 3.5.9]{Ga}), but proving it is currently far beyond reach. Yet, one would want to prove the Arthur-Ramanujan conjecture. 

\medskip

What is more accessible is the description of the automorphic space as 
$$\Gamma(\LS^{\on{arithm,ram}}_\cG,\on{Drinf})$$
(see \cite{LZ}),  where:

\medskip

\begin{itemize}

\item $\LS^{\on{arithm,ram}}_\cG$ is a variant of $\LS^{\on{arithm}}_\cG$, where we allow ramification at a finite collection
of points of $X$;

\medskip

\item $\on{Drinf}\in \QCoh(\LS^{\on{arithm}}_\cG)$ is the object that encodes the cohomologies of shtukas. 

\end{itemize} 

\medskip

One can show that $\on{Drinf}$ carries the structure of \emph{derived D-module} (a notion that was introduced by D.~Beraldo
in \cite{Be}). One wonders whether one can use this structure to deduce the assertion parallel to our \thmref{t:Rama ell}. 

\medskip

We note that some of the aspects of the strategy\footnote{Namely, the proof of one of the two inequalities.} 
in \cite{GPT1} are related to the above ideas. 

\begin{rem}

We wish to point out that we are not aware of a viable statement that generalizes the Arthur-Ramanujan conjecture
that applies to more general shtuka cohomology; it really seems to be something specific about automorphic functions. 

\end{rem}

\sssec{}

Over number fields, the phenomenon of \emph{non-temperedness} is closely related to the action of the Lefschetz 
operator on the cohomology of Shimura varieties. 

\medskip

We wonder: can the action of the Lefschetz operator on shtuka cohomology be directly related to the phenomenon of coherent
singular support (cf. Remark \ref{r:temp})? 

\ssec{Organization of the paper}

\sssec{}

In the first two sections of this paper, we explain how the Arthur-Ramanujan conjecture follows from algebro-geometric
statements on the spectral side. However, we present the material in an order that is in some sense opposite to what we did 
in Sects. \ref{ss:AR Intro}-\ref{ss:filtr Intro}. 

\medskip

In \secref{s:filtration}, we recall the filtration on the category $\IndCoh_\Nilp(\LS^{\on{restr}}_\cG)$ by nilpotent orbits,
the induced filtration on the space of automorphic functions, and state \thmref{t:main}, which can be regarded as 
the main result of this paper. 

\medskip

In \secref{s:ell} we introduce the notion of \emph{ellipticity} for connected components of
$\LS^{\on{arithm}}_H$ and $\LS^{\on{arithm,coarse}}_H$ for a reductive group $H$. We show that
the support of the space of cuspidal automorphic functions, viewed as a module over the excursion algebra,
is contained in the union of the images of the elliptic loci of $\LS^{\on{arithm}}_{H_\bO}$ for the various nilpotent
orbits $\bO$, thereby proving the Arthur-Ramanujan
conjecture. 
%We also show how our results (combined with a host of other conjectures that are plausible, but some being unaccessible
%at the moment) implies the Arthur multiplicity formula, see \secref{ss:Arth mult}. 

\sssec{} 

Starting with \secref{s:microloc coeff even}, our goal is to prove \thmref{t:main}. 

\medskip

In \secref{s:microloc coeff even} we define the functor $\on{coeff}_{\bO,\on{micro}}^{\on{spec}}$ in the case of an even nilpotent,
and in \secref{s:microloc coeff odd} we generalize this construction to the odd (i.e., general) case. We state Theorems 
\ref{t:coeff e Frob new} and \ref{t:coeff e Frob odd new} that say that the map at the level of $\Tr(\Frob,-)$ defined by 
$\on{coeff}_{\bO,\on{micro}}^{\on{spec}}$ is an isomorphism (in the even and odd cases, respectively). 

\medskip

In \secref{s:coeff dir} we give an alternative (in a sense, more direct) construction of the coefficient functor, and 
prove that it is isomorphic to the one introduced in the previous two sections.

\sssec{}

In \secref{s:def} we recall and study the general procedure of \emph{deformation to the normal cone}
of categories of the form $\IndCoh_0(\CZ^\wedge_\CY)$ and their localizations/colocalizations. 

\medskip

We prove a key technical result, \thmref{t:completeness}, which says that filtered vector spaces obtained
by taking categorical traces on the above deformed families are complete. 

\sssec{}

In \secref{s:proof main} we apply the results of the previous section to reduce the assertions of 
Theorems \ref{t:coeff e Frob new} and \ref{t:coeff e Frob odd new} to a calculation at the associated graded
level.

\medskip

We then perform this calculation using a contraction principle, borrowed from \cite{GaLiRe}. 

\sssec{}

In \secref{s:epsilon} we prove that the line bundle $\CL_\bO$ that appears in \thmref{t:main} is pulled
back from the coarse moduli space. This relies on the computation of certain quadratic characters. 

\sssec{}

In Appendix \ref{s:spin} we develop the theory of Clifford modules and spin gerbes in the setting of
\emph{generalized} vector bundles. 

\medskip

In Appendix \ref{s:mf} we relate the category of Clifford modules to the \emph{category of matrix factorizations}. 

\sssec{}

In Appendix \ref{s:corigid} we develop the theory of \emph{corigid} monoidal categories (which has many parallels 
with the theory of semi-rigid categories from \cite[Appendix C]{AGKRRV1}). We use this to develop the formalism
of \emph{enhanced categorical trace} with respect to the actions of categories of the form $\Dmod(-)$. 

\ssec{Notation and conventions}

The notation and conventions in this paper follow those in \cite{GLR}. Here are, however, two pieces of notation that are used repeatedly in the paper: 

\sssec{The total space} \label{sss:total}

Let $\CY$ be a prestack and $\CE$ an object of $\QCoh(\CY)$. We let $\on{Tot}(\CE)$ denote a vector-space-in-prestacks over $\CY$ defined 
as follows: for a test affine DG scheme $S$
$$\Maps(S,\on{Tot}(\CE))=\{f:S\to \CY,\, s\in \tau^{\leq 0}(\Gamma(S,f^*(\CE)))\},$$
where $\tau^{\leq 0}(\Gamma(S,f^*(\CE))\in \Vect^{\leq 0}$ is considered as a connective spectrum, and hence a space. 

\medskip

For example, when $\CE$ is perfect of Tor amplitude $[0,n]$, we have
$$\on{Tot}(\CE)=\Spec_\CY(\Sym_{\CO_\CY}(\CE^*)).$$

When $\CY=\on{pt}$ and $\CE=\sk[1]$, we have $\on{Tot}(\CE)\simeq \on{pt}/\BG_a$. 

\medskip

That said, if $\CY=\on{pt}$ and $\CE$ corresponds to a classical vector space $V$, we will sometimes simply write $V$ 
instead of $\on{Tot}(V)$. 

\sssec{Shearing} \label{sss:shearing}

Let 
\begin{equation} \label{e:usual shearing}
\on{shear}:\Rep(\BG_m)\to \Rep(\BG_m)
\end{equation} 
be the (symmetric) monoidal automorphism that sends the standard representation $\on{St}\in \Rep(\BG_m)$ to
$\on{St}[-2]$. 

\medskip 

Let $\bC$ be a DG category equipped with a (weak) action of $\BG_m$. We will denote by $\bC^\Rightarrow$
its shearing, as introduced in \cite[Sect. A.2]{AG1}. I.e., 
$$\bC\simeq \Vect\underset{\Rep(\BG_m)}\otimes \bC^{\BG_m},$$
where the functor $\Rep(\BG_m)\to \Vect$ is 
$$\Rep(\BG_m)\overset{\on{shear}}\to \Rep(\BG_m)\overset{\on{oblv}}\to \Vect.$$

\medskip

For example, if $\bC=A\mod$, where $A$ is a $\BZ$-graded algebra
$$\bC^\Rightarrow=A^{\on{shear}}\mod.$$

\medskip

Let $\CY$ be a prestack acted on by $\BG_m$. We will use the notation
$$\QCoh(\CY^\Rightarrow):=\QCoh(\CY)^\Rightarrow \text{ and } \Dmod(\CY^\Rightarrow):=\Dmod(\CY)^\Rightarrow.$$

\ssec{Acknowledgements}

The first author crucially benefitted from discussions with K.~Lin and W.~Reeves: these discussions led to very substantial
simplifications in the proofs of \thmref{t:Exc Intro} and the fact that \eqref{e:glob sect Intro} is an isomorphism, as well as the contents
of Sects. \ref{ss:tr and dual}, \ref{ss:tr and dual D} and \ref{ss:Tr enh dR 2}. 

\medskip

We thank S.~Beilinson, D.~Ben-Zvi, V.~Drinfeld, M.~Harris,
D.~Kazhdan, K.~Lin, S.~Lysenko, A.~Okounkov, and Y.~Sakellaridis 
for many discussions about the spectral theory of automorphic
forms.

\medskip 

The third author warmly thanks D.~Ben-Zvi and A.~Venkatesh for collaborating
on originally constructing the functor $\on{coeff}_e^{\on{spec}}$, albeit in a form different 
from the one we present it (in \secref{s:coeff dir}).

\medskip

We also wish to explicitly recognize the enormous 
influence of \cite{De} and \cite{LLaf} on this 
work, which ought to be apparent to the reader. 

\medskip

AI was used to generate Sage code in Appendix \ref{s:so5}. In addition, we used AI to proofread the paper,
and it found a number of imprecisions, which we subsequently corrected. Finally, AI was used to automatically
correct misspelled words. 

\medskip

The work of the third author was supported by NSF grant DMS-2401526

\section{The associated graded of the filtration on the space of automorphic functions} \label{s:filtration}

In this section we recall, following \cite{GLR}, the filtration on the category of automorphic sheaves and the induced
filtration on the space of automorphic functions. 

\medskip

We state our main result, \thmref{t:main}, that describes the subquotient corresponding to a given nilpotent orbit
in terms of the stack of local systems with respect to the reductive part of the centralizer of elements on this orbit. 

\ssec{Recollections}

\sssec{}

We start with the isomorphism
\begin{equation} \label{e:classical L}
\sFunct_c(\Bun_G(\BF_q),\ol\BQ_\ell)\overset{\sL_G}\simeq \Gamma^{\IndCoh}(\LS_\cG^{\on{arithm}},\omega_{\LS_\cG^{\on{arithm}}})
\end{equation} 
of \cite[Equation (1.2)]{GLR}, where:

\medskip

\begin{itemize}

\item We think of the left-hand side of \eqref{e:classical L}  as 
$$\Tr(\Frob,\Shv_{\Nilp}(\Bun_G)),$$
see \cite{AGKRRV3}; 

\medskip 

\item We think of the right-hand side of \eqref{e:classical L} as
\begin{equation} \label{e:autom as trace}
\Tr(\Frob,\IndCoh_\Nilp(\LS_\cG^{\on{restr}})),
\end{equation} 
see \cite[Sect. 1.5]{GR} and references therein;

\medskip

\item The isomorphism  \eqref{e:classical L} is induced by the equivalence of categories
\begin{equation} \label{e:GLC}
\Shv_{\Nilp}(\Bun_G)\simeq \IndCoh_\Nilp(\LS_\cG^{\on{restr}})
\end{equation} 
of \cite[Theorem 1.3.9]{GR}. 

\end{itemize} 

\begin{rem} \label{r:GPT2}

In \cite{GR}, the isomorphism \eqref{e:GLC} is stated with the right-hand side replaced by
$\IndCoh_\Nilp({}'\!\LS_\cG^{\on{restr}})$, where
\begin{equation} \label{e:LS prime}
'\LS_\cG^{\on{restr}}\subset \LS_\cG^{\on{restr}}
\end{equation}
is the union of \emph{some} of the connected components.

\medskip

According to \cite[Conjecture 1.3.10]{GR}, the inclusion \eqref{e:LS prime} is an equality. 
This conjecture was proved in \cite{GR} for $G=GL_n$, and recently for any $G$ in
\cite{GPT3}. Two of us (D.G. and S.R.) intend to write an exposition of the argument. 

\medskip

That said, since this paper is concerned with the estimates on the space of automorphic functions
``from above",  the fact that \eqref{e:LS prime} is an equality is \emph{not} needed for the main results
of this paper, including the Arthur-Ramanujan conjecture.\footnote{The only exception is \corref{c:discr series}(b),
where one would have to replace ``$1$-dimensional" by ``$\leq 1$-dimensional".}  
The reader who is not willing to use it
should simply replace all occurrences of $\LS_\cG^{\on{restr}}$ by $'\!\LS_\cG^{\on{restr}}$.

\end{rem} 

\sssec{}

Denote
$$\on{Exc}(X,\cG):=\Gamma(\LS_\cG^{\on{arithm}},\CO_{\LS_\cG^{\on{arithm}}}).$$

We will regard $\sFunct_c(\Bun_G(\BF_q),\ol\BQ_\ell)$ as a module over $\on{Exc}(X,\cG)$ via $\sL_G$.

\medskip

Denote also 
$$\LS_\cG^{\on{arithm,coarse}}:=\Spec(\on{Exc}(X,\cG))$$
and denote by $\fr$ the projection
$$\LS_\cG^{\on{arithm}}\to \LS_\cG^{\on{arithm,coarse}}.$$

\sssec{} \label{sss:introd filtr}

We now recall (see \cite[Sect. 2.1]{GLR}) that $\IndCoh_\Nilp(\LS_\cG^{\on{restr}})$ carries a natural 
filtration by \emph{coherent singular support} 
$$Y\rightsquigarrow \IndCoh_Y(\LS_\cG^{\on{restr}})\subset \IndCoh_\Nilp(\LS_\cG^{\on{restr}}),$$
indexed by the poset of $\cG$-invariant closed subsets $Y$ of the nilpotent cone $\CN\subset \cg$. 

\medskip

Taking the categorical trace of Frobenius we obtain a filtration 
\begin{equation} \label{e:filtr terms}
Y\rightsquigarrow \Tr(\Frob,\IndCoh_Y(\LS_\cG^{\on{restr}}))
\end{equation} 
on 
$$\Tr(\Frob,\IndCoh_\Nilp(\LS_\cG^{\on{restr}})).$$

\medskip

This filtration is compatible with the $\on{Exc}(X,\cG)$-module structure by construction: it is obtained from the action of the 
(symmetric) monoidal category $\QCoh(\LS_\cG^{\on{restr}})$ on $\IndCoh_Y(\LS_\cG^{\on{restr}})$ by taking $\Tr(\Frob,-)$ 
and the identification 
$$\on{Exc}(X,\cG)=\Gamma(\LS_\cG^{\on{arithm}},\CO_{\LS_\cG^{\on{arithm}}})\simeq
\Tr(\Frob,\QCoh(\LS_\cG^{\on{restr}})).$$

%\medskip
%
%
%direct summand corresponding to $'\!\LS_\cG^{\on{restr}}\subset \LS_\cG^{\on{restr}}$, we obtain a filtration
%on \eqref{e:autom as trace}. 

%\medskip

\sssec{} \label{sss:the subquot}

For a given nilpotent orbit $\bO$, we let $\ol\bO$ denote its closure. Consider the quotient category
$$\IndCoh_\bO(\LS_\cG^{\on{restr}}):=\IndCoh_{\ol\bO}(\LS_\cG^{\on{restr}})/\IndCoh_{\ol\bO-\bO}(\LS_\cG^{\on{restr}}).$$

\medskip

The main character of this paper is the object
\begin{equation} \label{e:O quotient}
\Tr(\Frob,\IndCoh_\bO(\LS_\cG^{\on{restr}}))\in \Vect.
\end{equation} 

It acquires a natural module structure over $\on{Exc}(X,\cG)$ as in \secref{sss:introd filtr}: it is obtained by taking $\Tr(\Frob,-)$ of the canonical action of
$\QCoh(\LS_\cG^{\on{restr}})$ on $\IndCoh_\bO(\LS_\cG^{\on{restr}})$. 

\sssec{}

Our \thmref{t:main} stated below gives an explicit description of \eqref{e:O quotient} in terms of a subgroup $H_\bO\subset \cG$. 

\medskip

In particular, \corref{c:main} says that \eqref{e:O quotient} is concentrated in cohomological degree $0$. 

\medskip

By \cite[Corollaries 2.1.11 and 2.1.13]{GLR}, this implies:

\begin{cor} \label{c:filtr} \hfill

\smallskip

\noindent{\em(a)} The terms of the filtration \eqref{e:filtr terms} are all concentrated in cohomological degree $0$, and the maps
$$\Tr(\Frob,\IndCoh_Y(\LS_\cG^{\on{restr}}))\to \Tr(\Frob,\IndCoh_\Nilp(\LS_\cG^{\on{restr}}))$$
are injective;

\smallskip

\noindent{\em(b)} For a pair of closed subsets $Y_1,Y_2\subset \Nilp$, we have
$$\Tr(\Frob,\IndCoh_{Y_1}(\LS_\cG^{\on{restr}}))\cap \Tr(\Frob,\IndCoh_{Y_2}(\LS_\cG^{\on{restr}}))=
\Tr(\Frob,\IndCoh_{Y_1\cap Y_2}(\LS_\cG^{\on{restr}}))$$
and 
$$\Tr(\Frob,\IndCoh_{Y_1}(\LS_\cG^{\on{restr}}))+ \Tr(\Frob,\IndCoh_{Y_2}(\LS_\cG^{\on{restr}}))=
\Tr(\Frob,\IndCoh_{Y_1\cup Y_2}(\LS_\cG^{\on{restr}}))$$
as subspaces of $\Tr(\Frob,\IndCoh_\Nilp(\LS_\cG^{\on{restr}}))$.

\end{cor} 

\sssec{}

%The statement of \corref{c:filtr} implies parallel assertions for $\Tr(\Frob,\IndCoh_\Nilp(\LS_\cG^{\on{restr}}))$ replaced by
%$\Tr(\Frob,\IndCoh_\Nilp({}'\!\LS_\cG^{\on{restr}}))$.
%
%\medskip

Transporting across $\sL_G$, we obtain a filtration
$$Y\rightsquigarrow \sFunct_c(\Bun_G(\BF_q),\ol\BQ_\ell)_Y$$
on the space 
\begin{equation} \label{e:autom}
\sFunct_c(\Bun_G(\BF_q),\ol\BQ_\ell)
\end{equation} 
of compactly supported automorphic functions, such that:

\medskip

\begin{itemize}

\item The terms $\sFunct_c(\Bun_G(\BF_q),\ol\BQ_\ell)_Y$ of the filtration are all concentrated in cohomological degree $0$, and the maps
$$\sFunct_c(\Bun_G(\BF_q),\ol\BQ_\ell)_Y\to \sFunct_c(\Bun_G(\BF_q),\ol\BQ_\ell)$$
are injective;

\medskip

\item 
For a pair of closed subsets $Y_1,Y_2\subset \Nilp$, we have
$$\sFunct_c(\Bun_G(\BF_q),\ol\BQ_\ell)_{Y_1}\cap \sFunct_c(\Bun_G(\BF_q),\ol\BQ_\ell)_{Y_2}=
\sFunct_c(\Bun_G(\BF_q),\ol\BQ_\ell)_{Y_1\cap Y_2}$$
and 
$$\sFunct_c(\Bun_G(\BF_q),\ol\BQ_\ell)_{Y_1}+ \sFunct_c(\Bun_G(\BF_q),\ol\BQ_\ell)_{Y_2}=
\sFunct_c(\Bun_G(\BF_q),\ol\BQ_\ell)_{Y_1\cup Y_2}$$
as subspaces of $\sFunct_c(\Bun_G(\BF_q),\ol\BQ_\ell)$.

\end{itemize} 

\sssec{}

In what follows, for a given nilpotent orbit $\bO$, we will denote by
$$\sFunct_c(\Bun_G(\BF_q),\ol\BQ_\ell)_\bO$$
the subquotient
$$\sFunct_c(\Bun_G(\BF_q),\ol\BQ_\ell)_{\ol\bO}/\sFunct_c(\Bun_G(\BF_q),\ol\BQ_\ell)_{\ol\bO-\bO}.$$

Thus, $\sL_G$ induces an isomorphism
\begin{equation} \label{e:clL O}
\sFunct_c(\Bun_G(\BF_q),\ol\BQ_\ell)_\bO\simeq \Tr(\Frob,\IndCoh_\bO(\LS_\cG^{\on{restr}})).
\end{equation} 

\ssec{Description of the \texorpdfstring{$\bO$}{O}-subquotient}

\sssec{}

Fix a nilpotent orbit $\bO\subset \CN$. Let
$$\phi_\bO:SL_2\to \cG$$
be the corresponding Jacobson-Morozov homomorphism; it is well-defined up to conjugacy.

\medskip

Denote
$$H_\bO:=Z_{\cG}(\phi_\bO).$$

Note that $H_\bO$ is a (possibly, disconnected) reductive group.

\sssec{}

Consider the stack
$$\LS_{H_\bO}^{\on{arithm}}.$$

It has the properties described in \cite[Sect. 24.1.4]{AGKRRV1} (the fact that $H_\bO$ may be disconnected plays no role). 

\medskip

In \secref{ss:line bundle} we will define a 2-torsion line bundle $\CL_{\bO}$ (i.e., a $\mu_2$-torsor) on $\LS_{H_\bO}^{\on{arithm}}$. 
This line bundle is tautologically trivial if $\bO$ is \emph{even} (see \secref{sss:even} for what this means). 

\medskip

Consider the object
\begin{equation} \label{e:the subquotient}
\Gamma(\LS_{H_\bO}^{\on{arithm}},\CL_{\bO})\in \Vect.
\end{equation} 

It is naturally a module over
$$\on{Exc}(X,H_\bO)=\Gamma(\LS_{H_\bO}^{\on{arithm}},\CO_{\LS_{H_\bO}^{\on{arithm}}}).$$

\sssec{} \label{sss:shifted action}

We define the \emph{shifted} action of $\on{Exc}(X,\cG)$
on \eqref{e:the subquotient} by precomposing the above action of $\on{Exc}(X,H_\bO)$ with the homomorphism
\begin{equation} \label{e:shifted homomorphism}
\on{Exc}(X,\cG)\to \on{Exc}(X,H_\bO),
\end{equation}
given by restriction along
\begin{equation} \label{e:shifted map}
i_{\LS}:\LS_{H_\bO}^{\on{arithm}}\to \LS_\cG^{\on{arithm}},
\end{equation} 
equal to the composition
\begin{equation} \label{e:shifted map bis}
\LS_{H_\bO}^{\on{arithm}} \to \LS_{H_\bO}^{\on{arithm}}\times \LS_{\BG_m}^{\on{arithm}}\simeq 
\LS_{H_\bO\times \BG_m}^{\on{arithm}} \to \LS_{H_\bO\times SL_2}^{\on{arithm}} \to  \LS_\cG^{\on{arithm}},
\end{equation} 
where:

\medskip

\begin{itemize}

\item The first arrow is the identity map along the first factor, and along the second factor it is the constant map
that creates the geometrically trivial $\BG_m$-local system with the action of $\Frob$ given by $q^{\frac{1}{2}}$;

\medskip

\item The last arrow is induced by the map $H_\bO\times SL_2\to \cG$, which is the natural embedding on $H_\bO$
and $\phi_\bO$ on $SL_2$. 

\end{itemize} 

\medskip

In what follows we will denote by $i^{\on{coarse}}_{\LS}$ the resulting map
$$\LS_{H_\bO}^{\on{arithm,coarse}}\to \LS_\cG^{\on{arithm,coarse}}.$$

\sssec{} \label{sss:shifted map can}

The map \eqref{e:shifted map} depends on the choice of $q^{\frac{1}{2}}$. A more canonical way to phrase this is as follows:

\medskip

Consider the stack
$$\LS_{H_\bO}^{\on{arithm},q} :=\LS_{H_\bO}^{\on{arithm}} \overset{\mu_2}\times \sqrt q,$$
where:

\medskip

\begin{itemize}

\item $\sqrt q$ is the $\mu_2$-torsor of square roots of $q$;

\medskip

\item The action of $\mu_2$ on $\LS_{H_\bO}^{\on{arithm},q}$ is given by altering the Weil structure on a given
local system by multiplication by the image of $-1\in \mu_2\to Z_{H_{\bO}}$, where the map $\mu_2\to  Z_{H_{\bO}}$
is induced by the composition 
$$\mu_2\subset \BG_m \overset{\phi_\bO}\to \cG.$$

\end{itemize} 

\medskip

We have a canonically defined map
\begin{equation} \label{e:shifted map can}
\LS_{H_\bO}^{\on{arithm},q}\to  \LS_\cG^{\on{arithm}},
\end{equation}
and as we will see in \secref{sss:line bundle can}, the line bundle $\CL_\bO$ is canonically defined on $\LS_{H_\bO}^{\on{arithm},q}$.

\medskip

A choice of $q^{\frac{1}{2}}$ identifies 
$$\LS_{H_\bO}^{\on{arithm},q}\simeq \LS_{H_\bO}^{\on{arithm}},$$
and the map \eqref{e:shifted map can} with \eqref{e:shifted map}.

\sssec{}

The main result of this paper reads:

\begin{thm} \label{t:main}
There exists a canonical isomorphism
\begin{equation} \label{e:main}
\Tr(\Frob,\IndCoh_\bO(\LS_\cG^{\on{restr}})) \simeq \Gamma(\LS_{H_\bO}^{\on{arithm}},\CL_{\bO}),
\end{equation} 
compatible with the actions of $\on{Exc}(X,\cG)$, where:

\medskip

\begin{itemize}

\item The action on the left-hand side is the one specified in \secref{sss:the subquot}; 

\medskip

\item The action on the right-hand side is the shifted action specified in \secref{sss:shifted action}.

\end{itemize}

\end{thm} 

\begin{rem}
A more precise version of \thmref{t:main} will be stated as Theorem(s) \ref{t:coeff e Frob new} and \ref{t:coeff e Frob odd new}. 
These theorems specify a functor 
\begin{equation} \label{e:main functor}
\IndCoh_\bO(\LS_\cG^{\on{restr}})\to \QCoh(\LS^{\on{restr}}_{H_{\bO}})_{\CG_{\bO}},
\end{equation}
whose trace of Frobenius is the isomorphism \eqref{e:main}.\footnote{In Theorem(s) \ref{t:coeff e Frob new} and \ref{t:coeff e Frob odd new},
we use the notations $\sH_e$ instead of $H_\bO$ and $\CG_e$ instead of $\CG_\bO$.} 

\medskip

Note, however, that the functor \eqref{e:main functor} itself is \emph{not} an equivalence\footnote{It is not, even in the simplest case when $X=\BP^1$.}.  

\end{rem} 

\sssec{}

In addition, we will prove:

\begin{thm} \label{t:torsion-free} \hfill

\medskip

\noindent{\em(a)} For a given connected component $\CZ$ of $\LS_{H_\bO}^{\on{arithm}}$, the $\ol\BQ_\ell$-algebra
$$\on{Exc}(X,H_\bO)_\CZ:=\Gamma(\CZ,\CO_\CZ)$$
is classical and integral; 

\medskip

\noindent{\em(b)} For every connected component $\CZ$ of $\LS_{H_\bO}^{\on{arithm}}$, the $\on{Exc}(X,H_\bO)_\CZ$-module
$\Gamma(\CZ,\CL_\bO)$ is classical and torsion-free. 

\end{thm}

Note that the assertion of \thmref{t:torsion-free}(a) coincides with \cite[Corollary 3.7.3]{GaLiRe}. 

\sssec{}

In particular, combining Theorems \ref{t:main} and \ref{t:torsion-free}(b) we obtain:

\begin{cor} \label{c:main}
The object \eqref{e:O quotient} is concentrated in cohomological degree $0$.
\end{cor} 

\ssec{Proof of \thmref{t:torsion-free}} \label{ss:proof torsion-free}

\sssec{}

Let 
$$\LS_{H_\bO}^{\on{restr},0}\to \LS_{H_\bO}^{\on{restr}} \text{ and } \LS_{H_\bO}^{\on{arithm},0}\to \LS_{H_\bO}^{\on{arithm}}$$
be as in \cite[Sects. 3.3.3 and 3.6.4]{GaLiRe}. 

\medskip

Consider the resulting maps
\begin{equation} \label{e:restr to 0}
\Gamma(\LS_{H_\bO}^{\on{arithm}},\CO_{\LS_{H_\bO}^{\on{arithm}}})\to \Gamma(\LS_{H_\bO}^{\on{arithm},0},\CO_{\LS_{H_\bO}^{\on{arithm},0}}).
\end{equation}
and 
\begin{equation} \label{e:restr to 0 L}
\Gamma( \LS_{H_\bO}^{\on{arithm}},\CL_\bO)\to \Gamma(\LS_{H_\bO}^{\on{arithm},0},\CL_\bO|_{\LS_{H_\bO}^{\on{arithm},0}}).
\end{equation}

According to \cite[Theorem 3.7.2]{GaLiRe}, the map \eqref{e:restr to 0} is an isomorphism. 
We claim that the map \eqref{e:restr to 0 L} is also an isomorphism. Indeed, the proof of \cite[Theorem 3.7.2]{GaLiRe}
applies in this case as well.

\sssec{}

Let us recall the explicit description of the stack $\LS_{H_\bO}^{\on{arithm},0}$, following \cite[Sect. 6.3.5]{GaLiRe}. 

\medskip

Fix a point $\sigma\in \LS_{H_\bO}^{\on{arithm},0}$, and let $\sigma_g\in  \LS_{H_\bO}^{\on{restr},0}$ be the underlying geometric local system; 
by assumption, $\sigma_g$ is semi-simple. Set 
$$H_\sigma:=\on{Aut}(\sigma_g).$$

The Weil structure on $\sigma_g$ provided by $\sigma$ gives rise to an automorphism of $H_\sigma$, to be denoted $\phi_\sigma$. With these
notations, the connected component of $\LS_{H_\bO}^{\on{arithm},0}$ containing $\sigma$ identifies with
$$H^0_\sigma/\on{Ad}_{\phi_\sigma}(H^1_\sigma),$$
where:

\medskip

\begin{itemize}

\item $H^0_\sigma$ denotes the neutral connected component of $H_\sigma$;

\medskip

\item $H^1_\sigma$ denotes the union of connected components of $H_\sigma$ that are preserved by $\phi_\sigma$;

\medskip

\item $\on{Ad}_{\phi_\sigma}$ refers to the action of $H_\sigma$ on itself by $\phi_\sigma$-twisted conjugacy.

\end{itemize} 

\sssec{}

The isomorphisms \eqref{e:restr to 0} and \eqref{e:restr to 0 L} and the above description of connected components of $\LS_{H_\bO}^{\on{arithm},0}$
make the assertion of \thmref{t:torsion-free} manifest:

\medskip

First, connected components of $\LS_{H_\bO}^{\on{arithm}}$ are in bijection with connected components of
$$\LS_{H_\bO}^{\on{arithm,coarse}}:=\Spec(\on{Exc}(X,H_\bO)),$$
and the latter are in bijection with connected components of $\LS_{H_\bO}^{\on{arithm},0}$.

\medskip

For a given connected component $\CZ^0$ of $\LS_{H_\bO}^{\on{arithm},0}$, the maps
$$\Gamma(\CZ^0,\CO_{\CZ^0})\simeq \Gamma(H^0_\sigma/\on{Ad}_{\phi_\sigma}(H^1_\sigma),\CO_{H^0_\sigma/\on{Ad}_{\phi_\sigma}(H^1_\sigma)})
\to \Gamma(H^0_\sigma,\CO_{H^0_\sigma})$$
and 
$$\Gamma(\CZ^0,\CL_\bO|_{\CZ^0})\simeq \Gamma(H^0_\sigma/\on{Ad}_{\phi_\sigma}(H^1_\sigma),\CL_\bO|_{H^0_\sigma/\on{Ad}_{\phi_\sigma}(H^1_\sigma)})
\to \Gamma(H^0_\sigma,\CL_\bO|_{H^0_\sigma})$$
are injective (in every cohomological degree) since $H^1_\sigma$ is reductive. 

\medskip

Hence, it is enough to show that:

\medskip

\noindent{(a)} $\Gamma(H^0_\sigma,\CO_{H^0_\sigma})$ is classical and integral;

\medskip

\noindent{(b)} $\Gamma(H^0_\sigma,\CL_\bO|_{H^0_\sigma})$ is classical and torsion-free as a $\Gamma(H^0_\sigma,\CO_{H^0_\sigma})$ -module.

\medskip

However, both assertions are evident since $H^0_\sigma$ is a smooth scheme. 

\qed[\thmref{t:torsion-free}]

\ssec{Structure of the line bundle}

\sssec{}

Let $\sigma$ be a \emph{semi-simple} Weil local system with respect to $H_\bO$. 

\medskip

The fiber of the (2-torsion) line bundle $\CL_\bO$ at $\sigma$ gives rise to a character
\begin{equation} \label{e:the character}
\epsilon_\sigma:\on{Aut}(\sigma)\to \pm 1.
\end{equation} 

In addition, J.~Arthur assigns to $\sigma$ a character
\begin{equation} \label{e:Arth character}
\epsilon^{\on{Arth}}_\sigma:\on{Aut}(\sigma)\to \pm 1;
\end{equation} 
we will recall the definition in \secref{ss:epsilon a}.

\sssec{}

In \secref{s:epsilon} we will prove:

\begin{thm} \label{t:epsilon factor} \hfill

\smallskip

\noindent{\em(a)} The character $\epsilon^{\on{Arth}}_\sigma$ is trivial. 

\smallskip

\noindent{\em(b)} The character $\epsilon_\sigma$ of \eqref{e:the character} is trivial. 

\end{thm} 

We thank Daniel Li-Huerta for informing us of {(a)} and communicating to us the proof,
which we reproduce. 

\begin{rem}
The reason we bring up Arthur's characters \eqref{e:Arth character} will be explained in Remark
\ref{r:Arth mult conj}.
\end{rem}

\sssec{}

In \secref{ss:bootstrap}, from \thmref{t:epsilon factor} we will deduce: 

\begin{thm} \label{t:line bundle triv}
The line bundle $\CL_\bO$ is canonically isomorphic to the pullback along
$$\fr:\LS_{H_\bO}^{\on{arithm}}\to \LS_{H_\bO}^{\on{arithm,coarse}}$$
of a line bundle, denoted $\CL^{\on{coarse}}_\bO$, on $\LS_{H_\bO}^{\on{arithm,coarse}}$.
\end{thm} 

\sssec{}

Thus, combining with the isomorphism \eqref{e:clL O} and \thmref{t:main}, we obtain:
\begin{cor}  \label{c:autom O subquot}
There exists an isomorphism
$$\sFunct_c(\Bun_G(\BF_q),\ol\BQ_\ell)_\bO\simeq \Gamma(\LS_{H_\bO}^{\on{arithm,coarse}},\CL_\bO^{\on{coarse}}).$$
\end{cor}

\begin{rem} 

We denote the direct sum
$$\underset{\bO}\oplus\, \sFunct_{c}(\Bun_G(\BF_q),\ol\BQ_\ell)_\bO$$
by 
$$L^2_{\on{alg}}(\Bun_G(\BF_q),\ol\BQ_\ell),$$
and refer to it as the \emph{algebraic $L^2$} of $\Bun_G(\BF_q)$
(in \cite{GLR} we called it \emph{fake} automorphic functions). This notation
is motivated by the Arthur decomposition conjecture, see \cite[Conjectures 3.1.7 and 3.3.3]{GLR}.

\medskip

Thus, from \corref{c:autom O subquot}, we obtain an identification
$$L^2_{\on{alg}}(\Bun_G(\BF_q),\ol\BQ_\ell)\simeq \underset{\bO}\oplus\, \Gamma(\LS_{H_\bO}^{\on{arithm,coarse}},\CL_\bO^{\on{coarse}}).$$

\end{rem} 

\section{Ellipticity, local finiteness and the Arthur-Ramanujan conjecture} \label{s:ell}

In this section, we will use theorems from the previous section to deduce the Arthur-Ramanujan conjecture. 

\ssec{Digression: elliptic local systems} \label{ss:ell new new}

In this subsection we recall the notion of \emph{ellipticity} of a local system. 

\sssec{} \label{sss:R-irred}

Let us first recall what it means for an $H$-local system to be irreducible, where 
$H$ is a reductive, but not necessarily connected, group.

\medskip

Recall the notion of an R-parabolic\footnote{``R" stands for Richardson.} subgroup in $H$, see \cite{Ri,BMR}. Namely, 
this is a subgroup obtained as the attractor locus for the action of $\BG_m$ on $H$ by conjugation corresponding 
to a cocharacter $\BG_m\to H$.

\medskip

We shall say that an $H$-local system is \emph{irreducible} if it does not admit a reduction to a proper R-parabolic.

\sssec{}

We have the following assertion, essentially borrowed from \cite{BMR}: 

\begin{lem} \label{l:R-irred}
Suppose that an $H$-local system is semi-simple. Then it is irreducible if and only if it does \emph{not} admit a reduction
to the centralizer of a non-central cocharacter $\BG_m\to H$.
\end{lem}

\begin{proof}

Let us view a local system $\sigma$ as a homomorphism
$$\pi_1\to H,$$
where $\pi_1$ is the relevant version of the fundamental group.

\medskip

One direction is clear: if the image of $\sigma$ lands in $Z_H(\lambda)$ for $\BG_m\overset{\lambda}\to H$, 
then $Z_H(\lambda)$ is the R-Levi subgroup of the R-parabolic $P_\lambda:=\on{Attr}(\on{Ad}_\lambda)$. If
$\lambda$ is non-central, then $P_\lambda$ is a proper R-parabolic. 

\medskip

In the opposite direction, assume that $\sigma$ factors via $P_\lambda$ for a proper R-parabolic
(and hence $\lambda$ is non-central). Since $\sigma$
was assumed semi-simple, the Zariski closure of $\on{Im}(\sigma)$ is a reductive group. 
Hence, it is contained in an R-Levi subgroup of $P_\lambda$. Hence, up to conjugation, it factors
via $Z_H(\lambda)$.

\end{proof} 

\sssec{}

We shall say that an $H$-local system is \emph{elliptic} if it is irreducible and the group of its automorphisms
is finite. 

\medskip

Note that, given the first condition, the second condition is equivalent to the requirement that $H$ 
has no connected center. 

\sssec{}

Here is a basic feature of elliptic local systems:

\begin{prop} \label{p:Weil irred}
Let $\sigma$ be an elliptic Weil local system with respect to $H$. Then $\sigma$ is pure of weight $0$.
\end{prop} 

\begin{proof}

The proof of \cite[Proposition 25.4.6]{AGKRRV1} applies. 

\end{proof}

\begin{rem}
Note that the proof of \cite[Proposition 25.4.6]{AGKRRV1} uses the key output of \cite{LLaf}, namely,
that any Weil local system of vector spaces is mixed.
\end{rem} 

\ssec{Elliptic connected components}  \label{ss:ell conn comp}

\sssec{}

For a (not necessarily connected) reductive group $H$ we shall say that a connected component $\CZ$ of $\LS_H^{\on{arithm}}$
is \emph{elliptic} if 
$$\on{Exc}(X,H)_\CZ:=\Gamma(\CZ,\CO_\CZ)\simeq \ol\BQ_\ell.$$ 

\sssec{}

The above definition is justified by the following:

\begin{prop}  \label{p:elliptic new}
Let $\CZ$ be a connected component of $\LS_H^{\on{arithm}}$, and let $\sigma$ be 
\emph{a semi-simple} Weil $H$-local system lying on $\CZ$. The following conditions are equivalent:

\smallskip

\noindent{\em(i)} $\sigma$ is elliptic. 

\smallskip

\noindent{\em(ii)} $\CZ$ is of the form $\on{pt}/\Gamma$, where $\Gamma$ is a finite group. 

\smallskip

\noindent{\em(iii)} $\CZ$ is elliptic. 

\end{prop} 

\begin{proof}

The implication (ii) $\Rightarrow$ (iii) is obvious. 

\medskip

Suppose that (iii) holds, i.e., $\CZ$ is an elliptic connected component. Then the argument in \cite[Sect. 2.6.4-2.6.5]{GLR} shows that $\sigma$
cannot factor through the centralizer of \emph{any} non-trivial cocharacter $\BG_m\to H$. Hence, $\sigma$ is
irreducible and $H$ has no connected center, i.e., (i) holds. 

\medskip

Finally, assume that (i) holds. Then the proof of \cite[Theorem 24.1.6]{AGKRRV1}, combined with \propref{p:Weil irred} above, 
applies, and we deduce that $\CZ$ is isomorphic to $\on{pt}/\Gamma$ (with $\Gamma$ finite).

\end{proof}

\sssec{}

Let 
$$\LS_H^{\on{arithm,ell}}\subset \LS_H^{\on{arithm}}$$
be the substack equal to the union of elliptic connected components.

\medskip

Thus, we obtain that the map
$$\fr:\LS_H^{\on{arithm}}\to \LS_H^{\on{arithm,coarse}}:=\Spec(\on{Exc}(X,H))$$
induces a bijection between the following sets:

\medskip

\begin{enumerate}

\item The subset $\pi_0(\LS_H^{\on{arithm,ell}})\subset \pi_0(\LS_H^{\on{arithm}})$;

\medskip

\item The subset of $\pi_0(\LS_H^{\on{arithm,coarse}})$ corresponding to connected components 
of $\LS_H^{\on{arithm,coarse}}$ isomorphic to $\on{pt}$; denote the corresponding subscheme 
by $\LS_H^{\on{arithm,ell,coarse}}$; 

\medskip

\item (assuming that $H$ has no connected center), the set of isomorphism classes of irreducible Weil $H$-local systems. 

\end{enumerate} 

\ssec{Ellipticity and local finiteness} \label{ss:ell 2 new}

Fix a nilpotent orbit $\bO$, and consider the corresponding reductive group $H_\bO$. Consider the stack $\LS_{H_\bO}^{\on{arithm}}$
and the substack
$$\LS_{H_\bO}^{\on{arithm,ell}}\subset \LS_{H_\bO}^{\on{arithm}}.$$

\sssec{}

We claim: 

\begin{prop} \label{p:elliptic}
Under the identification of \thmref{t:main}, the subspace of $$\Tr(\Frob,\IndCoh_\bO(\LS_\cG^{\on{restr}}))$$
that consists of vectors locally finite with respect to the action of $\on{Exc}(X,\cG)$ corresponds to the subspace of
$\Gamma(\LS_{H_\bO}^{\on{arithm}},\CL_{\bO})$ 
consisting of sections supported over $\LS_{H_\bO}^{\on{arithm,ell}}$. 
\end{prop} 

\begin{proof}

For a given connected component $\CZ$ of $\LS_{H_\bO}^{\on{arithm}}$,
the action of $\on{Exc}(X,\cG)$ on $\Gamma(\CZ,\CL_{\bO})$ factors via a homomorphism
$$\on{Exc}(X,\cG)\to \on{Exc}(X,H_\bO)_\CZ:=\Gamma(\CZ,\CO_\CZ).$$

Hence, if $\CZ$ is elliptic, the above action factors via a homomorphism
$$\on{Exc}(X,\cG)\to \ol\BQ_\ell.$$

This proves the inclusion in one direction. To prove the inclusion in the opposite direction we claim:

\begin{lem} \label{e:finite map}
The homomorphism
$$\on{Exc}(X,\cG)\to \on{Exc}(X,H_\bO),$$
induced by the map $i_{\LS}$ of \eqref{e:shifted map}, is finite.
\end{lem} 

Assuming the lemma, we obtain that the subspace of \eqref{e:O quotient} that consists of vectors 
locally finite with respect to the action of $\on{Exc}(X,\cG)$ corresponds under the identification of \thmref{t:main}
to the subspace of \eqref{e:the subquotient}
consisting of vectors that are locally finite with respect to $\on{Exc}(X,H_\bO)$.

\medskip

Thus, we need to show that the latter subspace consists of sections supported over elliptic connected 
components of $\LS_{H_\bO}^{\on{arithm}}$.

\medskip

We can work with one connected component at a time. Let $\CZ$ be a connected component 
such that $\Gamma(\CZ,\CL_\bO)$ contains a submodule with respect
to $\on{Exc}(X,H_\bO)_\CZ$ that is finite-dimensional as a vector space. 

\medskip

By \thmref{t:torsion-free}(b), $\Gamma(\CZ,\CL_\bO)$
is torsion-free over $\on{Exc}(X,H_\bO)_\CZ$. Hence, $\on{Exc}(X,H_\bO)_\CZ$
is finite-dimensional. By \thmref{t:torsion-free}(a), it is a domain. Hence, it is isomorphic to $\ol\BQ_\ell$.  

\end{proof} 

\sssec{Proof of \lemref{e:finite map}}

Pick an arbitrary closed point $x$ in $X$, and consider the evaluation maps
$$\on{ev}_x:\LS_\cG^{\on{arithm}}\to \cG/\on{Ad}(\cG) \text{ and } \on{ev}_x:\LS_{H_\bO}^{\on{arithm}}\to H_{\bO}/\on{Ad}(H_\bO).$$

\medskip 

Consider the map 
$$i:H_\bO\to \cG, \quad h\mapsto h\cdot q_{x,\bO},$$
where $q_{x,\bO}$ is as in \secref{sss:q O} but with $q$ replaced by $q_x$. 
 
\medskip

It induces a map
$$i_{/\on{Ad}}:H_\bO/\on{Ad}(H_\bO)\to \cG/\on{Ad}(\cG),$$
which makes the diagram 
$$
\CD
\LS_{H_\bO}^{\on{arithm}} @>{i_{\LS}}>> \LS_\cG^{\on{arithm}} \\
@V{\on{ev}_x}VV @VV{\on{ev}_x}V \\
H_\bO/\on{Ad}(H_\bO) @>{i_{/\on{Ad}}}>> \cG/\on{Ad}(\cG)
\endCD
$$
commute.

\medskip

Passing to global sections, we obtain a commutative diagram 
\begin{equation} \label{e:Hecke diag}
\CD
\on{Exc}(X,\cG) @>{(i^{\on{coarse}}_{\LS})^*}>> \on{Exc}(X,H_\bO) \\
@AAA @AAA \\
\on{Sph}^{\on{spec}}(\cG)_x @>{(i_{/\!/\on{Ad}})^*}>> \on{Sph}^{\on{spec}}(H_\bO)_x,
\endCD
\end{equation} 
where $\on{Sph}^{\on{spec}}(-)_x$ is the local Hecke algebra, see \cite[Sect. 4.3.3]{GaLiRe}.

\medskip 

By \cite[Theorem 4.4.2(a)]{GaLiRe}, the vertical arrows in \eqref{e:Hecke diag} are finite. 
Hence, it suffices to show that the homomorphism 
\begin{equation} \label{e:map of Hecke}
\on{Sph}^{\on{spec}}(\cG)_x \to  \on{Sph}^{\on{spec}}(H_\bO)_x,
\end{equation} 
induced by $i_{/\on{Ad}}$, is finite.

\medskip

We factor the map $i$ as
\begin{equation} \label{e:factor i}
H_\bO \to \cG \overset{(-)\cdot q_{x,\bO}}\to \cG,
\end{equation} 
where the first map is the natural inclusion.

\medskip

Consider the action of $\cG$ on the middle term in \eqref{e:factor i} by $\on{Ad}_{q_{x,\bO}}$-twisted conjugacy:
$$\on{Ad}_{q_{x,\bO}}(g)(g')=g\cdot g'\cdot \on{Ad}_{q_{x,\bO}}(g^{-1}).$$

We obtain that the map $i_{/\on{Ad}}$ factors as 
\begin{equation} \label{e:factor i bis}
H_\bO/\on{Ad}(H_\bO) \to \cG/\on{Ad}_{\on{Ad}_{q_{x,\bO}}}(\cG)\overset{\sim}\to  \cG/\on{Ad}(\cG).
\end{equation} 

Thus, it suffices to show that the map 
$$H_\bO/\!/\on{Ad}(H_\bO)\to \cG/\!/\on{Ad}_{\on{Ad}_{q_{x,\bO}}}(\cG),$$
induced by the first arrow in \eqref{e:factor i bis}, is finite.

\medskip 

However, this follows from \cite[Proposition 4.7.4]{GaLiRe}.

\qed[\lemref{e:finite map}]

\begin{rem} \label{r:Arth ell}

Note that isomorphism classes of semi-simple Weil local system with respect to $H_\bO$ are in bijection 
with conjugacy classes of semi-simple \emph{Arthur parameters}, i.e., homomorphisms  
$$\on{Weil}(X)\times SL_2\to \cG,$$
whose restriction to $SL_2$ corresponds to $\bO$.

\medskip

Under this bijection, a semi-simple Weil local system with respect to $H_\bO$ is elliptic if and only if
the corresponding Arthur parameter is elliptic. 

\end{rem}

\ssec{The local finiteness condition for the Hecke action}

\sssec{}

We regard $\sFunct_c(\Bun_G(\BF_q),\ol\BQ_\ell)$ as a module over the excursion algebra $\on{Exc}(X,\cG)$, 
and recall that  the filtration
\begin{equation} \label{e:filtr again}
Y\rightsquigarrow \sFunct_c(\Bun_G(\BF_q),\ol\BQ_\ell)_Y
\end{equation} 
is compatible with this action.

\sssec{}

For a closed point $x\in X$, consider the composition of the above action with the homomorphism
\begin{equation} \label{e:Hecke to Exc}
\on{Sph}^{\on{spec}}(\cG)_x:=\Gamma(\cG/\!/\on{Ad}(\cG),\CO_{\cG/\!/\on{Ad}(\cG)}) \overset{\on{ev}_x}\to \Gamma(\LS_\cG^{\on{arithm}},\CO_{\LS_\cG^{\on{arithm}}})=\on{Exc}(X,\cG).
\end{equation}

The resulting action of $\on{Sph}^{\on{spec}}(\cG)_x$ on $\sFunct_c(\Bun_G(\BF_q),\ol\BQ_\ell)$ is the usual action by Hecke operators. 

\medskip

In particular, we obtain that the Hecke action preserves the filtration \eqref{e:filtr again}.

\sssec{}

Recall now (see \cite[Theorem 4.4.2(a)]{GaLiRe}) that the homomorphism \eqref{e:Hecke to Exc} is finite. 

\medskip

Hence, for an $\on{Exc}(X,\cG)$-module $\CM$,
the subspace of $\on{Exc}(X,\cG)$-finite vectors equals the subspace of vectors that are locally finite with respect to the induced action of 
$\on{Sph}^{\on{spec}}(\cG)_x$. 

\ssec{The structure of algebraic discrete series}

\sssec{}

Fix a nilpotent orbit $\bO\subset \CN$. Let 
$$\sFunct_{c,\on{discr}}(\Bun_G(\BF_q),\ol\BQ_\ell)_\bO\subset \sFunct_c(\Bun_G(\BF_q),\ol\BQ_\ell)_\bO$$
be the subspace of vectors locally finite with respect to $\on{Exc}(X,\cG)$ (equivalently, with respect to $\on{Sph}^{\on{spec}}(\cG)_x$ for any $x\in X$). 

\begin{rem} \label{r:fake}

We will refer to the direct sum
$$\sFunct_{c,\on{discr}}(\Bun_G(\BF_q),\ol\BQ_\ell):=\underset{\bO}\oplus\, \sFunct_{c,\on{discr}}(\Bun_G(\BF_q),\ol\BQ_\ell)_\bO$$
as the space of \emph{algebraic} discrete series.

\medskip

We regard it as a subspace of
$$L^2_{\on{alg}}(\Bun_G(\BF_q),\ol\BQ_\ell)=\underset{\bO}\oplus\, \sFunct_{c}(\Bun_G(\BF_q),\ol\BQ_\ell)_\bO.$$

\end{rem} 

\sssec{}

Consider the set
\begin{equation} \label{e:support discr}
\on{Supp}_{\on{Exc}(X,\cG)}(\sFunct_{c,\on{discr}}(\Bun_G(\BF_q),\ol\BQ_\ell)_\bO)\subset \on{Specm}(\on{Exc}(X,\cG))\simeq \LS_{\cG}^{\on{arithm,coarse}}(\ol\BQ_\ell),
\end{equation} 
where ``Supp" means set-theoretic support. 

%\medskip
%
%Recall now that the projection
%$$\fr:\LS_{\cG}^{\on{arithm}}\to \LS_{\cG}^{\on{arithm,coarse}}$$
%identifies $\LS_{\cG}^{\on{arithm,coarse}}(\ol\BQ_\ell)$ with the set of isomorphism classes of Weil $\cG$-local systems on $X$
%\emph{up to semi-simplification}. 
%
%\medskip
%
%In particular, every point $\ol\sigma\in \LS_{\cG}^{\on{arithm,coarse}}(\ol\BQ_\ell)$ has a unique semi-simple representative
%$$\sigma\in \LS_{\cG}^{\on{arithm}}(\ol\BQ_\ell).$$

\sssec{}

The next corollary encapsulates the main takeaway for algebraic discrete series from the theorems stated earlier in the paper: 

\begin{cor} \label{c:discr series} \hfill 

\smallskip

\noindent{\em(a)} 
The set \eqref{e:support discr} is contained in the image of
$$\LS_{H_\bO}^{\on{arithm,ell,coarse}}(\ol\BQ_\ell)\hookrightarrow \LS_{H_\bO}^{\on{arithm,coarse}}(\ol\BQ_\ell) 
\overset{i^{\on{coarse}}_{\LS}}\to  \LS_{\cG}^{\on{arithm,coarse}}(\ol\BQ_\ell).$$

\smallskip

\noindent{\em(b)} For a point $\ol\sigma\in \LS_{H_\bO}^{\on{arithm,ell,coarse}}$, the subspace of $\sFunct_{c,\on{discr}}(\Bun_G(\BF_q),\ol\BQ_\ell)_\bO$
(set-theoretically) supported at $\ol\sigma$ is $1$-dimensional. 

\end{cor} 

Note that the statement of point (a) of \corref{c:discr series} coincides with point (a) of \cite[Conjecture 3.6.5]{GLR},
and the statement of point (b) of \corref{c:discr series} coincides with point (b) of \cite[Conjecture 3.6.5]{GLR},
up to replacing $\leq 1$ by $1$. 

\sssec{Proof of \corref{c:discr series}}

Point (a) follows by combining isomorphism \eqref{e:clL O}, \thmref{t:main} and \propref{p:elliptic}.

\medskip

Point (b) is obtained by combining the above with \corref{c:autom O subquot}. 

\qed[\corref{c:discr series}]

\begin{rem} \label{r:Arth mult conj}

We can reformulate the conclusion of \corref{c:discr series} as an isomorphism
$$\sFunct_{c,\on{discr}}(\Bun_G(\BF_q),\ol\BQ_\ell)_\bO \simeq \Gamma(\LS_{H_\bO}^{\on{arithm,ell,coarse}},\CL_\bO^{\on{coarse}}|_{\LS_{H_\bO}^{\on{arithm,ell,coarse}}}),$$
where we note that $\LS_{H_\bO}^{\on{arithm,ell,coarse}}$ is a (finite) disjoint union of copies of the point-scheme; in particular, the line bundle 
$\CL_\bO^{\on{coarse}}|_{\LS_{H_\bO}^{\on{arithm,ell,coarse}}}$ is (non-canonically) trivial. 

\medskip

Note that by combining with \cite[Conjecture 3.3.9]{GLR}, this confirms Arthur's multiplicity conjecture: indeed, according
to \thmref{t:epsilon factor}(a), the Arthur characters are trivial.

\end{rem}

\sssec{}

Fix a point $x\in X$ and consider the action of $\on{Sph}^{\on{spec}}(\cG)_x$ on $\sFunct_{c,\on{discr}}(\Bun_G(\BF_q),\ol\BQ_\ell)_\bO$. Consider the set
\begin{equation} \label{e:support discr Hecke}
\on{Supp}_{\on{Sph}^{\on{spec}}(\cG)_x}(\sFunct_{c,\on{discr}}(\Bun_G(\BF_q),\ol\BQ_\ell)_\bO)\subset
\on{Specm}(\on{Sph}^{\on{spec}}(\cG)_x)\simeq (\cG/\!/\on{Ad}(\cG))(\ol\BQ_\ell).
\end{equation}

\medskip

Let
%$$\sR^{\on{Weil}}_{q_x,\bO,\ol\BQ}\subset (\cG/\!/\on{Ad}(\cG))(\ol\BQ) \text{ and } 
$$\sR^{\on{Weil}}_{q_x,\bO,\ol\BQ_\ell}\subset (\cG/\!/\on{Ad}(\cG))(\ol\BQ_\ell)$$
be the subset defined in \secref{sss:R Weil} for $\sk=\ol\BQ_\ell$.% and $\sk=\ol\BQ_\ell$, respectively. 

\sssec{}

Combining \corref{c:discr series}(a) with \propref{p:Weil irred}, we obtain: 

\begin{cor} \label{c:discr series Hecke}
The subset \eqref{e:support discr Hecke} is contained in $\sR^{\on{Weil}}_{q_x,\bO,\ol\BQ_\ell}$.
\end{cor}

\ssec{The Arthur-Ramanujan conjecture}

We now assume that $G$ (equivalently, $\cG$) is semi-simple. 

\sssec{}

Let
$$\sFunct_{\on{cusp}}(\Bun_G(\BF_q),\ol\BQ_\ell)\subset \sFunct_c(\Bun_G(\BF_q),\ol\BQ_\ell)$$
be the subspace of cuspidal functions.

\medskip

Recall (see \cite[Proposition 9.7(c)]{VLaf}) that it equals\footnote{It is for this to be true that we have assumed that $G$ is semi-simple.} 
the subspace of $\sFunct_c(\Bun_G(\BF_q),\ol\BQ_\ell)$
consisting of vectors that are locally finite with respect to $\on{Exc}(X,\cG)$ (equivalently, $\on{Sph}^{\on{spec}}(\cG)_x$ for any/some $x\in X$).

\sssec{}

The filtration \eqref{e:filtr again} induces a filtration on $\sFunct_{\on{cusp}}(\Bun_G(\BF_q),\ol\BQ_\ell)$, 
$$\sFunct_{\on{cusp}}(\Bun_G(\BF_q),\ol\BQ_\ell)_Y:=\sFunct_{\on{cusp}}(\Bun_G(\BF_q),\ol\BQ_\ell)\cap \sFunct_c(\Bun_G(\BF_q),\ol\BQ_\ell)_Y.$$

For a given nilpotent orbit $\bO$, denote by 
$$\sFunct_{\on{cusp}}(\Bun_G(\BF_q),\ol\BQ_\ell)_\bO:=
\sFunct_{\on{cusp}}(\Bun_G(\BF_q),\ol\BQ_\ell)_{\ol\bO}/\sFunct_{\on{cusp}}(\Bun_G(\BF_q),\ol\BQ_\ell)_{\ol\bO-\bO}$$
the corresponding subquotient.

\medskip

Note that the embedding 
$$\sFunct_{\on{cusp}}(\Bun_G(\BF_q),\ol\BQ_\ell)_\bO\hookrightarrow \sFunct_c(\Bun_G(\BF_q),\ol\BQ_\ell)_\bO$$
factors via
\begin{equation} \label{e:cusp to discr}
\sFunct_{\on{cusp}}(\Bun_G(\BF_q),\ol\BQ_\ell)_\bO \hookrightarrow \sFunct_{c,\on{discr}}(\Bun_G(\BF_q),\ol\BQ_\ell)_\bO.
\end{equation} 

\begin{rem}
Note that the map \eqref{e:cusp to discr} is in general \emph{not} an isomorphism. For example, it is not
an isomorphism for $X=\BP^1$, $G=PGL_2$ and $\bO$ being a non-zero orbit.
\end{rem} 

\sssec{}

We now introduce three more subspaces of $\sFunct_{\on{cusp}}(\Bun_G(\BF_q),\ol\BQ_\ell)$ associated with $\bO$.

\medskip

Let
$$\sFunct_{\on{cusp}}(\Bun_G(\BF_q),\ol\BQ_\ell)_\bO^{\on{ell}}\subset \sFunct_{\on{cusp}}(\Bun_G(\BF_q),\ol\BQ_\ell)$$
be the subspace consisting of vectors, whose set-theoretic support with respect to the action of $\on{Exc}(X,\cG)$, viewed as a subset of
$$\on{Specm}(\on{Exc}(X,\cG))\simeq \LS_\cG^{\on{arithm,coarse}}(\ol\BQ_\ell),$$
is contained in the subset specified in \corref{c:discr series}(a).

\medskip

For a given closed point $x\in X$, let
$$\sFunct_{\on{cusp}}(\Bun_G(\BF_q),\ol\BQ_\ell)_\bO^{\on{Weil},x}\subset \sFunct_{\on{cusp}}(\Bun_G(\BF_q),\ol\BQ_\ell)$$
be the subspace consisting of vectors, whose set-theoretic support with respect to the action of $\on{Sph}^{\on{spec}}(\cG)_x$, viewed as a subset of
$$\on{Specm}(\on{Sph}^{\on{spec}}(\cG)_x)\simeq (\cG/\!/\on{Ad}(\cG))(\ol\BQ_\ell)$$
is contained in $\sR^{\on{Weil}}_{q_x,\bO,\ol\BQ_\ell}$.

\medskip

Set
$$\sFunct_{\on{cusp}}(\Bun_G(\BF_q),\ol\BQ_\ell)_\bO^{\on{Weil}}:=\underset{x\in |X|}\cap\, \sFunct_{\on{cusp}}(\Bun_G(\BF_q),\ol\BQ_\ell)_\bO^{\on{Weil},x}.$$

\medskip

A priori, we have
$$\sFunct_{\on{cusp}}(\Bun_G(\BF_q),\ol\BQ_\ell)_\bO^{\on{ell}}\subset \sFunct_{\on{cusp}}(\Bun_G(\BF_q),\ol\BQ_\ell)_\bO^{\on{Weil}},$$
by \corref{c:discr series Hecke}. 

\sssec{}

Note that the subsets $\sR^{\on{Weil}}_{q_x,\bO,\ol\BQ_\ell}\subset  (\cG/\!/\on{Ad}(\cG))(\ol\BQ_\ell)$ for different orbits
$\bO$ are pairwise disjoint (see \cite[Lemma 3.1.3]{GLR}). 

\medskip

Hence, the map
\begin{equation} \label{e:cusp decom}
\underset{\bO}\oplus\, \sFunct_{\on{cusp}}(\Bun_G(\BF_q),\ol\BQ_\ell)_\bO^{\on{Weil},x}\to
\sFunct_{\on{cusp}}(\Bun_G(\BF_q),\ol\BQ_\ell)
\end{equation}
is injective. 

\sssec{}

We claim:

\begin{cor} \label{c:supp cusp} \hfill

\smallskip

\noindent{\em(a)} 
For a given $\bO$ and $x$, the subspace $\sFunct_{\on{cusp}}(\Bun_G(\BF_q),\ol\BQ_\ell)_\bO^{\on{Weil},x}$ is contained in 
$$\sFunct_{\on{cusp}}(\Bun_G(\BF_q),\ol\BQ_\ell)_{\ol\bO},$$ and the maps in 
\begin{multline*}
\sFunct_{\on{cusp}}(\Bun_G(\BF_q),\ol\BQ_\ell)_\bO^{\on{ell}}\to  \sFunct_{\on{cusp}}(\Bun_G(\BF_q),\ol\BQ_\ell)_\bO^{\on{Weil}}\to \\
\to  \sFunct_{\on{cusp}}(\Bun_G(\BF_q),\ol\BQ_\ell)_\bO^{\on{Weil},x}
\to \sFunct_{\on{cusp}}(\Bun_G(\BF_q),\ol\BQ_\ell)_{\bO},
\end{multline*}
where the third arrow is
$$\sFunct_{\on{cusp}}(\Bun_G(\BF_q),\ol\BQ_\ell)_\bO^{\on{Weil},x}\hookrightarrow \sFunct_{\on{cusp}}(\Bun_G(\BF_q),\ol\BQ_\ell)_{\ol\bO}
\twoheadrightarrow \sFunct_{\on{cusp}}(\Bun_G(\BF_q),\ol\BQ_\ell)_{\bO},$$
are isomorphisms.

\smallskip

\noindent{\em(b)} 
For a given $x$, the maps 
\begin{multline*}
\underset{\bO}\oplus\, \sFunct_{\on{cusp}}(\Bun_G(\BF_q),\ol\BQ_\ell)_\bO^{\on{ell}}\to \underset{\bO}\oplus\, \sFunct_{\on{cusp}}(\Bun_G(\BF_q),\ol\BQ_\ell)_\bO^{\on{Weil}}\to \\
\to \underset{\bO}\oplus\, \sFunct_{\on{cusp}}(\Bun_G(\BF_q),\ol\BQ_\ell)_\bO^{\on{Weil},x}
\to \sFunct_{\on{cusp}}(\Bun_G(\BF_q),\ol\BQ_\ell)
\end{multline*}
are isomorphisms. 
\end{cor} 

\begin{proof}

Note that the set-theoretic support of $\sFunct_{\on{cusp}}(\Bun_G(\BF_q),\ol\BQ_\ell)_\bO$ 
with respect to the action of $\on{Exc}(X,\cG)$, viewed as a subset of 
$$\on{Specm}(\on{Exc}(X,\cG))\simeq \LS_\cG^{\on{arithm,coarse}}(\ol\BQ_\ell)$$
is contained in the subset specified in \corref{c:discr series}(a); indeed this follows from 
the embedding \eqref{e:cusp to discr} and \corref{c:discr series}(a). 

\medskip

Since these subsets for the different nilpotent orbits $\bO$ are disjoint, this implies both points
of the corollary. 

\end{proof}

\sssec{}

Let
$$\sR^{\on{Weil}}_{q_x,\bO,\ol\BQ}\subset  \on{Specm}(\on{Sph}^{\on{spec}}(\cG)_{x,\ol\BQ})\simeq (\cG/\!/\on{Ad}(\cG))(\ol\BQ)$$
and
$$\sR^{\on{Weil}}_{q_x,\bO,\BC}\subset  \on{Specm}(\on{Sph}^{\on{spec}}(\cG)_{x,\BC})\simeq (\cG/\!/\on{Ad}(\cG))(\BC)$$
be as in \secref{sss:R Weil} for $\sk=\ol\BQ$ and $\sk=\BC$, respectively. 

\medskip

Consider the corresponding subspaces
$$\sFunct_{\on{cusp}}(\Bun_G(\BF_q),\ol\BQ)_\bO^{\on{Weil},x}\subset
\sFunct_{\on{cusp}}(\Bun_G(\BF_q),\ol\BQ)$$
and
$$\sFunct_{\on{cusp}}(\Bun_G(\BF_q),\BC)_\bO^{\on{Weil},x}\subset
\sFunct_{\on{cusp}}(\Bun_G(\BF_q),\BC),$$
respectively.  

\medskip

Let
$$\sFunct_{\on{cusp}}(\Bun_G(\BF_q),\ol\BQ)_\bO^{\on{Weil}}:=\underset{x\in |X|}\cap\, \sFunct_{\on{cusp}}(\Bun_G(\BF_q),\ol\BQ)_\bO^{\on{Weil},x}\subset
\sFunct_{\on{cusp}}(\Bun_G(\BF_q),\ol\BQ)$$
and
$$\sFunct_{\on{cusp}}(\Bun_G(\BF_q),\BC)_\bO^{\on{Weil}}:=\underset{x\in |X|}\cap\, \sFunct_{\on{cusp}}(\Bun_G(\BF_q),\BC)_\bO^{\on{Weil},x}\subset
\sFunct_{\on{cusp}}(\Bun_G(\BF_q),\BC).$$

\sssec{}

We have
$$\ol\BQ_\ell\underset{\BQ}\otimes 
\sFunct_{\on{cusp}}(\Bun_G(\BF_q),\ol\BQ)_\bO^{\on{Weil},x}=\sFunct_{\on{cusp}}(\Bun_G(\BF_q),\ol\BQ_\ell)_\bO^{\on{Weil},x}$$
and
$$\ol\BQ_\ell\underset{\BQ}\otimes 
\sFunct_{\on{cusp}}(\Bun_G(\BF_q),\ol\BQ)_\bO^{\on{Weil}}=\sFunct_{\on{cusp}}(\Bun_G(\BF_q),\ol\BQ_\ell)_\bO^{\on{Weil}}$$
as subspaces of 
$$\ol\BQ_\ell\underset{\ol\BQ}\otimes \sFunct_{\on{cusp}}(\Bun_G(\BF_q),\ol\BQ)\simeq \sFunct_{\on{cusp}}(\Bun_G(\BF_q),\ol\BQ_\ell).$$

\medskip

Also, 
$$\BC\underset{\ol\BQ}\otimes 
\sFunct_{\on{cusp}}(\Bun_G(\BF_q),\ol\BQ)_\bO^{\on{Weil},x}=\sFunct_{\on{cusp}}(\Bun_G(\BF_q),\BC)_\bO^{\on{Weil},x}$$
and
$$\BC\underset{\ol\BQ}\otimes 
\sFunct_{\on{cusp}}(\Bun_G(\BF_q),\ol\BQ)_\bO^{\on{Weil}}=\sFunct_{\on{cusp}}(\Bun_G(\BF_q),\BC)_\bO^{\on{Weil}}$$
as subspaces of 
$$\BC\underset{\ol\BQ}\otimes \sFunct_{\on{cusp}}(\Bun_G(\BF_q),\ol\BQ)\simeq \sFunct_{\on{cusp}}(\Bun_G(\BF_q),\BC).$$

\sssec{}

Hence, from \corref{c:supp cusp}(b), we obtain:

\begin{cor} \label{c:Ramanu} Fix $x\in |X|$. 

\smallskip

\noindent{\em(a)}
The maps
$$\underset{\bO}\oplus\, \sFunct_{\on{cusp}}(\Bun_G(\BF_q),\ol\BQ)_\bO^{\on{Weil}}\to \underset{\bO}\oplus\, \sFunct_{\on{cusp}}(\Bun_G(\BF_q),\ol\BQ)_\bO^{\on{Weil},x}\to
\sFunct_{\on{cusp}}(\Bun_G(\BF_q),\ol\BQ)$$
are isomorphisms.

\smallskip

\noindent{\em(b)}
The maps
$$\underset{\bO}\oplus\, \sFunct_{\on{cusp}}(\Bun_G(\BF_q),\BC)_\bO^{\on{Weil}}\to \underset{\bO}\oplus\, \sFunct_{\on{cusp}}(\Bun_G(\BF_q),\BC)_\bO^{\on{Weil},x}\to 
\sFunct_{\on{cusp}}(\Bun_G(\BF_q),\BC)$$
are isomorphisms.

\end{cor} 

Note that point (b) of \corref{c:Ramanu} is the (strengthened) Arthur-Ramanujan conjecture, see \conjref{c:Ramanu Intro strong}.

\section{The coefficient functor (microlocal version)}  \label{s:microloc coeff even}

Starting from this section, we will be working with a connected reductive group $\sG$ (in practice, we will take $\sG$ to be $\cG$, the Langlands-dual 
of the initial group $G$).

\medskip

Our goal is to realize the sought-for isomorphism \eqref{e:main} as the trace of Frobenius on a certain canonically
constructed functor. 

\ssec{Lie subalgebras associated with Jacobson-Morozov} \label{ss:J-M}

For the duration of the paper we will choose a non-degenerate $\sG$-invariant symmetric bilinear form $(-,-)$ on $\sg$.

\sssec{}

Fix a homomorphism
$$\phi:SL_2\to \sG,$$
and denote by $e\in \sg$ the image of the same-named generator of ${\mathfrak{sl}}_2$.
Let $\bO_e$ denote the adjoint $\sG$-orbit of $e$. 

\medskip

For $i\in \BZ$, we will denote by $\sg^i\subset \sg$ the subspace of weight $i$ with respect to 
$\BG_m\subset SL_2$ and the adjoint action induced by $\phi$.  Note that $e\in \sg^2$.

\medskip

Let $\sP_e\subset \sG$ be the parabolic subgroup, whose Lie algebra $\sfp_e\subset \sg$
equals
$$\sg^{\geq 0}=\underset{i\geq 0}\oplus \sg^i;$$
the unipotent radical $\sN_e$ of $\sP_e$ has Lie algebra $\sn_e=\sg^{>0}$. 
Let $\sP^-_e$ be the opposite parabolic. The Levi subgroup $\sM_e=\sP_e\cap \sP^-_e$ equals $Z_\sG(\phi(\BG_m))$;
its Lie algebra $\sm_e$ is $\sg^0$. 

\sssec{}

Let $Z_\sG(e)$ be the centralizer of $e$ in $\sG$. Denote
$$\sH_e:=H_{\bO_e}=Z_{\sG}(\phi).$$

Note that 
$$Z_\sG(e)\subset \sP_e,\,\, \sH_e\subset \sM_e.$$ 

We have
$$Z_\sG(e)=\sH_e\ltimes (Z_\sG(e)\cap \sN_e);$$
this is a Levi decomposition of $Z_\sG(e)$. 

\sssec{}

We claim:

\begin{lem} \label{l:e orbit}
The $\sP_e$-orbit (resp., $\sM_e$-orbit) of $e$ in $\sg^{\geq 2}$ (in $\sg^2$) is open.
\end{lem}

\begin{proof}

We only have to show that the maps
$$[-,e]:\sfp_e\to \sg^{\geq 2} \text{ and } [-,e]:\sm_e\to \sg^2$$
are surjective. 

\medskip

However, this follows from the representation theory of $SL_2$.

\end{proof} 

In what follows we will denote by
$$\osg{}^{\geq 2} \subset \sg^{\geq 2} \text{ and } \osg{}^2\subset \sg^2$$
the corresponding open subsets. 

\sssec{} \label{sss:even}

We shall say that $e$ is \emph{even} if $\sg^i=0$ for $i$ odd. This is equivalent to the condition that
$\sg^1=0$. 

\medskip

Note that in this case, the functional $(e,-)$ on $\sg$ restricts to 
an $\sH_e$-invariant character on $\sn^-_e$. We exponentiate it to a character
\begin{equation} \label{e:char e}
\sN^-_e\to \BG_a.
\end{equation} 

\ssec{Digression: relative crystals} 

\sssec{}

Let $\CY\to \CZ$ be a map between (derived) schemes locally almost of finite type. Consider the prestack
$$\CZ^\wedge_\CY:=\CY_\dr\underset{\CZ_\dr}\times \CZ,$$
and the corresponding category
$$\IndCoh(\CZ^\wedge_\CY).$$

\medskip

According to \cite[Proposition 3.1.2]{AG2}, the naturally defined functor
\begin{equation} \label{e:IndCog tensor up}
\QCoh(\CZ^\wedge_\CY)\underset{\QCoh(\CZ)}\otimes \IndCoh(\CZ)\to \IndCoh(\CZ^\wedge_\CY)
\end{equation}
is an equivalence.

\sssec{}

Consider the forgetful functor
$$\oblv^l:\Dmod(\CZ)\to \QCoh(\CZ),$$
and note that we have:
$$\QCoh(\CZ^\wedge_\CY)\simeq \Dmod(\CY)\underset{\Dmod(\CZ)}\otimes \QCoh(\CZ).$$

Hence, we can rewrite \eqref{e:IndCog tensor up} as 
\begin{equation} \label{e:IndCog tensor up bis}
\IndCoh(\CZ^\wedge_\CY)\simeq \Dmod(\CY)\underset{\Dmod(\CZ)}\otimes  \IndCoh(\CZ)
\end{equation}
where $\Dmod(\CZ)$ acts on $\IndCoh(\CZ)$ via $\oblv^l$.

\sssec{} \label{sss:rel cryst pre}

Assume now that $\CZ$ is quasi-smooth. Recall that according to \cite[Theorem 1.4.2]{AG2}, generalized by \cite{BLR},
the action of $\Dmod(\CZ)$ on $\IndCoh(\CZ)$ extends to an action of 
$$\Dmod(\Sing(\CZ)^\Rightarrow),$$
see \secref{sss:shearing} for the notation $(-)^\Rightarrow$.

\medskip

Hence, we can rewrite \eqref{e:IndCog tensor up bis} further as
\begin{equation} \label{e:IndCog tensor up bis bis}
\IndCoh(\CZ^\wedge_\CY)\simeq \Dmod((\Sing(\CZ)\underset{\CZ}\times \CY)^\Rightarrow)\underset{\Dmod(\Sing(\CZ)^\Rightarrow)}\otimes \IndCoh(\CZ).
\end{equation}

In particular, the category $\IndCoh(\CZ^\wedge_\CY)$ acquires a natural action of $\Dmod((\Sing(\CZ)\underset{\CZ}\times \CY)^\Rightarrow)$. 

\sssec{} \label{sss:funct compl pullback}

Let us be given a commutative diagram
\begin{equation} \label{e:YZ comm diag}
\CD
\CY_1 @>>> \CZ_1  \\
@V{f_\CY}VV @VV{f_\CZ}V \\
\CY_2 @>>> \CZ_2
\endCD
\end{equation} 
of derived schemes as above. In particular, we obtain a map 
$$f:(\CZ_1^\wedge)_{\CY_1}\to (\CZ_2^\wedge)_{\CY_2}.$$

Consider the functor
$$f^!:\IndCoh((\CZ_2^\wedge)_{\CY_2})\to \IndCoh((\CZ_1^\wedge)_{\CY_1}).$$

This functor extends to a functor
\begin{equation} \label{e:f! enh}
\Dmod(\CY_1)\underset{\Dmod(\CY_2)}\otimes \IndCoh((\CZ_2^\wedge)_{\CY_2})\to \IndCoh((\CZ_1^\wedge)_{\CY_1}).
\end{equation} 

The functor \eqref{e:f! enh} intertwines:

\medskip

\noindent--the action of $\Dmod((\Sing(\CZ_2)\underset{\CZ_2}\times \CY_1)^\Rightarrow)$ on the left-hand side with

\smallskip

\noindent--the action of $\Dmod((\Sing(\CZ_1)\underset{\CZ_1}\times \CY_1)^\Rightarrow)$ on the right-hand side

\smallskip

\noindent--via the functor
$\Dmod((\Sing(\CZ_1)\underset{\CZ_1}\times \CY_1)^\Rightarrow)\to \Dmod((\Sing(\CZ_2)\underset{\CZ_2}\times \CY_1)^\Rightarrow)$, 
given by pullback along 
$$\Sing(\CZ_2)\underset{\CZ_2}\times \CY_1\to \Sing(\CZ_1)\underset{\CZ_1}\times \CY_1.$$

\sssec{} \label{sss:funct compl pushforward}

Suppose that in the situation of \eqref{e:YZ comm diag}, the map $f_\CY$ is an isomorphism. Denote
$$\CY_1=\CY=\CY_2.$$

Consider the functor
$$f^\IndCoh_*:\IndCoh((\CZ_1^\wedge)_\CY)\to \IndCoh((\CZ_2^\wedge)_\CY).$$

This functor intertwines:

\medskip

\noindent--the action of $\Dmod((\Sing(\CZ_1)\underset{\CZ_1}\times \CY)^\Rightarrow)$ on the left-hand side with

\smallskip

\noindent--the action of $\Dmod((\Sing(\CZ_2)\underset{\CZ_2}\times \CY)^\Rightarrow)$ on the right-hand side

\smallskip

\noindent--via the functor $\Dmod((\Sing(\CZ_1)\underset{\CZ_1}\times \CY)^\Rightarrow)\to \Dmod((\Sing(\CZ_2)\underset{\CZ_2}\times \CY)^\Rightarrow)$ given by
pullback along
$$\Sing(\CZ_2)\underset{\CZ_2}\times \CY\to \Sing(\CZ_1)\underset{\CZ_1}\times \CY.$$

\sssec{} \label{sss:rel cryst} 

Assume now that $\CY$ is also quasi-smooth, and consider the corresponding category
\begin{equation} \label{e:IndCoh 0}
\IndCoh_0(\CZ^\wedge_\CY)\subset \IndCoh(\CZ^\wedge_\CY),
\end{equation} 
see \cite[Sect. 3.2.10]{AG2}, i.e.,
$$\IndCoh_0(\CZ^\wedge_\CY):=\IndCoh(\CZ^\wedge_\CY)\underset{\IndCoh(\CY)}\times \QCoh(\CY),$$
where:

\medskip

\noindent--$\IndCoh(\CZ^\wedge_\CY)\to \IndCoh(\CY)$ is !-pullback along $\CY\to \CZ^\wedge_\CY$;

\smallskip

\noindent--$\QCoh(\CY)\to \IndCoh(\CY)$ is either $\Xi_\CY$ or $\Upsilon_\CY$ (the two functors have the same essential image). 

\begin{rem}

When we think of $\QCoh(\CY)$ as a full subcategory of $\IndCoh(\CY)$ via the (tautological) embedding $\Xi_\CY$ 
(i.e., the ind-extension of $\on{Perf}(\CY)\hookrightarrow \Coh(\CY)$), we can think of $\IndCoh_0(\CZ^\wedge_\CY)$ as
the category of quasi-coherent sheaves on $\CY$ equipped with a \emph{connection along the fibers of the map} $\CY\to \CZ$.

\end{rem}

\sssec{} \label{sss:sub 0 micro}

Denote
$$\Sing(\CZ/\CY):=\on{ker}\left(\Sing(\CZ)\underset{\CZ}\times \CY\to \Sing(\CY)\right).$$

It follows from \cite[Theorem 3.2.9]{AG2} that under the equivalence \eqref{e:IndCog tensor up bis bis}, the subcategory
\eqref{e:IndCoh 0} corresponds
to the full subcategory
$$\Dmod(\Sing(\CZ/\CY)^\Rightarrow) \underset{\Dmod(\Sing(\CZ)^\Rightarrow)}\otimes \IndCoh(\CZ)\subset 
\Dmod((\Sing(\CZ)\underset{\CZ}\times \CY)^\Rightarrow)\underset{\Dmod(\Sing(\CZ)^\Rightarrow)}\otimes \IndCoh(\CZ).$$

In particular, the category $\IndCoh_0(\CZ^\wedge_\CY)$ acquires a natural action of $\Dmod(\Sing(\CZ/\CY)^\Rightarrow)$. 
Thus, for a conical closed subset $\CV\subset \Sing(\CZ/\CY)$, we can consider the corresponding full subcategory
\begin{equation} \label{e:restr Sing supp gen}
\IndCoh_{0,\CV}(\CZ^\wedge_\CY)=\IndCoh_0(\CZ^\wedge_\CY)\underset{\Dmod(\Sing(\CZ/\CY)^\Rightarrow)}\otimes \Dmod(\CV^\Rightarrow)
\subset \IndCoh_0(\CZ^\wedge_\CY).
\end{equation} 

\sssec{} \label{sss:inf-sch}

The above discussion generalizes to the case when:

\medskip

\begin{itemize}

\item $\CY$ and $\CZ$ are allowed to be \emph{formal schemes} almost of finite type, see \cite[Sect. 7.1]{AGKRRV1}\footnote{The affineness assumption
in {\it loc. cit.} is immaterial.};

\medskip

\item More generally, the pair $\CY\to \CZ$ is of the form $\wt\CY/\sH\to \wt\CZ/\sH$, where $\wt\CY,\wt\CZ$ are formal schemes almost of finite type
equipped with an action of an algebraic group $\sH$. 

\end{itemize}

\sssec{Notational convention} \label{sss:Sing sch}

In the above discussion, as well as in \cite{AG1,AG2},  the objects such as $\Sing(\CZ)$ or $\Sing(\CZ/\CY)$ were considered 
with the reduced structure. 

\medskip

However, in this paper, specifically in Sects. \ref{s:def} and \ref{s:proof main}, we will need to consider them as equipped with
a (derived) scheme-theoretic structure. Namely:

\medskip

$$\Sing(\CZ):=\Spec_\CZ(\Sym_{\CO_\CZ}(T(\CZ)[1])) \text{ and } \Sing(\CZ/\CY):=\Spec_\CY(\Sym_{\CO_\CY}(T(\CY/\CZ)[2])).$$

Note that, in line with other notations in this paper, we have
$$\Sing(\CZ)=\on{Tot}(T^*(\CZ)[-1]) \text{ and } \Sing(\CZ/\CY)=\on{Tot}(T^*(\CY/\CZ)[-2]),$$
where $\on{Tot}(-)$ is as in \secref{sss:total}.

\medskip

In particular, we can consider the forgetful functor
$$\oblv^l:\Dmod(\Sing(\CZ/\CY))\to \QCoh(\Sing(\CZ/\CY)).$$

%\sssec{} \label{sss:ex Sing}
%
%Let us consider an example of the above situation. Let $\CE$ be a perfect complex on $\CY$ of Tor amplitude $[-\infty,1]$.
%Take 
%$$\CZ:=(\on{Tot}(\CE))^\wedge_\CY,$$
%where $\CY\to \on{Tot}(\CE)$ is the zero-section.
%
%\medskip
%
%Note that in this case
%$$\on{Sing}(\CZ/\CY)\simeq \on{Tot}(\CE^*[-1]).$$
%
%We identify
%$$\IndCoh_0(\CZ^\wedge_\CY)\simeq \Sym_{\CO_\CY}(\CE[-1])\mod(\QCoh(\CY))\simeq \QCoh(\on{Tot}(\CE^*[-1])^\Rightarrow)\simeq \QCoh(\on{Sing}(\CZ/\CY)^\Rightarrow).$$
%
%Unwinding the definitions, we obtain that the action of $\Dmod(\Sing(\CZ/\CY)^\Rightarrow)$ on $\IndCoh_0(\CZ^\wedge_\CY)$ is given in this case by the forgetful functor
%$$\oblv^l:\Dmod(\Sing(\CZ/\CY)^\Rightarrow)\to \QCoh(\Sing(\CZ/\CY)^\Rightarrow).$$

\ssec{A microlocal description of \texorpdfstring{$\IndCoh_{\bO_e}(\LS^{\on{restr}}_\sG)$}{IndCoh}}

We keep the notations from \secref{ss:J-M}. 

\medskip

Recall that our main goal is to understand the category $\IndCoh_{\bO_e}(\LS^{\on{restr}}_\sG)$; in particular, the trace of $\Frob$ on it.
A priori, it is defined as the quotient
$$\IndCoh_{\bO_e}(\LS^{\on{restr}}_\sG):=\IndCoh_{\ol\bO_e}(\LS^{\on{restr}}_\sG)/\IndCoh_{\ol\bO_e-\bO_e}(\LS^{\on{restr}}_\sG),$$
which does not make it obvious how to make calculations with it.

\medskip

In this subsection we will give a description of $\IndCoh_{\bO_e}(\LS^{\on{restr}}_\sG)$ in terms of relative crystals, which were introduced
in the previous subsection. 

\medskip

This material (as well as the microlocal description of the coefficient functors in the next few subsections) 
is equally applicable when we replace $\LS_\sG^{\on{restr}}$ by its de Rham and Betti variants.

\sssec{}

Consider the (proper) map
$$\pi:\LS^{\on{restr}}_{\sP_e}\to \LS^{\on{restr}}_\sG.$$

Consider the prestack
$$(\LS^{\on{restr}}_\sG)^\wedge_{\LS^{\on{restr}}_{\sP_e}}:=
(\LS^{\on{restr}}_{\sP_e})_\dr\underset{(\LS^{\on{restr}}_\sG)_\dr}\times \LS^{\on{restr}}_\sG \overset{\pi_{\on{rel,dR}}}\longrightarrow
\LS^{\on{restr}}_\sG,$$
and the category
$$\IndCoh_0((\LS^{\on{restr}}_\sG)^\wedge_{\LS^{\on{restr}}_{\sP_e}}):=
\IndCoh((\LS^{\on{restr}}_\sG)^\wedge_{\LS^{\on{restr}}_{\sP_e}})\underset{\IndCoh(\LS^{\on{restr}}_{\sP_e})}\times \QCoh(\LS^{\on{restr}}_{\sP_e}).$$

We let
$$(\pi^\IndCoh_{\on{rel,dR}})_*:\IndCoh_0((\LS^{\on{restr}}_\sG)^\wedge_{\LS^{\on{restr}}_{\sP_e}})\rightleftarrows 
\IndCoh(\LS^{\on{restr}}_\sG):(\pi_{\on{rel,dR}})^!$$
denote the resulting pair of adjoint functors. 

\sssec{}

According to \secref{sss:rel cryst}, we have a canonical identification
\begin{multline} \label{e:IndCoh 0 as ten up}
\IndCoh_0((\LS^{\on{restr}}_\sG)^\wedge_{\LS^{\on{restr}}_{\sP_e}}) \simeq  \\
\simeq \IndCoh(\LS^{\on{restr}}_\sG)\underset{\Dmod(\Sing(\LS^{\on{restr}}_\sG)^\Rightarrow)}\otimes 
\Dmod(\on{Sing}(\LS^{\on{restr}}_\sG/\LS^{\on{restr}}_{\sP_e})^\Rightarrow),
\end{multline} 
where 
$$\on{Sing}(\LS^{\on{restr}}_\sG/\LS^{\on{restr}}_{\sP_e}):=
\on{ker}\left(\on{Sing}(\LS^{\on{restr}}_\sG)\underset{\LS^{\on{restr}}_\sG}\times  \LS^{\on{restr}}_{\sP_e} \to \on{Sing}(\LS^{\on{restr}}_{\sP_e})\right).$$

\medskip

In particular, for a closed conical subset 
$$\CV\subset \on{Sing}(\LS^{\on{restr}}_\sG/\LS^{\on{restr}}_{\sP_e})$$
we have a well-defined subcategory
$$\IndCoh_{0,\CV}((\LS^{\on{restr}}_\sG)^\wedge_{\LS^{\on{restr}}_{\sP_e}})\overset{\iota}\hookrightarrow
\IndCoh_0((\LS^{\on{restr}}_\sG)^\wedge_{\LS^{\on{restr}}_{\sP_e}});$$
and this embedding admits a (continuous) right adjoint.

\medskip

Furthermore, for a dilation-invariant open $\CV'\subset \CV$, we have a well-defined localization
$$\IndCoh_{0,\CV}((\LS^{\on{restr}}_\sG)^\wedge_{\LS^{\on{restr}}_{\sP_e}})\overset{\jmath}\rightleftarrows 
\IndCoh_{0,\CV'}((\LS^{\on{restr}}_\sG)^\wedge_{\LS^{\on{restr}}_{\sP_e}}).$$

\medskip

In particular, we have a fully-faithful embedding 
\begin{equation} \label{e:locally closed embed}
\IndCoh_{0,\CV'}((\LS^{\on{restr}}_\sG)^\wedge_{\LS^{\on{restr}}_{\sP_e}})\overset{\jmath^R}\hookrightarrow
\IndCoh_{0,\CV}((\LS^{\on{restr}}_\sG)^\wedge_{\LS^{\on{restr}}_{\sP_e}})\overset{\iota}\hookrightarrow 
\IndCoh_0((\LS^{\on{restr}}_\sG)^\wedge_{\LS^{\on{restr}}_{\sP_e}}).
\end{equation} 

This embedding admits a left \emph{inverse} functor, given by $\jmath\circ \iota^R$. This functor
is in general neither a left nor a right adjoint to \eqref{e:locally closed embed}. It is, however,
the right adjoint if $\CV'=\CV$, and a left adjoint if $\CV$ is all of $\on{Sing}(\LS^{\on{restr}}_\sG/\LS^{\on{restr}}_{\sP_e})$. 

\sssec{} \label{sss:Sing e}

Using the bilinear form $(-,-)$ on $\sg$ and Verdier duality, 
we identify $\on{Sing}(\LS^{\on{restr}}_\sG/\LS^{\on{restr}}_{\sP_e})$ with the stack of pairs
$$(\sigma,A),$$
where:

\medskip

\begin{itemize}

\item $\sigma$ is a point of $\LS^{\on{restr}}_{\sP_e}$;

\medskip

\item $A$ is a point of $\on{C}^\bullet_{\on{et}}(X,(\sn_e)_\sigma)$.

\end{itemize} 

\medskip

Note that at the level of points with values in classical rings, we can write $H^0_{\on{et}}(X,(\sn_e)_\sigma)$ instead of
$\on{C}^\bullet_{\on{et}}(X,(\sn_e)_\sigma)$.

\sssec{} \label{sss:Sing e bis}

Let
$$\on{Sing}_e(\LS^{\on{restr}}_\sG/\LS^{\on{restr}}_{\sP_e})\subset \on{Sing}(\LS^{\on{restr}}_\sG/\LS^{\on{restr}}_{\sP_e})$$
be the locally closed subset corresponding to the condition that the value of $A$ at any/some point $x\in X$ belongs to
$$(\osg{}^{\geq 2})_{\sigma_x}\subset (\sn_e)_{\sigma_x}.$$

\medskip

Denote the corresponding full subcategory of $\IndCoh_0((\LS^{\on{restr}}_\sG)^\wedge_{\LS^{\on{restr}}_{\sP_e}})$ by 
$$\IndCoh_{0,e}((\LS^{\on{restr}}_\sG)^\wedge_{\LS^{\on{restr}}_{\sP_e}}).$$

\sssec{}

Consider the functor:
\begin{equation} \label{e:orbit functor}
\IndCoh_{0,e}((\LS^{\on{restr}}_\sG)^\wedge_{\LS^{\on{restr}}_{\sP_e}}) \overset{\text{\eqref{e:locally closed embed}}}\hookrightarrow
\IndCoh_0((\LS^{\on{restr}}_\sG)^\wedge_{\LS^{\on{restr}}_{\sP_e}}) \overset{(\pi^\IndCoh_{\on{rel,dR}})_*}\longrightarrow 
\IndCoh(\LS^{\on{restr}}_\sG).
\end{equation} 

We claim:

\begin{prop}  \label{p:orbit functor}
The functor is an equivalence onto $\IndCoh_{\bO_e}(\LS^{\on{restr}}_\sG)$, viewed as a full subcategory of $\IndCoh(\LS^{\on{restr}}_\sG)$ via
\begin{multline*} 
\IndCoh_{\bO_e}(\LS^{\on{restr}}_\sG)\simeq \IndCoh_{\ol\bO_e}(\LS^{\on{restr}}_\sG) \cap (\IndCoh_{\ol\bO_e-\bO_e}(\LS^{\on{restr}}_\sG))^\perp\hookrightarrow \\
\to \IndCoh_{\ol\bO_e}(\LS^{\on{restr}}_\sG) \hookrightarrow \IndCoh(\LS^{\on{restr}}_\sG).$$
\end{multline*} 
\end{prop} 

The rest of this subsection is devoted to the proof of this proposition.

\sssec{}

Recall that in terms of the identification
\eqref{e:IndCoh 0 as ten up}, the functor $(\pi^\IndCoh_{\on{rel,dR}})_*$ corresponds to the de Rham direct image functor along the projection
\begin{equation} \label{e:Sing pi e}
\on{Sing}(\LS^{\on{restr}}_\sG/\LS^{\on{restr}}_{\sP_e})\to \on{Sing}(\LS^{\on{restr}}_\sG),
\end{equation} 
tensored with the identity functor along $\IndCoh(\LS^{\on{restr}}_\sG)$.

\sssec{}

Recall also that according to \cite[Theorem 3.2.9]{AG2}, we can write
\begin{equation} \label{e:IndCoh orb as ten up}
\IndCoh_{\bO_e}(\LS^{\on{restr}}_\sG) 
\simeq \IndCoh(\LS^{\on{restr}}_\sG)\underset{\Dmod(\Sing(\LS^{\on{restr}}_\sG)^\Rightarrow)}\otimes \Dmod(\Sing_{\bO_e}(\LS^{\on{restr}}_\sG)^\Rightarrow),
\end{equation}
where 
$$\Sing_{\bO_e}(\LS^{\on{restr}}_\sG)\subset \Sing(\LS^{\on{restr}}_\sG)$$
is the locally closed subset consisting of pairs
$$(\sigma\in \LS^{\on{restr}}_\sG,A\in H^0_{\on{et}}(X,\sg_\sigma)),$$
such that for any/some point $x\in X$ , the value of $A$ at $x$ lies in $\bO_e$.

\sssec{}

Hence, in order to prove \propref{p:orbit functor}, it suffices to show that the map \eqref{e:Sing pi e} induces an isomorphism
\begin{equation} \label{e:ident orbits}
\on{Sing}_e(\LS^{\on{restr}}_\sG/\LS^{\on{restr}}_{\sP_e})\overset{\sim}\to \Sing_{\bO_e}(\LS^{\on{restr}}_\sG)
\end{equation} 
(at the reduced level). 

\medskip

However, this follows from the identification
$$(\osg{}^{\geq 2})/\on{Ad}(\sP_e)\overset{\sim}\to \bO_e/\on{Ad}(G).$$

\qed[\propref{p:orbit functor}]

\ssec{The microlocal functor of coefficient (even case), Step 1} \label{ss:micro 1}

For the duration of this section we will assume that $e$ is even. 

\medskip

The next few subsections are devoted to the construction of a functor
\begin{equation} \label{e:coeff e new even}
\on{coeff}_{\bO_e,\on{micro}}^{\on{spec}}:\IndCoh_{0,e}((\LS^{\on{restr}}_\sG)^\wedge_{\LS^{\on{restr}}_{\sP_e}})  \to \QCoh(\LS^{\on{restr}}_{\sH_e}).
\end{equation} 

\sssec{}

Note that the map
$$\phi:SL_2\to \sG$$
sends 
$$(\mu_2\subset SL_2) \mapsto Z(\sH_e).$$

Consider the group
$$\sH_e\overset{\mu_2}\times \BG_m.$$

The embedding $$\sH_e\hookrightarrow \sM_e\subset \sG$$ and the map
$$\BG_m\hookrightarrow SL_2\overset{\phi}\to \sG$$
combine to an embedding
\begin{equation} \label{e:tw prod into M}
\sH_e\overset{\mu_2}\times \BG_m\hookrightarrow \sM_e.
\end{equation} 

Let $\BG'_m$ denote the copy of the multiplicative group equal to $\BG_m/\mu_2$,
cf. \secref{sss:Gm prime}. We have a natural projection
$$\sH_e\overset{\mu_2}\times \BG_m\to \BG'_m.$$

\sssec{}

Consider the stack
\begin{equation} \label{e:LS N^-}
\LS^{\on{restr}}_{(\sH_e\overset{\mu_2}\times \BG_m)\ltimes \sN^-_e}\underset{\LS^{\on{restr}}_{\BG'_m}}\times \on{pt}/\BG'_m,
\end{equation} 
where
$$\on{pt}/\BG'_m\to \LS^{\on{restr}}_{\BG'_m}$$
corresponds to the trivial local system.

\medskip

Note that the fiber product of \eqref{e:LS N^-} with $\on{pt}$ over $\on{pt}/\BG'_m$ identifies with
$$\LS^{\on{restr}}_{\sH_e\ltimes \sN^-_e}.$$

So we can rewrite \eqref{e:LS N^-} as
\begin{equation} \label{e:LS N^- bis}
\LS^{\on{restr}}_{\sH_e\ltimes \sN^-_e}/\BG'_m
\end{equation}
for a canonically defined action of $\BG'_m$ on $\LS^{\on{restr}}_{\sH_e\ltimes \sN^-_e}$.

\sssec{}

Consider the action of $\BG'_m$ on $\LS^{\on{restr}}_{\sH_e}$ via the homomorphism $\BG'_m\to \on{pt}/\mu_2$ (see \eqref{e:two Gm})
and the action of $\on{pt}/\mu_2$ coming from the map $\mu_2\to Z(\sH_e)$.  

\medskip

We have a canonically defined map
$$\LS^{\on{restr}}_{\sH_e}/\BG'_m\to \LS^{\on{restr}}_{\sH_e\ltimes \sN^-_e}/\BG'_m.$$

Consider the prestack
$$\left(\LS^{\on{restr}}_{\sH_e\ltimes \sN^-_e}/\BG'_m\right)^\wedge_{\LS^{\on{restr}}_{\sH_e}/\BG'_m}\simeq
\left((\LS^{\on{restr}}_{\sH_e\ltimes \sN^-_e})^\wedge_{\LS^{\on{restr}}_{\sH_e}}\right)/\BG'_m$$
and the corresponding category
\begin{equation} \label{e:IndCoh 0 N-}
\IndCoh_0\left(\left(\LS^{\on{restr}}_{\sH_e\ltimes \sN^-_e}/\BG'_m\right)^\wedge_{\LS^{\on{restr}}_{\sH_e}/\BG'_m}\right).
\end{equation}

\sssec{}

We have a commutative square\footnote{This diagram is \emph{not} Cartesian, but the map from the top right corner to the fiber product
is an open embedding.} 
$$
\CD
\LS^{\on{restr}}_{\sP_e} @<<< \LS^{\on{restr}}_{\sH_e}/\BG'_m \\
@VVV @VVV \\
\LS^{\on{restr}}_\sG @<<< \LS^{\on{restr}}_{\sH_e\ltimes \sN^-_e}/\BG'_m,
\endCD
$$
which gives rise to a map
$$\left(\LS^{\on{restr}}_{\sH_e\ltimes \sN^-_e}/\BG'_m\right)^\wedge_{\LS^{\on{restr}}_{\sH_e}/\BG'_m}\to 
(\LS^{\on{restr}}_\sG)^\wedge_{\LS^{\on{restr}}_{\sP_e}}.$$

Hence, we have a well-defined functor of !-pullback
\begin{equation} \label{e:N- to G}
\IndCoh_0((\LS^{\on{restr}}_\sG)^\wedge_{\LS^{\on{restr}}_{\sP_e}})\to 
\IndCoh_0\left(\left(\LS^{\on{restr}}_{\sH_e\ltimes \sN^-_e}/\BG'_m\right)^\wedge_{\LS^{\on{restr}}_{\sH_e}/\BG'_m}\right).
\end{equation}

\begin{lem} \label{l:N- to G}
The functor \eqref{e:N- to G} preserves compactness.
\end{lem}

\begin{proof}

This is always the case in the situation of \secref{sss:funct compl pullback} when the map
\begin{equation} \label{e:obs open emb}
\CY_1\to \CY_2\underset{\CZ_2}\times \CZ_1
\end{equation} 
is an open embedding. 

\medskip

Indeed, it suffices to consider the case when \eqref{e:obs open emb} is an isomorphism. However, in this case, we have a canonical identification
$$\IndCoh_0((\CZ_1)^\wedge_{\CY_1})\simeq \QCoh(\CZ_1)\underset{\QCoh(\CZ_2)}\otimes \IndCoh_0((\CZ_2)^\wedge_{\CY_2}),$$
under which the !-pullback functor
$$\IndCoh_0((\CZ_2)^\wedge_{\CY_2})\to \IndCoh_0((\CZ_1)^\wedge_{\CY_1})$$
corresponds to 
\begin{multline*} 
\IndCoh_0((\CZ_2)^\wedge_{\CY_2})=
\QCoh(\CZ_2)\underset{\QCoh(\CZ_2)}\otimes \IndCoh_0((\CZ_2)^\wedge_{\CY_2})\overset{f_\CZ^*\otimes \on{Id}}\longrightarrow \\
\to \QCoh(\CZ_1)\underset{\QCoh(\CZ_2)}\otimes \IndCoh_0((\CZ_2)^\wedge_{\CY_2})\simeq 
\IndCoh_0((\CZ_1)^\wedge_{\CY_1}).
\end{multline*}

%Indeed, realize $\IndCoh_0((\CZ_i)^\wedge_{\CY_i})$ as 
%$$T_{\CY_i/\CZ_i}\mod)(\QCoh(\CY_i)),$$
%where $T_{\CY_i/\CZ_i}$ is the Lie algebroid of vertical vector fields. Now, the assumption on the diagram \secref{e:YZ comm diag}
%implies that the map from $T_{\CY_1/\CZ_1}$ to the pullback of $T_{\CY_2/\CZ_2}$, viewed as a Lie algebroid on $\CY_1$, is an isomorphism. 
%
%

%Realize $$\IndCoh_{0}((\LS^{\on{restr}}_\sG)^\wedge_{\LS^{\on{restr}}_{\sP_e}}) \text{ and }
%\IndCoh_0\Bigl(\Bigl(\LS^{\on{restr}}_{\sH_e\ltimes \sN^-_e}/\BG'_m\Bigr)^\wedge_{\LS^{\on{restr}}_{\sH_e}/\BG'_m}\Bigr)$$
%as
%$$T_{\on{vert}}\mod(\QCoh(\LS^{\on{restr}}_{\sP_e})) \text{ and } 
%T_{\on{vert}}\mod(\QCoh(\LS^{\on{restr}}_{\sH_e}/\BG'_m)),$$
%respectively, where in both cases $T_{\on{vert}}$ denotes the Lie algebroid of vertical vector fields along
%$$\LS^{\on{restr}}_\sG\to \LS^{\on{restr}}_{\sP_e} \text{ and }
%\LS^{\on{restr}}_{\sH_e}/\BG'_m\to \LS^{\on{restr}}_{\sH_e\ltimes \sN^-_e}/\BG'_m,$$
%see \cite[Corollary 3.2.5]{AG2}.
%
%\medskip
%
%Now the preservation of compactness assertion follows from the fact that 
%the map $\pi:\LS^{\on{restr}}_{\sP_e}\to \LS^{\on{restr}}_\sG$ induces an isomorphism
%$$\pi^*(T_{\on{vert}})\simeq T_{\on{vert}}.$$

\end{proof} 

\sssec{} \label{sss:Sing e 1} 

Let us consider the category \eqref{e:IndCoh 0 N-} as acted on by
$$\Dmod\left(\on{Sing}\Bigl((\LS^{\on{restr}}_{\sH_e\ltimes \sN^-_e}/\BG'_m)/(\LS^{\on{restr}}_{\sH_e}/\BG'_m)\Bigr)^\Rightarrow\right),$$
where
\begin{multline*}
\on{Sing}\Bigl((\LS^{\on{restr}}_{\sH_e\ltimes \sN^-_e}/\BG'_m)/(\LS^{\on{restr}}_{\sH_e}/\BG'_m)\Bigr):=\\
=\on{ker}\Bigl(\on{Sing}(\LS^{\on{restr}}_{\sH_e\ltimes \sN^-_e}/\BG'_m)\underset{\LS^{\on{restr}}_{\sH_e\ltimes \sN^-_e}/\BG'_m}\times 
\LS^{\on{restr}}_{\sH_e}/\BG'_m\to \on{Sing}(\LS^{\on{restr}}_{\sH_e}/\BG'_m)\Bigr).
\end{multline*}

Let
$$\on{Sing}_e\Bigl((\LS^{\on{restr}}_{\sH_e\ltimes \sN^-_e}/\BG'_m)/(\LS^{\on{restr}}_{\sH_e}/\BG'_m)\Bigr)\subset 
\on{Sing}\Bigl((\LS^{\on{restr}}_{\sH_e\ltimes \sN^-_e}/\BG'_m)/(\LS^{\on{restr}}_{\sH_e}/\BG'_m)\Bigr)$$
be the open subset corresponding to pairs 
$$\Bigl(\sigma\in \LS^{\on{restr}}_{\sH_e}/\BG'_m,A\in H^0_{\on{et}}(X,(\sn_e)_\sigma)\Bigr),$$ 
such that for any/some point $x\in X$, the value $A_x\in (\sn_e)_{\sigma_x}$ belongs 
to $(\osg{}^{\geq 2})_{\sigma_x}\subset (\sn_e)_{\sigma_x}$. 

\medskip

Let
\begin{equation} \label{e:loc H}
\IndCoh_0\left(\Bigl(\LS^{\on{restr}}_{\sH_e\ltimes \sN^-_e}/\BG'_m\Bigr)^\wedge_{\LS^{\on{restr}}_{\sH_e}/\BG'_m}\right)\rightleftarrows
\IndCoh_{0,e}\left(\Bigl(\LS^{\on{restr}}_{\sH_e\ltimes \sN^-_e}/\BG'_m\Bigr)^\wedge_{\LS^{\on{restr}}_{\sH_e}/\BG'_m}\right)
\end{equation} 
denote the corresponding localization. 

\sssec{}

It follows from \secref{sss:funct compl pullback} that the functor \eqref{e:N- to G} intertwines the localization \eqref{e:loc H} with the localization
$$\IndCoh_{0}((\LS^{\on{restr}}_\sG)^\wedge_{\LS^{\on{restr}}_{\sP_e}})\rightleftarrows
\IndCoh_{0,e}((\LS^{\on{restr}}_\sG)^\wedge_{\LS^{\on{restr}}_{\sP_e}}).$$

\medskip

In particular, the functor \eqref{e:N- to G} induces a functor
\begin{equation} \label{e:N- to G e}
\IndCoh_{0,e}((\LS^{\on{restr}}_\sG)^\wedge_{\LS^{\on{restr}}_{\sP_e}})\to 
\IndCoh_{0,e}\left(\left(\LS^{\on{restr}}_{\sH_e\ltimes \sN^-_e}/\BG'_m\right)^\wedge_{\LS^{\on{restr}}_{\sH_e}/\BG'_m}\right).
\end{equation}

By \lemref{l:N- to G}, the functor \eqref{e:N- to G e} also preserves compactness. 

\ssec{The microlocal functor of coefficient (even case), Step 2} \label{ss:micro 2}

\sssec{}

Consider the map 
\begin{equation} \label{e:N- to LS Ga}
\LS^{\on{restr}}_{(\sH_e\overset{\mu_2}\times \BG_m)\ltimes \sN^-_e}\to
\LS^{\on{restr}}_{(\sH_e\overset{\mu_2}\times \BG_m)\ltimes \BG_a},
\end{equation} 
induced by the character \eqref{e:char e}, where:

\medskip

\begin{itemize}

\item The action of $\sH_e$ on $\BG_a$ is trivial;

\medskip

\item $\BG_m$ acts on $\BG_a$ by the \emph{square} of the standard character.

\end{itemize} 

We identify
$$\LS^{\on{restr}}_{(\sH_e\overset{\mu_2}\times \BG_m)\ltimes \BG_a} \underset{\LS^{\on{restr}}_{\BG'_m}}\times \on{pt}/\BG'_m
\simeq (\LS^{\on{restr}}_{\sH_e}\times \LS^{\on{restr}}_{\BG_a})/\BG'_m,$$
where:

\medskip

\begin{itemize}

\item $\BG'_m$ acts on $\LS^{\on{restr}}_{\BG_a}$ via its action on $\BG_a$ by the standard character;

\medskip

\item $\BG'_m$ acts on $\LS^{\on{restr}}_{\sH_e}$ via the homomorphism $\BG'_m\to \on{pt}/\mu_2$ (see \eqref{e:two Gm})
and the action of $\on{pt}/\mu_2$ coming from the map $\mu_2\to Z(\sH_e)$.  

\end{itemize}

\medskip

Thus, \eqref{e:N- to LS Ga} induces a map 
\begin{equation} \label{e:N- to LSGa mod Gm'}
\LS^{\on{restr}}_{\sH_e\ltimes \sN^-_e}/\BG'_m \to (\LS^{\on{restr}}_{\sH_e}\times \LS^{\on{restr}}_{\BG_a})/\BG'_m,
\end{equation} 
where $\BG'_m$ acts on $\BG_a$ by the standard character. 

\sssec{}

We identify 
$$\LS^{\on{restr}}_{\BG_a}\simeq \on{Tot}(\on{C}^\cdot_{\on{et}}(X,\ol\BQ_\ell)[1]),$$
and consider the resulting map
\begin{equation} \label{e:H2}
\LS^{\on{restr}}_{\BG_a} \to \BG_a[-1],
\end{equation} 
where we identify
$$\BG_a\simeq H^2_{\on{et}}(X,\ol\BQ_\ell).$$

\sssec{}

Composing \eqref{e:N- to LSGa mod Gm'} with \eqref{e:H2}, we obtain a map
\begin{equation} \label{e:N- to Ga mod Gm'}
\LS^{\on{restr}}_{\sH_e\ltimes \sN^-_e}/\BG'_m \to (\LS^{\on{restr}}_{\sH_e}\times \BG_a[-1])/\BG'_m,
\end{equation}
where $\BG'_m$ acts on $\BG_a$ by the standard character. 

\medskip

Note that the composition
$$\LS^{\on{restr}}_{\sH_e}/\BG'_m\to \LS^{\on{restr}}_{\sH_e\ltimes \sN^-_e}/\BG'_m \to (\LS^{\on{restr}}_{\sH_e}\times \BG_a[-1])/\BG'_m$$
is induced by the map
$$\LS^{\on{restr}}_{\sH_e} \overset{(\on{id},0)}\longrightarrow \LS^{\on{restr}}_{\sH_e}\times \BG_a[-1].$$

In particular, we obtain a well-defined map
\begin{equation} \label{e:N- to Ga mod Gm' compl}
\left(\LS^{\on{restr}}_{\sH_e\ltimes \sN^-_e}/\BG'_m\right)^\wedge_{\LS^{\on{restr}}_{\sH_e}/\BG'_m}\to
\left((\LS^{\on{restr}}_{\sH_e}\times \BG_a[-1])/\BG'_m\right)^\wedge_{\LS^{\on{restr}}_{\sH_e}/\BG'_m}.
\end{equation}

\sssec{}

The operation of $(\IndCoh,*)$-direct image along \eqref{e:N- to Ga mod Gm' compl} 
$$
\IndCoh\left(\left(\LS^{\on{restr}}_{\sH_e\ltimes \sN^-_e}/\BG'_m\right)^\wedge_{\LS^{\on{restr}}_{\sH_e}/\BG'_m}\right)\to
\IndCoh\left(\left((\LS^{\on{restr}}_{\sH_e}\times \BG_a[-1])/\BG'_m\right)^\wedge_{\LS^{\on{restr}}_{\sH_e}/\BG'_m}\right).
$$
restricts to a functor 
\begin{equation} \label{e:N- to Ga funct}
\IndCoh_0\left(\left(\LS^{\on{restr}}_{\sH_e\ltimes \sN^-_e}/\BG'_m\right)^\wedge_{\LS^{\on{restr}}_{\sH_e}/\BG'_m}\right)\to
\IndCoh_0\left(\left((\LS^{\on{restr}}_{\sH_e}\times \BG_a[-1])/\BG'_m\right)^\wedge_{\LS^{\on{restr}}_{\sH_e}/\BG'_m}\right),
\end{equation} 
see Sects. \ref{sss:funct compl pushforward} and \ref{sss:sub 0 micro}. 

\medskip

\begin{lem} \label{l:N- to Ga funct}
The functor \eqref{e:N- to Ga funct} preserves compactness.
\end{lem}

\begin{proof}

This is a general assertion for a map of prestacks of the form
\begin{equation} \label{e:YZZ}
(\CZ_1)^\wedge_\CY\to (\CZ_2)^\wedge_\CY
\end{equation} 
with $\CY,\CZ_1,\CZ_2$ quasi-smooth.

\medskip

Indeed, it suffices to show that the direct image functor
$$\IndCoh((\CZ_1)^\wedge_\CY)\to \IndCoh((\CZ_2)^\wedge_\CY)$$
preserves compactness, but this follows from the fact that the morphism 
\eqref{e:YZZ} is a nil-isomorphism and hence (ind)-proper.\footnote{
Equivalently, the corresponding functor
$\IndCoh_0((\CZ_1)^\wedge_\CY)\to \IndCoh_0((\CZ_2)^\wedge_\CY)$
amounts to an induction functor for modules over the corresponding Lie algebroids.} 

\end{proof} 

\sssec{} \label{sss:Sing e 2}

We regard the category $\IndCoh_0\left(\left((\LS^{\on{restr}}_{\sH_e}\times \BG_a[-1])/\BG'_m\right)^\wedge_{\LS^{\on{restr}}_{\sH_e}/\BG'_m}\right)$
as acted on by 
$$\Dmod\left(\on{Sing}\Bigl(((\LS^{\on{restr}}_{\sH_e}\times \BG_a[-1])/\BG'_m)/(\LS^{\on{restr}}_{\sH_e}/\BG'_m)\Bigr)^\Rightarrow \right),$$
where 
\begin{multline*}
\on{Sing}\Bigl(((\LS^{\on{restr}}_{\sH_e}\times \BG_a[-1])/\BG'_m)/(\LS^{\on{restr}}_{\sH_e}/\BG'_m)\Bigr):=\\
=\on{ker}\Bigl(\on{Sing}(\LS^{\on{restr}}_{\sH_e}\times \BG_a[-1])/\BG'_m)\underset{\LS^{\on{restr}}_{\sH_e}\times \BG_a[-1]/\BG'_m}\times 
\LS^{\on{restr}}_{\sH_e}/\BG'_m\to \on{Sing}(\LS^{\on{restr}}_{\sH_e}/\BG'_m)\Bigr)\simeq \\
\simeq (\LS^{\on{restr}}_{\sH_e}/\BG'_m)\times \BA^1.
\end{multline*}

Let 
$$\on{Sing}_e\Bigl(((\LS^{\on{restr}}_{\sH_e}\times \BG_a[-1])/\BG'_m)/(\LS^{\on{restr}}_{\sH_e}/\BG'_m)\Bigr)\subset
\on{Sing}\Bigl(((\LS^{\on{restr}}_{\sH_e}\times \BG_a[-1])/\BG'_m)/(\LS^{\on{restr}}_{\sH_e}/\BG'_m)\Bigr)$$
be the open equal to
$$(\LS^{\on{restr}}_{\sH_e}/\BG'_m)\times (\BA^1-0)\subset  (\LS^{\on{restr}}_{\sH_e}/\BG'_m)\times \BA^1.$$

Let
\begin{equation} \label{e:bare bone loc}
\IndCoh_0\Bigl(((\LS^{\on{restr}}_{\sH_e}\times \BG_a[-1])/\BG'_m)^\wedge_{\LS^{\on{restr}}_{\sH_e}/\BG'_m}\Bigr) \rightleftarrows 
\IndCoh_{0,e}\Bigl(((\LS^{\on{restr}}_{\sH_e}\times \BG_a[-1])/\BG'_m)^\wedge_{\LS^{\on{restr}}_{\sH_e}/\BG'_m}\Bigr)
\end{equation}
denote the corresponding localization.

\sssec{}

It follows from \secref{sss:funct compl pushforward} that the 
functor \eqref{e:N- to Ga funct} intertwines the localizations \eqref{e:loc H} and \eqref{e:bare bone loc}. In particular,
it induces a functor
\begin{equation} \label{e:N- to Ga funct e}
\IndCoh_{0,e}\left(\left(\LS^{\on{restr}}_{\sH_e\ltimes \sN^-_e}/\BG'_m\right)^\wedge_{\LS^{\on{restr}}_{\sH_e}/\BG'_m}\right)\to
\IndCoh_{0,e}\left(\left((\LS^{\on{restr}}_{\sH_e}\times \BG_a[-1])/\BG'_m\right)^\wedge_{\LS^{\on{restr}}_{\sH_e}/\BG'_m}\right),
\end{equation} 
which also preserves compactness. 

\sssec{}

Composing the functors \eqref{e:N- to G e} and \eqref{e:N- to Ga funct e}, we obtain a functor
\begin{equation} \label{e:coeff e new even prel}
\IndCoh_{0,e}((\LS^{\on{restr}}_\sG)^\wedge_{\LS^{\on{restr}}_{\sP_e}})  \to 
\IndCoh_{0,e}\left(\left((\LS^{\on{restr}}_{\sH_e}\times \BG_a[-1])/\BG'_m\right)^\wedge_{\LS^{\on{restr}}_{\sH_e}/\BG'_m}\right)
\end{equation} 
that we denote by $\on{coeff}_{\bO_e,\on{micro,prel}}^{\on{spec}}$. 

\medskip

This functor preserves compactness, thanks to Lemmas \ref{l:N- to G} and \ref{l:N- to Ga funct}. 

\ssec{The microlocal functor of coefficient (even case), conclusion of the construction} \label{ss:micro 3}

\sssec{}

Note that the map
$$(\LS^{\on{restr}}_{\sH_e}/\BG'_m)_\dr\to ((\LS^{\on{restr}}_{\sH_e}\times \BG_a[-1])/\BG'_m)_\dr$$
is an isomorphism.

\medskip

Hence, the map
\begin{equation} \label{e:even no compl}
((\LS^{\on{restr}}_{\sH_e}\times \BG_a[-1])/\BG'_m)^\wedge_{\LS^{\on{restr}}_{\sH_e}/\BG'_m}\to (\LS^{\on{restr}}_{\sH_e}\times \BG_a[-1])/\BG'_m
\end{equation} 
is an isomorphism.

\sssec{}

Under the identification \eqref{e:even no compl}, the full subcategory
$$\IndCoh_0\left(((\LS^{\on{restr}}_{\sH_e}\times \BG_a[-1])/\BG'_m)^\wedge_{\LS^{\on{restr}}_{\sH_e}/\BG'_m}\right)\subset
\IndCoh\left(((\LS^{\on{restr}}_{\sH_e}\times \BG_a[-1])/\BG'_m)^\wedge_{\LS^{\on{restr}}_{\sH_e}/\BG'_m}\right)$$
corresponds to 
\begin{multline*} 
\left(\QCoh(\LS^{\on{restr}}_{\sH_e})\otimes \IndCoh(\BG_a[-1])\right)^{\BG'_m}\subset
\left(\IndCoh(\LS^{\on{restr}}_{\sH_e})\otimes \IndCoh(\BG_a[-1])\right)^{\BG'_m} \simeq \\
\simeq \left(\IndCoh(\LS^{\on{restr}}_{\sH_e}\times \BG_a[-1])\right)^{\BG'_m} = \IndCoh(\LS^{\on{restr}}_{\sH_e}\times \BG_a[-1])/\BG'_m).$$
\end{multline*} 

\medskip

Further, the localization \eqref{e:bare bone loc} corresponds to
$$\left(\QCoh(\LS^{\on{restr}}_{\sH_e})\otimes \IndCoh(\BG_a[-1])\right)^{\BG'_m} \leftrightarrows 
\left(\QCoh(\LS^{\on{restr}}_{\sH_e})\otimes \IndCoh_{\BA^1-0}(\BG_a[-1])\right)^{\BG'_m}.$$

\medskip 

Thus, we can identify
\begin{multline} \label{e:on Ga}
\IndCoh_{0,e}\left(((\LS^{\on{restr}}_{\sH_e}\times \BG_a[-1])/\BG'_m)^\wedge_{\LS^{\on{restr}}_{\sH_e}/\BG'_m}\right) \simeq \\
\simeq \left(\QCoh(\LS^{\on{restr}}_{\sH_e})\otimes \IndCoh_{\BA^1-0}(\BG_a[-1])\right)^{\BG'_m} 
\simeq  \QCoh(\LS^{\on{restr}}_{\sH_e}),
\end{multline}
where the last equivalence is the content of \secref{ss:tw zero bundle}, which is a (trivial) particular case of \thmref{t:mf formal mu 2}.

\sssec{}

Composing the functor $\on{coeff}_{\bO_e,\on{micro,prel}}^{\on{spec}}$ of \eqref{e:coeff e new even prel} with
\eqref{e:on Ga}, we obtain a functor
$$\IndCoh_{0,e}((\LS^{\on{restr}}_\sG)^\wedge_{\LS^{\on{restr}}_{\sP_e}})  \to \QCoh(\LS_{\sH_e}).$$

This is the sought-for functor $\on{coeff}_{\bO_e,\on{micro}}^{\on{spec}}$ of \eqref{e:coeff e new even}.

\medskip

This functor preserves compactness, since $\on{coeff}_{\bO_e,\on{micro,prel}}^{\on{spec}}$ does. 

\sssec{}

The functor $\on{coeff}_{\bO_e,\on{micro}}^{\on{spec}}$ is canonical, and in particular commutes with the
action of $\Frob$ on the two sides\footnote{Note that the action of $\Frob$ on $\BG_a[-1]$ in \eqref{e:H2} is by multiplication
by $q$ since $H^2_{\on{et}}(X,\ol\BQ_\ell)\simeq \ol\BQ_\ell(-1)$.}.

\medskip

Hence, it induces a map
\begin{equation} \label{e:coeff e Frob new}
\Tr\left(\Frob,\IndCoh_{0,e}((\LS^{\on{restr}}_\sG)^\wedge_{\LS^{\on{restr}}_{\sP_e}}) \right)
\to \Tr\left(\Frob, \QCoh(\LS^{\on{restr}}_{\sH_e})\right)\simeq \Gamma(\LS^{\on{arithm}}_{\sH_e},\CO_{\LS^{\on{arithm}}_{\sH_e}}). 
\end{equation}

\sssec{}

We will prove:
\begin{thm} \label{t:coeff e Frob new} \hfill 

\smallskip 

\noindent{\em(a)} 
The map \eqref{e:coeff e Frob new} is $\on{Exc}(X,\sG)$-linear, where  

\medskip

\begin{itemize}

\item The action on the left-hand side is obtained by taking $\Tr(\Frob,-)$ on the $\QCoh(\LS^{\on{restr}}_\sG)$-action on
$\IndCoh_{0,e}((\LS^{\on{restr}}_\sG)^\wedge_{\LS^{\on{restr}}_{\sP_e}})$;

\medskip

\item The action on the right-hand side is the shifted action specified in \secref{sss:shifted action}.

\end{itemize}

\medskip 

\noindent{\em(b)} 
The map \eqref{e:coeff e Frob new} is an isomorphism. 
\end{thm} 

Point (a) of the theorem will be proved in \secref{ss:linearity}. Point (b) will be proved in \secref{s:proof main}.

\sssec{}

Note that by combining the assertion of \thmref{t:coeff e Frob new} with that of \propref{p:orbit functor}, we obtain the assertion
of \thmref{t:main} in the case when $e$ is even. 

\section{The microlocal functor of coefficient (odd case)} \label{s:microloc coeff odd}

In this section we will explain the modifications that need to be made in the constructions from Sects. \ref{ss:micro 1}-\ref{ss:micro 3}
in order to construct (a counterpart of) the functor $\on{coeff}_{\bO_e,\on{micro}}^{\on{spec}}$ for $e$ 
odd\footnote{The word ``odd" here is somewhat of a misnomer: it is not the antonym of ``even". 
A more precise adjective would be ``general". We chose to use ``odd" to emphasize certain phenomena 
that have to do with $\sg^1$.}. 

\ssec{Generalization of Step 1}

\sssec{}

Let
$$\on{Sing}_{\ol{e}}(\LS^{\on{restr}}_\sG/\LS^{\on{restr}}_{\sP_e})\subset \on{Sing}(\LS^{\on{restr}}_\sG/\LS^{\on{restr}}_{\sP_e})$$
be the \emph{closed} subset that, in terms of \secref{sss:Sing e}, 
corresponds to the condition that the value of $A$ at any/some point $x\in X$ belongs to
$$(\sg^{\geq 2})_{\sigma_x}\subset (\sn_e)_{\sigma_x}.$$

\medskip

Denote
$$\IndCoh_{0,\ol{e}}((\LS^{\on{restr}}_\sG)^\wedge_{\LS^{\on{restr}}_{\sP_e}})\subset
\IndCoh_{0}((\LS^{\on{restr}}_\sG)^\wedge_{\LS^{\on{restr}}_{\sP_e}})$$
be the corresponding full subcategory.

\medskip

We have a \emph{colocalization}
\begin{equation} \label{e:coloc e-bar 1 G}
\IndCoh_{0,\ol{e}}((\LS^{\on{restr}}_\sG)^\wedge_{\LS^{\on{restr}}_{\sP_e}})\rightleftarrows 
\IndCoh_{0}((\LS^{\on{restr}}_\sG)^\wedge_{\LS^{\on{restr}}_{\sP_e}})
\end{equation} 
and a \emph{localization}
\begin{equation} \label{e:coloc e-bar 2 G}
\IndCoh_{0,\ol{e}}((\LS^{\on{restr}}_\sG)^\wedge_{\LS^{\on{restr}}_{\sP_e}})\rightleftarrows 
\IndCoh_{0,e}((\LS^{\on{restr}}_\sG)^\wedge_{\LS^{\on{restr}}_{\sP_e}})
\end{equation} 
corresponding to the open subset
$$\on{Sing}_{e}(\LS^{\on{restr}}_\sG/\LS^{\on{restr}}_{\sP_e})\subset \on{Sing}_{\ol{e}}(\LS^{\on{restr}}_\sG/\LS^{\on{restr}}_{\sP_e}).$$

\begin{rem}

We emphasize that the difference between the current situation and the even case is that now
$\on{Sing}_{e}(\LS^{\on{restr}}_\sG/\LS^{\on{restr}}_{\sP_e})$ 
is a locally closed (as opposed to open) 
subset of $\on{Sing}(\LS^{\on{restr}}_\sG/\LS^{\on{restr}}_{\sP_e})$.

\end{rem} 

\sssec{}

Let 
$$\on{Sing}_{\ol{e}}\Bigl((\LS^{\on{restr}}_{\sH_e\ltimes \sN^-_e}/\BG'_m)/(\LS^{\on{restr}}_{\sH_e}/\BG'_m)\Bigr)$$
be the similarly defined closed subset of 
$$\on{Sing}\Bigl((\LS^{\on{restr}}_{\sH_e\ltimes \sN^-_e}/\BG'_m)/(\LS^{\on{restr}}_{\sH_e}/\BG'_m)\Bigr).$$

\medskip

We have the corresponding colocalization
\begin{equation} \label{e:coloc e-bar 1 N-}
\IndCoh_{0,\ol{e}}\left(\Bigl(\LS^{\on{restr}}_{\sH_e\ltimes \sN^-_e}/\BG'_m\Bigr)^\wedge_{\LS^{\on{restr}}_{\sH_e}/\BG'_m}\right)
\rightleftarrows 
\IndCoh_0\left(\Bigl(\LS^{\on{restr}}_{\sH_e\ltimes \sN^-_e}/\BG'_m\Bigr)^\wedge_{\LS^{\on{restr}}_{\sH_e}/\BG'_m}\right)
\end{equation}
and a localization
\begin{equation} \label{e:coloc e-bar 2 N-}
\IndCoh_{0,\ol{e}}\left(\Bigl(\LS^{\on{restr}}_{\sH_e\ltimes \sN^-_e}/\BG'_m\Bigr)^\wedge_{\LS^{\on{restr}}_{\sH_e}/\BG'_m}\right)
\rightleftarrows 
\IndCoh_{0,e}\left(\Bigl(\LS^{\on{restr}}_{\sH_e\ltimes \sN^-_e}/\BG'_m\Bigr)^\wedge_{\LS^{\on{restr}}_{\sH_e}/\BG'_m}\right). 
\end{equation}

\sssec{}

It is easy to see that the functor \eqref{e:N- to G} intertwines the colocalizations \eqref{e:coloc e-bar 1 G} and \eqref{e:coloc e-bar 1 N-} 
and the localizations \eqref{e:coloc e-bar 2 G} and \eqref{e:coloc e-bar 2 N-}.

\medskip

In particular, it gives rise to a functor
\begin{equation} \label{e:N- to G odd}
\IndCoh_{0,e}((\LS^{\on{restr}}_\sG)^\wedge_{\LS^{\on{restr}}_{\sP_e}})\to
\IndCoh_{0,e}\left(\Bigl(\LS^{\on{restr}}_{\sH_e\ltimes \sN^-_e}/\BG'_m\Bigr)^\wedge_{\LS^{\on{restr}}_{\sH_e}/\BG'_m}\right),
\end{equation}
and the latter functor also preserves compactness.

\ssec{Digression: local systems with respect to the Heisenberg group}

\sssec{}

Recall that we regard $e$ as a linear functional on $\sg$ using the form $(-,-)$. Note that
$$\on{ker}((e,-)|_{\sg^{\leq -2}})\subset \sg^{<0}=\sn^-_e$$
is a Lie ideal. 

\medskip

The quotient
$$\sn^-_e/\on{ker}((e,-)|_{\sg^{\leq -2}}) \simeq \sg^{-1}\oplus \BG_a:=\on{heis}_e$$
is a Heisenberg extension of 
$$W:=\sg^{-1},$$ 
which we view as a symplectic vector space with
the form $(e,[-,-])$. 

\medskip

Let
\begin{equation} \label{e:Heis}
\sN^-_e\twoheadrightarrow \on{Heis}_e
\end{equation} 
denote the corresponding Heisenberg group. 

\sssec{} \label{sss:orth H1}

Let us regard $W:=\sg^{-1}$ as equipped with an action of $\sH_e$, which respects its symplectic
structure. Hence, the assignment
$$\sigma_{\sH_e}\rightsquigarrow \on{C}^\cdot_{\on{et}}(X,W_{\sigma_{\sH_e}})[1]$$
gives rise to a \emph{generalized orthogonal vector bundle} over $\LS^{\on{restr}}_{\sH_e}$ (see \secref{ss:orth} for what this means),
to be denoted $\on{C}^\cdot_{\on{et}}(X,W)_{\LS^{\on{restr}}_{\sH_e}}[1]$. 

\medskip

Explicitly, the map
\begin{equation} \label{e:quadratic}
Q_{\LS^{\on{restr}}_{\sH_e}}:\Sym^2\left(\on{C}^\cdot_{\on{et}}(X,W)_{\LS^{\on{restr}}_{\sH_e}}[1]\right)\to \CO_{\LS^{\on{restr}}_{\sH_e}}
\end{equation} 
is given by
\begin{multline*} 
\Sym^2(\on{C}^\cdot_{\on{et}}(X,W)_{\LS^{\on{restr}}_{\sH_e}}[1])\overset{\on{cup\,product}}\longrightarrow
\on{C}^\cdot_{\on{et}}(X,\Sym^2(W[1]))_{\LS^{\on{restr}}_{\sH_e}}\overset{(e,[-,-])}\to \\
\to \on{C}^\cdot_{\on{et}}(X,\ol\BQ_\ell)_{\LS^{\on{restr}}_{\sH_e}}[2]\to
\CO_{\LS^{\on{restr}}_{\sH_e}},
\end{multline*}
where the last arrow is given by the fundamental class of $X$, i.e.,
the identification\footnote{If we take into account the action of the Frobenius, the identification should read $H^2_{\on{et}}(X,\ol\BQ_\ell)\simeq \ol\BQ_\ell(-1)$.} 
$H^2_{\on{et}}(X,\ol\BQ_\ell)\simeq \ol\BQ_\ell$. 

\sssec{}

The short exact sequence of groups
$$1\to \BG_a\to \on{Heis}_e\to W\to 1$$
gives rise to a map
$$\on{Tors}_W(X)_{\LS^{\on{restr}}_{\sH_e}}\to \on{Ge}_{\BG_a}(X)$$
where:

\medskip

\begin{itemize}

\item $\on{Tors}_W(X)_{\LS^{\on{restr}}_{\sH_e}}$ is the stack over $\LS^{\on{restr}}_{\sH_e}$, whose fiber over $\sigma_{\sH_e}$
is the space of $W_{\sigma_{\sH_e}}$-torsors on $X$;

\medskip

\item $\on{Ge}_{\BG_a}(X)$ is the stack of $\BG_a$-gerbes on $X$.

\end{itemize}

\medskip

Thus, we obtain a map
$$\on{Tot}(\on{C}^\cdot_{\on{et}}(X,W)_{\LS^{\on{restr}}_{\sH_e}}[1])\to \on{Tot}(\on{C}^\cdot_{\on{et}}(X,\ol\BQ_\ell)[2]).$$

Composing with
$$\on{Tot}(\on{C}^\cdot_{\on{et}}(X,\ol\BQ_\ell)[2])\to \BG_a,$$
we obtain a map 
\begin{equation} \label{e:obstruction map}
\on{Tot}(\on{C}^\cdot_{\on{et}}(X,W)_{\LS^{\on{restr}}_{\sH_e}}[1])\to \BG_a.
\end{equation} 

We claim:

\begin{prop} \label{p:obstruction}
The map \eqref{e:obstruction map} is given by the quadratic form $Q_{\LS^{\on{restr}}_{\sH_e}}$ on $\on{C}^\cdot_{\on{et}}(X,W)_{\LS^{\on{restr}}_{\sH_e}}[1]$
from \eqref{e:quadratic}.
\end{prop} 

The proof will be given in \secref{ss:obstruction}. 

\sssec{}

Thus, we obtain that the map
$$\LS^{\on{restr}}_{\sH_e\ltimes \on{Heis}_e}\to \LS^{\on{restr}}_{\sH_e\ltimes W}$$
naturally factors via a map
\begin{equation} \label{e:map to zero fiber prel}
\LS^{\on{restr}}_{\sH_e\ltimes \on{Heis}_e}\to \on{Fib}(Q_{\LS^{\on{restr}}_{\sH_e}}),
\end{equation}
where
\begin{equation} \label{e:fib Q}
\on{Fib}(Q_{\LS^{\on{restr}}_{\sH_e}}):=\on{Tot}(\on{C}^\cdot_{\on{et}}(X,W)_{\LS^{\on{restr}}_{\sH_e}}[1])\underset{\BG_a}\times \{0\},
\end{equation}
with the fiber product formed using the map $Q_{\LS^{\on{restr}}_{\sH_e}}$ of \eqref{e:quadratic}.

\begin{rem} \label{r:Heis for even}

Note that in the even case, i.e., when $W=0$, the map \eqref{e:map to zero fiber prel} is the map
$$\LS^{\on{restr}}_{\sH_e\ltimes \on{Heis}_e}=\LS^{\on{restr}}_{\sH_e\ltimes \BG_a}\simeq
\LS^{\on{restr}}_{\sH_e}\times \LS^{\on{restr}}_{\BG_a}\overset{\on{id}\times \text{\eqref{e:H2}}}\to \LS^{\on{restr}}_{\sH_e}\times \BG_a[-1] 
\simeq \LS^{\on{restr}}_{\sH_e}\times (\on{pt}\underset{\BG_a}\times \on{pt})=\on{Fib}(Q_{\LS^{\on{restr}}_{\sH_e}}).$$

\end{rem}

\sssec{} \label{sss:BG' acts on LS}

Note that the fiber product
$$\LS^{\on{restr}}_{(\sH_e\overset{\mu_2}\times \BG_m)\ltimes  \on{Heis}_e}\underset{\LS^{\on{restr}}_{\BG'_m}}\times \on{pt}$$
identifies with
$$\LS^{\on{restr}}_{\sH_e\ltimes \on{Heis}_e};$$
it comes equipped with an action of $\BG'_m$ so that
$$\LS^{\on{restr}}_{(\sH_e\overset{\mu_2}\times \BG_m)\ltimes  \on{Heis}_e}\underset{\LS^{\on{restr}}_{\BG'_m}}\times \on{pt}/\BG'_m
\simeq \LS^{\on{restr}}_{\sH_e\ltimes \on{Heis}_e}/\BG'_m.$$

\sssec{}

The following is obtained by unwinding the constructions:

\begin{lem}
The map \eqref{e:map to zero fiber prel} is equivariant with respect to $\BG'_m$, where:

\smallskip

\begin{itemize}

\item The action on the source is as in \secref{sss:BG' acts on LS};

\smallskip

\item The action on the target is as in \secref{sss:Gm prime}.

\end{itemize}

\end{lem}

In particular, we obtain a map
\begin{equation} \label{e:map to zero fiber}
\LS^{\on{restr}}_{(\sH_e\overset{\mu_2}\times \BG_m)\ltimes  \on{Heis}_e}\underset{\LS^{\on{restr}}_{\BG'_m}}\times \on{pt}/\BG'_m\simeq 
\LS^{\on{restr}}_{\sH_e\ltimes \on{Heis}_e}/\BG'_m\to  \on{Fib}(Q_{\LS^{\on{restr}}_{\sH_e}})/\BG'_m.
\end{equation} 

\ssec{Generalization of Step 2}

\sssec{}

Consider the map
$$\LS^{\on{restr}}_{\sH_e\ltimes \sN^-_e}/\BG'_m\simeq 
\LS^{\on{restr}}_{(\sH_e\overset{\mu_2}\times \BG_m)\ltimes \sN^-_e}\underset{\LS^{\on{restr}}_{\BG'_m}}\times \on{pt}/\BG'_m 
\to \LS^{\on{restr}}_{(\sH_e\overset{\mu_2}\times \BG_m)\ltimes  \on{Heis}_e}\underset{\LS^{\on{restr}}_{\BG'_m}}\times \on{pt}/\BG'_m
\simeq \LS^{\on{restr}}_{\sH_e\ltimes \on{Heis}_e}/\BG'_m,$$
induced by the map \eqref{e:Heis}. 

\medskip

Composing with \eqref{e:map to zero fiber} we obtain a map
\begin{equation} \label{e:N- to Fib}
\LS^{\on{restr}}_{\sH_e\ltimes \sN^-_e}/\BG'_m\to  \on{Fib}(Q_{\LS^{\on{restr}}_{\sH_e}})/\BG'_m.
\end{equation} 

The map \eqref{e:N- to Fib} induces a map
\begin{equation} \label{e:N- to Fib compl}
\left(\LS^{\on{restr}}_{\sH_e\ltimes \sN^-_e}/\BG'_m\right)^\wedge_{\LS^{\on{restr}}_{\sH_e}/\BG'_m}\to
\left(\on{Fib}(Q_{\LS^{\on{restr}}_{\sH_e}})/\BG'_m\right)^\wedge_{\LS^{\on{restr}}_{\sH_e}/\BG'_m}.
\end{equation} 

The operation of $(\IndCoh,*)$-direct image along \eqref{e:N- to Fib compl} gives rise to a functor
$$\IndCoh_0\left(\left(\LS^{\on{restr}}_{\sH_e\ltimes \sN^-_e}/\BG'_m\right)^\wedge_{\LS^{\on{restr}}_{\sH_e}/\BG'_m}\right) \to 
\IndCoh_0\left(\left(\on{Fib}(Q_{\LS^{\on{restr}}_{\sH_e}})/\BG'_m\right)^\wedge_{\LS^{\on{restr}}_{\sH_e}/\BG'_m}\right),$$
i.e., 
\begin{equation} \label{e:N- to Fib funct}
\IndCoh_0\left(\left(\LS^{\on{restr}}_{\sH_e\ltimes \sN^-_e}\right)^\wedge_{\LS^{\on{restr}}_{\sH_e}}\right)^{\BG'_m} \to 
\IndCoh_0\Bigl(\left(\on{Fib}(Q_{\LS^{\on{restr}}_{\sH_e}})\right)^\wedge_{\LS^{\on{restr}}_{\sH_e}}\Bigr)^{\BG'_m},
\end{equation} 
which preserves compactness by the same mechanism as in \lemref{l:N- to Ga funct}. 

\sssec{}

We regard the category 
$$\IndCoh_0\Bigl(\left(\on{Fib}(Q_{\LS^{\on{restr}}_{\sH_e}})\right)^\wedge_{\LS^{\on{restr}}_{\sH_e}}\Bigr)$$
as acted on by 
$$\Dmod\left(\on{Sing}\left(\on{Fib}(Q_{\LS^{\on{restr}}_{\sH_e}})/\LS^{\on{restr}}_{\sH_e}\right)^\Rightarrow\right),$$
where 
$$\Sing\left(\on{Fib}(Q_{\LS^{\on{restr}}_{\sH_e}})/\LS^{\on{restr}}_{\sH_e}\right):= 
\on{ker}\left(\Sing(\on{Fib}(Q_{\LS^{\on{restr}}_{\sH_e}}))\underset{\on{Fib}(Q_{\LS^{\on{restr}}_{\sH_e}})}\times 
\LS^{\on{restr}}_{\sH_e}\to \Sing(\LS^{\on{restr}}_{\sH_e})\right).$$

\sssec{}

We identify
\begin{equation} \label{e:ident Sing rel Fib}
\Sing\left(\on{Fib}(Q_{\LS^{\on{restr}}_{\sH_e}})/\LS^{\on{restr}}_{\sH_e}\right) \simeq 
\on{Tot}\left(\on{C}^\cdot_{\on{et}}(X,\sg^1)_{\LS^{\on{restr}}_{\sH_e}}\right)\times \BA^1.
\end{equation} 

\medskip

Let 
$$\Sing_{\ol{e}}\left(\on{Fib}(Q_{\LS^{\on{restr}}_{\sH_e}})/\LS^{\on{restr}}_{\sH_e}\right) \subset 
\Sing\left(\on{Fib}(Q_{\LS^{\on{restr}}_{\sH_e})}/\LS^{\on{restr}}_{\sH_e}\right)$$
be the closed subset that under \eqref{e:ident Sing rel Fib} corresponds to 
$$\LS^{\on{restr}}_{\sH_e}\times \BA^1\subset \on{Tot}\left(\on{C}^\cdot_{\on{et}}(X,\sg^1)_{\LS^{\on{restr}}_{\sH_e}}\right)\times \BA^1.$$

\medskip

Let 
$$\Sing_e\left(\on{Fib}(Q_{\LS^{\on{restr}}_{\sH_e}})/\LS^{\on{restr}}_{\sH_e}\right) \subset 
\Sing_{\ol{e}}\left(\on{Fib}(Q_{\LS^{\on{restr}}_{\sH_e}})/\LS^{\on{restr}}_{\sH_e}\right)$$
be the open subset that corresponds to
$$\LS^{\on{restr}}_{\sH_e}\times (\BA^1-0)\subset \LS^{\on{restr}}_{\sH_e}\times \BA^1.$$

Consider the corresponding colocalization 
\begin{equation} \label{e:coloc e-bar 1 Fib}
\IndCoh_{0,\ol{e}}\Bigl(\left(\on{Fib}(Q_{\LS^{\on{restr}}_{\sH_e}})\right)^\wedge_{\LS^{\on{restr}}_{\sH_e}}\Bigr)^{\BG'_m}\leftrightarrows
\IndCoh_{0}\Bigl(\left(\on{Fib}(Q_{\LS^{\on{restr}}_{\sH_e}})\right)^\wedge_{\LS^{\on{restr}}_{\sH_e}}\Bigr)^{\BG'_m}
\end{equation} 
and the localization
\begin{equation} \label{e:coloc e-bar 2 Fib}
\IndCoh_{0,\ol{e}}\Bigl(\left(\on{Fib}(Q_{\LS^{\on{restr}}_{\sH_e}})\right)^\wedge_{\LS^{\on{restr}}_{\sH_e}}\Bigr)^{\BG'_m}\leftrightarrows
\IndCoh_{0,e}\Bigl(\left(\on{Fib}(Q_{\LS^{\on{restr}}_{\sH_e}})\right)^\wedge_{\LS^{\on{restr}}_{\sH_e}}\Bigr)^{\BG'_m}. 
\end{equation} 

\sssec{}

We claim: 

\begin{lem} \label{l:compat localizations}
The functor \eqref{e:N- to Fib funct} intertwines the colocalization \eqref{e:coloc e-bar 1 N-} with the 
colocalization \eqref{e:coloc e-bar 1 Fib} and the localization \eqref{e:coloc e-bar 2 N-} with the 
localization \eqref{e:coloc e-bar 2 Fib}.
\end{lem} 

\begin{proof}

Follows from the fact that both squares in the diagram
$$
\CD
\Sing\left(\on{Fib}(Q_{\LS^{\on{restr}}_{\sH_e}})/\LS^{\on{restr}}_{\sH_e}\right) @>>>
\on{Sing}\Bigl(\LS^{\on{restr}}_{\sH_e\ltimes \sN^-_e}/\LS^{\on{restr}}_{\sH_e}\Bigr) \\
@AAA @AAA \\
\Sing_{\ol{e}}\left(\on{Fib}(Q_{\LS^{\on{restr}}_{\sH_e}})/\LS^{\on{restr}}_{\sH_e}\right) @>>>
\Sing_{\ol{e}}\left(\LS^{\on{restr}}_{\sH_e\ltimes \sN^-_e}/\LS^{\on{restr}}_{\sH_e}\right) \\
@AAA @AAA \\
\Sing_e\left(\on{Fib}(Q_{\LS^{\on{restr}}_{\sH_e}})/\LS^{\on{restr}}_{\sH_e}\right) @>>>
\Sing_e\left(\LS^{\on{restr}}_{\sH_e\ltimes \sN^-_e}/\LS^{\on{restr}}_{\sH_e}\right) 
\endCD
$$
are Cartesian.

\end{proof} 

\sssec{}

Thus, we obtain that the functor \eqref{e:N- to Fib funct} induces a functor
\begin{equation} \label{e:N- to Fib funct e}
\IndCoh_{0,e}\left(\left(\LS^{\on{restr}}_{\sH_e\ltimes \sN^-_e}\right)^\wedge_{\LS^{\on{restr}}_{\sH_e}}\right)^{\BG'_m} \to
\IndCoh_{0,e}\Bigl(\left(\on{Fib}(Q_{\LS^{\on{restr}}_{\sH_e}})\right)^\wedge_{\LS^{\on{restr}}_{\sH_e}}\Bigr)^{\BG'_m},
\end{equation} 
and this functor also preserves compactness.

\sssec{}

Composing the functors \eqref{e:N- to G odd} and \eqref{e:N- to Fib funct e}, we obtain a functor 
\begin{equation} \label{e:coeff e odd new prel}
\on{coeff}_{\bO_e,\on{micro,prel}}^{\on{spec}}:\IndCoh_{0,e}((\LS^{\on{restr}}_\sG)^\wedge_{\LS^{\on{restr}}_{\sP_e}})
\to \IndCoh_{0,e}\Bigl(\left(\on{Fib}(Q_{\LS^{\on{restr}}_{\sH_e}})\right)^\wedge_{\LS^{\on{restr}}_{\sH_e}}\Bigr)^{\BG'_m},
\end{equation} 
which preserves compactness. 

\medskip

Note that when $e$ is even, the functor \eqref{e:coeff e odd new prel} is the same as the functor
$\on{coeff}_{\bO_e,\on{micro,prel}}^{\on{spec}}$ of \eqref{e:coeff e new even prel}, see Remark \ref{r:Heis for even}.

\ssec{Conclusion of the construction}

In this subsection, we will conclude the construction of the counterpart of the functor 
$\on{coeff}_{\bO_e,\on{micro}}^{\on{spec}}$ in the case of an odd nilpotent. 

\sssec{}  \label{sss:orth gerbe}

Recall the generalized orthogonal vector bundle $\on{C}^\cdot_{\on{et}}(X,W)_{\LS^{\on{restr}}_{\sH_e}}[1]$, see \secref{sss:orth H1}. 
Note that it has an even Euler characteristic. According to \secref{sss:spin gerbe stack}, we can associate to 
it a $\mu_2$-gerbe on $\LS^{\on{restr}}_{\sH_e}$. 

\medskip

We will use for it a short-hand notation $\CG_e$. 
%and we will denote by the same symbol $\CG_e$ its 
%restriction along
%$$\LS^{\on{restr}}_{\sH_e}\to \LS^{\on{restr}}_{\sM_e}.$$

\sssec{}

According to \corref{c:mf formal mu 2 bis}(b), 
we have a canonically defined equivalence
\begin{equation} \label{e:Q gerbe equiv}
\IndCoh_{0,e}\Bigl(\left(\on{Fib}(Q_{\LS^{\on{restr}}_{\sH_e}})\right)^\wedge_{\LS^{\on{restr}}_{\sH_e}}\Bigr)^{\BG'_m}
\simeq \QCoh(\LS^{\on{restr}}_{\sH_e})_{\CG_e}.
\end{equation} 

\medskip

Precomposing with the functor $\on{coeff}_{\bO_e,\on{micro,prel}}^{\on{spec}}$ of \eqref{e:coeff e odd new prel} we obtain
a functor 
\begin{equation} \label{e:coeff e odd new}
\IndCoh_{0,e}\left((\LS^{\on{restr}}_\sG)^\wedge_{\LS^{\on{restr}}_{\sP_e}}\right)
\to  \QCoh(\LS^{\on{restr}}_{\sH_e})_{\CG_e}.
\end{equation}

This is the sought-for functor $\on{coeff}_{\bO_e,\on{micro}}^{\on{spec}}$ in the odd case.

\ssec{The line bundle on \texorpdfstring{$\LS^{\on{arithm}}_{\sH_e}$}{L}} \label{ss:line bundle}

\sssec{}

Note that the action of $\Frob$ on $\LS^{\on{restr}}_{\sH_e}$ results in the scaling of the orthogonal form on $\on{C}^\cdot_{\on{et}}(X,W)_{\LS^{\on{restr}}_{\sH_e}}[1]$
by $q$. A choice of $q^{\frac{1}{2}}$ allows us to identify
$$\on{Cliff}(\CE,Q)\simeq \on{Cliff}(\CE,q\cdot Q)$$
by acting on $\CE$ by $q^{\frac{1}{2}}$.

\medskip

This gives the gerbe $\CG_e$ on $\LS^{\on{restr}}_{\sH_e}$ a structure of equivariance with respect to the action of $\Frob$
on $\LS^{\on{restr}}_{\sH_e}$:
\begin{equation} \label{e:gerbe Frob-equiv}
\Frob^*(\CG_e)\simeq \CG_e.
\end{equation} 

\sssec{}

The Frobenius-equivariant structure on $\CG_e$ gives rise to a Frobenius endomorphism of the category 
$\QCoh(\LS^{\on{restr}}_{\sH_e})_{\CG_e}$. 

\medskip

Unwinding, we obtain that the functor $\on{coeff}_{\bO_e,\on{micro,prel}}^{\on{spec}}$ intertwines the action of $\Frob$
on the two sides. 

\medskip

Hence (and using the fact that the functor $\on{coeff}_{\bO_e,\on{micro,prel}}^{\on{spec}}$ sends compact objects to compact objects), 
it induces a map
\begin{equation} \label{e:coeff e Frob odd new prel}
\Tr\left(\Frob,\IndCoh_{0,e}\Bigl((\LS^{\on{restr}}_\sG)^\wedge_{\LS^{\on{restr}}_{\sP_e}}\Bigr)\right)\to
\Tr\left(\Frob,  \QCoh(\LS^{\on{restr}}_{\sH_e})_{\CG_e} \right).
\end{equation}

We will now calculate explicitly the right-hand side in \eqref{e:coeff e Frob odd new prel}. 

\sssec{}

Restricting \eqref{e:gerbe Frob-equiv} to 
$$\LS^{\on{arithm}}_{\sH_e}=(\LS^{\on{restr}}_{\sH_e})^{\Frob}$$
we obtain an isomorphism
\begin{equation} \label{e:line bundle pre}
\CG_e|_{\LS^{\on{arithm}}_{\sH_e}}\simeq \Frob^*(\CG_e)|_{\LS^{\on{arithm}}_{\sH_e}} \overset{\text{\eqref{e:gerbe Frob-equiv}}}\simeq \CG_e|_{\LS^{\on{arithm}}_{\sH_e}}.
\end{equation}

The isomorphism \eqref{e:line bundle pre} is given by tensoring by a canonically defined $\mu_2$-torsor on $\LS^{\on{arithm}}_{\sH_e}$, which 
we denote by $\CL_e$. 

\medskip

We keep the same notation $\CL_e$ for the induced $\BG_m$-torsor, i.e., line bundle.  We have a canonical isomorphism 
$$\CL_e^{\otimes 2}\simeq \CO_{\LS^{\on{arithm}}_{\sH_e}}.$$

\sssec{}

The fiber of $\CL_e$ at a $\ol\BQ_\ell$-point $\sigma_{\sH_e}$ of $\LS^{\on{arithm}}_{\sH_e}$
can be explicitly described as follows. 

\medskip

Consider the (even-dimensional)
vector space
$$H^1_{\on{et}}(X,W_{\sigma_{\sH_e}}).$$

It is equipped with an orthogonal form
$$H^1_{\on{et}}(X,W_{\sigma_{\sH_e}})\otimes H^1_{\on{et}}(X,W_{\sigma_{\sH_e}})\to
H^2(X,\Lambda^2(W_{\sigma_{\sH_e}}))\overset{(e,[-,-])}\to H^2(X,\ol\BQ_\ell)\simeq \ol\BQ_\ell(-1).$$

The structure of Frobenius-invariance on $\sigma_{\sH_e}$  
\begin{equation} \label{e:Frob on sigma}
\Frob^*(\sigma_{\sH_e})\simeq \sigma_{\sH_e}
\end{equation} 
gives rise to an identification
\begin{equation} \label{e:Frob on sigma W}
H^1_{\on{et}}(X,W_{\sigma_{\sH_e}})\simeq H^1_{\on{et}}(X,\Frob^*(W_{\sigma_{\sH_e}}))
\overset{\text{\eqref{e:Frob on sigma}}}\simeq H^1_{\on{et}}(X,W_{\sigma_{\sH_e}}),
\end{equation} 
which scales the orthogonal form by $q$. 

\medskip

Dividing \eqref{e:Frob on sigma W} by $q^{\frac{1}{2}}$, we obtain an element of
$$O(H^1_{\on{et}}(X,W_{\sigma_{\sH_e}})).$$

The fiber of $\CL_e$ at $\sigma_{\sH_e}$ is the torsor of lifts of the above element to an element of
$$Pin(H^1_{\on{et}}(X,W_{\sigma_{\sH_e}})).$$

\sssec{} \label{sss:line bundle can}

By construction, the line bundle $\CL_e$, viewed as a $\mu_2$-torsor on $\LS^{\on{arithm}}_{\sH_e}$, 
depends on the choice of $q^{\frac{1}{2}}$. 

\medskip

Recall that the same choice gives rise to an identification
$$\LS^{\on{arithm}}_{\sH_e}\simeq \LS^{\on{arithm},q}_{\sH_e},$$
see \secref{sss:shifted map can}.

\medskip

It is easy to see that when we view $\CL_e$ as a $\mu_2$-torsor on $\LS^{\on{arithm},q}_{\sH_e}$,
it is canonically independent of the choice of  $q^{\frac{1}{2}}$. 

\ssec{Statement of the key theorem} 

\sssec{}

A standard calculation shows that 
$$\Tr\left(\Frob,  \QCoh(\LS^{\on{restr}}_{\sH_e})_{\CG_e} \right)\simeq \Gamma(\LS^{\on{arithm}}_{\sH_e},\CL_e).$$

Hence, we can interpret the map \eqref{e:coeff e Frob odd new prel} as
\begin{equation} \label{e:coeff e Frob odd new}
\Tr\left(\Frob,\IndCoh_{0,e}\Bigl((\LS^{\on{restr}}_\sG)^\wedge_{\LS^{\on{restr}}_{\sP_e}}\Bigr)\right)\to 
\Gamma(\LS^{\on{arithm}}_{\sH_e},\CL_e).
\end{equation} 

\sssec{}

We will prove:
\begin{thm} \label{t:coeff e Frob odd new} \hfill 

\smallskip 

\noindent{\em(a)} 
The map \eqref{e:coeff e Frob odd new} is $\on{Exc}(X,\sG)$-linear, where  

\medskip

\begin{itemize}

\item The action on the left-hand side is obtained by taking $\Tr(\Frob,-)$ on the $\QCoh(\LS^{\on{restr}}_\sG)$-action on
$\IndCoh_{0,e}\Bigl((\LS^{\on{restr}}_\sG)^\wedge_{\LS^{\on{restr}}_{\sP_e}}\Bigr)$;

\medskip

\item The action on the right-hand side is the one specified in \secref{sss:shifted action}. 

\end{itemize}

\medskip 

\noindent{\em(b)} 
The map \eqref{e:coeff e Frob odd new} is an isomorphism. 
\end{thm} 

Point (a) of the theorem will be proved in \secref{ss:linearity} below. Point (b) will be proved in \secref{s:proof main}.
Clearly, \thmref{t:coeff e Frob new} is a particular case of  \thmref{t:coeff e Frob odd new} in the case
of an even nilpotent. 

\sssec{}

Note that by combining \thmref{t:coeff e Frob odd new} with \propref{p:orbit functor} we obtain the assertion
of \thmref{t:main}. 

\ssec{Proof of linearity} \label{ss:linearity}

In this subsection we will prove point (a) of \thmref{t:coeff e Frob odd new}.

\sssec{}

By construction, it suffices to show that the map
\begin{equation} \label{e:Tr Frob coeff micro}
\Tr\left(\Frob,\IndCoh_{0,e}((\LS^{\on{restr}}_\sG)^\wedge_{\LS^{\on{restr}}_{\sP_e}})\right)\to
\Tr\left(\Frob,\IndCoh_{0,e}\Bigl(\left(\on{Fib}(Q_{\LS^{\on{restr}}_{\sH_e}})\right)^\wedge_{\LS^{\on{restr}}_{\sH_e}}\Bigr)^{\BG'_m}\right),
\end{equation}
induced by the functor $\on{coeff}_{\bO_e,\on{micro,prel}}^{\on{spec}}$ of \eqref{e:coeff e odd new prel}
is linear with respect to $\Gamma(\LS^{\on{arithm}}_\sG,\CO_{\LS^{\on{arithm}}_\sG})$, where:

\medskip

\begin{itemize}

\item The action on the left-hand side is obtained by taking $\Tr(\Frob,-)$ on the $\QCoh(\LS^{\on{restr}}_\sG)$-action on
$\IndCoh_{0,e}\Bigl((\LS^{\on{restr}}_\sG)^\wedge_{\LS^{\on{restr}}_{\sP_e}}\Bigr)$;

\medskip

\item The action on the right-hand side is obtained by composing the map
$$\Gamma(\LS^{\on{arithm}}_\sG,\CO_{\LS^{\on{arithm}}_\sG})\to 
\Gamma(\LS^{\on{arithm}}_{\sH_e},\CO_{\LS^{\on{arithm}}_{\sH_e}}),$$
induced by \eqref{e:shifted map} with the action obtained by 
taking $\Tr(\Frob,-)$ on the $\QCoh(\LS^{\on{restr}}_{\sH_e})$-action on
$$\IndCoh_{0,e}\Bigl(\left(\on{Fib}(Q_{\LS^{\on{restr}}_{\sH_e}})\right)^\wedge_{\LS^{\on{restr}}_{\sH_e}}\Bigr)^{\BG'_m}.$$

\end{itemize}

\sssec{}

Consider the stack $\LS^{\on{restr}}_{\sH_e\ltimes \sN^-_e}/\BG'_m$ equipped with a natural map to $\LS^{\on{restr}}_\sG$. 

\medskip

It is clear that the functor 
$$\IndCoh_{0,e}((\LS^{\on{restr}}_\sG)^\wedge_{\LS^{\on{restr}}_{P_{e}}}) \overset{\text{pullback}}\longrightarrow 
\IndCoh_{0,e}\Bigl((\LS^{\on{restr}}_{\sH_e\ltimes \sN^-_e})^\wedge_{\LS^{\on{restr}}_{\sH_e}}\Bigr)^{\BG'_m}$$
is $\QCoh(\LS^{\on{restr}}_\sG)$-linear, where the action on the target is via *-pullback along the above map 
\begin{equation} \label{e:N- map}
\LS^{\on{restr}}_{\sH_e\ltimes \sN^-_e}/\BG'_m\to \LS^{\on{restr}}_\sG.
\end{equation}

Hence, the induced map
$$\Tr\left(\Frob,\IndCoh_{0,e}((\LS^{\on{restr}}_\sG)^\wedge_{\LS^{\on{restr}}_{P_{e}}})\right) \to 
\Tr\left(\Frob,\IndCoh_{0,e}\Bigl((\LS^{\on{restr}}_{\sH_e\ltimes \sN^-_e})^\wedge_{\LS^{\on{restr}}_{\sH_e}}\Bigr)^{\BG'_m}\right)$$
is $\Gamma(\LS^{\on{arithm}}_\sG,\CO_{\LS^{\on{arithm}}_\sG})$-linear, where the action on the target is via pullback along the map
$$(\LS^{\on{restr}}_{\sH_e\ltimes \sN^-_e}/\BG'_m)^{\Frob} \to (\LS^{\on{restr}}_\sG)^{\Frob}=\LS^{\on{arithm}}_\sG,$$
induced by \eqref{e:N- map}. 

\sssec{}

Consider now the projection
\begin{equation} \label{e:proj H}
\LS^{\on{restr}}_{\sH_e\ltimes \sN^-_e}/\BG'_m \to \LS^{\on{restr}}_{\sH_e}/\BG'_m.
\end{equation}

The functor
$$\IndCoh_{0,e}\Bigl((\LS^{\on{restr}}_{\sH_e\ltimes \sN^-_e})^\wedge_{\LS^{\on{restr}}_{\sH_e}}\Bigr)^{\BG'_m}  \overset{\text{pushforward}}
\to \IndCoh_{0,\LS^{\on{restr}}_{\sH_e}\times (\BA^1-0)}(\on{Fib}(Q_{\LS^{\on{restr}}_{\sH_e}})^\wedge_{\LS^{\on{restr}}_{\sH_e}})^{\BG'_m}$$
is $\QCoh(\LS^{\on{restr}}_{\sH_e}/\BG'_m)$-linear, where the action on the target is via *-pullback along \eqref{e:proj H}.

\medskip

Hence, the induced map
$$\Tr\left(\Frob,\IndCoh_{0,e}\Bigl((\LS^{\on{restr}}_{\sH_e\ltimes \sN^-_e})^\wedge_{\LS^{\on{restr}}_{\sH_e}}\Bigr)^{\BG'_m}\right)\to
\Tr\left(\Frob,\IndCoh_{0,\LS^{\on{restr}}_{\sH_e}\times (\BA^1-0)}(\on{Fib}(Q_{\LS^{\on{restr}}_{\sH_e}})^\wedge_{\LS^{\on{restr}}_{\sH_e}})^{\BG'_m}\right)$$
is $\Gamma\left((\LS^{\on{restr}}_{\sH_e}/\BG'_m)^{\Frob},\CO_{(\LS^{\on{restr}}_{\sH_e}/\BG'_m)^{\Frob}}\right)$-linear, where the action on the source
is via pullback along the map
\begin{equation} \label{e:proj H funct}
\Gamma\left((\LS^{\on{restr}}_{\sH_e}/\BG'_m)^{\Frob},\CO_{(\LS^{\on{restr}}_{\sH_e}/\BG'_m)^{\Frob}}\right)\to
\Gamma\left((\LS^{\on{restr}}_{\sH_e\ltimes \sN^-_e}/\BG'_m)^{\Frob},\CO_{(\LS^{\on{restr}}_{\sH_e\ltimes \sN^-_e}/\BG'_m)^{\Frob}}\right),
\end{equation} 
induced by \eqref{e:proj H}.

\sssec{}

Consider now the section
\begin{equation} \label{e:incl H}
\LS^{\on{restr}}_{\sH_e}/\BG'_m\to \LS^{\on{restr}}_{\sH_e\ltimes \sN^-_e}/\BG'_m.
\end{equation}

Since the $\BG_m$ action on $\sN^-_e$ is \emph{contracting}, we obtain:

\begin{lem} \label{l:get rid of N-}
The map \eqref{e:proj H funct} and the map 
\begin{equation} \label{e:incl H funct}
\Gamma\left((\LS^{\on{restr}}_{\sH_e\ltimes \sN^-_e}/\BG'_m)^{\Frob},\CO_{(\LS^{\on{restr}}_{\sH_e\ltimes \sN^-_e}/\BG'_m)^{\Frob}}\right)\to 
\Gamma\biggl((\LS^{\on{restr}}_{\sH_e}/\BG'_m)^{\Frob},\CO_{(\LS^{\on{restr}}_{\sH_e}/\BG'_m)^{\Frob}}\biggr),
\end{equation}
induced by \eqref{e:incl H}, are mutually inverse isomorphisms.
\end{lem}

\sssec{}

Thus, we obtain that the map \eqref{e:Tr Frob coeff micro} is $\Gamma(\LS^{\on{arithm}}_\sG,\CO_{\LS^{\on{arithm}}_\sG})$-linear, where the action on the
target is via pullback along the map
\begin{equation} \label{e:H to G}
(\LS^{\on{restr}}_{\sH_e}/\BG'_m)^{\Frob}\to \LS_\sG^{\on{arithm}}.
\end{equation}

Therefore, in order to establish the sought-for linearity, it suffices to prove the following:

\medskip

\noindent{\bf Claim.}
{\it The action of $$\Gamma\left((\LS^{\on{restr}}_{\sH_e}/\BG'_m)^{\Frob},\CO_{(\LS^{\on{restr}}_{\sH_e}/\BG'_m)^{\Frob}}\right)$$ on 
$$\Tr\left(\Frob,\IndCoh_{0,\LS^{\on{restr}}_{\sH_e}\times (\BA^1-0)}(\on{Fib}(Q_{\LS^{\on{restr}}_{\sH_e}})^\wedge_{\LS^{\on{restr}}_{\sH_e}})^{\BG'_m}\right)$$
obtained from the action of $\QCoh(\LS^{\on{restr}}_{\sH_e}/\BG'_m)$ on 
$\IndCoh_{0,\LS^{\on{restr}}_{\sH_e}\times (\BA^1-0)}(\on{Fib}(Q_{\LS^{\on{restr}}_{\sH_e}})^\wedge_{\LS^{\on{restr}}_{\sH_e}})^{\BG'_m}$
factors via the homomorphism
$$\Gamma\left((\LS^{\on{restr}}_{\sH_e}/\BG'_m)^{\Frob},\CO_{(\LS^{\on{restr}}_{\sH_e}/\BG'_m)^{\Frob}}\right)\to
\Gamma\left((\LS^{\on{restr}}_{\sH_e})^{\Frob},\CO_{(\LS^{\on{restr}}_{\sH_e})^{\Frob}}\right)=
\Gamma\left(\LS^{\on{arithm}}_{\sH_e},\CO_{\LS^{\on{arithm}}_{\sH_e}}\right)$$
given by pullback along the map
\begin{equation} \label{e:shifted map again}
\LS^{\on{arithm}}_{\sH_e}\to 
(\LS^{\on{arithm}}_{\sH_e\overset{\mu_2}\times \BG_m})\underset{\LS^{\on{arithm}}_{\BG'_m}}\times (\on{pt}/\BG'_m)^{\Frob}\simeq
(\LS^{\on{restr}}_{\sH_e}/\BG'_m)^{\Frob},
\end{equation} 
where the first arrow is defined as follows:

\medskip

\begin{itemize}

\item The map $\LS^{\on{arithm}}_{\sH_e}\to \LS^{\on{arithm}}_{\sH_e\overset{\mu_2}\times \BG_m}$ is
$$\LS^{\on{arithm}}_{\sH_e}\overset{\on{id},q^{\frac{1}{2}}}\to \LS^{\on{arithm}}_{\sH_e}\times \LS^{\on{arithm}}_{\BG_m}\to
\LS^{\on{arithm}}_{\sH_e\overset{\mu_2}\times \BG_m};$$

\item The map $\LS^{\on{arithm}}_{\sH_e}\to (\on{pt}/\BG'_m)^{\Frob}\simeq \BG'_m\times \on{pt}/\BG'_m$ is constant with value $q$
along the first factor and the constant map to the base point along the second factor. 

\end{itemize}} 

\sssec{}

Recall the stack $\LS^{\on{arithm},q}_{\sH_e}$, see \secref{sss:shifted map can}. Note that we can interpret it as
$$(\LS^{\on{restr}}_{\sH_e})^{q\cdot \Frob},$$
where the superscript refers to the automorphism of $\LS^{\on{restr}}_{\sH_e}$, given by the composition of $\Frob$
and the action of the element $q\in \BG'_m$. 

\medskip

From this interpretation we obtain a canonically defined map
\begin{equation} \label{e:shifted map can again}
\LS^{\on{arithm},q}_{\sH_e}\to (\LS^{\on{restr}}_{\sH_e}/\BG'_m)^{\Frob}.
\end{equation}

For a choice of $q^{\frac{1}{2}}$ and the corresponding identification $\LS^{\on{arithm}}_{\sH_e}\simeq \LS^{\on{arithm},q}_{\sH_e}$, the map
\eqref{e:shifted map again} corresponds to the above map \eqref{e:shifted map can again}.

\medskip

Hence, in the statement of the Claim, we can replace $\LS^{\on{arithm}}_{\sH_e}$ by $\LS^{\on{arithm},q}_{\sH_e}$ and the map
\eqref{e:shifted map again} by \eqref{e:shifted map can again}.

\sssec{}

By unraveling the proof of \thmref{t:mf formal mu 2}, we obtain that 
the category $$\IndCoh_{0,\LS^{\on{restr}}_{\sH_e}\times (\BA^1-0)}(\on{Fib}(Q_{\LS^{\on{restr}}_{\sH_e}})^\wedge_{\LS^{\on{restr}}_{\sH_e}})^{\BG'_m},$$
viewed as a module over $\QCoh(\LS^{\on{restr}}_{\sH_e}/\BG'_m)$ fits into the following paradigm.

\medskip

Let $\CY$ be a stack equipped with an action of $\BG'_m$ (in our case $\CY=\LS^{\on{restr}}_{\sH_e}$ and the action comes from the homomorphism $\BG'_m\to \on{pt}/\mu_2$). 

\medskip

Let $\CG$ be a $\BG'_m$-equivariant gerbe on
$$\CY\times (\BA^1-0).$$
%where:
%
%\medskip
%
%\begin{itemize}
%
%\item $\BG'_m$ acts on $\BA^1-0$ by the standard character;
%
%\medskip
%
%\item $\BG'_m$ acts on $\CY$ via the homomorphism $\BG'_m\to \on{pt}/\mu_2$.
%
%\end{itemize}

We consider $(\QCoh(\CY\times (\BA^1-0))_\CG)^{\BG'_m}$ as a module over $\QCoh(\CY/\BG'_m)$.

\sssec{}

Suppose now that $\CY$ carries an endomorphism $\phi$ that commutes with the action of $\on{pt}/\mu_2$.

\medskip

Consider the endomorphism $(\phi,q)$ of $\CY\times (\BA^1-0)$, and suppose that the gerbe $\CG$ is
equivariant with respect to it, in a way compatible with the structure of $\BG'_m$-equivariance\footnote{In our case, the action of $q$ on $\BA^1$
comes from the Tate twist: this copy of $\BA^1$ is $H^2_{\on{et}}(X,\ol\BQ_\ell)$.}.

\medskip

Consider the resulting action of
$$\Gamma((\CY/\BG'_m)^\phi,\CO_{(\CY/\BG'_m)^\phi})\simeq \Tr(\phi^*,\QCoh(\CY/\BG'_m))$$
on 
$$\Tr((\phi,q)^*,(\QCoh(\CY\times (\BA^1-0))_\CG)^{\BG'_m}).$$

\sssec{}

Consider the stack
$$\CY^{q\cdot \phi},$$
where $q$ refers to the action of the element $q\in \BG'_m$ on $\CY$. We have a canonically defined map
\begin{equation} \label{e:shifted map can abs}
\CY^{q\cdot \phi}\to (\CY/\BG'_m)^\phi.
\end{equation}

\medskip

We have the following abstract version of the Claim:

\medskip

\noindent{\bf Claim'.} {\it Under the above circumstances, the action of $\Gamma((\CY/\BG'_m)^\phi,\CO_{(\CY/\BG'_m)^\phi})$
on $$\Tr((\phi,q)^*,(\QCoh(\CY\times (\BA^1-0))_\CG)^{\BG'_m})$$ factors canonically via the restriction map
$$\Gamma((\CY/\BG'_m)^\phi,\CO_{(\CY/\BG'_m)^\phi})\to \Gamma(\CY^{q\cdot \phi},\CO_{\CY^{q\cdot \phi}}).$$}

The rest of the subsection is devoted to the proof of Claim'. 

\sssec{}

Consider $(\QCoh(\CY\times (\BA^1-0))_\CG)^{\BG'_m}$ as an object of 
$$\QCoh(\CY/\BG'_m)\mmod,$$
and consider the corresponding object
\begin{multline} \label{e:Tr enh mu2}
\Tr^{\on{enh}}((\phi,q)^*,(\QCoh(\CY\times (\BA^1-0))_\CG)^{\BG'_m})\in \on{HH}(\QCoh(\CY/\BG'_m),\phi^*)=\\
=\Tr(\phi^*,\QCoh(\CY/\BG'_m)\mmod) 
\simeq \QCoh((\CY/\BG'_m)^\phi),
\end{multline}
see \cite[Sect. 3.8]{GKRV}.

\medskip

The object 
$$\Tr((\phi,q)^*,(\QCoh(\CY\times (\BA^1-0))_\CG)^{\BG'_m})\in \Gamma((\CY/\BG'_m)^\phi,\CO_{(\CY/\BG'_m)^\phi})\mod$$
is obtained as
$$\Gamma((\CY/\BG'_m)^\phi,\Tr^{\on{enh}}((\phi,q)^*,(\QCoh(\CY\times (\BA^1-0))_\CG)^{\BG'_m})),$$
see \cite[Theorem 3.8.5]{GKRV}.

\medskip

Hence, in order to prove Claim', it suffices to show that the object \eqref{e:Tr enh mu2} lies in the essential image of the 
direct image functor
$$\QCoh(\CY^{q\cdot \phi})\to \QCoh((\CY/\BG'_m)^\phi).$$

\sssec{}

Note that we can identify
$$\CY^{q\cdot \phi}\simeq ((\CY\times (\BA^1-0))/\BG'_m)^{(\phi,q)}.$$

Now, the required assertion is a particular case of the following general statement.

\sssec{}

Let $f:\CZ\to \CY'$ be a morphism of stacks, compatible with endomorphisms $\phi_\CZ$ and $\phi_{\CY'}$, respectively.
Let $\CG$ be a $\phi_\CZ$-equivariant $\BG_m$-gerbe on $\CZ$. 

\medskip

Consider $\QCoh(\CZ)_\CG$ as an object of $\QCoh(\CY')\mmod$, and consider the object 
\begin{equation} \label{e:Tr enh gerbe}
\Tr^{\on{enh}}(\phi_\CZ^*,\QCoh(\CZ)_\CG)\in \QCoh((\CY')^{\phi_{\CY'}}).
\end{equation}

We have the following assertion, which can be proved by a standard calculation: 

\begin{lem}
Under the above circumstances, the object \eqref{e:Tr enh gerbe} is the direct image 
along $$(\CZ)^{\phi_\CZ}\to (\CY')^{\phi_{\CY'}}$$ of the line bundle on $(\CZ)^{\phi_\CZ}$
obtained from $\CG$ and its $\phi_\CZ$-equivariant structure.
\end{lem} 

\ssec{Proof of \propref{p:obstruction}} \label{ss:obstruction}

\sssec{}

We will prove the following more general statement. Let $W$ be a local system (of vector spaces) on an algebraic variety $X$
equipped with an alternating form $\omega$. Let 
$$0\to \ol\BQ_\ell \to \on{heis}_{\omega}\to W\to 0$$
be the corresponding Heisenberg extension in lisse Lie algebras on $X$, and let $\on{Heis}_{\omega}$ be the corresponding algebraic 
group-object in the symmetric monoidal category\footnote{By an algebraic group-object in a symmetric monoidal category $\bO$ equipped with a t-structure
we mean a commutative Hopf algebra on $\bO^\heartsuit$.} 
$\qLisse(X)$:
$$1\to \BG_a\to \on{Heis}_{\omega} \to \on{Tot}(W) \to 1,$$
where we denote by $\on{Tot}(W)$ the abelian algebraic group-object in $\qLisse(X)$ corresponding to 
the local system $W$.

\medskip

We will show that the resulting map
\begin{equation} \label{e:obstruction map abs}
\on{Tors}_{\on{Tot}(W)}(X)\to \on{Ge}_{\BG_a}(X)
\end{equation}
equals 
$$\on{Tors}_{\on{Tot}(W)}(X)\simeq  \on{Tot}(\on{C}_{\on{et}}^\cdot(X,W)[1]) \to \on{Tot}(\on{C}_{\on{et}}^\cdot(X,\ol\BQ_\ell)[2])\simeq 
\on{Ge}_{\BG_a}(X),$$
where the middle arrow is a quadratic map corresponding to 
\begin{equation} \label{e:obstruction map abs answer}
\Sym^2(\on{C}_{\on{et}}^\cdot(X,W)[1])\overset{\text{cup product}}\longrightarrow
\on{C}_{\on{et}}^\cdot(X,\Sym^2(W[1]))\simeq \on{C}_{\on{et}}^\cdot(X,\Lambda^2(W)[2])\overset{\omega}\to \on{C}_{\on{et}}^\cdot(X,\ol\BQ_\ell)[2].
\end{equation}

\sssec{} \label{sss:maps of triv Lie}

For the rest of this subsection, we will place ourselves in the framework of \cite[Chapter 5]{GaRo2}, and we will adopt
the conventions from {\it loc. cit.}. 

\medskip

Thus, let $\bO$ be a symmetric monoidal category\footnote{As in {\it loc. cit.}, we are assuming that $\bO$ is tensored over $\Vect$, and the monoidal
operation on $\bO$ commutes with colimits in both variables.}.
Recall the pair of adjoint functors
$$\on{Chev}_\cdot: \on{Lie}(\bO)\rightleftarrows \on{CocomCoalg}(\bO):\on{prim}.$$

For $V\in \bO$, consider $\Sym(V)$ as an object of $\on{CocomCoalg}(\bO)$. We have 
$$\on{prim}(\Sym(V))\simeq \on{triv}_{\on{Lie}}(V[-1]),$$
where $\on{triv}_{\on{Lie}}$ is the functor $\bO\to \on{Lie}(\bO)$ that creates 
Lie algebras with the trivial bracket.

\medskip

Hence, for $V_1,V_2$ we obtain a map
\begin{multline} \label{e:maps of Lie}
\Maps_\bO(\Sym(V_1[1]),V_2[1])\to \Maps_{\on{CocomCoalg}(\bO)}(\Sym(V_1[1]),\Sym(V_2[1]))\to \\
\to \Maps_{\on{Lie}(\bO)}(\on{triv}_{\on{Lie}}(V_1),\on{triv}_{\on{Lie}}(V_2)).
\end{multline} 

\begin{rem}

One can show that both maps in \eqref{e:maps of Lie} are isomorphisms.

\end{rem}

\sssec{} \label{e:poly map}

Let $\CY$ be a prestack admitting deformation theory, and let $y\in \CY$ be a point.
Let $L_y(\CY)$ denote the corresponding inertia Lie algebra; its underlying object
of $\Vect$ is $T_y(\CY)[-1]$.

\medskip

Let $V_1,V_2$ be a pair of objects of $\Vect$. Let $f$ be a map
$$(\on{Tot}(V_1))^\wedge_0\to (\on{Tot}(V_2))^\wedge_0$$
given by a point 
$$Q_f\in \Maps(\Sym(V_1),V_2).$$ 

We identify $L_0(\on{Tot}(V_i))\simeq \on{triv}_{\on{Lie}}(V_i[-1])$. It follows from the definitions that the resulting map
$$L_0(df):\on{triv}_{\on{Lie}}(V_1[-1])\to \on{triv}_{\on{Lie}}(V_2[-1])$$
is given by $Q_f$ via \eqref{e:maps of Lie}. 

\sssec{}

Considering the $\BG_m$-action on $\on{heis}_\omega$ (with the action of $\ol\BQ_\ell$ being the square of the standard character),
and the induced action of $\BG_m$ on $\on{Heis}_\omega$, we obtain that the map \eqref{e:obstruction map abs} is quadratic. 

\medskip

Hence, by \secref{e:poly map} above, it suffices to show that the resulting map of Lie algebras
\begin{equation} \label{e:map Lie to check}
\on{triv}_{\on{Lie}}(\on{C}_{\on{et}}^\cdot(X,W))\simeq L_0(\on{Tors}_{\on{Tot}(W)}(X)) \to L_0(\on{Ge}_{\BG_a}(X))\simeq \on{triv}_{\on{Lie}}(\on{C}_{\on{et}}^\cdot(X,\ol\BQ_\ell)[1])
\end{equation} 
is given by \eqref{e:obstruction map abs answer} via \eqref{e:maps of Lie}. 

\sssec{}

We have
$$\on{Tors}_{\on{Heis}_{\omega}}(X)\simeq \on{Tors}_{\on{Tot}(W)}(X)\underset{\on{Ge}_{\BG_a}(X)}\times \{0\},$$
where 
$$\on{Tors}_{\on{Tot}(W)}(X)\to \on{Ge}_{\BG_a}(X)$$ 
is the map \eqref{e:obstruction map abs}. 

\medskip

Hence,
\begin{multline*} 
L_0(\on{Tors}_{\on{Heis}_{\omega}}(X))\simeq \on{Fib}\left(L_0(\on{Tors}_{\on{Tot}(W)}(X))\to L_0(\on{Ge}_{\BG_a}(X))\right)\simeq \\
\simeq \on{Fib}\left(\on{triv}_{\on{Lie}}(\on{C}_{\on{et}}^\cdot(X,W))\to \on{triv}_{\on{Lie}}(\on{C}_{\on{et}}^\cdot(X,\ol\BQ_\ell)[1])\right),
\end{multline*} 
where
$$\on{triv}_{\on{Lie}}(\on{C}_{\on{et}}^\cdot(X,W))\to \on{triv}_{\on{Lie}}(\on{C}_{\on{et}}^\cdot(X,\ol\BQ_\ell)[1])$$
is the map \eqref{e:map Lie to check}. 

\medskip

Therefore, in order to establish the desired description of the map \eqref{e:map Lie to check}, 
it suffices to construct an identification of Lie algebras 
\begin{equation} \label{e:Fib Lie to ident}
L_0(\on{Tors}_{\on{Heis}_{\omega}}(X))\simeq 
\on{Fib}\left(\on{triv}_{\on{Lie}}(\on{C}_{\on{et}}^\cdot(X,W))\to \on{triv}_{\on{Lie}}(\on{C}_{\on{et}}^\cdot(X,\ol\BQ_\ell)[1])\right),
\end{equation} 
for the map 
$$\on{triv}_{\on{Lie}}(\on{C}_{\on{et}}^\cdot(X,W))\to \on{triv}_{\on{Lie}}(\on{C}_{\on{et}}^\cdot(X,\ol\BQ_\ell)[1])$$
given by \eqref{e:obstruction map abs answer} via \eqref{e:maps of Lie}. 

\sssec{}

Let $N$ be a unipotent algebraic group-object in $\qLisse(X)$ with Lie algebra $\fn\in \on{Lie}(\qLisse(X))$. 
Note that
\begin{equation} \label{e:identify Lie}
L_1(\on{Tors}_N(X))\simeq \on{C}^\cdot_{\on{et}}(X,\fn),
\end{equation} 
where:

\medskip

\begin{itemize}

\item The point $1\in \on{Tors}_N(X)$ is the trivial bundle;

\medskip

\item $\on{C}^\cdot_{\on{et}}(X,\fn)$ acquires a Lie algebra structure since the functor $\on{C}^\cdot_{\on{et}}(X,-)$ is right-lax symmetric monoidal. 

\end{itemize}

\sssec{}

Thus, an identification \eqref{e:Fib Lie to ident} can be reformulated as an identification of Lie algebras 
\begin{equation} \label{e:Fib Lie to ident bis}
\on{C}^\cdot_{\on{et}}(X,\on{heis}_{\omega})\simeq \on{Fib}\left(\on{triv}_{\on{Lie}}(\on{C}^\cdot_{\on{et}}(X,W))\to
\on{triv}_{\on{Lie}}(\on{C}_{\on{et}}^\cdot(X,\ol\BQ_\ell)[1])\right)
\end{equation}
for the map given by \eqref{e:obstruction map abs answer} via \eqref{e:maps of Lie}. 

\medskip

To establish the latter, using the right-lax symmetric monoidal structure on the functor $\on{C}^\cdot_{\on{et}}(X,-)$, 
it suffices to construct an isomorphism 
$$\on{heis}_{\omega}\simeq 
\on{Fib}\left(\on{triv}_{\on{Lie}}(W)\to \on{triv}_{\on{Lie}}(\ol\BQ_\ell[1])\right)$$
in $\on{Lie}(\qLisse(X))$, where 
$$\on{triv}_{\on{Lie}}(W)\to \on{triv}_{\on{Lie}}(\ol\BQ_\ell)[1]$$ is given via \eqref{e:maps of Lie}
by
$$\Sym^2(W[1])\simeq \Lambda^2(W)[2]\overset{\omega}\to \ol\BQ_\ell[2].$$

This follows from the following general paradigm.

\sssec{}

Let $V$ be an object in a symmetric monoidal category $\bO$, equipped with an alternating form
$$\omega:\Lambda^2(V)\to \one_\bO.$$

Let $\on{heis}_\omega\in \on{Lie}(\bO)$ be the corresponding Heisenberg extension
$$0\to \on{triv}_{\on{Lie}}(\one_\bO)\to \on{heis}_\omega\to \on{triv}_{\on{Lie}}(V) \to 0.$$

Then 
\begin{equation} \label{e:Heis as fib}
\on{heis}_\omega\simeq \on{Fib}(\on{triv}_{\on{Lie}}(V)\to \on{triv}_{\on{Lie}}(\one_\bO[1])),
\end{equation}
for the map 
$$\on{triv}_{\on{Lie}}(V)\to \on{triv}_{\on{Lie}}(\one_\bO[1])$$
given in terms of \eqref{e:maps of Lie} by
$$\Sym^2(V[1]) \simeq \Lambda^2(V)[2]\overset{\omega}\to \one_\bO[2].$$

\qed[\propref{p:obstruction}]

\section{A direct description of the coefficient functor} \label{s:coeff dir}

This section is included for the sake of completeness. The results described here are \emph{not} needed 
for the proof of \thmref{t:main}. 

\ssec{The functor of coefficient (even case)} \label{ss:e coeff}

In this subsection we will assume that $e$ is even and we will construct a functor
\begin{equation} \label{e:coeff e pre}
\on{coeff}_e^{\on{spec}}:\IndCoh(\LS^{\on{restr}}_\sG) \to \QCoh(\LS^{\on{restr}}_{\sH_e}).
\end{equation}

\begin{rem}

The construction presented in this subsection is a generalization of one 
initially suggested by V.~L. in the case when $e$ is a regular nilpotent (see \secref{ss:reg nilp} below). This generalization is also given in \cite{BZSV} Sect. 11.9.

\medskip

Its variant when $e$ is an odd nilpotent (discussed in \secref{ss:e coeff odd}) is substantially
more involved. In the current generality it was carried out by S.~R. in collaboration with 
D.~Ben-Zvi and A.~Venkatesh, albeit in a different form. 

\end{rem} 

\sssec{} \label{sss:e coeff}

The functor \eqref{e:coeff e pre} is constructed as the composition of the following four steps:

\medskip

\begin{enumerate}

\item The functor of !-pullback along
$$\LS^{\on{restr}}_{\sH_e\ltimes \sN^-_e}/\BG'_m\simeq 
\LS^{\on{restr}}_{(\sH_e\overset{\mu_2}\times \BG_m)\ltimes \sN^-_e}\underset{\LS^{\on{restr}}_{\BG'_m}}\times \on{pt}/\BG'_m\to \LS^{\on{restr}}_\sG;$$

\medskip

\item The functor of $(\IndCoh,*)$-pushforward along 
$$\LS^{\on{restr}}_{\sH_e\ltimes \sN^-_e}/\BG'_m \overset{\text{\eqref{e:N- to Ga mod Gm'}}}\longrightarrow
(\LS^{\on{restr}}_{\sH_e}\times \BG_a[-1])/\BG'_m;$$

\medskip

\item The colocalization 
\begin{multline*} 
\IndCoh((\LS^{\on{restr}}_{\sH_e}\times \BG_a[-1])/\BG'_m)=(\IndCoh(\LS^{\on{restr}}_{\sH_e}\times \BG_a[-1])^{\BG'_m}\simeq \\
\simeq (\IndCoh(\LS^{\on{restr}}_{\sH_e})\otimes \IndCoh(\BG_a[-1]))^{\BG'_m}\twoheadrightarrow 
\left(\QCoh(\LS^{\on{restr}}_{\sH_e})\otimes \IndCoh(\BG_a[-1])\right)^{\BG'_m};
\end{multline*}

\medskip

\item  The localization
\begin{multline*} 
\left(\QCoh(\LS^{\on{restr}}_{\sH_e})\otimes \IndCoh(\BG_a[-1])\right)^{\BG'_m}=\left(\QCoh(\LS^{\on{restr}}_{\sH_e})\otimes \IndCoh_{\BA^1}(\BG_a[-1])\right)^{\BG'_m}
\twoheadrightarrow \\
\twoheadrightarrow \left(\QCoh(\LS^{\on{restr}}_{\sH_e})\otimes \IndCoh_{\BA^1-0}(\BG_a[-1])\right)^{\BG'_m}
\simeq \QCoh(\LS^{\on{restr}}_{\sH_e}),
\end{multline*}
where the last equivalence is the content of \secref{ss:tw zero bundle}, which is a (trivial) particular case of \thmref{t:mf formal mu 2}.
\end{enumerate} 

\sssec{}

The main result of this section (in the even case) reads:

\begin{thm} \label{t:two functors} \hfill 

\smallskip

\noindent{\em(a)} 
The functor \eqref{e:coeff e pre} vanishes when restricted to 
$$\IndCoh_{\ol\bO_e-\bO_e}(\LS^{\on{restr}}_\sG)\subset \IndCoh(\LS^{\on{restr}}_\sG);$$

\smallskip

\noindent{\em(b)} 
The induced functor
$$\IndCoh_{\bO_e}(\LS^{\on{restr}}_\sG) \simeq \IndCoh_{\ol\bO_e}(\LS^{\on{restr}}_\sG)/\IndCoh_{\ol\bO_e-\bO_e}(\LS^{\on{restr}}_\sG)\to 
\QCoh(\LS^{\on{restr}}_{\sH_e})$$
identifies with the precomposition of the functor 
$$\on{coeff}_{\bO_e,\on{micro}}^{\on{spec}}:\IndCoh_{0,e}((\LS^{\on{restr}}_\sG)^\wedge_{\LS^{\on{restr}}_{\sP_e}})  \to \QCoh(\LS_{\sH_e})$$
of \eqref{e:coeff e new even} with the inverse of the equivalence of \propref{p:orbit functor}. 

\end{thm} 

This theorem will be proved in Sects. \ref{ss:two functors 1}-\ref{ss:two functors 2}. We note that the particular case of this
theorem when $e$ is a principal nilpotent has been established in \cite[Proposition 4.3]{Su}.

\ssec{Example: the case of a regular nilpotent} \label{ss:reg nilp}

In this subsection we consider a particular case of the above construction, namely, one where $e$ is a regular 
nilpotent element.

\medskip

We take $\sG=\cG$ to be the Langlands-dual of $G$. 

\sssec{}

Note that for $e$ a regular nilpotent, we have
$$\sH_e=Z(\cG).$$

Note also that the homomorphism 
$$\mu_2\to Z(\cG)$$
is
$$\mu_2\hookrightarrow \BG_m \overset{2\check\rho}\to \cG.$$

\sssec{}

Let us compose the functor \eqref{e:coeff e pre} with restriction along
$$\on{pt}\to \on{Tors}_{Z(\cG)}(X)\simeq \LS^{\on{restr}}_{Z(\cG)}.$$

The resulting functor
\begin{equation} \label{e:usual spec Whit coeff}
\IndCoh(\LS^{\on{restr}}_\cG)\to \Vect
\end{equation}
is the following composition:

\medskip

\begin{enumerate}

\item $\IndCoh(\LS^{\on{restr}}_\cG)\to \IndCoh(\LS^{\on{restr}}_{\cB^-})$, given by !-pullback;

\medskip

\item $\IndCoh(\LS^{\on{restr}}_{\cB^-})\to \IndCoh(\LS^{\on{restr}}_{\BG_m\ltimes \cN^-})$, given by !-pullback;

\medskip

\item $\IndCoh(\LS^{\on{restr}}_{\BG_m\ltimes \cN^-})\to \IndCoh(\LS^{\on{restr}}_{\BG_m\ltimes \cN^-}\underset{\LS^{\on{restr}}_{\BG'_m}}\times \on{pt}/\BG'_m)$,
given by !-pullback; 

\medskip

\item $\IndCoh(\LS^{\on{restr}}_{\BG_m\ltimes \cN^-}\underset{\LS^{\on{restr}}_{\BG'_m}}\times \on{pt}/\BG'_m)\to
\IndCoh(\LS^{\on{restr}}_{\BG_m\ltimes \BG_a}\underset{\LS^{\on{restr}}_{\BG'_m}}\times \on{pt}/\BG'_m)$, given by *-pushforward; 

\medskip

\item 
$\IndCoh(\LS^{\on{restr}}_{\BG_m\ltimes \BG_a}\underset{\LS^{\on{restr}}_{\BG'_m}}\times \on{pt}/\BG'_m)\to
\IndCoh(\LS^{\on{restr}}_{\BG'_m\ltimes \BG_a}\underset{\LS^{\on{restr}}_{\BG'_m}}\times \on{pt}/\BG'_m)$, given by *-pushforward; 

\medskip

\item $\IndCoh(\LS^{\on{restr}}_{\BG'_m\ltimes \BG_a}\underset{\LS^{\on{restr}}_{\BG'_m}}\times \on{pt}/\BG'_m)\simeq
\IndCoh(\LS^{\on{restr}}_{\BG_a}/\BG'_m) \to \IndCoh(\BG_a[-1]/\BG'_m)$, given by *-pushforward; 

\medskip

\item The localization 
$$\IndCoh(\BG_a[-1]/\BG'_m)=\IndCoh_{\BA^1}(\BG_a[-1]/\BG'_m)\twoheadrightarrow \IndCoh_{\BA^1-0}(\BG_a[-1]/\BG'_m)\simeq \Vect.$$

\end{enumerate} 

\sssec{}

It was conjectured by the second author and proved in \cite{Su} that under the geometric Langlands equivalence
\begin{equation} \label{e:GL}
\Shv_{\Nilp}(\Bun_G)\overset{\BL_G}\simeq \IndCoh_{\Nilp}(\LS_\cG^{\on{restr}}),
\end{equation} 
the restriction of the functor \eqref{e:usual spec Whit coeff} to
$$\IndCoh_{\Nilp}(\LS_\cG^{\on{restr}})\subset \IndCoh(\LS_\cG^{\on{restr}})$$
corresponds to the functor
$$\Shv_{\Nilp}(\Bun_G)\hookrightarrow \Shv(\Bun_G)\overset{\on{C}_c^\cdot(\Bun_G,-)}\longrightarrow \Vect.$$

\sssec{}

The entire functor \eqref{e:coeff e pre} can also be described in terms of \eqref{e:GL} (this is also contained in \cite{Su}). 
Let us assume for simplicity that the group $G$ is semi-simple. 

\medskip

First, the category $\QCoh(\on{Tors}_{Z(\cG)}(X))$ splits according to characters of the $Z(\cG)$. This splitting
corresponds to the splitting of $\Shv_{\Nilp}(\Bun_G)$ according to the connected components of $\Bun_G$:
$$\pi_0(\Bun_G)\simeq \pi_{1,\on{alg}}(G)\simeq Z(\cG)^\vee.$$

\sssec{}

Let us fix a character on the spectral side, i.e., a connected component $\Bun'_G$ on the geometric side. The corresponding
subcategory of $\QCoh(\on{Tors}_{Z(\cG)}(X))$ splits according to the connected components of $\on{Tors}_{Z(\cG)}(X)$,
i.e., $H^1_{\on{et}}(X,Z(\cG))$. 

\medskip

Now, $H^1_{\on{et}}(X,Z(\cG))$ is the Cartier dual of $\pi_1(\Bun'_G)$. For an element $\chi\in H^1_{\on{et}}(X,Z(\cG))$, let
$\on{Const}_{\Bun_G,\chi}$ be the corresponding 1-dimensional local system on $\Bun'_G$. Then the corresponding factor of
\eqref{e:coeff e pre} identifies with
$$\Shv_{\Nilp}(\Bun_G)\hookrightarrow \Shv(\Bun_G)\overset{\on{C}_c^\cdot(\Bun_G,-\otimes \on{Const}_{\Bun_G,\chi})}\longrightarrow \Vect.$$

\ssec{Proof of \thmref{t:two functors}(a)} \label{ss:two functors 1}

\sssec{}

Let $e'$ be a nilpotent element that lies in $\ol\bO_e$. According to \propref{p:orbit functor},
in order to prove \thmref{t:two functors}(a), it suffices to show that the functor
\begin{equation} \label{e:coeff microloc}
\IndCoh_{0,e'}((\LS^{\on{restr}}_\sG)^\wedge_{\LS^{\on{restr}}_{\sP_{e'}}}) \overset{\text{\eqref{e:orbit functor}}}\longrightarrow 
\IndCoh(\LS^{\on{restr}}_\sG) \overset{\on{coeff}_e^{\on{spec}}}\longrightarrow \QCoh(\LS^{\on{restr}}_{\sH_e})
\end{equation}
vanishes unless $e'\in \bO_e$. 

%\medskip
%
%In order to prove  \thmref{t:two functors}(b), it suffices to show that the composition
%\begin{equation} \label{e:coeff microloc}
%\IndCoh_{0,e}((\LS^{\on{restr}}_\sG)^\wedge_{\LS^{\on{restr}}_{\sP_{e}}}) \overset{\text{\eqref{e:orbit functor}}}\longrightarrow 
%\IndCoh(\LS^{\on{restr}}_\sG) \overset{\on{coeff}_e^{\on{spec}}}\longrightarrow \QCoh(\LS^{\on{restr}}_{\sH_e})
%\end{equation}
%identifies with the functor $\on{coeff}_{\bO_e,\on{micro}}^{\on{spec}}$. 

\sssec{} \label{sss:A1 in Sing}

Consider the map
\begin{equation} \label{e:map to A1}
\LS^{\on{restr}}_{\sH_e\ltimes \sN^-_e}/\BG'_m \overset{\text{\eqref{e:N- to Ga mod Gm'}}}\longrightarrow
(\LS^{\on{restr}}_{\sH_e}\times \BG_a[-1])/\BG'_m.
\end{equation}

Note that the fibers of this map are quasi-smooth. Therefore, the codifferential
\begin{equation} \label{e:codiff to A1}
\on{Sing}(\BG_a[-1]/\BG'_m)\underset{\BG_a[-1]/\BG'_m}\times 
\LS^{\on{restr}}_{\sH_e\ltimes \sN^-_e}/\BG'_m 
\to \on{Sing}\left(\LS^{\on{restr}}_{\sH_e\ltimes \sN^-_e}/\BG'_m\right)
\end{equation}
is a closed embedding. 

\medskip

We identify 
$$\on{Sing}(\BG_a[-1]) \simeq \BG_a[-1]\times \BA^1.$$

Thus, \eqref{e:codiff to A1} supplies an embedding
\begin{equation} \label{e:Sing A1}
\left(\LS^{\on{restr}}_{\sH_e\ltimes \sN^-_e} \times \BA^1\right)/\BG'_m \hookrightarrow 
\on{Sing}\left(\LS^{\on{restr}}_{\sH_e\ltimes \sN^-_e}/\BG'_m\right).
\end{equation}

In order to unburden the notation, we will denote the colocalization corresponding to \eqref{e:Sing A1} by
\begin{equation} \label{e:Sing A1 subcat}
\IndCoh_{\BA^1}\left(\LS^{\on{restr}}_{\sH_e\ltimes \sN^-_e}/\BG'_m\right)\rightleftarrows
\IndCoh\left(\LS^{\on{restr}}_{\sH_e\ltimes \sN^-_e}/\BG'_m\right).
\end{equation}

We will also consider its localization
\begin{equation} \label{e:Sing A1 subcat loc}
\IndCoh_{\BA^1}\left(\LS^{\on{restr}}_{\sH_e\ltimes \sN^-_e}/\BG'_m\right)\rightleftarrows
\IndCoh_{\BA^1-0}\left(\LS^{\on{restr}}_{\sH_e\ltimes \sN^-_e}/\BG'_m\right).
\end{equation}

\sssec{} \label{sss:factor 1}

We claim that the composition of Steps 2 and 3 in \secref{sss:e coeff}, which is a functor
\begin{multline} \label{e:Steps 4-6}
\IndCoh\left(\LS^{\on{restr}}_{\sH_e\ltimes \sN^-_e}/\BG'_m\right)\to 
\IndCoh_{\BA^1}((\LS^{\on{restr}}_{\sH_e}\times \BG_a[-1])/\BG'_m)=\\
=\left(\QCoh(\LS^{\on{restr}}_{\sH_e})\otimes \IndCoh(\BG_a[-1])\right)^{\BG'_m},
\end{multline} 
factors as
$$\IndCoh\left(\LS^{\on{restr}}_{\sH_e\ltimes \sN^-_e}/\BG'_m\right)\twoheadrightarrow 
\IndCoh_{\BA^1}\left(\LS^{\on{restr}}_{\sH_e\ltimes \sN^-_e}/\BG'_m\right) \dashrightarrow 
\left(\QCoh(\LS^{\on{restr}}_{\sH_e})\otimes \IndCoh(\BG_a[-1])\right)^{\BG'_m}.$$

\medskip

Indeed, this follows by passing to dual functors in \cite[Proposition 7.1.3(a)]{AG1}.

\sssec{} \label{sss:factor 2}

Further, we claim that the composition of the resulting functor
$$\IndCoh_{\BA^1}\left(\LS^{\on{restr}}_{\sH_e\ltimes \sN^-_e}/\BG'_m\right) \to
\left(\QCoh(\LS^{\on{restr}}_{\sH_e})\otimes \IndCoh(\BG_a[-1])\right)^{\BG'_m}$$
with Step 4  in \secref{ss:e coeff}, which is a functor 
$$\IndCoh_{\BA^1}\left(\LS^{\on{restr}}_{\sH_e\ltimes \sN^-_e}/\BG'_m\right) \to \QCoh(\LS^{\on{restr}}_{\sH_e}),$$
factors as 
\begin{equation} \label{e:Steps 5-7 loc}
\IndCoh_{\BA^1}\left(\LS^{\on{restr}}_{\sH_e\ltimes \sN^-_e}/\BG'_m\right) 
\twoheadrightarrow \IndCoh_{\BA^1-0}\left(\LS^{\on{restr}}_{\sH_e\ltimes \sN^-_e}/\BG'_m\right) 
\dashrightarrow 
\QCoh(\LS^{\on{restr}}_{\sH_e}).
\end{equation}
%where the first arrow is the localization \eqref{e:Sing A1 subcat loc}. 

\medskip

To prove this, it suffices to show that the functor
\begin{multline*}
\IndCoh_{\BA^1}\left(\LS^{\on{restr}}_{\sH_e\ltimes \sN^-_e}/\BG'_m\right) 
\overset{\text{\eqref{e:Sing A1 subcat}}}
\hookrightarrow  \IndCoh\left(\LS^{\on{restr}}_{\sH_e\ltimes \sN^-_e}/\BG'_m\right) 
\overset{\text{\eqref{e:Steps 4-6}}}\longrightarrow \\
\to \left(\QCoh(\LS^{\on{restr}}_{\sH_e})\otimes \IndCoh(\BG_a[-1])\right)^{\BG'_m} \twoheadrightarrow \QCoh(\LS^{\on{restr}}_{\sH_e})
\end{multline*}
factors via \eqref{e:Sing A1 subcat loc}. I.e., we have to show that the composition
\begin{multline*}
\QCoh\left(\LS^{\on{restr}}_{\sH_e\ltimes \sN^-_e}/\BG'_m\right) 
\overset{\text{\eqref{e:Sing A1 subcat}}}
\hookrightarrow  \IndCoh\left(\LS^{\on{restr}}_{\sH_e\ltimes \sN^-_e}/\BG'_m\right) 
\overset{\text{\eqref{e:Steps 4-6}}}\longrightarrow \\
\to \left(\QCoh(\LS^{\on{restr}}_{\sH_e})\otimes \IndCoh(\BG_a[-1])\right)^{\BG'_m} \twoheadrightarrow \QCoh(\LS^{\on{restr}}_{\sH_e})
\end{multline*}
vanishes.

\medskip

For that, it suffices to show that the $\IndCoh$-direct image functor with respect to \eqref{e:map to A1} sends $\QCoh(-)$ to $\QCoh(-)$.
However, this follows from the fact that \eqref{e:map to A1} is of finite Tor-dimension (alternatively, from \cite[Proposition 7.1.3(b)]{AG1}).

\sssec{} \label{sss:steps microloc}

We now return to studying the functor \eqref{e:coeff microloc}. By base change, we compute it as the composition of the following four steps:

\medskip

\noindent{(a)} The functor 
$$\IndCoh_{0,e'}((\LS^{\on{restr}}_\sG)^\wedge_{\LS^{\on{restr}}_{\sP_{e'}}}) \overset{\text{\eqref{e:locally closed embed}}}\hookrightarrow
\IndCoh_{0}((\LS^{\on{restr}}_\sG)^\wedge_{\LS^{\on{restr}}_{\sP_{e'}}});$$

\medskip

\noindent{(b)} Pull-push along the diagram
$$
\xy 
(0,0)*+{(\LS^{\on{restr}}_\sG)^\wedge_{\LS^{\on{restr}}_{\sP_{e'}}}}="A";
(40,0)*+{\LS^{\on{restr}}_{\sP^-_e}}="B";
(20,-30)*+{\LS^{\on{restr}}_\sG}="C";
(20,30)*+{(\LS^{\on{restr}}_\sG)^\wedge_{\LS^{\on{restr}}_{\sP_{e'}}}\underset{\LS^{\on{restr}}_\sG}\times \LS^{\on{restr}}_{\sP^-_e}}="D";
(110,0)*+{\LS^{\on{restr}}_{\sH_e\ltimes \sN^-_e}/\BG'_m}="E";
(90,30)*+{\Bigl((\LS^{\on{restr}}_\sG)^\wedge_{\LS^{\on{restr}}_{\sP_{e'}}}\Bigr)\underset{\LS^{\on{restr}}_\sG}\times
\Bigl(\LS^{\on{restr}}_{\sH_e\ltimes \sN^-_e}/\BG'_m\Bigr)}="F";
{\ar@{->} "A";"C"};
{\ar@{->} "B";"C"};
{\ar@{->} "D";"A"};
{\ar@{->} "D";"B"};
{\ar@{->} "E";"B"};
{\ar@{->} "F";"D"};
{\ar@{->} "F";"E"};
\endxy
$$

\medskip

\noindent{(c)}
The functor
$$
\IndCoh\left(\LS^{\on{restr}}_{\sH_e\ltimes \sN^-_e}/\BG'_m\right)\twoheadrightarrow 
\IndCoh_{\BA^1}\left(\LS^{\on{restr}}_{\sH_e\ltimes \sN^-_e}/\BG'_m\right) 
\twoheadrightarrow 
\IndCoh_{\BA^1-0}\left(\LS^{\on{restr}}_{\sH_e\ltimes \sN^-_e}/\BG'_m\right);
$$

\medskip

\noindent{(d)}
The functor
$$\IndCoh_{\BA^1-0}\left(\LS^{\on{restr}}_{\sH_e\ltimes \sN^-_e}/\BG'_m\right)\to
\QCoh(\LS^{\on{restr}}_{\sH_e})$$ 
from \eqref{e:Steps 5-7 loc}. 

\sssec{} \label{sss:Bruhat}

We decompose
$$\LS^{\on{restr}}_{\sP_{e'}}\underset{\LS^{\on{restr}}_\sG}\times \LS^{\on{restr}}_{\sP^-_e}$$
according to Bruhat strata
$$\Bigr(\LS^{\on{restr}}_{\sP_{e'}}\underset{\LS^{\on{restr}}_\sG}\times \LS^{\on{restr}}_{\sP^-_e}\Bigl){}_w,$$
where $w$ runs over cosets in $\sP_{e'}\backslash \sG/\sP^-_e$. 

\medskip

For each $w$ denote by $\CZ_w$ the corresponding locally closed substack in
$$\LS^{\on{restr}}_{\sP_{e'}}\underset{\LS^{\on{restr}}_\sG}\times 
\Bigl(\LS^{\on{restr}}_{\sH_e\ltimes \sN^-_e}/\BG'_m\Bigr).$$

\medskip

Then the functor in (b) acquires a filtration with terms given by pull-push along
$$
\xy 
(0,0)*+{(\LS^{\on{restr}}_\sG)^\wedge_{\LS^{\on{restr}}_{\sP_{e'}}}}="A";
(60,0)*+{\LS^{\on{restr}}_{\sH_e\ltimes \sN^-_e}/\BG'_m}="B";
(30,-30)*+{\LS^{\on{restr}}_\sG.}="C";
(30,30)*+{\Bigl(\LS^{\on{restr}}_{\sH_e\ltimes \sN^-_e}/\BG'_m\Bigr)^\wedge_{\CZ_w}}="D";
{\ar@{->} "A";"C"};
{\ar@{->} "B";"C"};
{\ar@{->} "D";"A"};
{\ar@{->} "D";"B"};
\endxy
$$

This gives a filtration to the composition \eqref{e:coeff microloc}. We will show that the composition of the steps (a), (b) (with a fixed $w$) and (c) in
\secref{sss:steps microloc} vanishes, unless $e'\in \bO_e$ and in the latter case unless $w$ corresponds to the open Bruhat cell. 

\sssec{} \label{sss:fiber prod ident}

To prove the required vanishing, it suffices to show that in all the indicated cases, the fiber product of 
\begin{equation} \label{e:fib prod Sing1}
\on{Sing}_{e'}(\LS^{\on{restr}}_\sG/\LS^{\on{restr}}_{\sP_{e'}})\underset{\LS^{\on{restr}}_{\sP_{e'}}}\times \CZ_w
\end{equation} 
and 
\begin{equation} \label{e:fib prod Sing2}
(\BA^1-0)\times \CZ_w
\end{equation} 
over
\begin{equation} \label{e:fib prod Sing3}
\on{Sing}\Bigl(\LS^{\on{restr}}_{\sH_e\ltimes \sN^-_e}/\BG'_m\Bigr)
\underset{\LS^{\on{restr}}_{\sH_e\ltimes \sN^-_e}/\BG'_m}\times \CZ_w
\end{equation} 
is empty, where:

\medskip

\begin{itemize} 

\item \eqref{e:fib prod Sing1} maps to \eqref{e:fib prod Sing3} via the map
\begin{multline*}
\on{Sing}_{e'}(\LS^{\on{restr}}_\sG/\LS^{\on{restr}}_{\sP_{e'}})\underset{\LS^{\on{restr}}_{\sP_{e'}}}\times \CZ_w\hookrightarrow
\on{Sing}(\LS^{\on{restr}}_\sG)\underset{\LS^{\on{restr}}_\sG}\times \LS^{\on{restr}}_{\sP_{e'}}\underset{\LS^{\on{restr}}_{\sP_{e'}}}\times \CZ_w
\simeq \on{Sing}(\LS^{\on{restr}}_\sG)\underset{\LS^{\on{restr}}_\sG}\times \CZ_w\simeq \\
\simeq \on{Sing}(\LS^{\on{restr}}_\sG)\underset{\LS^{\on{restr}}_\sG}\times 
\Bigl(\LS^{\on{restr}}_{\sH_e\ltimes \sN^-_e}/\BG'_m\Bigr)
\underset{\LS^{\on{restr}}_{\sH_e\ltimes \sN^-_e}/\BG'_m}\times \CZ_w
\to \on{Sing}\Bigl(\LS^{\on{restr}}_{\sH_e\ltimes \sN^-_e}/\BG'_m\Bigr)
\underset{\LS^{\on{restr}}_{\sH_e\ltimes \sN^-_e}/\BG'_m}\times \CZ_w;
\end{multline*} 

\medskip

\item  \eqref{e:fib prod Sing2} maps to \eqref{e:fib prod Sing3} via the map
$$
\Bigl(\LS^{\on{restr}}_{\sH_e\ltimes \sN^-_e}/\BG'_m\Bigr)\times (\BA^1-0)
\hookrightarrow \Bigl(\LS^{\on{restr}}_{\sH_e\ltimes \sN^-_e}/\BG'_m\Bigr)\times \BA^1
\overset{\text{\eqref{e:Sing A1}}}\to 
\on{Sing}\Bigl(\LS^{\on{restr}}_{\sH_e\ltimes \sN^-_e}/\BG'_m\Bigr).
$$

\end{itemize} 

\sssec{} \label{sss:elimination}

Let $(\sigma,A)$ be a point of \eqref{e:fib prod Sing1}, where:

\medskip

\begin{itemize}

\item $\sigma$ is a point of $\LS^{\on{restr}}_{\sP_{e'}}$, equipped with a lift to $\CZ_w$;

\medskip

\item $A$ is an element of $H^0_{\on{et}}(X,(\fn_{e'})_\sigma)$, whose value $A_x$ at any/some 
point $x\in X$ belongs to $$(\osg{}^{\geq 2})_{\sigma_x}\subset (\fn_{e'})_{\sigma_x}.$$

\end{itemize}

\medskip

The condition that this point belongs to the fiber product from \secref{sss:fiber prod ident} means that
when we view $\sigma$ as a point of $\LS^{\on{restr}}_{(\sH_e\overset{\mu_2}\times \BG_m)\ltimes \sN^-_e}$,
for any/some point $x\in X$, the element $A_x$, viewed as an element of 
$$\sg_{\sigma_x}\simeq \sg^*_{\sigma_x},$$ projects to a (non-zero) multiple of $e$, viewed as an element 
of $(\sh_e\ltimes \sn^-_e)_{\sigma_x}^*$ under
$$\sg^*_{\sigma_x}\to (\sh_e\ltimes \sn^-_e)_{\sigma_x}^*.$$

\medskip

We claim that the above conditions on $A_x$ are incompatible (for the indicated cases of $e'$ and $w$).
This follows from the next assertion (inspired by \cite[Lemma 1.3]{BBM}):

\begin{lem} \label{l:BBM} \hfill

\smallskip

\noindent{\em(a)}
Assume that $e\notin \ol\bO_{e'}$. Then for any conjugate $\sP'_{e'}$ of $\sP_{e'}$ and the subsets $\osg{}^{\geq 2}\subset \sg^{\geq 2}\subset  \sg$ corresponding to it, we have: 
\begin{equation} \label{e:Lie alg fib prod}
\osg{}^{\geq 2} \underset{(\sn^-_e)^*}\times \{e\}=\emptyset.
\end{equation} 

\smallskip

\noindent{\em(b)} If $e\in \bO_{e'}$, then \eqref{e:Lie alg fib prod} is non-empty only
if $\sP'_{e'} \cap \sN^-_e=\{1\}$.

\end{lem}

\begin{proof}

Note that $\osg{}^{\geq 2} \underset{(\sn^-_e)^*}\times \{e\} = 
\osg{}^{\geq 2} \cap (e+\sfp^-_e)$. 

\medskip 

Let $\phi:SL_2\to \sG$ correspond to $e$.
Consider the \emph{Kazhdan-Kostant} action $\star$ of $\BG_m$ on 
$\sg$, which is given by multiplying the inverse to  
$\phi|_{\BG_m}$ by the square to the scaling action. By design, this action
contracts $e+\sfp^-_e$ onto $\{e\}$.

\medskip 

Note that the Kazhdan-Kostant action preserves any nilpotent orbits,
as these are preserved under scaling. Since $\osg{}^{\geq 2} \subset \bO_{e'}$, we obtain that 
for $$A \in \osg{}^{\geq 2} \underset{(\sn^-_e)^*}\times \{e\}$$ and
$\lambda \in \BG_m$, $\lambda \star A \in \bO_{e'}$, and $\lim_{\lambda \to 0} \lambda \star A
= e$, so $e \in \ol\bO_{e'}$, proving (a).

\medskip 

The proof of (b) is similar. Here we may take $e' = e$, so $\sP'_{e'} = \sP'_e$
is a conjugate of $\sP_e$.
There is a canonical map $\pi: \bO_{e} \to \sG/\sP_{e}$ 
sending a nilpotent element to the resulting Jacobson-Morozov parabolic.
%so $\sg{}^{\geq 0} = \pi^{-1}(\sP'_e)$.

\medskip 

Note that $\pi$ is $\BG_m$-equivariant for the Kazhdan-Kostant action on the source and the
inverse to the action $\phi|_{\BG_m}$ on the target, which 
we will also denote by $\star$. Therefore, if $A \in \osg{}^{\geq 2} \cap (e+\sfp^-_e)$,
then as above, we have $\lim_{\lambda \to 0} \lambda \star A = e$, so 
$$\sP_e = \pi(e) = \lim_{\lambda \to 0} \lambda \star \sP'_e.$$ 

\medskip 

As $\sP_e \cap \sN^-_e = \{1\}$, it follows that 
$(\lambda \star \sP'_e) \cap \sN^-_e = \{1\}$ for generic $\lambda$, 
which clearly implies it for all $\lambda \in \BG_m$.

\end{proof} 

\ssec{Proof of \thmref{t:two functors}(b)} \label{ss:two functors 2}

\sssec{}

By \secref{sss:Bruhat}, it remains to show that for $e'=e$, the composition of Steps (a), (b) (with $w=1$), (c) and (d) 
from  \secref{sss:steps microloc} is isomorphic to the functor $\on{coeff}_{\bO_e,\on{micro}}^{\on{spec}}$. 

\medskip

Note that  when $e'=e$ and $w=1$, we have 
$$\Bigl(\LS^{\on{restr}}_{\sP_e}\underset{\LS^{\on{restr}}_\sG}\times \LS^{\on{restr}}_{P^-_{e'}}\Bigr){}_w \simeq \LS^{\on{restr}}_{\sM_e}.$$

So in this case,
$$\CZ_w\simeq \LS^{\on{restr}}_{\sH_e\overset{\mu_2}\times \BG_m}\underset{\LS^{\on{restr}}_{\BG'_m}}\times \on{pt}/\BG'_m=:
\LS^{\on{restr}}_{\sH_e}/\BG'_m.$$

\sssec{}

We obtain that the corresponding subquotient of the composition of Steps (b), (c) and (d) in \secref{sss:steps microloc}
is the composition of the following steps:

\medskip

\noindent{(i)} Pullback 
$$\IndCoh_{0}((\LS^{\on{restr}}_\sG)^\wedge_{\LS^{\on{restr}}_{\sP_e}})\to 
\IndCoh_0\Bigl(\Bigl(\LS^{\on{restr}}_{\sH_e\ltimes \sN^-_e}/\BG'_m\Bigr)^\wedge_{\LS^{\on{restr}}_{\sH_e}/\BG'_m}\Bigr)$$
along the map
$$\Bigl(\LS^{\on{restr}}_{\sH_e\ltimes \sN^-_e}/\BG'_m\Bigr)
^\wedge_{\LS^{\on{restr}}_{\sH_e}/\BG'_m}
\to(\LS^{\on{restr}}_\sG)^\wedge_{\LS^{\on{restr}}_{\sP_e}};$$

\medskip

\noindent{(ii)} The embedding 
$$\IndCoh_0\Bigl(\Bigl(\LS^{\on{restr}}_{\sH_e\ltimes \sN^-_e}/\BG'_m\Bigr)^\wedge_{\LS^{\on{restr}}_{\sH_e}/\BG'_m}\Bigr)\hookrightarrow
\IndCoh\Bigl(\Bigl(\LS^{\on{restr}}_{\sH_e\ltimes \sN^-_e}/\BG'_m\Bigr)^\wedge_{\LS^{\on{restr}}_{\sH_e}/\BG'_m}\Bigr);$$

\medskip

\noindent{(iii)} Pushforward 
$$\IndCoh\Bigl(\Bigl(\LS^{\on{restr}}_{\sH_e\ltimes \sN^-_e}/\BG'_m\Bigr)^\wedge_{\LS^{\on{restr}}_{\sH_e}/\BG'_m}\Bigr)
\to \IndCoh\Bigl(\LS^{\on{restr}}_{\sH_e\ltimes \sN^-_e}/\BG'_m\Bigr);$$

\medskip

\noindent{(iv)} Pushforward 
$$\IndCoh\Bigl(\LS^{\on{restr}}_{\sH_e\ltimes \sN^-_e}/\BG'_m\Bigr)\to
\IndCoh((\LS^{\on{restr}}_{\sH_e}\times \BG_a[-1])/\BG'_m);$$

\medskip

\noindent{(v)} Step 3 from \secref{ss:e coeff};

\medskip

\noindent{(vi)} Step 4 from \secref{ss:e coeff}. 

\sssec{}

We recombine Steps (ii)-(iv) as

\medskip

\noindent(ii') Pushforward 
$$\IndCoh_0\Biggl(\Bigl(\LS^{\on{restr}}_{\sH_e\ltimes \sN^-_e}/\BG'_m\Bigr)^\wedge_{\LS^{\on{restr}}_{\sH_e}/\BG'_m}\Bigr)
\to \IndCoh_0\Biggl(((\LS^{\on{restr}}_{\sH_e}\times \BG_a[-1])/\BG'_m)^\wedge_{\LS^{\on{restr}}_{\sH_e}/\BG'_m}\Biggr);$$

\medskip 

\noindent(iii') The embedding
$$\IndCoh_0\Biggl(((\LS^{\on{restr}}_{\sH_e}\times \BG_a[-1])/\BG'_m)^\wedge_{\LS^{\on{restr}}_{\sH_e}/\BG'_m}\Biggr)\hookrightarrow
\IndCoh\Biggl(((\LS^{\on{restr}}_{\sH_e}\times \BG_a[-1])/\BG'_m)^\wedge_{\LS^{\on{restr}}_{\sH_e}/\BG'_m}\Biggr);$$

\medskip 

\noindent(iv') Pushforward 
$$\IndCoh\Bigl(((\LS^{\on{restr}}_{\sH_e}\times \BG_a[-1])/\BG'_m)^\wedge_{\LS^{\on{restr}}_{\sH_e}/\BG'_m}\Bigr)
\to \IndCoh((\LS^{\on{restr}}_{\sH_e}\times \BG_a[-1])/\BG'_m).$$

\sssec{}

As we have seen in Sects. \ref{ss:micro 1}-\ref{ss:micro 2}, the composition of Step (a) in \secref{sss:steps microloc} with the
above steps (i) and (ii') is the functor
%\begin{multline*} %\label{e:steps recombined new}
$$\IndCoh_{0,e}((\LS^{\on{restr}}_\sG)^\wedge_{\LS^{\on{restr}}_{P_{e}}}) \overset{\on{coeff}_{\bO_e,\on{micro,prel}}^{\on{spec}}}\longrightarrow 
 \IndCoh_{0,e}\Bigl(((\LS^{\on{restr}}_{\sH_e}\times \BG_a[-1])/\BG'_m)^\wedge_{\LS^{\on{restr}}_{\sH_e}/\BG'_m}\Bigr).$$
%\hookrightarrow \\
%\to \IndCoh_0\Bigl(((\LS^{\on{restr}}_{\sH_e}\times \BG_a[-1])/\BG'_m)^\wedge_{\LS^{\on{restr}}_{\sH_e}/\BG'_m}\Bigr).
%\end{multline*}

\medskip

Hence, it remains to show that the composition
\begin{multline*} %\label{e:Steps iii,iv,v}
\IndCoh_{0,e}\Bigl(((\LS^{\on{restr}}_{\sH_e}\times \BG_a[-1])/\BG'_m)^\wedge_{\LS^{\on{restr}}_{\sH_e}/\BG'_m}\Bigr) 
\hookrightarrow \IndCoh\Bigl(((\LS^{\on{restr}}_{\sH_e}\times \BG_a[-1])/\BG'_m)^\wedge_{\LS^{\on{restr}}_{\sH_e}/\BG'_m}\Bigr)\to \\
\overset{\text{Step (iv')}}\longrightarrow \IndCoh((\LS^{\on{restr}}_{\sH_e}\times \BG_a[-1])/\BG'_m) \overset{\text{Step (3)}}\longrightarrow \\
\to \left(\QCoh(\LS^{\on{restr}}_{\sH_e})\otimes \IndCoh(\BG_a[-1])\right)^{\BG'_m} \overset{\text{Step (4)}}\longrightarrow  
\QCoh(\LS^{\on{restr}}_{\sH_e})
\end{multline*} 
is the functor \eqref{e:on Ga}. 

\medskip

However, the latter is obvious since the map
$$((\LS^{\on{restr}}_{\sH_e}\times \BG_a[-1])/\BG'_m)^\wedge_{\LS^{\on{restr}}_{\sH_e}/\BG'_m}
\to (\LS^{\on{restr}}_{\sH_e}\times \BG_a[-1])/\BG'_m$$
is an isomorphism. 

\ssec{The functor of coefficient (odd case)} \label{ss:e coeff odd}

In this subsection we will construct a functor
\begin{equation} \label{e:coeff e pre odd}
\on{coeff}_e^{\on{spec}}:\IndCoh(\LS^{\on{restr}}_\sG) \to \QCoh(\LS^{\on{restr}}_{\sH_e})_{\CG_e},
\end{equation}
where $\CG_e$ is as in \secref{sss:orth gerbe}.

\sssec{} \label{sss:coeff e odd}

The functor \eqref{e:coeff e pre odd} will be obtained as a composition of the following four steps:

\medskip

\begin{enumerate}

\item The functor of !-pullback along
$$\LS^{\on{restr}}_{\sH_e\ltimes \sN^-_e}/\BG'_m\simeq 
\LS^{\on{restr}}_{(\sH_e\overset{\mu_2}\times \BG_m)\ltimes \sN^-_e}\underset{\LS^{\on{restr}}_{\BG'_m}}\times \on{pt}/\BG'_m\to \LS^{\on{restr}}_\sG;$$

\medskip

\item The functor of $(\IndCoh,*)$-direct image along
$$\LS^{\on{restr}}_{\sH_e\ltimes \sN^-_e}/\BG'_m \overset{\text{\eqref{e:N- to Fib}}}\longrightarrow  \on{Fib}(Q_{\LS^{\on{restr}}_{\sH_e}})/\BG'_m;$$

\medskip

\item The composition 
\begin{multline*} 
\IndCoh(\on{Fib}(Q_{\LS^{\on{restr}}_{\sH_e}})/\BG'_m) \overset{\text{\eqref{e:loc IndCoh Q}}}\longrightarrow 
\IndCoh_{\on{Sing}(\on{Fib}(Q_{\LS^{\on{restr}}_{\sH_e}}))^\circ}(\on{Fib}(Q))^{\BG'_m} 
\overset{\text{\eqref{e:coloc IndCoh Q}}}\longrightarrow \\
\to \IndCoh_{\LS^{\on{restr}}_{\sH_e}\times (\BA^1-0)}(\on{Fib}(Q))^{\BG'_m};
\end{multline*}

\medskip

\item The equivalence 
$$\IndCoh_{\LS^{\on{restr}}_{\sH_e}\times (\BA^1-0)}(\on{Fib}(Q))^{\BG'_m} 
\overset{\text{\corref{c:mf formal mu 2 bis}(a)}}\simeq
\QCoh(\LS^{\on{restr}}_{\sH_e})_{\CG_e}.$$

\end{enumerate} 

\sssec{}

We will prove:

\begin{thm} \label{t:two functors odd} \hfill 

\smallskip

\noindent{\em(a)} 
The functor \eqref{e:coeff e pre odd} vanishes when restricted to 
$$\IndCoh_{\ol\bO_e-\bO_e}(\LS^{\on{restr}}_\sG)\subset \IndCoh(\LS^{\on{restr}}_\sG);$$

\smallskip

\noindent{\em(b)} 
The induced functor
$$\IndCoh_{\bO_e}(\LS^{\on{restr}}_\sG) \simeq \IndCoh_{\ol\bO_e}(\LS^{\on{restr}}_\sG)/\IndCoh_{\ol\bO_e-\bO_e}(\LS^{\on{restr}}_\sG)\to 
\QCoh(\LS^{\on{restr}}_{\sH_e})_{\CG_e}$$
identifies with the precomposition of the functor 
$$\on{coeff}_{\bO_e,\on{micro}}^{\on{spec}}:\IndCoh_{0,e}((\LS^{\on{restr}}_\sG)^\wedge_{\LS^{\on{restr}}_{\sP_e}})  \to \QCoh(\LS_{\sH_e})_{\CG_e}$$
of \eqref{e:coeff e odd new} with the inverse of the equivalence of \propref{p:orbit functor}. 

\end{thm} 

\ssec{Proof of \thmref{t:two functors odd}}

In this subsection we explain the adjustments one needs to make in Sects. \ref{ss:two functors 1}-\ref{ss:two functors 2} for the proof to 
work in the odd case.

\medskip

We are studying the functor 
\begin{equation} \label{e:coeff microloc odd}
\IndCoh_{0,e'}((\LS^{\on{restr}}_\sG)^\wedge_{\LS^{\on{restr}}_{\sP_{e'}}}) \overset{\text{\eqref{e:orbit functor}}}\longrightarrow 
\IndCoh(\LS^{\on{restr}}_\sG) \overset{\on{coeff}_e^{\on{spec}}}\longrightarrow \QCoh(\LS^{\on{restr}}_{\sH_e})_{\CG_e}. 
\end{equation}

\sssec{}

The main modification is that instead of \eqref{e:map to A1}, we consider the map 
\begin{equation} \label{e:map to Fib Q}
\LS^{\on{restr}}_{\sH_e\ltimes \sN^-_e}/\BG'_m \to \on{Fib}(Q_{\LS^{\on{restr}}_{\sH_e}})/\BG'_m,
\end{equation} 
where the latter is as in \eqref{e:fib Q}. This map is also quasi-smooth.

%\medskip
%
%Denote $\sn_e^{--}:=\sg^{\leq -2}$, and let $N^{--}\subset \sG$ be the corresponding subgroup. We have a Cartesian square
%$$
%\CD
%\LS^{\on{restr}}_{\sH_e\ltimes N^{--}_e}@>>>  \LS^{\on{restr}}_{\sH_e\ltimes \sN^-_e} \\
%@VVV @VVV \\
%\LS^{\on{restr}}_{\sH_e} @>>> \on{Fib}(Q_{\LS^{\on{restr}}_{\sH_e}}).
%\endCD
%$$

\sssec{}

Consider the resulting closed embedding
$$\on{Sing}(\on{Fib}(Q_{\LS^{\on{restr}}_{\sH_e}}))\underset{\on{Fib}(Q_{\LS^{\on{restr}}_{\sH_e}})}\times 
\LS^{\on{restr}}_{\sH_e\ltimes \sN^-_e}\hookrightarrow \on{Sing}(\LS^{\on{restr}}_{\sH_e\ltimes \sN^-_e}).$$

The maps
$$\LS^{\on{restr}}_{\sH_e}\times (\BA^1-0)\hookrightarrow \on{Sing}(\on{Fib}(Q_{\LS^{\on{restr}}_{\sH_e}}))^\circ \hookrightarrow
\on{Sing}(\on{Fib}(Q_{\LS^{\on{restr}}_{\sH_e}}))$$ 
(see \eqref{e:S in Sing}) give rise to maps
\begin{multline*} 
\LS^{\on{restr}}_{\sH_e}\times (\BA^1-0)\overset{\on{closed}}\hookrightarrow
\on{Sing}(\on{Fib}(Q_{\LS^{\on{restr}}_{\sH_e}}))^\circ \underset{\on{Fib}(Q_{\LS^{\on{restr}}_{\sH_e}})}\times 
\LS^{\on{restr}}_{\sH_e\ltimes \sN^-_e}\overset{\on{open}}\hookrightarrow \\
\to \on{Sing}(\on{Fib}(Q_{\LS^{\on{restr}}_{\sH_e}})) \underset{\on{Fib}(Q_{\LS^{\on{restr}}_{\sH_e}})}\times 
\LS^{\on{restr}}_{\sH_e\ltimes \sN^-_e}\overset{\on{closed}}\hookrightarrow \on{Sing}(\LS^{\on{restr}}_{\sH_e\ltimes \sN^-_e}).
\end{multline*}

\sssec{}

Consider the corresponding subcategories
\begin{multline*}  %\label{e:coloca 1}
\IndCoh(\LS^{\on{restr}}_{\sH_e\ltimes \sN^-_e}/\BG'_m)=\IndCoh(\LS^{\on{restr}}_{\sH_e\ltimes \sN^-_e})^{\BG'_m} \overset{\on{colocalization}}\leftrightarrows \\
\leftrightarrows
\IndCoh_{\on{Sing}(\on{Fib}(Q_{\LS^{\on{restr}}_{\sH_e}}))\underset{\on{Fib}(Q_{\LS^{\on{restr}}_{\sH_e}})}\times 
\LS^{\on{restr}}_{\sH_e\ltimes \sN^-_e}}(\LS^{\on{restr}}_{\sH_e\ltimes \sN^-_e})^{\BG'_m},
\end{multline*}
\begin{multline*}  %\label{e:loca 2}
\IndCoh_{\on{Sing}(\on{Fib}(Q_{\LS^{\on{restr}}_{\sH_e}}))\underset{\on{Fib}(Q_{\LS^{\on{restr}}_{\sH_e}})}\times 
\LS^{\on{restr}}_{\sH_e\ltimes \sN^-_e}}(\LS^{\on{restr}}_{\sH_e\ltimes \sN^-_e})^{\BG'_m} \overset{\on{localization}}\rightleftarrows \\
\rightleftarrows \IndCoh_{\on{Sing}(\on{Fib}(Q_{\LS^{\on{restr}}_{\sH_e}}))^\circ\underset{\on{Fib}(Q_{\LS^{\on{restr}}_{\sH_e}})}\times 
\LS^{\on{restr}}_{\sH_e\ltimes \sN^-_e}}(\LS^{\on{restr}}_{\sH_e\ltimes \sN^-_e})^{\BG'_m},
\end{multline*}
and 
\begin{multline*}  %\label{e:coloca 3}
\IndCoh_{\on{Sing}(\on{Fib}(Q_{\LS^{\on{restr}}_{\sH_e}}))^\circ\underset{\on{Fib}(Q_{\LS^{\on{restr}}_{\sH_e}})}\times 
\LS^{\on{restr}}_{\sH_e\ltimes \sN^-_e}}(\LS^{\on{restr}}_{\sH_e\ltimes \sN^-_e})^{\BG'_m}  \overset{\on{colocalization}}\leftrightarrows \\
\leftrightarrows \IndCoh(\LS^{\on{restr}}_{\sH_e}\times (\BA^1-0))(\LS^{\on{restr}}_{\sH_e\ltimes \sN^-_e})^{\BG'_m}
=:\IndCoh_{\BA^1-0}(\LS^{\on{restr}}_{\sH_e\ltimes \sN^-_e})^{\BG'_m}.
\end{multline*}

Composing, we obtain a functor 
\begin{equation} \label{e:colocaloca}
\IndCoh(\LS^{\on{restr}}_{\sH_e\ltimes \sN^-_e}/\BG'_m)=\IndCoh(\LS^{\on{restr}}_{\sH_e\ltimes \sN^-_e})^{\BG'_m}
 \twoheadrightarrow \IndCoh_{\BA^1-0}(\LS^{\on{restr}}_{\sH_e\ltimes \sN^-_e})^{\BG'_m}.
\end{equation} 
 
\sssec{}

As in Sects. \ref{sss:factor 1} and \ref{sss:factor 2}, the composition of Steps 2 and 3 in \secref{sss:coeff e odd}, which is a functor
\begin{multline*} 
\IndCoh(\LS^{\on{restr}}_{\sH_e\ltimes \sN^-_e}/\BG'_m)\to \IndCoh(\on{Fib}(Q_{\LS^{\on{restr}}_{\sH_e}})/\BG'_m)=
\IndCoh(\on{Fib}(Q_{\LS^{\on{restr}}_{\sH_e}}))^{\BG'_m}\overset{\text{\eqref{e:loc IndCoh Q}}}\to \\
\to \IndCoh_{\Sing(\on{Fib}(Q_{\LS^{\on{restr}}_{\sH_e}}))^\circ}(\on{Fib}(Q_{\LS^{\on{restr}}_{\sH_e}}))^{\BG'_m} \overset{\text{\eqref{e:coloc IndCoh Q}}}\to 
\IndCoh_{\LS^{\on{restr}}_{\sH_e}\times (\BA^1-0)}(\on{Fib}(Q_{\LS^{\on{restr}}_{\sH_e}}))^{\BG'_m},
\end{multline*}
factors as
\begin{multline} \label{e:loca odd}
\IndCoh(\LS^{\on{restr}}_{\sH_e\ltimes \sN^-_e}/\BG'_m)  \overset{\text{\eqref{e:colocaloca}}}\twoheadrightarrow \\
\to \IndCoh_{\BA^1-0}(\LS^{\on{restr}}_{\sH_e\ltimes \sN^-_e})^{\BG'_m} \dashrightarrow
\IndCoh_{\LS^{\on{restr}}_{\sH_e}\times (\BA^1-0)}(\on{Fib}(Q_{\LS^{\on{restr}}_{\sH_e}}))^{\BG'_m}.
\end{multline} 

\sssec{}

Next, we claim that the functor
\begin{multline*}
\IndCoh_{0,e'}((\LS^{\on{restr}}_\sG)^\wedge_{\LS^{\on{restr}}_{\sP_{e'}}}) \overset{\text{\eqref{e:orbit functor}}}\longrightarrow 
\IndCoh(\LS^{\on{restr}}_\sG)  \overset{\text{pullback}}\longrightarrow 
\IndCoh(\LS^{\on{restr}}_{\sH_e\ltimes \sN^-_e}/\BG'_m)  \overset{\text{\eqref{e:colocaloca}}}\twoheadrightarrow \\
\to \IndCoh_{\BA^1-0}(\LS^{\on{restr}}_{\sH_e\ltimes \sN^-_e})^{\BG'_m}
\end{multline*}
vanishes unless $e'\in \bO_e$, and in the latter case identifies with the composition 
\begin{multline} \label{e:functor stratum odd}
\IndCoh_{0,e}((\LS^{\on{restr}}_\sG)^\wedge_{\LS^{\on{restr}}_{P_{e}}}) \hookrightarrow 
\IndCoh((\LS^{\on{restr}}_\sG)^\wedge_{\LS^{\on{restr}}_{P_{e}}}) \overset{\text{pullback}}\longrightarrow \\
\to \IndCoh\Bigl((\LS^{\on{restr}}_{\sH_e\ltimes \sN^-_e}/\BG'_m)^\wedge_{\LS^{\on{restr}}_{\sH_e}/\BG'_m}\Bigr) 
\overset{\text{pushforward}}\longrightarrow \IndCoh(\LS^{\on{restr}}_{\sH_e\ltimes \sN^-_e}/\BG'_m) \overset{\text{\eqref{e:colocaloca}}}\twoheadrightarrow  \\
\to \IndCoh_{\BA^1-0}(\LS^{\on{restr}}_{\sH_e\ltimes \sN^-_e})^{\BG'_m}.
\end{multline} 

Indeed, the argument in Sects. \ref{sss:Bruhat}-\ref{sss:elimination} applies verbatim. This already proves
point (a) of \thmref{t:two functors odd}. 

\sssec{}

Thus, we obtain that the functor \eqref{e:coeff microloc odd} (with $e'=e$) identifies with the composition 
of \eqref{e:functor stratum odd} followed by the functor 
$$\IndCoh_{\BA^1-0}(\LS^{\on{restr}}_{\sH_e\ltimes \sN^-_e})^{\BG'_m}\to 
\IndCoh_{\LS^{\on{restr}}_{\sH_e}\times (\BA^1-0)}(\on{Fib}(Q_{\LS^{\on{restr}}_{\sH_e}}))^{\BG'_m}$$
from \eqref{e:loca odd}, and followed by the equivalence of Step 4 in \secref{sss:coeff e odd}. 

\medskip

This is the same as the composition of 
\begin{multline} \label{e:functor stratum odd bis}
\IndCoh_{0,e}((\LS^{\on{restr}}_\sG)^\wedge_{\LS^{\on{restr}}_{P_{e}}}) \hookrightarrow 
\IndCoh((\LS^{\on{restr}}_\sG)^\wedge_{\LS^{\on{restr}}_{P_{e}}}) \overset{\text{pullback}}\longrightarrow \\
\to \IndCoh\Bigl(((\LS^{\on{restr}}_{\sH_e\ltimes \sN^-_e})^\wedge_{\LS^{\on{restr}}_{\sH_e}}/\BG'_m\Bigr)
\overset{\text{pushforward}}\longrightarrow \IndCoh(\LS^{\on{restr}}_{\sH_e\ltimes \sN^-_e}/\BG'_m),
\end{multline} 
followed by Steps 2, 3 and 4 in \secref{sss:coeff e odd}. 

\sssec{}

We rewrite the composition of \eqref{e:functor stratum odd bis} with Step 2 from \secref{sss:coeff e odd} as the composition of 
\begin{multline} \label{e:functor stratum odd bis 1}  
\IndCoh_{0,e}((\LS^{\on{restr}}_\sG)^\wedge_{\LS^{\on{restr}}_{P_{e}}}) \hookrightarrow 
\IndCoh((\LS^{\on{restr}}_\sG)^\wedge_{\LS^{\on{restr}}_{P_{e}}}) \overset{\text{pullback}}\longrightarrow \\
\to \IndCoh\Bigl((\LS^{\on{restr}}_{\sH_e\ltimes \sN^-_e}/\BG'_m)^\wedge_{\LS^{\on{restr}}_{\sH_e}/\BG'_m}\Bigr)=
\IndCoh\Bigl(((\LS^{\on{restr}}_{\sH_e\ltimes \sN^-_e})^\wedge_{\LS^{\on{restr}}_{\sH_e}})/\BG'_m\Bigr) \overset{\text{pushforward}}\longrightarrow \\
\to \IndCoh\Bigl((\on{Fib}(Q_{\LS^{\on{restr}}_{\sH_e}})^\wedge_{\LS^{\on{restr}}_{\sH_e}})/\BG'_m\Bigr),
\end{multline}
followed by
$$\IndCoh\Bigl((\on{Fib}(Q_{\LS^{\on{restr}}_{\sH_e}})^\wedge_{\LS^{\on{restr}}_{\sH_e}})/\BG'_m\Bigr)
\overset{\text{pushforward}}\longrightarrow 
\IndCoh(\on{Fib}(Q_{\LS^{\on{restr}}_{\sH_e}})/\BG'_m).$$

\sssec{}

Note, however, that the functor \eqref{e:functor stratum odd bis 1} is isomorphic to the composition of the functor
$\on{coeff}_{\bO_e,\on{micro,prel}}^{\on{spec}}$ of \eqref{e:coeff e odd new prel} and the embedding
$$\IndCoh_{0,e}\Bigl((\on{Fib}(Q_{\LS^{\on{restr}}_{\sH_e}})^\wedge_{\LS^{\on{restr}}_{\sH_e}})/\BG'_m\Bigr)\hookrightarrow 
\IndCoh\Bigl((\on{Fib}(Q_{\LS^{\on{restr}}_{\sH_e}})^\wedge_{\LS^{\on{restr}}_{\sH_e}})/\BG'_m\Bigr).$$

\medskip

Thus, in order to prove point (b) of \thmref{t:two functors odd}, it remains to show that the composition
\begin{multline*}
\IndCoh_{0,e}\Bigl((\on{Fib}(Q_{\LS^{\on{restr}}_{\sH_e}})^\wedge_{\LS^{\on{restr}}_{\sH_e}})/\BG'_m\Bigr)\hookrightarrow 
\IndCoh\Bigl((\on{Fib}(Q_{\LS^{\on{restr}}_{\sH_e}})^\wedge_{\LS^{\on{restr}}_{\sH_e}})/\BG'_m\Bigr) \overset{\on{pushforward}}\longrightarrow \\
\to \IndCoh(\on{Fib}(Q_{\LS^{\on{restr}}_{\sH_e}})/\BG'_m) \overset{\text{Steps 3 and 4}}\longrightarrow \QCoh(\LS_{\sH_e})_{\CG_e}
\end{multline*}
is the same as (the equivalence) \eqref{e:Q gerbe equiv}.

\medskip

However, the latter identification of functors is built into the equivalence of Step 4 in \secref{sss:coeff e odd}, see \corref{c:mf formal mu 2}. 

\qed[\thmref{t:two functors odd}]

\section{The deformation of \texorpdfstring{$\Tr(-,\IndCoh_0(-))$}{Tr}: abstract setting} \label{s:def}

Our approach to the proof of Theorems \ref{t:coeff e Frob new}(b) and \ref{t:coeff e Frob odd new}(b) will consist of 
deforming the source category to a ``quasi-classical situation", i.e., one when instead of relative D-modules
we have quasi-coherent sheaves on the corresponding relative (co)tangent space.

\medskip

In this section we explain the general framework for such a deformation. The key result is \thmref{t:completeness},
which says that the passage to the special fiber does not lose information. 

\ssec{Deformation to the normal cone} \label{ss:def}

\sssec{} \label{sss:def}

Let $\CY\to \CZ$ be a map of prestacks locally almost of finite type. Recall (see \cite[Chapter 8, Sect. 2.4]{GaRo2}) that the prestack
$$\CZ^\wedge_\CY:=\CY_\dr\underset{\CZ_\dr}\times \CZ$$
fits into a family
\begin{equation} \label{e:def norm cone}
\CY\to (\CZ^\wedge_\CY)_{\hbar}\to \CZ\times \BA^1,
\end{equation}
such that:

\medskip

\begin{itemize}

\item The fiber of \eqref{e:def norm cone} over $1\in \BA^1$ is $\CZ^\wedge_\CY$;

\medskip

\item The fiber of \eqref{e:def norm cone} over $0\in \BA^1$ is $\on{Tot}(T(\CY/\CZ)[1])^\wedge_\CY$;

\medskip

\item The family \eqref{e:def norm cone} carries an action of $\BG_m$, where $\BG_m$ acts on $\BA^1$ by dilations.

\end{itemize} 

\sssec{} \label{sss:act Dmod}

Since the prestack $(\CZ^\wedge_\CY)_{\hbar}$ is locally almost of finite type, the category
$$\IndCoh((\CZ^\wedge_\CY)_{\hbar})$$
is well-defined. 

\medskip

It carries a natural action of $\QCoh((\CZ^\wedge_\CY)_{\hbar})$ and hence of 
$\Dmod((\CZ^\wedge_\CY)_{\hbar})$ via the forgetful functor
$$\oblv^l:\Dmod((\CZ^\wedge_\CY)_{\hbar})\to \QCoh((\CZ^\wedge_\CY)_{\hbar}).$$

Note, however, that the family $((\CZ^\wedge_\CY)_{\hbar})_\dr$ is constant with value $\CY_\dr\times \BA^1$. 
Hence,
$$\Dmod((\CZ^\wedge_\CY)_{\hbar})\simeq \Dmod(\CY)\otimes \Dmod(\BA^1).$$

In particular, $\IndCoh((\CZ^\wedge_\CY)_{\hbar})$ carries an action of $\Dmod(\CY)$, which is easily seen to
commute with the action of $\QCoh(\BA^1)$. 

\sssec{}

Let us be given a commutative diagram \eqref{e:YZ comm diag}. The above construction is functorial; in particular, the map
$$f:(\CZ_1)^\wedge_{\CY_1}\to (\CZ_2)^\wedge_{\CY_2}$$
extends to a map
$$f_{\hbar}:((\CZ_1)^\wedge_{\CY_1})_{\hbar}\to ((\CZ_2)^\wedge_{\CY_2})_{\hbar},$$
compatible with the actions of $\BG_m$.

\medskip

In particular, we have a pullback functor
\begin{equation} \label{e:pullback def}
f_{\hbar}^!:\IndCoh(((\CZ_2)^\wedge_{\CY_2})_{\hbar})\to \IndCoh(((\CZ_1)^\wedge_{\CY_1})_{\hbar}).
\end{equation} 

The functor $f_{\hbar}^!$ intertwines the action of $\Dmod(\CY_2)$ on the left-hand side with the action of
$\Dmod(\CY_1)$ on the right-hand side via the functor
$$\Dmod(\CY_2)\to \Dmod(\CY_1),$$
given by pullback. 

\sssec{}

For the rest of this section we will assume that $\CY$ and $\CZ$ are quasi-smooth formal schemes. 

\medskip

In this case $(\CZ^\wedge_\CY)_{\hbar}$ is an \emph{inf-scheme} (see \cite[Chapter 2, Sect. 3.1.1]{GaRo2} for what this means). 
It is \emph{quasi-smooth} in the sense that its tangent complex has Tor amplitude $[-1,1]$.  

\sssec{}

However, it is typically \emph{not} a formal scheme:

\medskip

For example, in the simplest case $\CY=\BA^1$ and $\CZ=\on{pt}$, the special fiber $(\CZ^\wedge_\CY)_0$ of
$(\CZ^\wedge_\CY)_{\hbar}$ is isomorphic to 
$$\BA^1\times \on{pt}/(\BG_a)^\wedge_0.$$

\medskip

In this paper we will not attempt to develop the theory of coherent singular support for objects of this type.
Instead, we will use more \emph{ad hoc} methods by having a particular monoidal category act on 
$\IndCoh((\CZ^\wedge_\CY)_{\hbar})$. 

\ssec{The acting agent}

\sssec{}

Suppose that $\CZ$ is realized as 
\begin{equation} \label{e:compl intersect}
\CZ\simeq \CZ'\underset{V}\times \{0\},
\end{equation} 
where $V$ is a finite-dimensional (classical) vector space and $\CZ'$ is a smooth formal scheme. 

\sssec{}

The existence of such a presentation (Zariski-locally on $\CZ$) was claimed in \cite[Corollary 2.1.6]{AG1}, which relies on 
{\it loc. cit.} Proposition 2.1.10. However, the proof of the latter contains an imprecision. We use this
occasion to correct it:

\medskip

In the notations of {\it loc. cit.}, consider the fiber sequence
$$0\to I\to \CO_{Z_2}\to \CO_{Z_1}\to 0.$$

We have a \emph{surjective} map of coherent sheaves on $^{\on{cl}}Z_1$:
$$H^0(I|_{^{\on{cl}}Z_1})\to \CN^*(Z_1/Z_2)|_{^{\on{cl}}Z_1},$$
see \cite[Chapter 1, Lemma 5.4.3(a)]{GaRo2}.

\medskip

Locally, choose a basis $\ol{f}_1,....,\ol{f}_m$ 
of sections $\CN^*(Z_1/Z_2)|_{^{\on{cl}}Z_1}$. Lift these elements to sections $f_1,...,f_m$ of $I$. 
We obtain a map $Z_2\to \BA^m$
such that the composition
$$Z_1\to Z_2\to \BA^m$$
maps to $0$. I.e., we obtain a map
$$Z_1\to Z_2\underset{\BA^m}\times \{0\}.$$

This map is a closed embedding, and induces an isomorphism on the restriction of cotangent bundles to $^{\on{cl}}Z_1$,
and hence is formally \'etale. Therefore, it is an isomorphism on a Zariski neighborhood of $Z_1$.

\qed\cite[Proposition 2.1.10]{AG1}

\sssec{} 

From \eqref{e:compl intersect} we obtain: 
$$(\CZ^\wedge_\CY)_{\hbar}\simeq ((\CZ')^\wedge_\CY)_{\hbar}\underset{(V^\wedge_\CY)_{\hbar}}\times \CY_\dr,$$
while
$$(V^\wedge_\CY)_{\hbar}\simeq (V^\wedge_0)_{\hbar}\times \CY_\dr.$$

Note now that we have a canonical isomorphism
$$(V^\wedge_0)_{\hbar}\simeq V^\wedge_0\times \BA^1,$$
where the $\BG_m$-action on the left-hand side from \secref{sss:def} corresponds to the diagonal action on the right-hand side.

\medskip

Thus, we obtain 
\begin{equation} \label{e:compl intersect def}
(\CZ^\wedge_\CY)_{\hbar}\simeq ((\CZ')^\wedge_\CY)_{\hbar}\underset{V}\times \{0\}. 
\end{equation}
where the $\BG_m$-action on the left-hand side from \secref{sss:def} is the diagonal
action on the right-hand side with respect to the action of $\BG_m$ on $V$ by dilations. 

\sssec{}  \label{sss:compl intersect def fib 1}

By construction, the fiber of \eqref{e:compl intersect def} at $1\in \BA^1$ is the identification 
$$\CZ^\wedge_\CY\simeq ((\CZ')^\wedge_\CY)\underset{\CZ'}\times \CZ\overset{\text{\eqref{e:compl intersect}}}\simeq
((\CZ')^\wedge_\CY)\underset{\CZ'}\times (\CZ'\underset{V}\times \{0\})\simeq 
((\CZ')^\wedge_\CY)\underset{V}\times \{0\}$$
obtained from \eqref{e:compl intersect} by completion along $\CY$.

\sssec{}  \label{sss:compl intersect def fib 0}

The special fiber (i.e., the fiber at $0\in \BA^1$) of \eqref{e:compl intersect def} is obtained by completion along $\CY$ from the identification
$$\on{Tot}(T(\CY/\CZ)[1])\simeq \on{Tot}(T(\CY/\CZ')[1])\underset{V}\times \{0\},$$
where the map $\on{Tot}(T(\CY/\CZ')[1]\to V$ is obtained from the fiber sequence
$$T(\CY/\CZ)\to T(\CY/\CZ'))\to T(\CZ/\CZ')\simeq V[-1].$$

\medskip

Note for example that when $\CY=\CZ$, the special fiber of \eqref{e:compl intersect def} is the identification
$$\CZ \simeq \on{Tot}(T(\CZ/\CZ')[1])\underset{V}\times \{0\}.$$

\sssec{} \label{sss:act on def}

From \eqref{e:compl intersect def} we obtain that $(\CZ^\wedge_\CY)_{\hbar}$ is acted on by the (derived) group-scheme 
$$\{0\}\underset{V}\times \{0\}=V[-1].$$

Hence, the category 
$$\IndCoh((\CZ^\wedge_\CY)_{\hbar})$$
carries an action of 
$$(\IndCoh(V[-1]),\star)\simeq \QCoh((V^*)^\Rightarrow,\otimes),$$
where $\star$ and $\otimes$ refer to the convolution and pointwise tensor product monoidal structures, respectively.

\medskip

It is easy to see that this action is compatible with the other pieces of structure as follows:

\medskip

\begin{itemize}

\item It is $\QCoh(\BA^1)$-linear;

\medskip

\item It commutes with action of $\Dmod(\CY)$ on $\IndCoh((\CZ^\wedge_\CY)_{\hbar})$ (see \secref{sss:act Dmod}); 

\medskip

\item It is compatible with the $\BG_m$-action on $\IndCoh((\CZ^\wedge_\CY)_{\hbar})$, where $\BG_m$ acts on 
$V^*$ by dilations.

\end{itemize} 

\bigskip

Thus, we can view $\IndCoh((\CZ^\wedge_\CY)_{\hbar})$ as acted on by 
\begin{equation} \label{e:acting agent coord}
\Dmod(\CY)\otimes \QCoh((V^*)^\Rightarrow),
\end{equation} 
in a way compatible with the actions of $\QCoh(\BA^1)$ and $\BG_m$. 

\sssec{}

Note that the presentation \eqref{e:compl intersect} gives rise to a closed embedding
$$\on{Sing}(\CZ)\hookrightarrow \CZ\times V^*,$$
and hence
\begin{equation} \label{e:Sing to V}
\on{Sing}(\CZ)\underset{\CZ}\times \CY\hookrightarrow \CY\times V^*.
\end{equation} 

In particular, we obtain a closed embedding 
\begin{equation} \label{e:Sing to V rel}
\on{Sing}(\CZ/\CY)\hookrightarrow \CY\times V^*.
\end{equation} 

\sssec{} \label{sss:fiber 1}

It follows from the construction of the action in \cite[Theorem 1.4.2]{AG2} that 
the action of \eqref{e:acting agent coord} on 
$$\IndCoh(\CZ^\wedge_\CY)_1=\IndCoh(\CZ^\wedge_\CY)$$ is compatible with the action of
$\Dmod((\on{Sing}(\CZ)\underset{\CZ}\times \CY)^\Rightarrow)$ from \secref{sss:rel cryst pre} as follows:

\medskip

The two induced actions of $\Dmod(\CY)\otimes \Dmod((V^*)^\Rightarrow)$ on $\IndCoh(\CZ^\wedge_\CY)$ 
coincide, where:

\medskip

\begin{itemize}

\item The first action comes from the symmetric monoidal functor
$$\Dmod(\CY)\otimes \Dmod((V^*)^\Rightarrow) \overset{\on{Id}\otimes \oblv^l}\longrightarrow 
\Dmod(\CY)\otimes \QCoh((V^*)^\Rightarrow);$$

\medskip 

\item The second action comes from the restriction functor
$$\Dmod(\CY)\otimes \Dmod((V^*)^\Rightarrow)\to \Dmod((\on{Sing}(\CZ)\underset{\CZ}\times \CY)^\Rightarrow).$$ 

\end{itemize} 

\sssec{}  \label{sss:fiber 0}

Let us now consider the special fiber $\IndCoh(\CZ^\wedge_\CY)_0$ of $\IndCoh(\CZ^\wedge_\CY)_{\hbar}$.   We identify
\begin{equation} \label{e:spec fib def}
\IndCoh(\CZ^\wedge_\CY)_0\simeq \Sym_{\CO_\CY}(T(\CY/\CZ))\mod(\IndCoh(\CY)).
\end{equation} 

From \secref{sss:compl intersect def fib 0}, we obtain that in terms of this identification, the action of \eqref{e:acting agent coord} on $\IndCoh(\CZ^\wedge_\CY)_0$
is given by:

\medskip

\begin{itemize}

\item The action of $\Dmod(\CY)$ on $\IndCoh(\CY)$ via $\oblv^l:\Dmod(\CY)\to \QCoh(\CY)$ and the natural action of 
$\QCoh(\CY)$ on $\IndCoh(\CY)$; 

\medskip

\item The homomorphism $\CO_{(V^*)^\Rightarrow}\to  \Sym_{\CO_\CY}(T(\CY/\CZ))$, induced by 
$$V[-2]\to T(\CZ)|_{\CY}[-1]\to T(\CY/\CZ).$$

\end{itemize}

\sssec{}

Finally, we note that along with the category $\IndCoh(\CZ^\wedge_\CY)_{\hbar}$ we can consider its full subcategory 
\begin{equation} \label{e:IndCoh 0 def norm cone}
\IndCoh_0(\CZ^\wedge_\CY)_{\hbar}:=\IndCoh((\CZ^\wedge_\CY)_{\hbar})\underset{\IndCoh(\CY\times \BA^1)}\times \QCoh(\CY\times \BA^1).
\end{equation}

This subcategory is preserved by the action of \eqref{e:acting agent coord}. 

\medskip

Note that at the level of special fibers we have
\begin{equation} \label{e:spec fib def 0}
\IndCoh_0(\CZ^\wedge_\CY)_0\simeq \Sym_{\CO_\CY}(T(\CY/\CZ))\mod(\QCoh(\CY)),
\end{equation} 
where the two sides are the corresponding full subcategories of the two sides of \eqref{e:spec fib def}.

\medskip

Note also that we can identify the right-hand side of \eqref{e:spec fib def 0} with
$$\QCoh(\Sing(\CZ/\CY)^\Rightarrow),$$
see \secref{sss:Sing sch}. 

\medskip

In terms of this identification, the action of \eqref{e:acting agent coord} on $\IndCoh_0(\CZ^\wedge_\CY)_0$ is given via
\begin{multline*} 
\Dmod(\CY)\otimes \QCoh((V^*)^\Rightarrow) \overset{\oblv^l\otimes \on{Id}}\longrightarrow
\QCoh(\CY)\otimes \QCoh((V^*)^\Rightarrow) \simeq \\
\simeq \QCoh((\CY\times V^*)^\Rightarrow)\overset{\on{restriction}}\to
\QCoh(\Sing(\CZ/\CY)^\Rightarrow).
\end{multline*} 

\ssec{Restricting the singular support}

\sssec{}

Given the action of \eqref{e:acting agent coord} on $\IndCoh(\CZ^\wedge_\CY)_{\hbar}$, it makes sense to say that a collection of
objects is (set-theoretically) supported on a conical closed subset
$$\CV\subset \CY\times V^*.$$

We claim:

\begin{lem} \label{l:supp in Sing} \hfill 

\smallskip 

\noindent{\em(a)} 
The category $\IndCoh(\CZ^\wedge_\CY)_{\hbar}$ is supported on the image of
\eqref{e:Sing to V}.

\smallskip 

\noindent{\em(b)} 
The category $\IndCoh_0(\CZ^\wedge_\CY)_{\hbar}$ is supported on the image of
\eqref{e:Sing to V rel}.

\end{lem}

\begin{proof}

It suffices to prove this statement separately for
$$\IndCoh(\CZ^\wedge_\CY)_{\BA^1-0} \text{ and } \IndCoh(\CZ^\wedge_\CY)_0$$
and 
$$\IndCoh_0(\CZ^\wedge_\CY)_{\BA^1-0} \text{ and } \IndCoh_0(\CZ^\wedge_\CY)_0,$$
respectively.

\medskip

The first case follows from \secref{sss:fiber 1} and the second case from \secref{sss:fiber 0}.

\end{proof} 

\medskip

In what follows we will focus on the case of  $\IndCoh_0(\CZ^\wedge_\CY)_{\hbar}$, since this is what we need
for our applications. The discussion can be adapted to $\IndCoh(\CZ^\wedge_\CY)_{\hbar}$, mutatis mutandis.

\sssec{} \label{sss:closed in Sing}

Let $\CV\subset \on{Sing}(\CZ/\CY)$ be a closed conical subset, and let $\CU$ be its (open) complement. 
Let 
$$\IndCoh_{0,\CV}(\CZ^\wedge_\CY)_{\hbar} \subset \IndCoh_0(\CZ^\wedge_\CY)_{\hbar}$$
be the category obtained by restricting support. 

\medskip

Denote
$$\IndCoh_{0,\CU}(\CZ^\wedge_\CY)_{\hbar}:=(\IndCoh_{0,\CV}(\CZ^\wedge_\CY)_{\hbar})^\perp,$$
its right orthogonal. 

\sssec{}

We obtain a localization sequence
\begin{equation} \label{e:loc U V hbar}
\IndCoh_{0,\CV}(\CZ^\wedge_\CY)_{\hbar} \rightleftarrows \IndCoh_0(\CZ^\wedge_\CY)_{\hbar} \rightleftarrows \IndCoh_{0,\CU}(\CZ^\wedge_\CY)_{\hbar}
\end{equation}
as categories acted on by \eqref{e:acting agent coord}. 

\sssec{} \label{sss:loc seq fib 1}

Note that by \secref{sss:fiber 1}, the fiber of \eqref{e:loc U V hbar} at $1\in \BA^1$ identifies with the localization sequence 
\begin{equation} \label{e:loc U V}
\IndCoh_{0,\CV}(\CZ^\wedge_\CY) \rightleftarrows \IndCoh_0(\CZ^\wedge_\CY) \rightleftarrows \IndCoh_{0,\CU}(\CZ^\wedge_\CY),
\end{equation}
obtained from the action of $\Dmod(\on{Sing}(\CZ/\CY)^\Rightarrow)$ on $\IndCoh_0(\CZ^\wedge_\CY)$, see
\eqref{e:restr Sing supp gen}.

\sssec{} \label{sss:loc seq fib 0}

At the level of special fibers, the localization sequence \eqref{e:loc U V hbar} identifies
\begin{equation} \label{e:loc U V 0} 
\QCoh(\on{Sing}(\CZ/\CY)^\Rightarrow)_\CV \rightleftarrows \QCoh(\on{Sing}(\CZ/\CY)^\Rightarrow)  \rightleftarrows \QCoh(\CU^\Rightarrow).
\end{equation} 

\sssec{}

The construction of the localization sequence \eqref{e:loc U V hbar} used the presentation \eqref{e:compl intersect}. However,
it is easy to see that it is in fact independent of such a presentation:

\medskip

Given two such presentations  
$$\CZ\simeq \CZ'_1\underset{V_1}\times \{0\} \text{ and } \CZ\simeq \CZ'_2\underset{V_2}\times \{0\},$$
Zariski-locally on $\CZ$, we can find a third one 
$$\CZ\simeq \CZ'\underset{V}\times \{0\}$$
so that there exist cartesian squares
$$
\CD
\CZ'_1 @>>> \CZ' @<<< \CZ'_2 \\
@VVV @VVV @VVV \\
V_1 @>>> V @<<< V_2.
\endCD
$$

In particular, the localization sequence \eqref{e:loc U V hbar} is defined for any quasi-smooth formal scheme $\CZ$
(i.e., we do not need a global presentation \eqref{e:compl intersect}). 

\sssec{} \label{sss:funct def pullback}

Let us be given a commutative diagram \eqref{e:YZ comm diag}. Consider the corresponding diagram
$$
\CD
\Sing(\CZ_2/\CY_2)\underset{\CY_2}\times \CY_1 @>{df^*}>> \Sing(\CZ_1/\CY_1) \\
@VV{\on{id}\times f_\CY}V \\
\Sing(\CZ_2/\CY_2). 
\endCD
$$

Let 
$$\CV_i\subset  \Sing(\CZ_i/\CY_i) \supset \CU_i$$
be as above.

\medskip

We claim that:

\medskip

\begin{itemize}

\item If $(\on{id}\times f_\CY)^{-1}(\CV_2)\subset (df^*)^{-1}(\CV_1)$, then the functor \eqref{e:pullback def} sends
$$\IndCoh_{0,\CV_2}((\CZ_2)^\wedge_{\CY_2})_{\hbar}\to \IndCoh_{0,\CV_1}((\CZ_1)^\wedge_{\CY_1})_{\hbar};$$

\medskip

\item If $(\on{id}\times f_\CY)^{-1}(\CU_2)\subset (df^*)^{-1}(\CU_1)$, then the functor \eqref{e:pullback def} sends
$$\IndCoh_{0,\CU_2}((\CZ_2)^\wedge_{\CY_2})_{\hbar}\to \IndCoh_{0,\CU_1}((\CZ_1)^\wedge_{\CY_1})_{\hbar}.$$

\end{itemize}

\medskip

Indeed, this follows from the fact that locally with respect to $\CZ_1$, we realize $f_\CZ$ as
$$\CZ'_1\underset{V_1}\times \{0\}\to \CZ'_2\underset{V_2}\times \{0\}$$
for a commutative square
\begin{equation} \label{e:funct pres}
\CD
\CZ'_1 @>>> V_1 \\
@V{f'_\CZ}VV @VV{f_V}V \\
\CZ'_2 @>>> V_2,
\endCD
\end{equation} 
where $f'_{\CZ}$ is smooth and $f_V$ is a linear map. The diagram \eqref{e:funct pres} leads to a compatibility
of the corresponding actions as in \secref{sss:funct compl pullback}. 

\sssec{}  \label{sss:funct def pushforward}

Assume now that in the above situation, the map $f_\CY:\CY_1\to \CY_2$ is an isomorphism.
Denote $\CY_1=\CY=\CY_2$. Consider the resulting functor 
\begin{equation} \label{e:hbar pushforward}
(f_{\hbar})^\IndCoh_*:\IndCoh_{0}((\CZ_1)^\wedge_{\CY})_{\hbar}\to \IndCoh_{0}((\CZ_2)^\wedge_{\CY})_{\hbar}.
\end{equation} 

\medskip

Consider the map
$$\Sing(\CZ_2/\CY)\overset{df^*}\to \Sing(\CZ_1/\CY).$$

\medskip

We claim that:

\medskip

\begin{itemize}

\item If $(df^*)^{-1}(\CV_1)\subset \CV_2$, then the functor \eqref{e:hbar pushforward} sends
$$\IndCoh_{0,\CV_1}((\CZ_1)^\wedge_\CY)_{\hbar}\to \IndCoh_{0,\CV_2}((\CZ_2)^\wedge_{\CY})_{\hbar};$$

\medskip

\item If $(df^*)^{-1}(\CU_1)\subset \CU_2$, then the functor \eqref{e:hbar pushforward} sends
$$\IndCoh_{0,\CU_1}((\CZ_1)^\wedge_\CY)_{\hbar}\to \IndCoh_{0,\CU_2}((\CZ_2)^\wedge_{\CY})_{\hbar}.$$

\end{itemize}

\medskip

Indeed, this is obtained by the same mechanism as in \secref{sss:funct def pullback} above.

\ssec{The completeness property} \label{ss:compl}

\sssec{} 

Let $\phi$ be an endomorphism of $\CY\to \CZ$; consider $\phi^!$ as an endofunctor of $\IndCoh_0(\CZ^\wedge_\CY)$. 
The endomorphism $\phi$ canonically extends to \eqref{e:def norm cone}, and $\phi^!$ extends to an endofunctor of
$\IndCoh_0(\CZ^\wedge_\CY)_{\hbar}$. 

\medskip

In addition, $\phi$ gives rise to a correspondence
\begin{equation} \label{e:corr Sing}
\CD
\on{Sing}(\CZ/\CY)_\phi:=\on{Sing}(\CZ/\CY)\underset{\CY,\phi}\times \CY @>{d\phi^*}>>  \on{Sing}(\CZ/\CY), \\
@V{\text{projection}}VV \\
\on{Sing}(\CZ/\CY).
\endCD
\end{equation}

For future use denote
$$\on{Sing}(\CZ/\CY)^\phi:=\on{Sing}(\CZ/\CY)\underset{\on{diag},\on{Sing}(\CZ/\CY)\times \on{Sing}(\CZ/\CY)}\times \on{Sing}(\CZ/\CY)_\phi.$$

\sssec{}

Let $\CV$ be as in \secref{sss:closed in Sing} and suppose that it is $\phi$-invariant in the sense that the preimages of $\CV$ in
$\on{Sing}(\CZ/\CY)_\phi$ under the two maps in \eqref{e:corr Sing} coincide. 

\medskip

In this case the endomorphism $\phi^!$ preserves the localization sequence \eqref{e:loc U V hbar}, see \secref{sss:funct def pullback}. 

\sssec{}

Consider the object
\begin{equation} \label{e:Tr phi}
\Tr(\phi^!,\IndCoh_{0,\CU}(\CZ^\wedge_\CY))\in \Vect.
\end{equation} 

The existence of $\IndCoh_{0,\CU}(\CZ^\wedge_\CY)_{\hbar}$ allows us also to consider the object
\begin{equation} \label{e:Tr phi h}
\Tr(\phi^!,\IndCoh_{0,\CU}(\CZ^\wedge_\CY))_{\hbar}\in \QCoh(\BA^1),
\end{equation} 
where the latter trace is taken in the 2-category 
$\QCoh(\BA^1)\mmod$.  

\medskip

The object \eqref{e:Tr phi h} is equipped with a structure of $\BG_m$-equivariance.

\sssec{} \label{sss:ass gr U}

Recall the identification\footnote{In the formula below $\Vect^{\on{Filtr}}:=\on{Funct}(\BZ,\Vect)$, where $\BZ$ is viewed as a category 
with the arrows $i\to i+1$.} 
$$\QCoh(\BA^1)^{\BG_m}\simeq \Vect^{\on{Filtr}}.$$

Thus, we obtain that we can regard \eqref{e:Tr phi h} as an object 
\begin{equation} \label{e:Tr phi filtr}
\Tr(\phi^!,\IndCoh_{0,\CU}(\CZ^\wedge_\CY))_{\hbar}\in \Vect^{\on{Filtr}},
\end{equation} 
such that:

\medskip

\begin{itemize}

\item The object of $\Vect$ underlying \eqref{e:Tr phi filtr} is \eqref{e:Tr phi};

\medskip

\item The associated graded 
$\Tr(\phi^!,\IndCoh_{0,\CU}(\CZ^\wedge_\CY))_0$ of \eqref{e:Tr phi filtr} identifies with 
$\Gamma(\CU^\phi,\CO_{\CU^\phi})^\Rightarrow$, where
$$\CU^\phi:=\on{Sing}(\CZ/\CY)^\phi\underset{\on{Sing}(\CZ/\CY)\times \on{Sing}(\CZ/\CY)}\times (\CU\times \CU).$$

\end{itemize}

\sssec{} \label{sss:compl filtr}

Recall that an object 
$$\{i\mapsto \on{Fil}_i(W)\}\in \Vect^{\on{Filtr}}, \quad W:= \underset{i\in \BZ}{\on{colim}}\, \on{Fil}_i(W)$$
is said to be \emph{complete} if the map
$$W\to \underset{i\in \BZ^{\geq 0}}{\on{lim}}\, \on{coFib}(\on{Fil}_{-i}(W)\to W)$$
is an isomorphism. 

\medskip

This is equivalent to the condition that
$$\underset{i\in \BZ^{\geq 0}}{\on{lim}}\, \on{Fil}_{-i}(W)=0.$$

\medskip

Note that the above condition is trivially satisfied if $W\in \Vect^{\on{Filtr},\geq -n}$ for some $n$.

\sssec{}

We now state the main result of this section: 

\begin{thm} \label{t:completeness} 
Assume that $\CZ$ admits a presentation \eqref{e:compl intersect} compatible with the action of $\phi$. 
Then the object \eqref{e:Tr phi filtr} is complete.
\end{thm} 

\begin{rem}
We suspect that the assertion of \thmref{t:completeness} holds without the additional assumption of the
existence of a $\phi$-compatible presentation \eqref{e:compl intersect}. 
\end{rem} 

\sssec{}

Let now $\CV\subset  \on{Sing}(\CZ/\CY)$ be a $\BG_m$-equivariant \emph{locally} closed subset. As in \secref{sss:closed in Sing}, we can 
associate to it the subcategory
$$\IndCoh_{0,\CV}(\CZ^\wedge_\CY)_{\hbar}.$$

Namely, $\IndCoh_{0,\CV}(\CZ^\wedge_\CY)_{\hbar}$ is a localization of $\IndCoh_0(\CZ^\wedge_\CY)_{\ol\CV,\hbar}$,
where $\ol\CV$ is a closure of $\CV$.

\medskip

Assume that $\CV$ is $\phi$-invariant. In this case, we can consider the object
$$\Tr(\phi^!,\IndCoh_{0,\CV}(\CZ^\wedge_\CY))_{\hbar}\in \QCoh(\BA^1)$$
that is $\BG_m$-equivariant, i.e., we can regard it as an object 
\begin{equation} \label{e:Tr phi filtr loc closed}
\Tr(\phi^!,\IndCoh_{0,\CV}(\CZ^\wedge_\CY))_{\hbar}\in \Vect^{\on{Filtr}}
\end{equation} 

\sssec{}

As a formal consequence of \thmref{t:completeness} we obtain:

\begin{cor} \label{c:completeness} 
Under the assumptions of \thmref{t:completeness}, the object \eqref{e:Tr phi filtr loc closed}
is complete.
\end{cor} 

\begin{proof}
Follows from the fiber sequence
$$\Tr(\phi^!,\IndCoh_{0,\CV}(\CZ^\wedge_\CY))_{\hbar}\to
\Tr(\phi^!,\IndCoh_0(\CZ^\wedge_\CY)_{\CU_1})_{\hbar}\to \Tr(\phi^!,\IndCoh_0(\CZ^\wedge_\CY)_{\CU_2})_{\hbar},$$
induced by the localization sequence 
$$\IndCoh_{0,\CV}(\CZ^\wedge_\CY)_{\hbar} \rightleftarrows \IndCoh_0(\CZ^\wedge_\CY)_{\CU_1\hbar} \rightleftarrows \IndCoh_0(\CZ^\wedge_\CY)_{\CU_2,\hbar},$$
where $\CU_2\subset \CU_1$ are two opens (assumed $\phi$- and $\BG_m$-invariant) such that $\CU_1-\CU_2=\CV$. 
\end{proof}

\ssec{Proof of \thmref{t:completeness}, beginning} \label{ss:Tr enh begin}

%\sssec{} \label{sss:Tr enh begin}
%
%Note that all categories involved are linear with respect to $\QCoh(\CZ)$. The corresponding traces can be computed
%by taking the enhanced trace with respect to $\QCoh(\CZ)$, and then passing to global sections along $\CZ^\phi$
%(see \cite[Sect. 3.7]{GKRV}).
%
%\medskip
%
%The latter can computed as the totalization of the cosimplicial object corresponding to the cover of $\CZ$
%by a (formal) scheme as in the statement of the theorem.
%
%\medskip
%
%This allows us to assume that $\CZ$ (and hence $\CY$) is a (formal) scheme. Moreover, we can assume that $\CZ$
%can be written as 
%\begin{equation} \label{e:compl intersect}
%\CZ\simeq \CZ'\underset{V}\times \on{pt},
%\end{equation} 
%where $V$ is a finite-dimensional (classical) vector space and $\CZ'$ is smooth. 

\sssec{}

Since \eqref{e:compl intersect} is compatible with $\phi$, pullback defines a (symmetric) monoidal
functor
$$\phi^!\otimes \phi^*:\Dmod(\CY)\otimes \QCoh((V^*)^\Rightarrow)\to \Dmod(\CY)\otimes \QCoh((V^*)^\Rightarrow).$$

Restriction along $\phi^!\otimes \phi^*$ gives rise to an endofunctor
$$\Phi:\left(\Dmod(\CY)\otimes \QCoh((V^*)^\Rightarrow)\right)\mmod\to \left(\Dmod(\CY)\otimes \QCoh((V^*)^\Rightarrow)\right)\mmod.$$

\medskip

Moreover, the endofunctor $\phi^!$ of $\IndCoh_0(\CZ^\wedge_\CY)_{\hbar}$ is compatible with the action of \eqref{e:acting agent coord}
in the sense that it extends to a map
$$\phi^{!,\on{enh}}:\IndCoh_0(\CZ^\wedge_\CY)_{\hbar}\to \Phi(\IndCoh_0(\CZ^\wedge_\CY)_{\hbar}).$$

This map restricts to a map
$$\phi^{!,\on{enh}}:\IndCoh_{0,\CU}(\CZ^\wedge_\CY)_{\hbar}\to \Phi(\IndCoh_{0,\CU}(\CZ^\wedge_\CY)_{\hbar}).$$

\sssec{}

Following \cite[Sect. 3.8]{GKRV}, we can consider the objects\footnote{In the formula below, the subscript $\hbar$ outside the parenthesis is meant to emphasize
that we are considering the trace in the world of $\QCoh(\BA^1)$-linear categories.} 
\begin{equation} \label{e:Tr enh obj}
\Tr^{\on{enh}}(\phi^{!,\on{enh}},\IndCoh_0(\CZ^\wedge_\CY))_{\hbar} \text{ and }
\Tr^{\on{enh}}(\phi^{!,\on{enh}},\IndCoh_{0,\CU}(\CZ^\wedge_\CY))_{\hbar}
\end{equation} 
in 
$$\on{HH}_\bullet\left(\Dmod(\CY)\otimes \QCoh((V^*)^\Rightarrow,\Phi)\right) \otimes \QCoh(\BA^1),$$
where we identify
$$\on{HH}_\bullet\left(\Dmod(\CY)\otimes \QCoh((V^*)^\Rightarrow,\Phi)\right)\simeq \Dmod(\CY^\phi)\otimes \QCoh(((V^*)^\phi)^\Rightarrow).$$

In terms of this identification, the objects \eqref{e:Tr enh obj} are set-theoretically supported on the image of the closed embedding
\begin{equation} \label{e:Sing to V phi}
\on{Sing}(\CZ/\CY)^\phi\hookrightarrow (\CY\times V^*)^\phi,
\end{equation} 
induced by \eqref{e:Sing to V}. 

\sssec{}

We claim:

\begin{lem} \label{l:Tr enh express} \hfill

\smallskip

\noindent{\em(a)} The object $\Tr^{\on{enh}}(\phi^{!,\on{enh}},\IndCoh_{0,\CU}(\CZ^\wedge_\CY))_{\hbar}$ is obtained from
$\Tr^{\on{enh}}(\phi^{!,\on{enh}},\IndCoh_0(\CZ^\wedge_\CY))_{\hbar}$ by applying pull-push along $\CU^\phi\hookrightarrow \on{Sing}(\CZ/\CY)^\phi$. 

\smallskip

\noindent{\em(b)} The object $\Tr(\phi^!,\IndCoh_{0,\CU}(\CZ^\wedge_\CY))_{\hbar}$ is obtained from 
$\Tr^{\on{enh}}(\phi^{!,\on{enh}},\IndCoh_{0,\CU}(\CZ^\wedge_\CY))_{\hbar}$ by applying the functor
$$\on{C}^\cdot_\dr(\CY^\phi,-)\otimes \Gamma(((V^*)^\phi)^\Rightarrow,-):
\Dmod(\CY^\phi)\otimes \QCoh(((V^*)^\phi)^\Rightarrow)\to \Vect.$$

\end{lem} 

Point (a) of the lemma is a particular case of \cite[Theorem 3.10.6]{GKRV}. Point (b) will be proved in \secref{ss:Tr enh dR 1}. 

\sssec{}

We claim:

\begin{prop} \label{p:Tr enh fib 0}
The special fiber 
\begin{multline*}
\Tr^{\on{enh}}(\phi^{!,\on{enh}},\IndCoh_0(\CZ^\wedge_\CY))_0\in 
\on{HH}_\bullet\left(\Dmod(\CY)\otimes \QCoh((V^*)^\Rightarrow,\phi)\right) \simeq \\
\simeq \Dmod(\CY^\phi)\otimes \QCoh(((V^*)^\phi)^\Rightarrow)
\end{multline*}
identifies with
$$((\oblv^l)^\vee\otimes \on{id})(\CO_{(\on{Sing}(\CZ/\CY)^\phi)^\Rightarrow}),$$
where:

\medskip

\begin{itemize}

\item $(\oblv^l)^\vee$ is the functor $\QCoh(\CY)\to \Dmod(\CY)$ dual to the forgetful functor $\oblv^l$;

\medskip

\item We view $\CO_{(\on{Sing}(\CZ/\CY)^\phi)^\Rightarrow}$ as an object of $\QCoh(\CY^\phi)\otimes  \QCoh(((V^*)^\phi)^\Rightarrow)$
via the closed embedding \eqref{e:Sing to V phi}. 

\end{itemize}

\end{prop}

The proposition will be proved in \secref{ss:Tr enh dR 2}. 

\begin{rem}

In the statement of \propref{p:Tr enh fib 0} we have used the functor $(\oblv^l)^\vee$ dual to $\oblv^l$ with respect to the canonical self-dualities
$$\Dmod(\CY)^\vee \simeq \Dmod(\CY) \text{ and } \QCoh(\CY)^\vee \simeq \QCoh(\CY),$$
see \secref{sss:duality QCoh formal} for the latter when $\CY$ is a formal scheme.

\medskip

When $\CY$ is an eventually coconnective (formal) scheme, the functor $(\oblv^l)^\vee$ identifies with the left adjoint
$$\ind^l:\QCoh(\CY)\to \Dmod(\CY).$$

When $\CY$ is scheme that is not eventually coconnective, the functor $(\oblv^l)^\vee$ is the ind-extension 
of the functor
\begin{equation} \label{e:oblv dual}
\on{Perf}(\CY)\simeq \QCoh(\CY)^c\to \Dmod(\CY)
\end{equation}
described as follows:

\medskip

For an integer $n$, let $^{\leq n}\!\CY$ denote the $n$-coconnective truncation of $\CY$. Then for $\CM\in \on{Perf}(\CY)$,
$$(\oblv^l)^\vee(\CM)=\underset{n}{\on{lim}}\, \ind^l_{^{\leq n}\!\CY}(\CM|_{^{\leq n}\!\CY}).$$

Note that the inverse family appearing above stabilizes at the truncated level $\geq -m$ for any $m$. 

\end{rem}

\ssec{Proof of \thmref{t:completeness}, continuation} \label{ss:Tr enh continue}

\sssec{}

We now note the following additional feature of the object $\Tr^{\on{enh}}(\phi^!,\IndCoh_0(\CZ^\wedge_\CY))_{\hbar}$. 
A priori, by construction, it lifts to an object of 
\begin{multline*} 
\left(\Dmod(\CY^\phi)\otimes \QCoh(((V^*)^\phi)^\Rightarrow)\otimes \QCoh(\BA^1)\right)^{\BG_m}\simeq \\
\simeq \Dmod(\CY^\phi) \otimes \left(\QCoh(((V^*)^\phi)^\Rightarrow)\otimes \QCoh(\BA^1)\right)^{\BG_m}.
\end{multline*} 

Note, however, that the action of $\BG_m$ on 
\begin{equation} \label{e:Dmod times A1}
\QCoh(((V^*)^\phi)^\Rightarrow)
\end{equation} 
naturally extends to an action of the monoid $\BA^1$.%, which covers the natural action of $\BA^1$ on itself by multiplication.

\sssec{}

Let $\bC$ be a category equipped with an action of $\BA^1$.  Recall (see \cite[Chapter 8, Sect. 1.1]{GaRo2}) that in this case, it makes sense to ask that
an object
$$\bc\in (\bC\otimes \QCoh(\BA^1))^{\BG_m}$$
be left-lax or right-lax $\BA^1$-equivariant.

\medskip

In particular, a left-lax equivariant structure on $\bc$ gives rise to a map
$$\on{co-act}(\bc)\to \bc\otimes \CO_{\BA^1}$$
in $\bC\otimes \QCoh(\BA^1)\otimes \QCoh(\BA^1)$, where $\on{co-act}$ is the functor
$$\bC\otimes \QCoh(\BA^1)\overset{\on{co-act}_\bC\otimes \on{mult}^*}\longrightarrow 
(\bC\otimes \QCoh(\BA^1))\otimes (\QCoh(\BA^1)\otimes \QCoh(\BA^1))\to  \bC\otimes \QCoh(\BA^1)\otimes \QCoh(\BA^1),$$
where:

\medskip

\begin{itemize}

\item $\on{co-act}_\bC$ denotes the functor $\bC\to \bC\otimes \QCoh(\BA^1)$ that encodes the action of $\BA^1$ on $\bC$;

\medskip

\item The second arrow is the functor of tensor product along the 2nd and 4th factors.

\end{itemize} 

\medskip

Denote by
$$(\bC\otimes \QCoh(\BA^1))^{\on{left-}\!\BA^1}\subset (\bC\otimes \QCoh(\BA^1))^{\BG_m}$$
the (full) subcategory of left-lax $\BA^1$-equivariant objects.

\sssec{} \label{sss:A mod}

For example, let $\bC=A\mod$, where $A$ is a non-negatively graded algebra. Then the category 
$$(A\mod\otimes \QCoh(\BA^1))^{\BG_m}\simeq (A[t]\mod)^{\on{gr}},$$
consists of pairs 
\begin{equation} \label{e:filtered A mod}
(M,t),\,\,M\simeq \underset{i}\oplus\, M_i \in A\mod^{\on{gr}},\,\, t:M\to M(1),
\end{equation} 
where
$$M(1)\in A\mod^{\on{gr}},\,\, M(1)_i=M_{i+1}.$$

\medskip

Under this identification, we have:

\medskip

\begin{itemize}

\item 
The forgetful functor 
$$(A\mod\otimes \QCoh(\BA^1))^{\BG_m}\to A\mod\otimes \QCoh(\BA^1)
\overset{\on{Id}\otimes \text{fiber at 1}}\longrightarrow A\mod$$
sends 
$$
(M,t)\mapsto \on{coFib}(M\overset{\on{id}-t}\to M),$$
which we can also identify with
$$\underset{i}{\on{colim}}\, M_i,$$
where:

\begin{itemize}

\item The transition maps are given by $t$;

\item The colimit carries a natural $A$-module structure.

\end{itemize} 

\medskip

\item
The forgetful functor
$$(A\mod\otimes \QCoh(\BA^1))^{\BG_m}\to \QCoh(\BA^1)^{\BG_m}\simeq \Vect^{\on{Filtr}}$$
sends 
$$(M,t)\mapsto (\{M_i\},\, M_i\overset{t}\to M_{i+1}).$$

\medskip

\item 
The functor of fiber at $0\in \BA^1$ 
$$(A\mod\otimes \QCoh(\BA^1))^{\BG_m} \to A\mod^{\BG_m}=A\mod^{\on{gr}}$$
sends 
$$(M,t)\mapsto \on{coFib}(M\overset{t}\to M)=:\on{gr}(M)\simeq \underset{i}\oplus\,  \on{coFib}(M_{i-1}\overset{t}\to M_i),$$
with its natural structure of graded $A$-module; 

\medskip

\item 
The full subcategory
$$(A\mod\otimes \QCoh(\BA^1))^{\on{left-}\!\BA^1}\subset (A\mod\otimes \QCoh(\BA^1))^{\BG_m}$$
corresponds to pairs $(M,t)$ with $M$ non-negatively graded. 

\end{itemize} 

\sssec{}

We will prove:

\begin{prop} \label{p:non-neg graded}
The object 
$$\Tr^{\on{enh}}(\phi^{!,\on{enh}},\IndCoh_0(\CZ^\wedge_\CY))_{\hbar}\in 
 \Dmod(\CY^\phi) \otimes \left(\QCoh(((V^*)^\phi)^\Rightarrow)\otimes \QCoh(\BA^1)\right)^{\BG_m}$$
belongs to
\begin{multline*}
\Dmod(\CY^\phi) \otimes \left(\QCoh(((V^*)^\phi)^\Rightarrow)\otimes \QCoh(\BA^1)\right)^{\on{left-}\!\BA^1}\subset \\
\subset \Dmod(\CY^\phi) \otimes \left(\QCoh(((V^*)^\phi)^\Rightarrow)\otimes \QCoh(\BA^1)\right)^{\BG_m}.
\end{multline*}
\end{prop}

The proposition will be proved in \secref{ss:pz grad}. We proceed with the proof of \thmref{t:completeness}. 

\ssec{Where does completeness come from?}

In this subsection we will introduce a general paradigm that guarantees completeness of (not necessarily positively) filtered
vector spaces.

\sssec{}

We start with the following observation:

\medskip

Let $W$ be as in \secref{sss:compl filtr}. Suppose that the following condition holds: 

\medskip 

For every $m$ there exists an index $i$ such that for all $i'\geq i$, we have
$$\on{Fil}_{-i'}(W)\in \Vect^{< m}.$$

(Equivalently, for every $m$, the induced filtration on $\tau^{\geq m}(W)$ is \emph{positive up to a shift}, i.e., 
$\on{Fil}_{-n}(\tau^{\geq m}(W))=0$ for $n\gg 0$.)  

\begin{lem} \label{l:trunc compl}
Under the above circumstances, $W$ is complete.
\end{lem}

\begin{proof} 
Follows from the left-completeness of the t-structure on $\Vect$ combined with the fact that the functor
$$\on{lim}:\on{Funct}(\BZ^{\leq 0},\Vect)\to \Vect$$
has cohomological amplitude $1$. 
\end{proof}

Ultimately, we will deduce \thmref{t:completeness} by showing that it fits into the paradigm 
of \lemref{l:trunc compl}.

\sssec{} \label{sss:int k}

Let $A$ be a non-negatively graded algebra. 
%Let us assume that $A$ satisfies the following ``cohomological growth" condition
%for some $k\in \BZ^{>0}$:
%
%\begin{itemize}
%
%\item $A_i$ lives in cohomological degrees $\leq i\cdot k+\on{const}$.
%
%\end{itemize}
%
%\sssec{}
Let $f$ be a point of $A_n[n\cdot k]$ for some $n$ and $k>0$. For 
$$M\in (A\mod\otimes \QCoh(\BA^1))^{\BG_m}\simeq (A[t]\mod)^{\on{gr}},$$
we define an object
\begin{equation} \label{e:localization}
M_f\in \Vect^{\on{Filtr}}
\end{equation} 
as follows 
$$\on{Fil}_i(M_f):=\underset{j}{\on{colim}}\, M_{i+j\cdot n}[j\cdot k\cdot n],$$
where in the formation of the colimit, the transition maps are given by the action of $f$ (the notation $M_?$ is as in \eqref{e:filtered A mod})\footnote{Note that
the maps $\on{Fil}_i(M_f)\to \on{Fil}_{i+1}(M_f)$ are given by the action of $t$.}.

\medskip

Note that the object of $\Vect$ underlying $M_f$ identifies with 
$$\underset{j}{\on{colim}}\, M[j\cdot k\cdot n],$$
where the transition maps are given by the action of $f$.

\sssec{}

We claim:

\begin{prop} \label{p:guru's completeness}
Let 
$$M\in (A\mod\otimes \QCoh(\BA^1))^{\on{left-}\!\BA^1}\simeq (A[t]\mod)^{\on{gr},\geq 0}$$ 
satisfy the following ``cohomological growth" condition
with respect to the above integer $k$:

\begin{itemize}

\item There exists an integer $C$ such that $\on{gr}_i(M)$ lives in cohomological degrees $\leq i\cdot k+C$.

\end{itemize}

\medskip

Then the object \eqref{e:localization}
is complete.

\end{prop}

\sssec{Proof of \propref{p:guru's completeness}} 

We will show that the conditions of \lemref{l:trunc compl} hold for $M_f$. I.e., we will show that for every $m$, there exists $i$ such that for
all $i'\geq i$,
$$\underset{j}{\on{colim}}\, M_{-i'+j\cdot n}[j\cdot k\cdot n]\in \Vect^{< m}.$$

We will show that for $i\gg 0$ and every $i'\geq i$ and $j\gg 0$ (in fact, for any $j$) we have
$$M_{-i'+j\cdot n}[j\cdot k\cdot n]\in \Vect^{< m}.$$

In other words, we will show that for a given $m$ and $i\gg 0$, 
\begin{equation} \label{e:ijk est}
H^{m'+j\cdot k\cdot n}(M_{-i'+j\cdot n})=0 \text{ for } m'\geq m,\,\, i'\geq i,\,\, \forall j.
\end{equation}

\medskip

Now, the cohomological growth condition on $M$, combined with the assumption that $M$ is non-negatively graded
implies that $M_l$ lives in cohomological degrees $\leq l\cdot k+C$. 

\medskip

Hence, $M_{-i'+j\cdot n}$ lives in cohomological degrees 
$$\leq k(-i'+j\cdot n)+C=-k\cdot i'+j\cdot k\cdot n+C \leq -k\cdot i+j\cdot k\cdot n+C.$$

This implies the desired vanishing in \eqref{e:ijk est} as soon as $i$ is such that 
$$m> -k\cdot i+C.$$

\qed[\propref{p:guru's completeness}]

\ssec{Proof of \thmref{t:completeness}, end of the argument} \label{ss:Tr enh end}

The idea of the proof is to apply \propref{p:guru's completeness}. 

\sssec{}

Denote
$$\CF:=\Tr^{\on{enh}}(\phi^{!,\on{enh}},\IndCoh_0(\CZ^\wedge_\CY))_{\hbar} \text{ and } 
\CF_\CU:=\Tr^{\on{enh}}(\phi^{!,\on{enh}},\IndCoh_{0,\CU}(\CZ^\wedge_\CY))_{\hbar}$$
which we regard as objects of 
$$\Dmod(\CY^\phi) \otimes \left(\QCoh(((V^*)^\phi)^\Rightarrow)\otimes \QCoh(\BA^1)\right)^{\BG_m}.$$

%
%\Dmod(\CY) \otimes \left(\QCoh((V^*)^\Rightarrow)\otimes \QCoh(\BA^1)\right)^{\BG_m}$$
%via the direct image functor
%\begin{multline*} 
%\Dmod(\CY^\phi) \otimes \left(\QCoh(((V^*)^\phi)^\Rightarrow)\otimes \QCoh(\BA^1)\right)^{\BG_m}\to \\
%\to \Dmod(\CY) \otimes \left(\QCoh((V^*)^\Rightarrow)\otimes \QCoh(\BA^1)\right)^{\BG_m}.
%\end{multline*} 

%$$\Dmod(\CY^\phi) \otimes \left(\QCoh(((V^*)^\phi)^\Rightarrow)\otimes \QCoh(\BA^1)\right)^{\BG_m}.$$

\sssec{} \label{sss:three bullets}

According to \lemref{l:Tr enh express}(b), the object
$$\Tr(\phi^!,\IndCoh_{0,\CU}(\CZ^\wedge_\CY))_{\hbar}\in \QCoh(\BA^1)^{\BG_m}\simeq \Vect^{\on{Filtr}}$$
is obtained from $\CF_\CU$ by applying the functor
$$\on{C}^\cdot_\dr(\CY^\phi,-)\otimes \Gamma(((V^*)^\phi)^\Rightarrow,-):
\Dmod(\CY^\phi)\otimes \QCoh(((V^*)^\phi)^\Rightarrow)\to \Vect.$$

\medskip

Denote
$$\wt\CY:=\CY^\phi,\,\, \CW:=(V^*)^\phi,\,\, \CW':=\on{Sing}(\CZ/\CY)^\phi,\,\, \wt\CU':=\CU^\phi$$

We will only use the following three facts:

\medskip

\begin{itemize}

\item $\CF$ belongs to $\Dmod(\wt\CY) \otimes \left(\QCoh(\CW^\Rightarrow)\otimes \QCoh(\BA^1)\right)^{\on{left-}\!\BA^1}$
(this is \propref{p:non-neg graded}); 

\medskip

\item $\CF_\CU$ is obtained from $\CF$ by pull-push along $\wt\CU'\hookrightarrow \CW'$
(this is \lemref{l:Tr enh express}(a)); 

\medskip

\item The special fiber of $\CF$, i.e., the object $\CF_0\in \Dmod(\wt\CY) \otimes \left(\QCoh(\CW^\Rightarrow)\right)^{\on{left-}\!\BA^1}$,
identifies with $((\oblv^l)^\vee\otimes \on{id})(\CO_{\CW'{}^\Rightarrow})$ (this is \propref{p:Tr enh fib 0}); 

\end{itemize}

\medskip

We wish to show that the filtration on 
\begin{equation} \label{e:dr tr enh}
\left(\on{C}^\cdot_\dr(\wt\CY,-)\otimes \Gamma(\CW^\Rightarrow,-)\right)(\CF_\CU)
\end{equation} 
is complete. 

\sssec{}

%We can replace the original $\CY$ (which was a formal scheme) by its underlying scheme, since it only enters
%via its category of D-modules. 
First, covering $\wt\CY$ by affines, we can assume that it is affine. 

\medskip

Further, embedding 
it into a smooth scheme, we can assume that it is smooth. For the behavior on the special fiber (the third bullet point in \secref{sss:three bullets})
this is justified by the fact that for a map $f:\CY_1\to \CY_2$ 
the diagram
$$
\CD
\Dmod(\CY_1) @>{f_*}>> \Dmod(\CY_2) \\
@A{(\oblv^l)^\vee}AA @A{(\oblv^l)^\vee}AA \\
\QCoh(\CY_1) @>{f_!}>> \QCoh(\CY_2) 
\endCD
$$
commutes\footnote{When $\CY_i$ are formal schemes, the functor $f_*$ should be replaced by $(f^*)^!$ with respect the
canonical self-duality of $\QCoh(\CY_i)$, see \secref{sss:duality QCoh formal}.}. 

\sssec{}

Resolving the constant D-module on $\wt\CY$
by (finitely many) copies of $\on{Diff}(\wt\CY)$, we can replace the functor $\on{C}^\cdot_\dr(\wt\CY,-)$ 
by $\Gamma(\wt\CY,-)$. 

\medskip

Let $\wt\CU\subset \wt\CY\times \CW$ be a $\BG_m$-invariant open subset such that
$$\wt\CU\cap \CW'=\wt\CU'.$$

Thus, it is sufficient to show that the filtration on 
\begin{equation} \label{e:Gamma tr enh}
\Gamma(\wt\CU^\Rightarrow,-)\circ ((\oblv^l\otimes \on{Id})(\CF)|_{\wt\CU})
\end{equation} 
is complete. 

\sssec{}

Covering $\wt\CU$ by $\BG_m$-invariant basic affines, we can assume that it is such. Let $f^{\Leftarrow}\in \CO_{\wt\CY\times \CW}$ 
be the corresponding (homogeneous) element. Let us  denote by $f$ the corresponding element in
$\CO_{\wt\CY\times (\CW)^\Rightarrow}$. Note that if $f^{\Leftarrow}$ was homogeneous of
degree $n$, then $f$ is a point of $\CO_{\wt\CY\times (\CW)^\Rightarrow}[2n]$. 

\medskip

Thus, the object \eqref{e:Gamma tr enh} is obtained from
$$\Gamma((\wt\CY\times \CW)^\Rightarrow,-)\circ (\oblv^l\otimes \on{Id})(\CF)$$
by localization with respect to $f$. 

\sssec{}

We apply \propref{p:guru's completeness} to 
$$A:=\on{Diff}(\wt\CY)\otimes \CO_{(\CW)^\Rightarrow}.$$

I.e., $A$ is the associative algebra (=monad on $\Vect$) corresponding to the functor
$$\Gamma((\wt\CY\times \CW)^\Rightarrow,-)\circ (\oblv^l\otimes \on{Id}):
\Dmod(\wt\CY) \otimes \QCoh(\CW^\Rightarrow)\to \Vect.$$

By a slight abuse of notation, we will denote by the same symbol $f$ its image under 
$$\CO_{(\wt\CY\times \CW)^\Rightarrow}\simeq \CO_{\wt\CY}\otimes \CO_{\CW^\Rightarrow}
\to \on{Diff}(\wt\CY)\otimes \CO_{(\CW)^\Rightarrow}.$$

\medskip

We take $M$ to be the object of $(A[t]\mod)^{\on{gr},\geq 0}$ corresponding to $\CF$. Thus, we 
have to show that $\on{gr}(M)$, which corresponds to $\CF_0$, satisfies the cohomological growth condition with $k=2$.  

\sssec{}

Since $\wt\CY$ is smooth, the functor 
$$\ind^l\simeq (\oblv^l)^\vee:\QCoh(\wt\CY)\to \Dmod(\wt\CY)$$ 
is t-exact up to a cohomological shift. 

\medskip

Hence, it suffices to prove the cohomological growth condition for $\CO_{\CW'{}^\Rightarrow}$,
where we recall that $\CW':=\on{Sing}(\CZ/\CY)^\phi$. 

\sssec{}

Note, however that $\CO_{(\on{Sing}(\CZ/\CY)^\phi)^\Rightarrow}$ can be written as
$$\Sym_{\CO_{\wt\CY}}(\CE),$$
where $\CE$ is a complex of vector bundles over $\wt\CY=\CY^\phi$ of cohomological amplitude $[-1,2]$:

\medskip

Indeed,
$$\on{Sing}(\CZ/\CY)^\phi\simeq \on{Tot}\left((T^*(\CY/\CZ)[-2]|_{\CY^\phi})^\phi\right).$$

\medskip

This makes the required estimate manifest.

\qed[\thmref{t:completeness}]

\ssec{Proof of \propref{p:non-neg graded}} \label{ss:pz grad}

\sssec{}

First, we note that an object of 
$$\Dmod(\CY^\phi) \otimes \left(\QCoh(((V^*)^\phi)^\Rightarrow)\otimes \QCoh(\BA^1)\right)^{\BG_m}$$
belongs to
\begin{multline*}
\Dmod(\CY^\phi) \otimes \left(\QCoh(((V^*)^\phi)^\Rightarrow)\otimes \QCoh(\BA^1)\right)^{\on{left-}\!\BA^1}\subset \\
\subset \Dmod(\CY^\phi) \otimes \left(\QCoh(((V^*)^\phi)^\Rightarrow)\otimes \QCoh(\BA^1)\right)^{\BG_m}
\end{multline*}
if and only if its image under the forgetful functor
\begin{equation} \label{e:drop V}
\Dmod(\CY^\phi) \otimes \left(\QCoh(((V^*)^\phi)^\Rightarrow)\otimes \QCoh(\BA^1)\right)^{\BG_m}\to
\Dmod(\CY^\phi) \otimes \QCoh(\BA^1)^{\BG_m}
\end{equation} 
belongs to
\begin{equation} \label{e:poz Filtr Y}
\Dmod(\CY^\phi) \otimes \QCoh(\BA^1)^{\on{left-}\!\BA^1}\subset \Dmod(\CY^\phi) \otimes \QCoh(\BA^1)^{\BG_m}.
\end{equation} 

\medskip

Note that the image of 
$$\Tr^{\on{enh}}(\phi^{!,\on{enh}},\IndCoh_0(\CZ^\wedge_\CY))_{\hbar}\in 
\Dmod(\CY^\phi) \otimes \left(\QCoh(((V^*)^\phi)^\Rightarrow)\otimes \QCoh(\BA^1)\right)^{\BG_m}$$
under \eqref{e:drop V} is the enhanced trace of $\phi^!$ acting on $\IndCoh_0(\CZ^\wedge_\CY)_{\hbar}$, when viewed
as a module over $\Dmod(\CY)\otimes \QCoh(\BA^1)$. 

\medskip

Thus, it suffices to show that the latter, which, ignoring the slight inconsistency of notation, for the duration of this subsection
we will denote by the same symbol
$$\Tr^{\on{enh}}(\phi^{!,\on{enh}},\IndCoh_0(\CZ^\wedge_\CY))_{\hbar}\in \Dmod(\CY^\phi) \otimes \QCoh(\BA^1)^{\BG_m},$$
belongs to \eqref{e:poz Filtr Y}.  

\sssec{} 

The key fact that we will use to construct the required upgrade is that the $\BG_m$-action on $(\CZ^\wedge_\CY)_{\hbar}$
extends to a \emph{left-lax} equivariant structure with respect to the action of the monoid $\BA^1$ (see \cite[Chapter 8, Sect. 1.2]{GaRo2}
for what this means).

\medskip

In particular, we have a map
\begin{equation} \label{e:coact A1 Z}
(\CZ^\wedge_\CY)_{\hbar}\underset{\BA^1,\on{mult}}\times (\BA^1\times \BA^1)\to 
(\CZ^\wedge_\CY)_{\hbar}\underset{\BA^1,\on{pr}}\times (\BA^1\times \BA^1),
\end{equation} 
where 
$$\on{mult},\on{pr}:\BA^1\times \BA^1\to \BA^1$$
are the maps given by multiplication and projection on the first factor, respectively (see \cite[Chapter 8, Sect. 2.5]{GaRo2}
for the construction).

\sssec{}

From here we obtain a functor 
\begin{equation} \label{e:coact A1 IndCoh}
\on{co-act}:\IndCoh_0(\CZ^\wedge_\CY)_{\hbar}\to \IndCoh_0(\CZ^\wedge_\CY)_{\hbar}\otimes \QCoh(\BA^1),
\end{equation}
defined as the composition
\begin{multline*} 
\IndCoh_0(\CZ^\wedge_\CY)_{\hbar} \to
\IndCoh_0((\CZ^\wedge_\CY)_{\hbar}\underset{\BA^1,\on{mult}}\times (\BA^1\times \BA^1)) \to
\IndCoh_0((\CZ^\wedge_\CY)_{\hbar}\underset{\BA^1,\on{pr}}\times (\BA^1\times \BA^1)) \simeq \\
\simeq \IndCoh_0(\CZ^\wedge_\CY)_{\hbar}\otimes \QCoh(\BA^1),
\end{multline*}
where:

\medskip

\begin{itemize}

\item In the right-hand side, $\IndCoh_0(-)$ is taken with respect to the base $\CZ\times \BA^1\times \BA^1$;

\medskip

\item The first arrow is 
\begin{multline*} 
\IndCoh_0(\CZ^\wedge_\CY)_{\hbar} \simeq \IndCoh_0(\CZ^\wedge_\CY)_{\hbar} \underset{\QCoh(\BA^1)}\otimes \QCoh(\BA^1)
\overset{\on{Id}\otimes \on{act}^*}\longrightarrow \\
\to \IndCoh_0(\CZ^\wedge_\CY)_{\hbar} \underset{\QCoh(\BA^1)}\otimes \QCoh(\BA^1\times \BA^1)\simeq
\IndCoh_0((\CZ^\wedge_\CY)_{\hbar}\underset{\BA^1,\on{mult}}\times (\BA^1\times \BA^1)); 
\end{multline*}

\medskip

\item The second arrow is $(\IndCoh,*)$-\emph{pushforward} with respect to \eqref{e:coact A1 Z}.

\end{itemize} 

\sssec{} \label{sss:action A1 def}

The functor \eqref{e:coact A1 IndCoh} extends to a co-action of $\QCoh(\BA^1)$ on $\IndCoh((\CZ^\wedge_\CY)_{\hbar})$, compatible with the 
co-action of $\QCoh(\BA^1)$ on itself, induced by the multiplication operation. 

\medskip

The above structure is compatible with the action of $\Dmod(\CY)$ and the Frobenius in the natural way. 

\sssec{}

Consider the following paradigm. Let $\bA$ be a monoidal category, equipped with an endomorphism $\phi_\bA$. 
Let $\Phi$ denote the resulting endomorphism of $\bA\mod$, given by restriction. 

\medskip

Let $\bC$ be an object
of $(\bA\otimes \QCoh(\BA^1))\mmod$ equipped with a map
$$\bC\overset{\phi_\bC}\to (\Phi\otimes \on{Id})(\bC).$$

Assume that $\bC$ is dualizable as an $\bA$-module, which is equivalent to being dualizable as a module over $(\bA\otimes \QCoh(\BA^1))$. 
Then to the above data we can associate 
the $\QCoh(\BA^1)$-linear enhanced trace
\begin{equation} \label{e:Tr enh A1}
\Tr^{\on{enh}}_{\QCoh(\BA^1)}(\phi_\bC,\bC)\in \on{HH}(\bA,\phi_\bA)\otimes \QCoh(\BA^1)\simeq \Tr(\Phi,\bA\mmod)\otimes \QCoh(\BA^1).
\end{equation} 

\sssec{}

Assume now that $\bC$ is equipped with a co-action of the monoid $\BA^1$, compatible with the $\BA^1$ action on itself by multiplication. 
In particular, we have a functor 
\begin{equation} \label{e:coact A1 C}
\on{co-act}_\bC:\bC \to \bC\otimes \QCoh(\BA^1),
\end{equation} 
which is linear with respect to
$$\QCoh(\BA^1) \overset{\on{mult}^*}\to \QCoh(\BA^1\times \BA^1)\simeq \QCoh(\BA^1)\otimes \QCoh(\BA^1)$$
and the action of $\bA$. 

\sssec{}

Suppose that this datum is \emph{lax-compatible} with the datum of $\phi_\bC$. In particular, we have a natural transformation
$$\on{co-act}_{\Phi(\bC)}\circ \phi_\bC \overset{\alpha}\Rightarrow (\phi_\bC\otimes \on{Id})\circ \on{co-act}_\bC,$$
where 
$$\on{co-act}_{\Phi(\bC)}:\Phi(\bC) \to \Phi(\bC)\otimes \QCoh(\BA^1)$$
is induced by $\on{co-act}_\bC$. 

\medskip

We claim: 

\begin{lem} \label{l:3-funct}
Assume that \eqref{e:coact A1 C} admits a right adjoint in $\bA\mmod$. Then 
the object \eqref{e:Tr enh A1} naturally upgrades to an object of
$$\Tr(\Phi,\bA\mmod)\otimes \QCoh(\BA^1)^{\on{left-}\!\BA^1}.$$
\end{lem} 

\begin{proof}

This is a particular case of \cite[Sect. 1.6]{GRV}.

\end{proof}

\sssec{}

We take $\bA:=\Dmod(\CY)$ and $\bC:=\IndCoh_0(\CZ^\wedge_\CY)_{\hbar}$. The co-action of
$\QCoh(\BA^1)$ on $\bC$ is that from \secref{sss:action A1 def}.  

\medskip

In order to apply \lemref{l:3-funct} we need to show the adjointability property of \eqref{e:coact A1 IndCoh}.

\sssec{}

By \lemref{l:adj corigid}, it suffices to show that the functor \eqref{e:coact A1 IndCoh} admits a right adjoint in $\DGCat$.

\medskip

%As in \secref{sss:Tr enh begin}, we reduce to the case when $\CZ$ (and hence $\CY$) are schemes, in which case
Since the category $\IndCoh_0(\CZ^\wedge_\CY)_{\hbar}$ is compactly generated, it suffices to show that the functor 
\eqref{e:coact A1 IndCoh} preserves compactness.

\medskip

This is equivalent to the fact that the functor 
$$\IndCoh_0((\CZ^\wedge_\CY)_{\hbar}\underset{\BA^1,\on{mult}}\times (\BA^1\times \BA^1)) \to
\IndCoh_0((\CZ^\wedge_\CY)_{\hbar}\underset{\BA^1,\on{pr}}\times (\BA^1\times \BA^1)),$$
given by  $(\IndCoh,*)$-pushforward with respect to \eqref{e:coact A1 Z}, preserves compactness.

\medskip

However, this is a general fact for a map
$$(\CZ_1)^\wedge_\CY\to (\CZ_2)^\wedge_\CY,$$
induced by a map $\CZ_1\to \CZ_2$ under $\CY$, see \lemref{l:N- to Ga funct}. 

\qed[\propref{p:non-neg graded}]

\ssec{Generalization to stacks} \label{ss:def stacks}

\sssec{}

In this subsection we let
$$\CY\to \CZ$$
be a map between \emph{formal algebraic stacks} of the form specified in \secref{sss:inf-sch}, i.e., 
it is realized as 
\begin{equation} \label{e:cover by group}
\wt\CY/\sH\to \wt\CZ/\sH,
\end{equation} 
where $\wt\CY,\wt\CZ$ are quasi-smooth formal schemes almost of finite type
equipped with an action of an algebraic group $\sH$.

\sssec{}

Identifying
$$\IndCoh_0(\CZ^\wedge_\CY)\simeq \left(\IndCoh_0(\wt\CZ^\wedge_{\wt\CY})\right)^\sH,$$
we obtain that the construction of the localization sequence \eqref{e:loc U V hbar} carries
over to the present context.

\sssec{}

Moreover, the discussion in Sects. \ref{sss:funct def pullback} and \ref{sss:funct def pushforward} also
applies, provided that the map $f_\CZ:\CZ_1\to \CZ_2$ is \emph{formal-schematic}. 

\sssec{} \label{sss:completeness stacks}

We now claim that \thmref{t:completeness} also applies to the present context, provided:

\medskip

\begin{itemize}

\item We can find \eqref{e:cover by group} compatible with an action of $\phi$;

\medskip

\item We can find a presentation 
\begin{equation} \label{e:cover by group pres}
\wt\CZ\simeq \wt\CZ'\underset{V}\times \{0\},
\end{equation} 
compatible with an action of $\phi$ (so that $\phi$ is a linear endomorphism of $V$) and the action of $\sH$. 

\end{itemize}

\sssec{}

Indeed, we consider the category
$$\IndCoh_{0,\CU}(\CZ^\wedge_\CY)_{\hbar}$$
as acted on by $\Rep(\sH)$, and we consider the enhanced trace
\begin{equation} \label{e:Tr enh Rep}
\Tr^{\on{enh}}(\phi^!,\IndCoh_{0,\CU}(\CZ^\wedge_\CY))_{\hbar}\in \on{HH}_\bullet(\Rep(\sH))^{\on{Filtr}}\simeq \QCoh(\sH/\on{Ad}(\sH))^{\on{Filtr}}.
\end{equation}

We have
$$\Tr(\phi^!,\IndCoh_{0,\CU}(\CZ^\wedge_\CY))_{\hbar}\simeq
\Gamma\left(\sH/\on{Ad}(\sH),\Tr^{\on{enh}}(\phi^!,\IndCoh_{0,\CU}(\CZ^\wedge_\CY))_{\hbar}\right),$$
see \cite[Theorem 3.8.5]{GKRV}. 

\medskip

Hence, it suffices to establish the corresponding completeness property of the object \eqref{e:Tr enh Rep}. 

\sssec{}

We realize $\QCoh(\sH/\on{Ad}(\sH))$ as $\on{Tot}(B^\bullet(\sH,\on{Ad}(\sH)))$, where $B^\bullet(\sH,\on{Ad}(\sH))$ is the simplicial 
scheme with terms $\sH^n\times \sH$, associated with the adjoint action of $\sH$ on itself.

\medskip

It is easy to see that for an object of $\QCoh(\sH/\on{Ad}(\sH))^{\on{Filtr}}$ to be complete, it is sufficient that its pullback to 
every term, i.e., the corresponding object of $\QCoh(\sH^n\times \sH)^{\on{Filtr}}$, be complete.

\medskip

We will show that the pullback of \eqref{e:Tr enh Rep} to $\sH$, which is an object of $\QCoh(\sH)^{\on{Filtr}}$, is complete.
This will be an in-families version of \thmref{t:completeness}. The case of $n>0$ is similar. 

\sssec{}

Consider the pair
$$\wt\CY\times \sH\to \wt\CZ\times \sH,$$
equipped with an endomorphism $\phi_{\sH}$, whose value at a point $\sfh\in \sH$ is $\phi\circ (\sfh\cdot -)$,
where $(\sfh\cdot -)$ refers to the action of $\sfh$ on $\wt\CY\to \wt\CZ$. 

\medskip

The pullback of \eqref{e:Tr enh Rep} to $\sH$ is the object 
\begin{equation} \label{e:Tr enh H}
\Tr^{\on{enh}}(\phi^!_{\sH},\IndCoh_{0,\CU\times \sH}(\CZ^\wedge_\CY\times \sH)_{\hbar})\in \QCoh(\sH)^{\on{Filtr}},
\end{equation}
where $\Tr^{\on{enh}}$ is taken with respect to the action of $\QCoh(\sH)$ on $\IndCoh_{0,\CU\times \sH}(\CZ^\wedge_\CY\times \sH))$. 

\medskip

We need to show that \eqref{e:Tr enh H} is complete.

\sssec{}

Since the functor
$$\Gamma(\sH,-):\QCoh(\sH)\to \Vect$$
is conservative and commutes with limits, it is enough to establish the completeness property of 
\begin{equation} \label{e:Tr enh H Gamma}
\Gamma\left(\sH,\Tr^{\on{enh}}(\phi^!_{\sH},\IndCoh_{0,\CU\times \sH}(\CZ^\wedge_\CY\times \sH)_{\hbar})\right).
\end{equation}

However, by  \cite[Theorem 3.8.5]{GKRV}, the object \eqref{e:Tr enh H Gamma} identifies with the non-enhanced
$$\Tr(\phi^!_{\sH},\IndCoh_{0,\CU\times \sH}(\CZ^\wedge_\CY\times \sH)_{\hbar})\in \Vect^{\on{Filtr}}.$$

The latter is complete by \thmref{t:completeness}.

\section{Proof of Theorems \ref{t:coeff e Frob new}(b) and \ref{t:coeff e Frob odd new}(b)} \label{s:proof main}

In this section we prove Theorems \ref{t:coeff e Frob new}(b) and \ref{t:coeff e Frob odd new}(b) by applying
the deformation procedure from the previous section, thereby reducing the assertion to a calculation on the
special fibers. 

\medskip

The latter will be done by the \emph{contraction principle} borrowed from \cite[Proof of Theorem 3.7.2]{GaLiRe}.

\ssec{The even case} \label{ss:trace calc even}

\sssec{}

We wish to show that the map \eqref{e:coeff e Frob new} is an isomorphism. This is equivalent to proving that the map
\begin{multline} \label{e:coeff e Frob new to prove}
\Tr\left(\Frob,\IndCoh_{0,e}((\LS^{\on{restr}}_\sG)^\wedge_{\LS^{\on{restr}}_{\sP_e}})\right) \to \\
\to \Tr\left(\Frob,\IndCoh_{0,e}\Bigl(((\LS^{\on{restr}}_{\sH_e}\times \BG_a[-1])/\BG'_m)^\wedge_{\LS^{\on{restr}}_{\sH_e}/\BG'_m}\Bigr)\right),
\end{multline} 
induced by the functor $\on{coeff}_{\bO_e,\on{micro,prel}}^{\on{spec}}$ of \eqref{e:coeff e new even prel}, is an isomorphism. 

\sssec{}

We apply the setting of \secref{ss:def stacks} to the map
$$\LS^{\on{restr}}_{\sP_e}\to \LS^{\on{restr}}_\sG.$$

We let the presentation of $\LS^{\on{restr}}_\sG$ as in \eqref{e:cover by group} be 
$$\LS^{\on{restr}}_\sG\simeq \LS^{\on{restr,rigid}_x}_\sG/\sG,$$
where the latter is as in \cite[Sect. 1.6]{AGKRRV1} (for some choice of a $\BF_q$-rational\footnote{A minor modification of this works for any closed point.} 
point $x\in X$). 

\medskip

We let the presentation \eqref{e:cover by group pres} be obtained by pullback along $\on{pt}\to \on{pt}/\sG$ from
$$\LS^{\on{restr}}_\sG\simeq (\LS^{\on{restr,tame_x}}_\sG)^\wedge_{\LS^{\on{restr}}_\sG}
\underset{\sg^\wedge_0/\on{Ad}(\sG)}\times \on{pt}/\sG,$$
where: 

\medskip 

\begin{itemize}

\item The prestack $\LS^{\on{restr,tame_x}}_\sG$ is a variant of $\LS^{\on{restr}}_\sG$ constructed using the
gentle Tannakian category $\qLisse(X)^{\on{tame}_x}$, where we allow our local systems to be tamely\footnote{Here instead of  $\qLisse(X)^{\on{tame}_x}$
we could use all of $\qLisse(X-x)$: the resulting stack $\LS^{\on{restr,puncture_x}}_\sG$ is bigger than $\LS^{\on{restr,tame_x}}_\sG$, but their 
respective formal completions along $\LS^{\on{restr}}_\sG$ are the same.}
ramified at $x$;

\medskip

\item We identify 
$$\LS^{\on{restr,loc}}_\sG\simeq \on{pt}/\sG \text{ and }
(\LS^{\on{restr,loc,tame_x}}_\sG)^\wedge_{\LS^{\on{restr,loc}}_\sG}\simeq \sg^\wedge_0/\on{Ad}(\sG),$$
where the superscript ``loc" means that we are considering the corresponding objects for the formal
disc around $x$ instead of $X$.

\medskip

\item The map $\LS^{\on{restr,tame_x}}_\sG\to \LS^{\on{restr,loc,tame_x}}_\sG$ is given by restriction from 
$X$ to the formal disc. 

\end{itemize} 

\sssec{}

We take 
$$\CU\subset \Sing(\LS^{\on{restr}}_\sG/\LS^{\on{restr}}_{\sP_e})$$ 
to be the \emph{open}\footnote{Due to the assumption that $e$ is even.} subset 
$$\Sing_e(\LS^{\on{restr}}_\sG/\LS^{\on{restr}}_{\sP_e})\subset \Sing(\LS^{\on{restr}}_\sG/\LS^{\on{restr}}_{\sP_e}),$$ 
see \secref{sss:Sing e bis}. 

\medskip

Taking $\Tr(\Frob,-)$ we obtain that the object
$$\Tr\left(\Frob,\IndCoh_{0,e}((\LS^{\on{restr}}_\sG)^\wedge_{\LS^{\on{restr}}_{\sP_e}})\right)\in \Vect$$
upgrades to an object
$$\Tr\left(\Frob,\IndCoh_{0,e}((\LS^{\on{restr}}_\sG)^\wedge_{\LS^{\on{restr}}_{\sP_e}})\right)_{\hbar}\in \Vect^{\on{Filtr}}.$$

\sssec{}

We now apply the setting of  \secref{ss:def stacks} to two more maps:

\medskip

\begin{itemize}

\item $\LS^{\on{restr}}_{\sH_e}/\BG'_m\to \LS^{\on{restr}}_{\sH_e\ltimes \sN^-_e}/\BG'_m$ with
$$\CU=\Sing_e\left((\LS^{\on{restr}}_{\sH_e\ltimes \sN^-_e}/\BG'_m)/(\LS^{\on{restr}}_{\sH_e}/\BG'_m)\right),$$
see \secref{sss:Sing e 1}; 

\medskip

\item $\LS^{\on{restr}}_{\sH_e}/\BG'_m \to (\LS^{\on{restr}}_{\sH_e}\times \BG_a[-1])/\BG'_m$ with
$$\CU=\on{Sing}_e\Bigl(((\LS^{\on{restr}}_{\sH_e}\times \BG_a[-1])/\BG'_m)/(\LS^{\on{restr}}_{\sH_e}/\BG'_m)\Bigr)\subset
\on{Sing}\Bigl(((\LS^{\on{restr}}_{\sH_e}\times \BG_a[-1])/\BG'_m)/(\LS^{\on{restr}}_{\sH_e}/\BG'_m)\Bigr),$$
see \secref{sss:Sing e 2}.

\end{itemize}

\sssec{}

Thus, we obtain the objects
$$\Tr\left(\Frob,\IndCoh_{0,e}\Bigl(\Bigl(\LS^{\on{restr}}_{\sH_e\ltimes \sN^-_e}/\BG'_m\Bigr)^\wedge_{\LS^{\on{restr}}_{\sH_e}/\BG'_m}\Bigr)\right)_{\hbar}$$
 and 
$$\Tr\left(\Frob,\IndCoh_{0,e}\Bigl(((\LS^{\on{restr}}_{\sH_e}\times \BG_a[-1])/\BG'_m)^\wedge_{\LS^{\on{restr}}_{\sH_e}/\BG'_m}\Bigr)\right)_{\hbar}$$
in $\Vect^{\on{Filtr}}$.

\medskip

The functoriality of the construction (see Sects. \ref{sss:funct def pullback} and \ref{sss:funct def pushforward}) 
implies that the functors of pullback and pushforward involved in the construction of the functor 
$\on{coeff}_{\bO_e,\on{micro}}^{\on{spec}}$ of \eqref{e:coeff e new even}
extend to the deformed situation, and continue to admit continuous right adjoints, and thus
induce maps 
\begin{multline} \label{e:filtr maps}
\Tr\left(\Frob,\IndCoh_{0,e}((\LS^{\on{restr}}_\sG)^\wedge_{\LS^{\on{restr}}_{\sP_e}})\right)_{\hbar}\to \\
\to \Tr\left(\Frob,\IndCoh_{0,e}\Bigl(\Bigl(\LS^{\on{restr}}_{\sH_e\ltimes \sN^-_e}/\BG'_m\Bigr)^\wedge_{\LS^{\on{restr}}_{\sH_e}/\BG'_m}\Bigr)\right)_{\hbar}\to \\
\to \Tr\left(\Frob,\IndCoh_{0,e}\Bigl(((\LS^{\on{restr}}_{\sH_e}\times \BG_a[-1])/\BG'_m)^\wedge_{\LS^{\on{restr}}_{\sH_e}/\BG'_m}\Bigr)\right)_{\hbar}.
\end{multline} 

\medskip

We will prove that the composite map in \eqref{e:filtr maps} is an isomorphism, which would imply that \eqref{e:coeff e Frob new to prove}
is an isomorphism by forgetting the filtration. 

\sssec{}

By \thmref{t:completeness} (rather, its stacky version in \secref{sss:completeness stacks}), 
the filtered objects appearing in \eqref{e:filtr maps} are complete. Hence, it suffices to show that the map of the
corresponding associated graded objects
\begin{multline} \label{e:gr maps}
\Tr\left(\Frob,\IndCoh_{0,e}((\LS^{\on{restr}}_\sG)^\wedge_{\LS^{\on{restr}}_{\sP_e}})\right)_0\to \\
\to \Tr\left(\Frob,\IndCoh_{0,e}\Bigl(\Bigl(\LS^{\on{restr}}_{\sH_e\ltimes \sN^-_e}/\BG'_m\Bigr)^\wedge_{\LS^{\on{restr}}_{\sH_e}/\BG'_m}\Bigr)\right)_0\to \\
\to \Tr\left(\Frob,\IndCoh_{0,e}\Bigl(((\LS^{\on{restr}}_{\sH_e}\times \BG_a[-1])/\BG'_m)^\wedge_{\LS^{\on{restr}}_{\sH_e}/\BG'_m}\Bigr)\right)_0
\end{multline} 
is an isomorphism. 

\medskip

In order to do so, we will describe the map \eqref{e:gr maps} explicitly. 

\sssec{}

By \secref{sss:loc seq fib 0}, we identify the special fiber 
$$\IndCoh_{0,e}((\LS^{\on{restr}}_\sG)^\wedge_{\LS^{\on{restr}}_{\sP_e}})_0$$
with
$$\QCoh(\Sing_e(\LS^{\on{restr}}_\sG/\LS^{\on{restr}}_{\sP_e})^\Rightarrow).$$

\medskip

Hence, we obtain:
\begin{multline} \label{e:ident gr source}
\Tr\left(\Frob,\IndCoh_{0,e}((\LS^{\on{restr}}_\sG)^\wedge_{\LS^{\on{restr}}_{\sP_e}})\right)_0 \simeq \\
\simeq \Gamma\left((\Sing_e(\LS^{\on{restr}}_\sG/\LS^{\on{restr}}_{\sP_e})^{\Frob})^\Rightarrow,
\CO_{(\Sing_e(\LS^{\on{restr}}_\sG/\LS^{\on{restr}}_{\sP_e})^{\Frob})^\Rightarrow}\right).
\end{multline} 

\medskip

Note, however, that since
$$\osg{}^{\geq 2}/\on{Ad}(\sP_e)\simeq \on{pt}/Z_{\sG}(e),$$
we can identify
\begin{equation} \label{e:identify Sing e}
\Sing_e(\LS^{\on{restr}}_\sG/\LS^{\on{restr}}_{\sP_e})\simeq \LS^{\on{restr}}_{Z_\sG(e)}.
\end{equation} 

Under the identification \eqref{e:identify Sing e}, the \emph{square} of the action of $\BG'_m$ on $\Sing_e(\LS^{\on{restr}}_\sG/\LS^{\on{restr}}_{\sP_e})$
by dilations corresponds to the \emph{inverse} of the action on $\LS^{\on{restr}}_{Z_\sG(e)}$ induced by
the adjoint action of 
\begin{equation} \label{e:that GM again}
\BG_m\subset SL_2\overset{\phi_e}\to \sG.
\end{equation} 

\sssec{} \label{sss:Frob'}

Taking into account the Tate twist that appears in the Verdier duality manipulation in \secref{sss:Sing e}, we obtain that we can identify
\begin{equation} \label{e:ident rr source 1}
\Tr\left(\Frob,\IndCoh_{0,e}((\LS^{\on{restr}}_\sG)^\wedge_{\LS^{\on{restr}}_{\sP_e}})\right)_0 \simeq 
\Gamma\left((\LS^{'\!\on{arithm}}_{Z_\sG(e)})^\Rightarrow,\CO_{(\LS^{'\!\on{arithm}}_{Z_\sG(e)})^\Rightarrow}\right),
\end{equation}
where:

\medskip

\begin{itemize}

\item $\LS^{'\!\on{arithm}}_{Z_\sG(e)}:=(\LS^{\on{restr}}_{Z_\sG(e)})^{{}'\!\Frob}$;

\medskip

\item ${}'\!\Frob$ is the automorphism of $\LS^{\on{restr}}_{Z_\sG(e)}$ equal to the composition of $\Frob$
and the action of the element $q^{\frac{1}{2}}\in \BG_m$ via \eqref{e:that GM again}. 

\end{itemize}

\sssec{}

Similarly, we identify the special fiber
$$\IndCoh_{0,e}\Bigl(((\LS^{\on{restr}}_{\sH_e}\times \BG_a[-1])/\BG'_m)^\wedge_{\LS^{\on{restr}}_{\sH_e}/\BG'_m}\Bigr)_0$$
with
$$\QCoh\left(\Sing_e((\LS^{\on{restr}}_{\sH_e}\times \BG_a[-1]/\BG'_m)/(\LS^{\on{restr}}_{\sH_e}/\BG'_m))^{\Rightarrow}\right)$$

Note, however, that
$$\Sing_e\Bigl(((\LS^{\on{restr}}_{\sH_e}\times \BG_a[-1])/\BG'_m)/(\LS^{\on{restr}}_{\sH_e}/\BG'_m)\Bigr)\simeq \LS^{\on{restr}}_{\sH_e}.$$

\medskip

Hence, we obtain that we can identify 
\begin{multline} \label{e:ident gr target}
\Tr\left(\Frob,\IndCoh_{0,e}\Bigl(((\LS^{\on{restr}}_{\sH_e}\times \BG_a[-1])/\BG'_m)^\wedge_{\LS^{\on{restr}}_{\sH_e}/\BG'_m}\Bigr)\right)_0\simeq \\
\simeq \Gamma((\LS^{\on{arithm}}_{\sH_e})^{\Rightarrow},\CO_{(\LS^{\on{arithm}}_{\sH_e})^{\Rightarrow}})\simeq
\Gamma(\LS^{\on{arithm}}_{\sH_e},\CO_{\LS^{\on{arithm}}_{\sH_e}}),
%_{(\Sing_e((\LS^{\on{restr}}_{\sH_e}\times \BG_a[-1])/\BG'_m)/(\LS^{\on{restr}}_{\sH_e}/\BG'_m))^{\Frob})^\Rightarrow}\Bigr).
\end{multline}
where the shearing disappears because the resulting $\BG_m$-action (and hence the $\BG'_m$-action) is trivial. 

\sssec{} \label{sss:restr to sect}

Under the identifications \eqref{e:ident rr source 1} and \eqref{e:ident gr target}, the map \eqref{e:gr maps} corresponds to the 
(shearing of the) map 
\begin{equation} \label{e:ident gr map}
\Gamma\left(\LS^{'\!\on{arithm}}_{Z_\sG(e)},\CO_{\LS^{'\!\on{arithm}}_{Z_\sG(e)}}\right)\to
\Gamma(\LS^{\on{arithm}}_{\sH_e},\CO_{\LS^{\on{arithm}}_{\sH_e}}),
\end{equation}
given by restriction along the section
$$\LS^{\on{arithm}}_{\sH_e}\to \LS^{'\!\on{arithm}}_{Z_\sG(e)},$$
induced by the section
$$\LS^{\on{restr}}_{\sH_e}\to \LS^{\on{restr}}_{Z_\sG(e)},$$
which is in turn induced by the splitting
$$\sH_e\to Z_\sG(e).$$

\medskip

Thus, in order to prove \thmref{t:coeff e Frob new}(b), it remains to show that the map \eqref{e:ident gr map} is an isomorphism.
We will prove this in the next subsection in the following general framework.

\sssec{} \label{sss:group Q}

Let $H$ be a reductive group and 
$$Q:=H\ltimes N,$$
where $N$ is unipotent. Let us be given an action of $\BG_m$ on $N$ that commutes with the adjoint
$H$-action. 

\medskip

Let $\lambda\in \BG_m$ be a Weil number \emph{of positive weight}. Denote by ${}'\!\Frob$ the automorphism of $\LS^{\on{restr}}_Q$ equal 
to the product of $\Frob$ and dilation by $\lambda$. Denote
$$\LS_Q^{'\!\on{arithm}}:=(\LS_Q^{\on{restr}})^{{}'\!\Frob}.$$

\medskip

Consider the map
\begin{equation} \label{e:contr LS abs}
\Gamma(\LS_Q^{'\!\on{arithm}},\CO_{\LS_Q^{'\!\on{arithm}}})\to \Gamma(\LS_H^{\on{arithm}},\CO_{\LS_H^{\on{arithm}}}),
\end{equation} 
induced by
$$\LS_H^{\on{restr}}\to \LS_Q^{\on{restr}}.$$

\medskip

We claim:

\begin{thm} \label{t:contr LS abs}
Assume that the action of $\BG_m$ on $N$ is \emph{contracting}.  Then the map \eqref{e:contr LS abs}
is an isomorphism. 
\end{thm} 

\medskip

Clearly, the assertion that \eqref{e:ident gr map} is an isomorphism is a particular case of 
\thmref{t:contr LS abs} with $\lambda=q^{\frac{1}{2}}$. 

\qed[\thmref{t:coeff e Frob new}(b)]

\ssec{Proof of \thmref{t:contr LS abs}}

\sssec{}

Let 
$$\LS_H^{\on{restr,relev}}\subset \LS_H^{\on{restr}}$$
be as in \cite[Sect. 3.4.1]{GaLiRe}. 

\medskip

The map
$$(\LS_H^{\on{restr,relev}})^{\Frob}\to (\LS_H^{\on{restr}})^{\Frob}=:\LS_H^{\on{arithm}}$$
is an isomorphism. Hence, in \thmref{t:contr LS abs} we can replace $\LS_Q^{\on{restr}}$ by
$$\LS_Q^{\on{restr}}\underset{\LS_H^{\on{restr}}}\times \LS_H^{\on{restr,relev}}.$$

Note, however, that since $N$ is unipotent, the embedding
$$\LS_Q^{\on{restr,relev}}\hookrightarrow \LS_Q^{\on{restr}}\underset{\LS_H^{\on{restr}}}\times \LS_H^{\on{restr,relev}}$$
is an isomorphism. 

\medskip

Hence, in \thmref{t:contr LS abs} we can further replace $\LS_Q^{\on{restr}}$ by $\LS_Q^{\on{restr,relev}}$.

\sssec{}

Recall (see \cite[Sect. 3.5.1]{GaLiRe}) that the stack $\LS_Q^{\on{restr,relev}}$ carries an action of the group 
$\BZ^{\on{alg,wt}}$ from \cite[Sect. 2.1.4]{GaLiRe}. This action commutes with the action of $\BG_m$ from 
\secref{sss:group Q}, so we can regard $\LS_Q^{\on{restr,relev}}$ as acted on by
$$\BG_m\times \BZ^{\on{alg,wt}}.$$

Let ${}'\!\Frob$ denote the element 
\begin{equation} \label{e:new Frob'}
(\lambda,\Frob)\in \BG_m\times \BZ^{\on{alg,wt}},
\end{equation} 
where we recall that $\Frob\in \BZ^{\on{alg,wt}}$ is the image of $1\in \BZ$ under the tautological map $\BZ\to  \BZ^{\on{alg,wt}}$. 

\medskip

It generates a subgroup, to be denoted
$$'\BZ^{\on{alg,wt}}\subset \BG_m\times \BZ^{\on{alg,wt}},$$
equal to the graph of the homomorphism
$$\BZ^{\on{alg,wt}}\to \BG_m, \quad \Frob\mapsto \lambda.$$

\sssec{}

We obtain:
$$\LS_Q^{'\!\on{arithm}}\simeq(\LS_Q^{\on{restr,relev}})^{{}'\!\Frob},$$
where ${}'\!\Frob$ is understood as in \eqref{e:new Frob'}. 

\sssec{} \label{sss:GM sq}

Consider the embedding
\begin{equation} \label{e:Gm in Zwt}
\BG_m\hookrightarrow \BZ^{\on{alg,wt}},
\end{equation} 
see \cite[Sect. 2.1.4]{GaLiRe}. 

\medskip

Note that the copy of $\BG_m\subset {}'\BZ^{\on{alg,wt}}$ viewed as a subgroup of
$$\BG_m\times \BG_m\subset \BG_m\times \BZ^{\on{alg,wt}}$$
equals the graph of the homomorphism 
$$\BG_m\to \BG_m$$
given by raising to the power $n$, where $n$ is the weight of $\lambda$. 

\medskip

We denote this subgroup by
$$'\BG_m\subset \BG_m\times \BG_m.$$

\sssec{} \label{sss:attr Q}

Recall now that the action of the subgroup \eqref{e:Gm in Zwt} on 
$\LS_Q^{\on{restr,relev}}$ extends to an action of the monoid $\BA^1$, 
which contracts it onto the locus $\LS_Q^{\on{restr,relev},0}$, see \cite[Sect. 3.5.4]{GaLiRe}. 

\medskip

Hence, we obtain that the action of $\BG_m\times \BG_m$ on $\LS_Q^{\on{restr,relev}}$ extends to an action of 
$\BA^1\times \BA^1$, which contracts it onto $\LS_H^{\on{restr,relev},0}$.

\medskip

Therefore, the action of $'\BG_m$ 
on $\LS_Q^{\on{restr,relev}}$ also extends to an action of $\BA^1$, which contracts it onto $\LS_H^{\on{restr,relev},0}$.

\sssec{}

Now, the argument from \cite[Sect. 3.7.5 and Remark 3.7.12]{GaLiRe} proving Theorem 3.7.2 from {\it loc. cit.} applies for 
$$'\BG_m\subset {}'\BZ^{\on{alg,wt}}$$ acting on $\LS_Q^{\on{restr,relev}}$, 
and we obtain that the map 
\begin{equation} \label{e:GaLiRe Q map}
\Gamma((\LS_Q^{\on{restr,relev}})^{{}'\!\Frob},\CO_{(\LS_Q^{\on{restr,relev}})^{{}'\!\Frob}})\to 
\Gamma((\LS_H^{\on{restr,relev,0}})^{{}'\!\Frob},\CO_{(\LS_H^{\on{restr,relev},0})^{{}'\!\Frob}})
\end{equation}
is an isomorphism.

\medskip 

Finally, we observe that we have a commutative diagram
$$
\CD
\Gamma(\LS_Q^{'\!\on{arithm}},\CO_{\LS_Q^{'\!\on{arithm}}})  @>{\text{\eqref{e:contr LS abs}}}>> \Gamma(\LS_H^{\on{arithm}},\CO_{\LS_H^{\on{arithm}}}) \\
@V{\sim}VV @VVV \\
\Gamma((\LS_Q^{\on{restr,relev}})^{{}'\!\Frob},\CO_{(\LS_Q^{\on{restr,relev}})^{{}'\!\Frob}}) @>{\text{\eqref{e:GaLiRe Q map}}}>> 
\Gamma((\LS_H^{\on{restr,relev},0})^{{}'\!\Frob},\CO_{(\LS_H^{\on{restr,relev},0})^{{}'\!\Frob}}),
\endCD
$$
where the right vertical arrow is an isomorphism by \cite[Theorem 3.7.2]{GaLiRe} (which is a particular case of the above argument with $Q$ replaced by $H$). 

\medskip

Hence, the top horizontal arrow is also an isomorphism, as desired. 

\qed[\thmref{t:contr LS abs}]

\begin{rem}
A similar proof applies when $\lambda$ is \emph{not} a Weil number. In this case, $'\BZ^{\on{alg,wt}}$ is all of 
$\BG_m\times \BZ^{\on{alg,wt}}$, and one can use the diagonal copy
$$\Delta(\BG_m)\subset \BG_m\times \BG_m\subset \BG_m\times \BZ^{\on{alg,wt}}$$
to make the argument work.
\end{rem}

\ssec{The odd case} \label{ss:trace calc odd}

We now explain how to adapt the contents of \secref{ss:trace calc even} to the case when $e$ is odd.

\sssec{}

We wish to show that the map \eqref{e:coeff e Frob odd new} is an isomorphism.  This is equivalent to showing that the map
\begin{multline} \label{e:coeff e Frob odd new to prove}
\Tr\left(\Frob,\IndCoh_{0,e}((\LS^{\on{restr}}_\sG)^\wedge_{\LS^{\on{restr}}_{\sP_e}})\right) \to \\
\to  \Tr\left(\Frob,\IndCoh_{0,\LS^{\on{restr}}_{\sH_e}\times (\BA^1-0)}(\on{Fib}(Q_{\LS^{\on{restr}}_{\sH_e}})^\wedge_{\LS^{\on{restr}}_{\sH_e}}/\BG'_m)\right),
\end{multline} 
induced by the functor $\on{coeff}_{\bO_e,\on{micro,prel}}^{\on{spec}}$ of \eqref{e:coeff e odd new prel} is an isomorphism. 
 
\sssec{}

We upgrade \eqref{e:coeff e Frob odd new to prove} to a map
\begin{multline*}
\Tr\left(\Frob,\IndCoh_{0,e}((\LS^{\on{restr}}_\sG)^\wedge_{\LS^{\on{restr}}_{P_{e}}})\right)_{\hbar} \to \\
\to \Tr\left(\Frob,\IndCoh_{0,\LS^{\on{restr}}_{\sH_e}\times (\BA^1-0)}(\on{Fib}(Q_{\LS^{\on{restr}}_{\sH_e}})^\wedge_{\LS^{\on{restr}}_{\sH_e}}/\BG'_m)\right)_{\hbar},
\end{multline*} 
and we will show that the latter is an isomorphism. 

\medskip

By \thmref{t:completeness}, it suffices to show that the map
\begin{multline} \label{e:odd gr}
\Tr\left(\Frob,\IndCoh_{0,e}((\LS^{\on{restr}}_\sG)^\wedge_{\LS^{\on{restr}}_{P_{e}}})\right)_0 \to \\
\to \Tr\left(\Frob,\IndCoh_{0,\LS^{\on{restr}}_{\sH_e}\times (\BA^1-0)}(\on{Fib}(Q_{\LS^{\on{restr}}_{\sH_e}})^\wedge_{\LS^{\on{restr}}_{\sH_e}}/\BG'_m)\right)_0
\end{multline} 
is an isomorphism.

\sssec{}

We identify the special fiber
$$\IndCoh_{0,e}((\LS^{\on{restr}}_\sG)^\wedge_{\LS^{\on{restr}}_{P_{e}}})_0$$
with
$$\QCoh\left(\left((\on{Sing}(\LS^{\on{restr}}_\sG/\LS^{\on{restr}}_{\sP_e}))^\wedge_{\on{Sing}_e(\LS^{\on{restr}}_\sG/\LS^{\on{restr}}_{\sP_e})}\right)^\Rightarrow\right).$$

\medskip

We identify the special fiber
$$\IndCoh_{0,\LS^{\on{restr}}_{\sH_e}\times (\BA^1-0)}(\on{Fib}(Q_{\LS^{\on{restr}}_{\sH_e}})^\wedge_{\LS^{\on{restr}}_{\sH_e}}/\BG'_m)_0$$ with
$$\QCoh\left(\left(\on{Tot}(\on{C}^\cdot_{\on{et}}(X,W)_{\LS^{\on{restr}}_{\sH_e}})^\wedge_{\LS^{\on{restr}}_{\sH_e}}\right)^\Rightarrow\right),$$
where $\on{C}^\cdot_{\on{et}}(X,W)_{\LS^{\on{restr}}_{\sH_e}}$ is as in \secref{sss:orth H1}. 

\medskip

The associated graded of the (filtered version of the) functor $\on{coeff}_{\bO_e,\on{micro,prel}}^{\on{spec}}$ is *-pullback along the (shearing of the) map
\begin{equation} \label{e:sect odd}
\on{Tot}(\on{C}^\cdot_{\on{et}}(X,W)_{\LS^{\on{restr}}_{\sH_e}})^\wedge_{\LS^{\on{restr}}_{\sH_e}}\to
(\on{Sing}(\LS^{\on{restr}}_\sG/\LS^{\on{restr}}_{\sP_e}))^\wedge_{\on{Sing}_e(\LS^{\on{restr}}_\sG/\LS^{\on{restr}}_{\sP_e})},
\end{equation}
induced by the map
\begin{equation} \label{e:sect odd base}
(W)^\wedge_0/\on{Ad}(\sH_e) \to ((\sn_e)^\wedge_{\osg{}^{\geq 2}})/\on{Ad}(\sP_e), \quad 0\mapsto e.
\end{equation} 

\sssec{}

Thus, we have to show that the map
\begin{multline*} %\label{e;Tr restr map odd}
\Tr\left({}'\!\Frob,\QCoh\left(\left((\on{Sing}(\LS^{\on{restr}}_\sG/\LS^{\on{restr}}_{\sP_e}))^\wedge_{\on{Sing}_e(\LS^{\on{restr}}_\sG/\LS^{\on{restr}}_{\sP_e})}\right)^\Rightarrow\right)\right)\to \\
\to 
\Tr\left({}'\!\Frob,\QCoh\left(\left(\on{Tot}(\on{C}^\cdot_{\on{et}}(X,W)_{\LS^{\on{restr}}_{\sH_e}})^\wedge_{\LS^{\on{restr}}_{\sH_e}}\right)^\Rightarrow\right)\right),
\end{multline*}
%
%
%\Gamma_!\left(\left((\on{Sing}(\LS^{\on{restr}}_\sG/\LS^{\on{restr}}_{\sP_e}))^\wedge_{\on{Sing}_e(\LS^{\on{restr}}_\sG/\LS^{\on{restr}}_{\sP_e})}\right)^{{}'\!\Frob},
%\CO\right)\to \\ %_{((\on{Sing}(\LS^{\on{restr}}_\sG/\LS^{\on{restr}}_{\sP_e}))^\wedge_{\on{Sing}_e(\LS^{\on{restr}}_\sG/\LS^{\on{restr}}_{\sP_e})}})^{{}'\!\Frob}\right)\to \\
%\to
%\Gamma\left(\left(\on{Tot}(\on{C}^\cdot_{\on{et}}(X,W)_{\LS^{\on{restr}}_{\sH_e}})^\wedge_{\LS^{\on{restr}}_{\sH_e}}\right)^{{}'\!\Frob},
%\CO\right)%_{\left(\on{Tot}(\on{C}^\cdot_{\on{et}}(X,W)_{\LS^{\on{restr}}_{\sH_e}})^\wedge_{\LS^{\on{restr}}_{\sH_e}}\right)^{{}'\!\Frob}}\right),
%\end{multline*}
induced by \eqref{e:sect odd}, is an isomorphism, where ${}'\!\Frob$ is as in \secref{sss:Frob'}. 

\medskip

This is equivalent to the map
\begin{multline} \label{e;Tr restr map odd}
\Tr\left({}'\!\Frob,\QCoh\left((\on{Sing}(\LS^{\on{restr}}_\sG/\LS^{\on{restr}}_{\sP_e}))^\wedge_{\on{Sing}_e(\LS^{\on{restr}}_\sG/\LS^{\on{restr}}_{\sP_e})}\right)\right)\to \\
\to 
\Tr\left({}'\!\Frob,\QCoh\left(\on{Tot}(\on{C}^\cdot_{\on{et}}(X,W)_{\LS^{\on{restr}}_{\sH_e}})^\wedge_{\LS^{\on{restr}}_{\sH_e}}\right)\right)
\end{multline}
being an isomorphism (i.e., a map is an isomorphism if and only if it is such after shearing). 

\sssec{}

We now perform another deformation. We deform the embedding (as (formal) schemes, equipped with actions of $\sP_e$)
$$\osg{}^{\geq 2}\to (\sn_e)^\wedge_{\osg{}^{\geq 2}}$$
to its normal cone, thereby creating a left-lax $\BA^1$-equivariant family over $\BA^1$.

\medskip

The special fiber of this family is
$$\osg{}^{\geq 2}\times (W)^\wedge_0,$$
on which $\sP_e$ acts naturally along the first factor and via the projection $\sP_e\to \sM_e$ along the second factor. 

\medskip

The special fiber of the resulting deformation of 
$$\on{Sing}(\LS^{\on{restr}}_\sG/\LS^{\on{restr}}_{\sP_e}))^\wedge_{\on{Sing}_e(\LS^{\on{restr}}_\sG/\LS^{\on{restr}}_{\sP_e})}$$
identifies with
$$\LS^{\on{restr}}_{Z_\sG(e)}\underset{\LS^{\on{restr}}_{\sH_e}}\times \on{Tot}(\on{C}^\cdot_{\on{et}}(X,W)_{\LS^{\on{restr}}_{\sH_e}})^\wedge_{\LS^{\on{restr}}_{\sH_e}}.$$

By left-lax $\BA^1$-equivariance, completeness is automatic; hence, it is enough to establish the isomorphism at the special fiber. 

\sssec{}

Thus, it suffices to show that the map
\begin{multline} \label{e:Tr restr map odd def}
\Tr\left({}'\!\Frob,
\QCoh\left(\LS^{\on{restr}}_{Z_\sG(e)}\underset{\LS^{\on{restr}}_{\sH_e}}\times \on{Tot}(\on{C}^\cdot_{\on{et}}(X,W)_{\LS^{\on{restr}}_{\sH_e}})^\wedge_{\LS^{\on{restr}}_{\sH_e}}\right)\right)\to \\
\to
\Tr\left({}'\!\Frob,\QCoh\left(\on{Tot}(\on{C}^\cdot_{\on{et}}(X,W)_{\LS^{\on{restr}}_{\sH_e}})^\wedge_{\LS^{\on{restr}}_{\sH_e}}\right)\right), 
\end{multline}
induced by 
\begin{equation} \label{e:Tr restr map odd def spc}
\on{Tot}(\on{C}^\cdot_{\on{et}}(X,W)_{\LS^{\on{restr}}_{\sH_e}})^\wedge_{\LS^{\on{restr}}_{\sH_e}}
\to \LS^{\on{restr}}_{Z_\sG(e)}\underset{\LS^{\on{restr}}_{\sH_e}}\times \on{Tot}(\on{C}^\cdot_{\on{et}}(X,W)_{\LS^{\on{restr}}_{\sH_e}})^\wedge_{\LS^{\on{restr}}_{\sH_e}},
\end{equation}
which is in turn induced by the section
$$\LS^{\on{restr}}_{\sH_e}\to \LS^{\on{restr}}_{Z_\sG(e)},$$
is an isomorphism. 

\sssec{}

Consider the prestacks 
\begin{equation} \label{e:Q and W}
\LS^{\on{restr}}_{Z_\sG(e)}\underset{\LS^{\on{restr}}_{\sH_e}}\times \on{Tot}(\on{C}^\cdot_{\on{et}}(X,W)_{\LS^{\on{restr}}_{\sH_e}})^\wedge_{\LS^{\on{restr}}_{\sH_e}}
\text{ and } \on{Tot}(\on{C}^\cdot_{\on{et}}(X,W)_{\LS^{\on{restr}}_{\sH_e}})^\wedge_{\LS^{\on{restr}}_{\sH_e}}
\end{equation} 
as equipped with their respective projections to 
$$\LS^{\on{restr}}_{Z_\sG(e)} \text{ and } \LS^{\on{restr}}_{\sH_e}.$$

\medskip

This makes the two $\QCoh(-)$ categories into objects of 
$$\QCoh(\LS^{\on{restr}}_{Z_\sG(e)} )\mmod \text{ and } \QCoh(\LS^{\on{restr}}_{\sH_e})\mmod,$$ 
respectively, in a way compatible with the action of ${}'\!\Frob$. 

\medskip

Consider the corresponding objects
\begin{multline} \label{e:Tr enh W big}
\Tr^{\on{enh}}\left({}'\!\Frob,
\QCoh\left(\LS^{\on{restr}}_{Z_\sG(e)}\underset{\LS^{\on{restr}}_{\sH_e}}\times \on{Tot}(\on{C}^\cdot_{\on{et}}(X,W)_{\LS^{\on{restr}}_{\sH_e}})^\wedge_{\LS^{\on{restr}}_{\sH_e}}\right)\right)
\in \\
\in \on{HH}_\bullet({}'\!\Frob,\QCoh(\LS^{\on{restr}}_{Z_\sG(e)}))\simeq \QCoh(\LS^{'\!\on{arithm}}_{Z_\sG(e)}).
\end{multline} 
and
\begin{multline} \label{e:Tr enh W small}
\Tr^{\on{enh}}\left({}'\!\Frob,\QCoh\left(\on{Tot}(\on{C}^\cdot_{\on{et}}(X,W)_{\LS^{\on{restr}}_{\sH_e}})^\wedge_{\LS^{\on{restr}}_{\sH_e}}\right)\right)\in \\
\in \on{HH}_\bullet({}'\!\Frob,\QCoh(\LS^{\on{restr}}_{\sH_e}))= \on{HH}_\bullet(\Frob,\QCoh(\LS^{\on{restr}}_{\sH_e}))\simeq
\QCoh(\LS^{\on{arithm}}_{\sH_e}).
\end{multline} 

Note that by the functoriality of the enhanced trace, the object \eqref{e:Tr enh W big} is isomorphic to the
pullback of \eqref{e:Tr enh W small} along the projection
$$\LS^{'\!\on{arithm}}_{Z_\sG(e)}\to \LS^{'\!\on{arithm}}_{H_e}\simeq \LS^{\on{arithm}}_{H_e}.$$

\sssec{}

We consider the action of $\BG_m\times \BG_m$ on the prestacks \eqref{e:Q and W} as in \secref{sss:GM sq}, where the left copy of $\BG_m$ acts on 
$\on{Tot}(\on{C}^\cdot_{\on{et}}(X,W)_{\LS^{\on{restr}}_{\sH_e}})$ by the \emph{inverse} of the standard character. 

\medskip

Consider also the underlying action on 
\begin{equation} \label{e:Q and W arithm}
\LS^{'\!\on{arithm}}_{Z_\sG(e)} \text{ and } \LS^{\on{arithm}}_{\sH_e}.
\end{equation} 

The objects \eqref{e:Tr enh W big} and  \eqref{e:Tr enh W small} are equivariant with respect to this action.

\sssec{} \label{sss:contr module}

Consider the diagonal copy 
$$'\BG_m:=\Delta(\BG_m)\subset \BG_m\times \BG_m.$$

\medskip

Since the action of $'\BG_m$ on the stacks \eqref{e:Q and W arithm} is \emph{contracting}, i.e., extends to an action of the monoid $\BA^1$, for an object
$$\CF\in \QCoh(\CY)^{'\BG_m}$$
it makes sense to ask whether it belongs to\footnote{We will think of this property of $\CF$ as also admitting a contraction.} 
$\QCoh(\CY)^{\on{left-}\!\BA^1}$ for
$$\CY=\LS^{'\!\on{arithm}}_{Z_\sG(e)} \text{ or } \LS^{\on{arithm}}_{\sH_e}.$$

\sssec{} \label{sss:contr module statement}

We will prove:

\medskip

\noindent{\bf Claim:} {\it The objects \eqref{e:Tr enh W big} and  \eqref{e:Tr enh W small} are left-lax $\BA^1$-equivariant.}

\medskip

The proof will be given in Sects. \ref{ss:contr sheaf}-\ref{ss:proof of Claim}. 
We will now show how the above claim implies the fact that \eqref{e:Tr restr map odd def} is an isomorphism. 

\sssec{}

Note that in the situation of \secref{sss:contr module}, it makes sense to consider the object
$$\CF_0\in \QCoh(\CY_0),$$
where:

\medskip

\begin{itemize}

\item $\CY_0$ is the fixed-point locus\footnote{I.e., the image of the idempotent $[0]\in \BA^1$ acting on $\CY$.} 
of $\BA^1$ on $\CY$;

\medskip

\item $\CF_0$ is the direct summand of $\CF|_{\CY_0}$ corresponding to the trivial character of $\BG_m$. 

\end{itemize}

\medskip

Now, by the argument from \cite[Sect. 3.7.5 and Remark 3.7.12]{GaLiRe}, we obtain that the map
$$\Gamma(\CY,\CF)\to \Gamma(\CY_0,\CF_0)$$
induced by the maps
$$\CY_0\to \CY \text{ and } \CF_0\to \CF|_{\CY_0},$$
is an isomorphism.

\sssec{}

Now the required assertion follows from the fact that the map
$$\LS^{\on{arithm}}_{\sH_e}\to \LS^{'\!\on{arithm}}_{Z_\sG(e)}$$
induces an isomorphism of the attracting loci: 

\medskip

Indeed, the map
$$\LS^{\on{restr}}_{\sH_e}\to \LS^{\on{restr}}_{Z_\sG(e)}$$
already induces an isomorphism of the attracting loci, see \secref{sss:attr Q}. 

\ssec{Contraction on the sheaf} \label{ss:contr sheaf}

In this subsection we will begin the proof of the claim from \secref{sss:contr module statement}. 

\sssec{} \label{sss:split the claim}

Since the object \eqref{e:Tr enh W big} is the pullback of \eqref{e:Tr enh W small}, it suffices to prove the 
assertion for the latter.

\medskip

Consider the projection and the section 
\begin{equation} \label{e:original contraction}
c_{\LS}:\LS^{\on{arithm}}_{\sH_e}\leftrightarrow \LS^{\on{arithm,0}}_{\sH_e}:s_{\LS}
\end{equation}
that arise from the $\BA^1$-action on $\LS^{\on{arithm}}_{\sH_e}$.

\medskip

We will prove:

\medskip

\noindent{\bf Claim':} {\it The object 
$$\Tr^{\on{enh}}\left({}'\!\Frob,\QCoh\left(\on{Tot}(\on{C}^\cdot_{\on{et}}(X,W)_{\LS^{\on{restr}}_{\sH_e}})^\wedge_{\LS^{\on{restr}}_{\sH_e}}\right)\right)\in
\QCoh(\LS^{\on{arithm}}_{\sH_e})^{'\BG_m}$$
admits a non-negative filtration with associated graded 
isomorphic to 
$$(c_{\LS})^*\circ 
(s_{\LS})^*\left(\Tr^{\on{enh}}\left({}'\!\Frob,\QCoh\left(\on{Tot}(\on{C}^\cdot_{\on{et}}(X,W)_{\LS^{\on{restr}}_{\sH_e}})^\wedge_{\LS^{\on{restr}}_{\sH_e}}\right)\right)\right).$$} 

\bigskip

And we will prove:

\bigskip

\noindent{\bf Claim'':} {\it The object 
$$(s_{\LS})^*\left(\Tr^{\on{enh}}\left({}'\!\Frob,\QCoh\left(\on{Tot}(\on{C}^\cdot_{\on{et}}(X,W)_{\LS^{\on{restr}}_{\sH_e}})^\wedge_{\LS^{\on{restr}}_{\sH_e}}\right)\right)\right)\in
\QCoh(\LS^{\on{arithm},0}_{\sH_e})^{'\BG_m}$$
is non-negatively graded.} 

\medskip

It is clear that Claim' and Claim'' $\Rightarrow$ Claim. In this subsection we will prove Claim'; Claim'' will be proved in \secref{ss:proof of Claim}. 

\sssec{} \label{sss:filtr prince}

Consider the following general principle: let $\CY$ be a prestack equipped with an action of the monoid $\BA^1$; denote by $\CY_0$ the
attracting locus, and by
$$\on{act}:\BA^1\times \CY\to \CY \text{ and } c_\CY:\CY\leftrightarrow \CY_0:s_\CY$$
the corresponding maps.

\medskip

Let $\CF$ be an object in $\QCoh(\CY)$. Suppose that $\CF$ can be equipped with a structure of left-lax equivariance with respect to 
$\BA^1$. Then it carries a canonical non-negative filtration with associated graded 
$$(c_\CY)^*\circ (s_\CY)^*(\CF).$$

Indeed, the corresponding $\BA^1$-family of objects in $\QCoh(\CY)$ is given by
\begin{equation} \label{e:act F}
\on{act}^*(\CF),
\end{equation} 
and the left-lax equivariant structure on \eqref{e:act F} (with respect to the action of $\BA^1$ on itself) is induced
by the left-lax equivariant structure on $\CF$.

\sssec{}

We apply the above paradigm to $\CY:=\LS^{\on{arithm}}_{\sH_e}$, and 
$$\CF:=\Tr^{\on{enh}}\left({}'\!\Frob,\QCoh\left(\on{Tot}(\on{C}^\cdot_{\on{et}}(X,W)_{\LS^{\on{restr}}_{\sH_e}})^\wedge_{\LS^{\on{restr}}_{\sH_e}}\right)\right).$$

We consider the structure of $\BG_m$-equivariance on $\CF$, induced by the action of the \emph{right} copy of $\BG_m$ in $\BG_m\times \BG_m$ on
$\on{C}^\cdot_{\on{et}}(X,W)_{\LS^{\on{restr}}_{\sH_e}}$. (We emphasize that this action comes from just the 
$\BZ^{\on{alg,wt}}$-action, \emph{without} the contribution of the left copy of
$\BG_m$, which has to do with dilations.)

\medskip

In order to apply the principle from \secref{sss:filtr prince}, we need to show that the above structure of $\BG_m$-equivariance on $\CF$ extends
to a structure of left-lax equivariance with respect to $\BA^1$.

\sssec{} \label{sss:coact biz}

By the same principle as in \secref{ss:pz grad}, in order to define the above structure of left-lax equivariance, it suffices to construct a co-action
of $\QCoh(\BA^1)$ on the category
\begin{equation} \label{e:QCoh W compl}
\QCoh\left(\on{Tot}(\on{C}^\cdot_{\on{et}}(X,W)_{\LS^{\on{restr,relev}}_{\sH_e}})^\wedge_{\LS^{\on{restr,relev}}_{\sH_e}}\right),
\end{equation} 
compatible with:

\medskip

\begin{itemize}

\item The action of $\BA^1$ on $\LS^{\on{restr}}_{\sH_e}$;

\medskip

\item The action of $'\!\Frob$,

\medskip

\item The action of $'\BG_m$, 

\end{itemize}

\medskip

\noindent with the crucial property that the co-action functor
\begin{multline} \label{e:co act W compl}
\QCoh\left(\on{Tot}(\on{C}^\cdot_{\on{et}}(X,W)_{\LS^{\on{restr,relev}}_{\sH_e}})^\wedge_{\LS^{\on{restr,relev}}_{\sH_e}}\right)\to \\
\to \QCoh\left(\on{Tot}(\on{C}^\cdot_{\on{et}}(X,W)_{\LS^{\on{restr,relev}}_{\sH_e}})^\wedge_{\LS^{\on{restr,relev}}_{\sH_e}}\right)\otimes \QCoh(\BA^1)
\end{multline} 
admits a continuous right adjoint. 

\sssec{}

Note that the prestack 
\begin{equation} \label{e:Tot W}
\on{Tot}(\on{C}^\cdot_{\on{et}}(X,W)_{\LS^{\on{restr,relev}}_{\sH_e}})
\end{equation}
carries an action of $\BA^1$ by the same principle as any stack of the form $\LS_\sH^{\on{restr,relev}}$, see 
\cite[Sect. 3.5]{GaLiRe}.

\medskip 

This defines a co-action of $\QCoh(\BA^1)$ on $\QCoh(\on{Tot}(\on{C}^\cdot_{\on{et}}(X,W)_{\LS^{\on{restr,relev}}_{\sH_e}})$ by taking
pullback. The corresponding functor
\begin{equation} \label{e:co act W}
\QCoh\left(\on{Tot}(\on{C}^\cdot_{\on{et}}(X,W)_{\LS^{\on{restr,relev}}_{\sH_e}})\right)
\to \QCoh\left(\on{Tot}(\on{C}^\cdot_{\on{et}}(X,W)_{\LS^{\on{restr,relev}}_{\sH_e}})\right)\otimes \QCoh(\BA^1)
\end{equation} 
admits a continuous right adjoint (given by pushforward; indeed, the corresponding action morphism  is schematic
by \cite[Proposition 3.6.7]{GaLiRe}). 

\sssec{}

Hence, in order to construct the co-action as in \secref{sss:coact biz}, it suffices to show that the functor \eqref{e:co act W} sends
$$\QCoh\left(\on{Tot}(\on{C}^\cdot_{\on{et}}(X,W)_{\LS^{\on{restr,relev}}_{\sH_e}})^\wedge_{\LS^{\on{restr,relev}}_{\sH_e}}\right)\subset
\QCoh\left(\on{Tot}(\on{C}^\cdot_{\on{et}}(X,W)_{\LS^{\on{restr,relev}}_{\sH_e}})\right)$$
to
\begin{multline*} 
\QCoh\left(\on{Tot}(\on{C}^\cdot_{\on{et}}(X,W)_{\LS^{\on{restr,relev}}_{\sH_e}})^\wedge_{\LS^{\on{restr,relev}}_{\sH_e}}\right)\otimes \QCoh(\BA^1)
\subset \\
\subset \QCoh\left(\on{Tot}(\on{C}^\cdot_{\on{et}}(X,W)_{\LS^{\on{restr,relev}}_{\sH_e}})\right)\otimes \QCoh(\BA^1).
\end{multline*}

\sssec{}

This amounts to the following geometric property: the pullback of 
$$\LS^{\on{restr,relev}}_{\sH_e} \overset{\text{0-sect}}\subset \on{Tot}(\on{C}^\cdot_{\on{et}}(X,W)_{\LS^{\on{restr,relev}}_{\sH_e}})$$
under the action map
$$\BA^1\times \on{Tot}(\on{C}^\cdot_{\on{et}}(X,W)_{\LS^{\on{restr,relev}}_{\sH_e}})\to \on{Tot}(\on{C}^\cdot_{\on{et}}(X,W)_{\LS^{\on{restr,relev}}_{\sH_e}})$$
coincides \emph{set-theoretically} with 
$$\BA^1\times \LS^{\on{restr,relev}}_{\sH_e} \overset{\on{id}\times \text{0-sect}}\subset \BA^1\times  \on{Tot}(\on{C}^\cdot_{\on{et}}(X,W)_{\LS^{\on{restr,relev}}_{\sH_e}}).$$

\sssec{}

Concretely, this amounts to the following:

\medskip

Fix a $\sk$-point $\sigma$ of $\LS^{\on{restr,relev}}_{\sH_e}$ for some $\sk\supset \ol\BQ_\ell$, and denote
$$\sigma^0:=c_{\LS}(\sigma)\in \LS^{\on{restr,relev,0}}_{\sH_e}.$$

\medskip

The $\BA^1$-action of \eqref{e:Tot W} gives rise to a map
\begin{equation} \label{e:map Fib H0 W}
H^0_{\on{et}}(X,W_\sigma)\to H^0_{\on{et}}(X,W_{\sigma^0}).
\end{equation} 

We need to show that the map \eqref{e:map Fib H0 W} is \emph{injective}. 

\sssec{}

Let $\CE$ be an object of $\qLisse^{\on{relev}}(X)^{\heartsuit,c}$, and let $\CE^0$ be its image under the
contraction. We claim that the corresponding map
$$H^0_{\on{et}}(X,\CE)\to H^0_{\on{et}}(X,\CE^0),$$
induced by the action of $[0]\in \BA^1$ on $\qLisse^{\on{relev}}(X)^{\heartsuit,c}$,
is injective.

\medskip

Let $\CE_{\on{triv}}$ be the maximal sub-object in $\CE$ isomorphic to the direct sum of copies of
the trivial local system.

\medskip

We have a commutative square
$$
\CD
H^0_{\on{et}}(X,\CE) @>>> H^0_{\on{et}}(X,\CE^0) \\
@AAA  @AAA  \\
H^0_{\on{et}}(X,\CE_{\on{triv}}) @>>> H^0_{\on{et}}(X,(\CE_{\on{triv}})^0),
\endCD
$$
in which:

\medskip

\begin{itemize}

\item The left vertical arrow is an isomorphism by the definition of $\CE_{\on{triv}}$;

\medskip

\item The bottom horizontal arrow is an isomorphism tautologically;

\medskip

\item The right vertical arrow is injective since $(\CE_{\on{triv}})^0\to \CE^0$ is an inclusion of a direct summand.

\end{itemize}

\bigskip

Hence, the top horizontal arrow is also injective, as desired. 

\ssec{Estimating the weights} \label{ss:proof of Claim}

In this subsection we will prove Claim'' from \secref{sss:split the claim}. 

\sssec{}

Fix a $\sk$-point $\sigma$ of $\LS^{\on{arithm,0}}_{\sH_e}$ for some $\sk\supset \ol\BQ_\ell$. It suffices to show that the characters of $'\BG_m$ acting on the fiber of
$$\Tr^{\on{enh}}\left({}'\!\Frob,\QCoh\left(\on{Tot}(\on{C}^\cdot_{\on{et}}(X,W)_{\LS^{\on{restr}}_{\sH_e}})^\wedge_{\LS^{\on{restr}}_{\sH_e}}\right)\right)$$
at $\sigma$ are non-negative. 

\medskip

Consider the $\sk$-vector space $\on{C}^\cdot_{\on{et}}(X,W_\sigma)$, and the category
$$\QCoh(\on{Tot}(\on{C}^\cdot_{\on{et}}(X,W_\sigma))^\wedge_0),$$
equipped with the action of ${}'\!\Frob$ and $'\BG_m$. 

\medskip

The above fiber identifies with
$$\Tr\left({}'\!\Frob,\QCoh(\on{Tot}(\on{C}^\cdot_{\on{et}}(X,W_\sigma))^\wedge_0)\right),$$
viewed as a representation of $'\BG_m$.

\sssec{}

Write 
$$\on{C}^\cdot_{\on{et}}(X,W_\sigma)=H^0_{\on{et}}(X,W_\sigma) \oplus \on{C}^{\geq 1}_{\on{et}}(X,W_\sigma).$$

We have
$$\on{Tot}(\on{C}^\cdot_{\on{et}}(X,W_\sigma))^\wedge_0\simeq 
\on{Tot}(H^0_{\on{et}}(X,W_\sigma))^\wedge_0 \times \on{Tot}(\on{C}^{\geq 1}_{\on{et}}(X,W_\sigma)),$$
and hence 
$$\QCoh(\on{Tot}(\on{C}^\cdot_{\on{et}}(X,W_\sigma))^\wedge_0) 
\simeq 
\QCoh\Bigl(\on{Tot}(H^0_{\on{et}}(X,W_\sigma))^\wedge_0\Bigr)\otimes \QCoh\Bigl(\on{Tot}(\on{C}^{\geq 1}_{\on{et}}(X,W_\sigma))\Bigr).$$

From here we obtain:
\begin{multline}  \label{e:Tr enh biz 1}
\Tr\left({}'\!\Frob,\QCoh(\on{Tot}(\on{C}^\cdot_{\on{et}}(X,W_\sigma))^\wedge_0)\right) \simeq \\
\simeq 
\Gamma\left(\on{Tot}((H^0_{\on{et}}(X,W_\sigma)^*)_{'\!\Frob}),\CO_{\on{Tot}((H^0_{\on{et}}(X,W_\sigma)^*)_{'\!\Frob})}\right) \otimes \\
\otimes \Gamma\left(\on{Tot}(\on{C}^{\geq 1}_{\on{et}}(X,W_\sigma))^{'\!\Frob},
\CO_{\on{Tot}(\on{C}^{\geq 1}_{\on{et}}(X,W_\sigma))^{'\!\Frob}}\right).
\end{multline} 

\sssec{}

We will show that the characters of $'\BG_m$ on both factors in the right-hand side \eqref{e:Tr enh biz 1} are non-negative. For that
it suffices to show that the characters of $'\BG_m$ on both 
\begin{equation} \label{e:0 coh}
H^0_{\on{et}}(X,W_\sigma)^*
\end{equation} 
and
\begin{equation} \label{e:>0 coh}
\on{C}^{\geq 1}_{\on{et}}(X,W_\sigma)
\end{equation}
are non-negative, for any $k$-point $\sigma$ of $\LS^{\on{restr,relev,0}}_{H_e}$, where the latter is as in \cite[Sect. 3.4.4]{GaLiRe}. 

\sssec{}

Note that for $\sigma$ as above, the vector spaces
$$H^i_{\on{et}}(X,W_\sigma)$$
are naturally graded by \emph{Frobenius weights}. 

\medskip

The character of $'\BG_m$ equals
$$(\text{Frob.wt})-1.$$

\sssec{}

Now, by \cite{De}, the Frobenius weights on $H^0_{\on{et}}(X,W_\sigma)$ are $0$. Hence, the $'\BG_m$-character on 
$H^0_{\on{et}}(X,W_\sigma)$ is $-1$, and hence on \eqref{e:0 coh} it is $1$. 

\medskip

Similarly, the Frobenius weights on $H^i_{\on{et}}(X,W_\sigma)$, $i>0$ are $\geq 1$. Hence, the $'\BG_m$-characters on \eqref{e:>0 coh} are $\geq 0$. 

\qed[\thmref{t:coeff e Frob odd new}(b)]

\section{Identification of characters} \label{s:epsilon}

\ssec{Proof of \thmref{t:epsilon factor}(a)}\label{ss:epsilon a}

In this subsection we recall the definition of the factors of Arthur's sign character, simultaneously proving that
they are trivial in the everywhere unramified situation. 

\sssec{}

Recall that we have fixed a semi-simple Weil local system $\sigma$ with respect to 
$H_{\bO}$. Taking the Jacobson-Morozov homomorphism $\phi_\bO:SL_2 \to \check{G}$,
we obtain a homomorphism
\[
\on{Aut}(\sigma) \times \on{Weil}(X) \times SL_2 \to \check{G}.
\]

\medskip We will write $\check{\fg}_{\sigma}$ for the resulting
representation of $\on{Aut}(\sigma) \times \on{Weil}(X) \times SL_2$ on the
vector space $\check{\fg}$.

\sssec{} \label{sss:Arth eps a}

Since $\sigma$ was assumed semi-simple, $\check{\fg}_{\sigma}$ is a semi-simple
representation of $\on{Aut}(\sigma) \times \on{Weil}(X) \times SL_2$.
Therefore, it breaks up as a direct sum
\begin{equation} \label{e:triple decomp}
\check{\fg}_{\sigma} = 
\underset{k}\bigoplus\, \lambda_k \otimes \mu_k \otimes \nu_k \otimes \on{mult}_k,
\end{equation} 

\noindent where the notation is essentially as in \cite{Ar}: 
$\lambda_k$ (resp. $\mu_k$, resp. $\nu_k$) is an irreducible representation of $\on{Aut}(\sigma)$ (resp. $\on{Weil}(X)$, resp. $SL_2$), while
$\on{mult}_k$ is the multiplicity space for 
$\lambda_k \otimes \mu_k \otimes \nu_k$.

\medskip 

Arthur's character $$\epsilon_\sigma^{\on{Arth}}:\on{Aut}(\sigma) \to \{\pm 1\}$$
is the product of 
$$\epsilon_k^{\on{Arth}}:\on{Aut}(\sigma) \to \{\pm 1\}$$
over the indices $k$. We will now specify the value of
$\epsilon_k^{\on{Arth}}$ for a given $k$. 

\sssec{}  \label{sss:Arth eps b}

As $\check{\fg}_{\sigma}$ admits an invariant symmetric bilinear form, there are two types of $k$: 

\medskip

\noindent{(a)} Those for which the summand $\lambda_k \otimes \mu_k \otimes \nu_k \otimes \on{mult}_k$ is self-dual;

\medskip

\noindent{(b)} Those for which the summand $\lambda_k \otimes \mu_k \otimes \nu_k \otimes \on{mult}_k$ is not self-dual;

\medskip

We have $\epsilon_k^{\on{Arth}}=1$ for $k$ of type (b). Thus, let $k$ be of type (a). 

\medskip

The factor $\lambda_k \otimes \mu_k \otimes \nu_k \otimes \on{mult}_k$
admits an invariant symmetric bilinear form, so each factor admits
a suitably invariant form with an even number of symmetric and symplectic
factors. 

\medskip 

We have $\epsilon_k^{\on{Arth}}=1$ unless the form on $\mu_k$ is symplectic \emph{and} the root number
$\epsilon(\mu_k,\frac{1}{2})$ equals $-1$, where we recall that 
$$\epsilon(\mu_k,\frac{1}{2}) = q^{-(g-1)\cdot \dim(\mu_k)}\cdot \det(-\Frob,\on{C}^\cdot_{\on{et}}(X,\mu_k))^{-1}.$$

\sssec{}  \label{sss:Arth eps c}

We claim, however, that \emph{if} $\mu_k$ is symplectic, then $\epsilon(\mu_k,\frac{1}{2})=1$. 

\medskip

Indeed, the Deligne-Laumon product formula \cite[Sect. 3]{Lau} implies that for the Weil local
system $\mu_k$ on $X$, we have
\[
\epsilon(\mu_k,\frac{1}{2}) = \prod_{x \in D} \det(\on{Frob}_x,\mu_k),
\]
\noindent where $D$ is a canonical divisor and we count points with
multiplicities in the product. 

\medskip

However, since $\mu_k$ is symplectic, the action of $\Frob_x$ on its fibers
has determinant $1$. 

\qed[\thmref{t:epsilon factor}(a)]

%$$\epsilon_k^{\on{Arth}}(g)=\det(g,\lambda_k)^{\dim(\on{mult}_k)}, \quad g\in \on{Aut}(\sigma).$$

\ssec{Proof of \thmref{t:epsilon factor}(b)}

\sssec{} \label{sss:the commutator}

Recall the following construction:

\medskip

Given an orthogonal vector space $V$, and a pair of commuting elements
$g_1,g_2\in O(V)$, we can construct an element 
$$\epsilon(g_1,g_2)\in \pm 1$$
as follows:

\medskip

Lift $g_i$ to an element $\wt{g}_i\in Pin(V)$, and consider $[\wt{g}_1,\wt{g}_2]$. This element
belongs to $$\on{ker}(Pin(V)\to O(V))\simeq \pm 1.$$ This is the sought-for element $\epsilon(g_1,g_2)$. 
It is easily seen to be independent of the choices.

\medskip

For future reference, we note:

\begin{lem} \label{l:orth dir sum} \hfill

\smallskip

\noindent{\em(a)} Let $L\subset V$ be a Lagrangian, and assume that $g_1$ and $g_2$ preserve $L$.
Then $\epsilon(g_1,g_2)=1$. 

\smallskip

\noindent{\em(b)} 
Let $V$ be an orthogonal sum $V\simeq V'\oplus V''$, and $g_i=(g'_i,g''_i)$ with
$\det(g'_1)=\det(g''_1)=1$. Then
$$\epsilon(g_1,g_2)=\epsilon(g'_1,g'_2)\cdot \epsilon(g''_1,g''_2).$$
\end{lem} 

\sssec{}

We now express the character $\epsilon_\sigma$ of \eqref{e:the character} explicitly
in terms of \secref{sss:the commutator}.

\medskip

Recall that $W = \cg^{-1}$ carries a symplectic form. Hence, 
$H_{\on{et}}^1(X,W_\sigma)$ carries an orthogonal form by Poincar\'e duality,
and $q^{-\frac{1}{2}}\cdot \on{Frob}$ preserves the form.
Given $g \in \on{Aut}(\sigma)$, we obtain a commuting orthogonal automorphism.

\medskip

We have
$$\epsilon_\sigma(g):=\epsilon(g,q^{-\frac{1}{2}}\cdot \on{Frob}).$$

\sssec{}

Decomposing $\cg_{\sigma}$ as in \secref{sss:Arth eps a}, we see that 
\begin{equation} \label{e:triple decomp bis}
W_{\sigma} \simeq \underset{k,\dim(\nu_k) \text{ is even}}\bigoplus\, 
\lambda_k \otimes \mu_k \otimes \on{mult}_k.
\end{equation}

We distinguish cases (a) and (b) for the index $k$ as in \secref{sss:Arth eps b}. 

\sssec{}

First, we claim that we can replace \eqref{e:triple decomp bis} by the direct sum of terms of type (a). 

\medskip

Indeed, consider the direct sum of terms corresponding to $k$ of type (b). It admits a Lagrangian, preserved by 
both $g$ and $\Frob$. Hence, so does the corresponding direct summand of $H_{\on{et}}^1(X,W_\sigma)$, and this Lagrangian 
is preserved by $g$ and $q^{-\frac{1}{2}}\cdot \on{Frob}$. 

\medskip

The assertion follows now from \lemref{l:orth dir sum}. (Note that for $g_i$ as in \lemref{l:orth dir sum}(a), we always have $\det(g_i)=1$.)

\sssec{}

We now fix $k$ of type (a), and consider the corresponding direct summand 
\begin{equation} \label{e:triple decomp bis k H1}
H^1_{\on{et}}(X,\mu_k)\otimes (\lambda_k\otimes \on{mult}_k)
\end{equation} 
of $H_{\on{et}}^1(X,W_\sigma)$. 

\medskip

Note that since $\nu_k$ is even-dimensional, the bilinear form on it is symplectic. Hence, an \emph{odd} number of factors in 
\begin{equation} \label{e:triple decomp bis k}
\lambda_k \otimes \mu_k \otimes \on{mult}_k
\end{equation} 
are symplectic, and \eqref{e:triple decomp bis k} is a symplectic direct summand of \eqref{e:triple decomp bis}. Hence,
\eqref{e:triple decomp bis k H1} 
is an orthogonal direct summand of $H_{\on{et}}^1(X,W_\sigma)$. 

\medskip

Using \lemref{l:orth dir sum}(b), we obtain that $\epsilon_\sigma$ equals the product of characters $\epsilon_k$, each computed 
by the recipe of \secref{sss:the commutator} on the corresponding factor \eqref{e:triple decomp bis k H1}, provided that
the determinant of $g$ on each factor equals $1$. 

%
%
%is also symplectic structures. Thus, \eqref{e:triple decomp bis} is an isomorphism
%of symplectic representations of 
%$\Aut(\sigma) \times \on{Weil}(X)$. 
%
%\medskip
%
%In particular, we find that \eqref{e:the character} is a product
%of characters 
%$$\epsilon_k:\on{Aut}(\sigma) \to \{\pm 1\}.$$
%
%We will show that $\epsilon_k$ is non-trivial \emph{only if} Arthur's condition's hold, i.e., if $\mu_k$ is symplectic and the root number
%$\epsilon(\mu_k,\frac{1}{2})$ equals $-1$. 
%
%\medskip
%
%However, as we have seen in \secref{sss:mu k}, the set of such $k$ is empty, so
%$\epsilon_k$ is trivial for all $k$. 

\sssec{} \label{sss:Pin an}

The character $\epsilon_k$ on $\Aut(\sigma)$ equals the value on
$$\Aut(\sigma) \times 1\subset \Aut(\sigma) \times \BZ$$
of the bilinear form 
\[
\Aut(\sigma) \times \BZ \overset{\on{id}\times q^{-\frac{1}{2}}\cdot \on{Frob}}\longrightarrow \Aut_{\on{form}}(\lambda_k \otimes \on{mult}_k)
\times \Aut_{\on{form}}(H_{\on{et}}^1(X,\mu_k)) \xrightarrow{B} \mu_2,
\]
where:

\medskip

\begin{itemize}

\item The notation $\Aut_{\on{form}}$ stands for the group of automorphisms of a given vector
space preserving the relevant bilinear form;

\medskip

\item For $g \in \Aut_{\on{form}}(\lambda_k \otimes \on{mult}_k)$
and $h \in \Aut_{\on{form}}(H_{\on{et}}^1(X,\mu_k))$, the value $B(g,h)$ is computed by the recipe of \secref{sss:the commutator},
where we view $g \otimes \on{id}$ and $\on{id} \otimes h$ as commuting automorphisms
of the orthogonal space $\lambda_k \otimes H_{\on{et}}^1(X,\mu_k) \otimes
\on{mult}_k$.

\end{itemize} 

\medskip 

The pairing $B$ considered above is constant on connected
components, and the latter are products of connected components of
$\Aut_{\on{form}}(\lambda_k \otimes \on{mult}_k)$ and
$\Aut_{\on{form}}(H_{\on{et}}^1(X,\mu_k))$, respectively. 
Moreover, $B$ is trivial when either factor is the component of the 
identity.

\medskip

Therefore, the pairing is trivial unless 
the form on $\lambda_k \otimes \on{mult}_k$ is symmetric,
which forces the form on $\mu_k$ to be symplectic. 

\medskip

Furthermore, for $\epsilon_k$ to be non-trivial, the element $q^{-\frac{1}{2}}\cdot \on{Frob}\in O(H_{\on{et}}^1(X,\mu_k))$
should lie outside the identity component, i.e., must have determinant $-1$. Note, however, that since 
$H_{\on{et}}^1(X,\mu_k)$ is even-dimensional,
$$\det(q^{-\frac{1}{2}}\cdot \on{Frob},H_{\on{et}}^1(X,\mu_k))=\det(-q^{-\frac{1}{2}}\cdot \on{Frob},H_{\on{et}}^1(X,\mu_k)).$$

Now, since $\mu_k$ is symplectic and irreducible,
$$\det(-q^{-\frac{1}{2}}\cdot \on{Frob},H_{\on{et}}^1(X,\mu_k))=
q^{-(g-1)\cdot \dim(\mu_k)}\cdot \det(-\Frob,\on{C}^\cdot_{\on{et}}(X,\mu_k))^{-1}=\epsilon(\mu_k,\frac{1}{2}).$$

However, we have seen in \secref{sss:Arth eps c} that for $\mu_k$ symplectic, the latter determinant equals $1$. 

\sssec{}

Finally, we claim that for every $k$ and $g$ as in \secref{sss:Pin an}, the determinant of $g\otimes \on{id}$ equals
$$(\det(g,\lambda_k\otimes \on{mult}_k))^{\dim(H^1_{\on{et}}(X,\mu_k))},$$
and the assertion follows from the fact that $\dim(H^1_{\on{et}}(X,\mu_k))$ is even. 

\qed[\thmref{t:epsilon factor}(b)]

%\begin{rem}
%
%We note that the equality
%$$\epsilon_k=\epsilon^{\on{Arth}}_k$$
%holds for all $k$ that $\mu_k$ is symplectic even if $\epsilon(\mu_k,\frac{1}{2})$ were equal to $-1$.  
%
%\medskip
%
%Indeed, let $V_1$ and $V_2$ be a pair of orthogonal vector space. Consider the pairing:
%$$O(V_1) \times O(V_2) \to \mu_2$$
%as in \secref{sss:the commutator}. As was noted above, it factors as 
%$$O(V_1) \times O(V_2) \to \pi_0(O(V_1))\times \pi_0(O(V_2))\overset{B_0}\to \mu_2,$$
%and its only possibly non-trivial value is on the element
%\begin{equation} \label{e:odd odd}
%\on{odd}\times \on{odd}\in \pi_0(O(V_1))\times \pi_0(O(V_2)).
%\end{equation} 
%
%Now, an elementary calculation shows that if one of the vector spaces $V_1$ and $V_2$ is even-dimensional,
%then the pairing value of $B_0$ on the element \eqref{e:odd odd} is $-1$. 
%
%\medskip
%
%We apply this observation to $V_1=\lambda_k\otimes \on{mult}_k$ and $V_2=\mu_k$, while noting
%that the latter \emph{is} even-dimensional. Hence, if $\epsilon(\mu_k,\frac{1}{2})$ were $-1$, then 
%$\epsilon_k(g)$ would also be $-1$ if and only if the element
%$$g\otimes \on{id}_{\on{mult}_k}\in O(\lambda_k\otimes \on{mult}_k)$$
%projected to $\on{odd}\in \pi_0(O(\lambda_k\otimes \on{mult}_k))$, i.e., if
%$\det(g,\lambda_k)^{\dim(\on{mult}_k)}$ were $-1$, which would mean that $\epsilon^{\on{Arth}}_k(g)=-1$. 
%
%\end{rem} 

\ssec{Proof of \thmref{t:line bundle triv}} \label{ss:bootstrap}

The strategy of the proof will be the following: we will first show that
\begin{equation} \label{e:push forward line bundle}
\fr_*(\CL_\bO)\in \QCoh(\LS^{\on{arithm,coarse}}_{H_\bO})
\end{equation}
is a line bundle; denote it by $\CL_\bO^{\on{coarse}}$.

\medskip

In the course of the proof, we will also show that the resulting map
\begin{equation} \label{e:push forward line bundle bis}
\fr^*(\CL_\bO^{\on{coarse}})\to \CL_\bO
\end{equation}
is an isomorphism, see \secref{sss:play line bundles}.

\sssec{}

First, we claim:

\begin{lem} \label{l:push forward line coh}
The object \eqref{e:push forward line bundle} has coherent cohomologies.
\end{lem}

\begin{proof}

This is a general property of objects $\CF\in \QCoh(Y/H)$, where:

\medskip

\begin{itemize}

\item $Y$ is an affine scheme;

\medskip

\item $H$ is a reductive group;

\medskip

\item $\CF$ has coherent cohomologies.

\end{itemize}

\end{proof}

\sssec{} \label{sss:play line bundles}

Since the object \eqref{e:push forward line bundle} is a priori cohomologically bounded above, and using \lemref{l:push forward line coh},
by the Nakayama lemma, in order to show that it is a line bundle, it suffices to show that its (derived) *-fiber at every point
$\ol\sigma\in \LS^{\on{arithm,coarse}}_{H_\bO}$ is isomorphic to the residue field (i.e., $\ol\BQ_\ell$).

\medskip

To prove the latter, by base change, it suffices to show that 
\begin{equation} \label{e:line bundle on fiber}
\CL_\bO|_{\LS^{\on{arithm}}_{H_\bO,\ol\sigma}}\simeq \CO_{\LS^{\on{arithm}}_{H_\bO,\ol\sigma}},
\end{equation}
where
$$\LS^{\on{arithm}}_{H_\bO,\ol\sigma}:=\on{pt}\underset{\LS^{\on{arithm,coarse}}_{H_\bO}}\times \LS^{\on{arithm}}_{H_\bO}.$$

Note that once we prove that, we would obtain that the map \eqref{e:push forward line bundle bis} is an isomorphism on $\LS^{\on{arithm}}_{H_\bO,\ol\sigma}$
(for every $\ol\sigma$) and, hence, is an isomorphism, again by the Nakayama lemma. 

\sssec{}

Let $Y$ and $H$ be as in \lemref{l:push forward line coh}. Let $Y'\subset Y$ be an $H$-invariant closed subscheme that
contains all closed $H$-orbits. Let $\CL$ be a line bundle on $Y/H$. 

\begin{lem} \label{l:line bundle trivial}
Assume that $\CL':=\CL|_{Y'/H}$ is trivial. Then $\CL$ is trivial.
\end{lem}

\sssec{}

Let us show how \lemref{l:line bundle trivial} implies \eqref{e:line bundle on fiber}. 

\medskip

We take $H=H_\bO$ and $Y/H:=\LS^{\on{arithm}}_{H_\bO,\ol\sigma}$. We take 
$$Y'/H=\on{pt}/\on{Aut}(\sigma),$$ 
where $\sigma$ is the unique (up to isomorphism) closed point of $\LS^{\on{arithm}}_{H_\bO}$
that maps to $\ol\sigma$. 

\medskip

Now, the datum of $\CL_\bO|_{\on{pt}/\on{Aut}(\sigma)}$ is encoded by a character of $\on{Aut}(\sigma)$.
However, \thmref{t:epsilon factor}(b) says that this character is trivial.

\qed[\thmref{t:line bundle triv}]

\sssec{Proof of \lemref{l:line bundle trivial}}

Since $H$ is reductive, the map
$$\Gamma(Y/H,\CL)\to \Gamma(Y'/H,\CL|_{Y'/H})$$
is surjective on $H^0$.

\medskip

Choose an isomorphism 
$$\CL|_{Y'/H}\simeq \CO_{Y'/H},$$
and lift the corresponding section to a section of $\CL$. We claim that the resulting map
$$\CO_{Y/H}\to \CL$$
is an isomorphism.

\medskip

Indeed, denote the cone of the above map by $\CK$. This is an object of $\QCoh(Y/H)$ with coherent cohomologies,
whose *-restriction to $Y'/H$ is zero. Hence, by the Nakayama lemma, $\CK$ vanishes on some Zariski neighborhood
of $Y'/H$. 

\medskip

Let $Y''/H$ denote the set-theoretic support of $\CK$. We obtain that $Y''$ is a closed subscheme of $Y$ with $Y''\cap Y'=\emptyset$.
Suppose that $Y''\neq \emptyset$. Then $Y''$ contains a closed $H$-orbit. This is contradiction, since $Y'$ was assumed to contain all 
closed $H$-orbits. 

\qed[\lemref{l:line bundle trivial}]

\newpage 

\appendix

\section{Clifford modules and the spin gerbe} \label{s:spin}

In this section we will be working over an algebraically closed field $\sk$ of characteristic $0$. 

\medskip

We show how to render the theory of Clifford modules and associated spin gerbes to the setting when instead
of an orthogonal vector bundle, we are dealing with a \emph{generalized vector bundle}, over a derived base. 

\ssec{The notion of generalized orthogonal vector bundle} \label{ss:orth}

\sssec{} \label{sss:ampltd -1,1}

Let $S$ be a derived affine scheme, and let $\CE$ be an object of $\on{Perf}(S)$ of Tor-amplitude $[-1,1]$.
By the Nakayama lemma, any such $\CE$ can be represented by a complex
\begin{equation} \label{e:present}
\CE^{-1}\to \CE^0\to \CE^1,
\end{equation}
where $\CE^i$ are \emph{vector bundles}\footnote{In the context of derived algebraic geometry,
being a complex means that the composite map $\CE^{-1}\to \CE^1$ is equipped with a null-homotopy.}. 
We will call such $\CE$ a \emph{generalized vector bundle} on $S$. 

\medskip

We shall say that $\CE$ is \emph{even-dimensional} if the Euler characteristic of its fibers, which is the same as
$$\on{rk}(\CE^0)-\on{rk}(\CE^1)-\on{rk}(\CE^{-1}),$$ 
is even. 

%\sssec{} \label{sss:realize by ft}
%
%Suppose that $S$ is $n$-coconnective (i.e., its structure sheaf is concentrated in cohomological degrees $\geq -n$). 
%Then we can find a map
%$$S\to S',$$
%where $S'$ is an $n$-coconnective affine scheme \emph{of finite type}, such that $\CE$ is the pullback of a generalized vector bundle
%$\CE'$ on $S'$.
%
%\medskip
%
%The same applies to maps between generalized vector bundles. 

\sssec{}  \label{sss:orth}

Since $\on{char}(\sk)=0$, we identify 
$$\Sym^2(E)\simeq (\CE\otimes \CE)^{S^2}$$
via the symmetrization map.

\medskip

By an \emph{orthogonal structure} on $\CE$ we will mean a map
$$Q:\Sym^2(\CE)\to \CO_S,$$
such that the resulting bilinear form 
$$B:\CE\otimes \CE\to \CO_S$$
identifies $\CE$ with its dual. 

\medskip

We will call the pair $(\CE,Q)$ a \emph{generalized orthogonal vector bundle} on $S$. 

\sssec{}

A particular case of the above situation is when $\CE$ is a vector bundle on $S$, equipped with an orthogonal 
structure in the usual sense. 

\sssec{} \label{sss:deg orth}

Another (in some sense, degenerate) example is 
$$\CE\simeq \CV[1]\oplus \CV^*[-1],$$
where $\CV$ is a vector bundle on $S$.

\medskip

The quadratic form is given by the canonical pairing between $\CV$ and $\CV^*$. 

\sssec{} \label{sss:orth stack}

The above notions generalize automatically to the case when an affine scheme $S$ is replaced by any 
prestack $\CY$ by the procedure of right Kan extension (i.e., by restricting to affine schemes mapping to $\CY$). 

\sssec{}

We have the following structural result:

\begin{prop} \label{p:orth induced from q-smooth}
Let $(\CE,Q)$ be a generalized orthogonal vector bundle on an affine derived scheme $S$. Then
\'etale-locally on $S$, there
exists a quasi-smooth derived scheme $S_0$ and $S\to S_0$ such that $(\CE,Q)$ is isomorphic to
the pullback of a generalized orthogonal vector bundle $(\CE_0,Q_0)$ on $S_0$.
\end{prop} 

\begin{proof}

A standard argument shows that the functor on derived affine schemes that sends $S$ to the $\infty$-groupoid of
generalized orthogonal vector bundles on it is representable by a (derived) 3-Artin stack (see \cite[Chapter 2, Sect. 4.1]{GaRo1}
for what this means), to be denoted $\on{GenOrth}$. 

\medskip

Moreover, deformation theory shows that $\on{GenOrth}$ is \emph{quasi-smooth}, i.e., that it can be smoothly covered
by a quasi-smooth affine scheme (equivalently, any derived affine scheme that maps smoothly to $\on{GenOrth}$ is
quasi-smooth).

\medskip

This implies the assertion of the proposition. 

\end{proof}

\ssec{Isotropic and Lagrangian (generalized) subbundles}

In this subsection, we continue to assume that $S$ is a derived affine scheme, and $(\CE,Q)$ is a generalized
orthogonal vector bundle on it. 

\sssec{} \label{sss:isotropic}

Let $\CF$ be another generalized vector bundle equipped with a map
\begin{equation} \label{e:pre-pre-Lagr}
\CF\to \CE.
\end{equation}

We shall say that \eqref{e:pre-pre-Lagr} is \emph{isotropic} if the composition
\begin{equation} \label{e:pre-Lagr}
\CF\to \CE\to \CF^*
\end{equation}
is equipped with a null-homotopy, 
where the second arrow is the dual of \eqref{e:pre-pre-Lagr} with respect to $\CE\overset{Q}\simeq \CE^*$.

\sssec{}

We shall say that \eqref{e:pre-pre-Lagr} is \emph{Lagrangian} if \eqref{e:pre-Lagr} is a fiber sequence.
(Note that while being isotropic is an \emph{extra datum} for the map \eqref{e:pre-pre-Lagr}, being Lagrangian
is a \emph{property} of an isotropic subbundle.) 

\medskip

Evidently, a Lagrangian can exist only if $\CE$ is even-dimensional. 

\sssec{}

We note:

\medskip

\begin{lem} \label{l:good isotr} Let $\CF\to \CE$ be isotropic (resp., Lagrangian). 

\smallskip

\noindent{\em(a)} Assume that $\CF$ is of Tor-amplitude $[0,1]$ and 
$\on{Fib}(\on{coFib}(\CF\to \CE)\to \CF^*)$ is a vector bundle. Then $\on{coFib}(\CF\to \CE)$ is of Tor-amplitude $[-1,0]$.

\smallskip

\noindent{\em(b)} Assume that $\CF[1]$ is a vector bundle and $\on{coFib}(\CF\to \CE)$ is of Tor-amplitude $[-1,0]$.
Then $\on{Fib}(\on{coFib}(\CF\to \CE)\to \CF^*)$ is also a vector bundle. 

\end{lem}

\medskip 

We shall say that an isotropic $\CF\to \CE$ is good (resp., very good) if it satisfies the conditions 
of \lemref{l:good isotr}(a) (resp., (b)). 

\medskip

Note that if $\CF\to \CE$ is Lagrangian and of Tor-amplitude $[0,1]$, 
it is automatically good. 

\sssec{} \label{sss:sp present}

Let $\CF\to \CE$ be a very good isotropic. Then 
$\CE$ acquires an explicit presentation \eqref{e:present} with $\CE^1=\CF[1]$, $\CE^{-1}=\CF^*[-1]$ and 
$$\CE^0=\on{Fib}(\on{coFib}(\CF\to \CE)\to \CF^*).$$

In this case $Q$ induces a structure of orthogonal vector bundle on $\CE^0$. We will call such a presentation of
$\CE$ \emph{special}. 

\medskip

In other words, a special presentation \eqref{e:present} is one for which: 

\medskip

\begin{itemize}

\item $\CE^1[-1]$, viewed as mapping to $\CE$, is equipped with an isotropic structure;

\medskip

\item $Q$ identifies $\CE^{-1}$ with the dual of $\CE^1$;

\medskip

\item $Q$ induces an orthogonal structure on $\CE^0$.

\end{itemize}

\sssec{} \label{sss:sp isotropic}

Note also that any $\CE$ admits a very good isotropic: indeed, let $\CE^1$ be a vector bundle, equipped with a map
$$\CE^1[-1]\to \CE$$
that is surjective on $H^1$. 

\medskip

Then $\CF:=\CE^1[-1]$, equipped with its map to $\CE$, has an isotropic structure (albeit, non-canonical), since $S$ is affine. And 
it is automatically very good. 

\sssec{} \label{sss:domination}

Let $\alpha:\CF\to \CE$ be a very good isotropic. We shall say that another very good isotropic $\alpha':\CF'\to \CE$ \emph{dominates} it
if $\alpha'=\alpha\circ \beta$, where $\beta:\CF'\to \CF$ is such that $\on{Fib}(\beta)[1]$ is a vector bundle. 

\medskip

Note that in this case the corresponding orthogonal vector bundles $\CE^0$ and $\CE'{}^0$ are related as follows:
$\CK:=\on{Fib}(\beta)[1]$ is an isotropic subbundle in $\CE'{}^0$ and 
$$\CE^0\simeq \CK^\perp/\CK.$$

\medskip

Note also that given two very good isotropics
$$\CF \to \CE \leftarrow \CF',$$
we can find a third one that dominates both.

%\sssec{}
%
%Note that given a good isotropic subbundle $\CF\to \CE$, for a vector bundle $\CE^0$ and a map
%$$\CE^0[-1]\overset{\alpha}\to \CF$$
%such that $\on{coFib}(\CE^0[-1]\to \CF)$ is a vector bundle (i.e., $\alpha$ is surjective on $H^1$), 
%the composite map
%$$\CE^0[-1]\overset{\alpha}\to \CF\to \CE$$
%is special.

\sssec{} \label{sss:sp Lagr}

Note also that if $\CE$ is even-dimensional, given a special presentation \eqref{e:present}, \'etale-locally on $S$, we can
extend it to a good Lagrangian
$$\CL\to \CE.$$

Namely, a choice of $\CL$ is determined by a choice of a Lagrangian $\CL^0$ in $\CE^0$. We will call such Lagrangians 
\emph{special}.

\medskip

Combining with \secref{sss:sp isotropic}, we obtain: 

\begin{cor} \label{c:good Lagr}
Any even-dimensional $(\CE,Q)$ admits a good Lagrangian \'etale-locally on $S$. 
\end{cor}

\begin{rem} \label{r:sp Lagr}
Note that any good Lagrangian $\CL\to \CE$ can be realized as a special Lagrangian: namely choose a
vector bundle $\CE^1$ and a map $\CE^1[-1]\to \CL$ that is surjective on $H^1$.
\end{rem} 

\ssec{The Clifford algebra and modules} \label{ss:Cliff}

Let $(S,\CE,Q)$ be as in \secref{ss:orth}. 

\sssec{}

Let 
$$\on{Cliff}(\CE,Q)\in \on{AssocAlg}(\QCoh(S))$$
be the Clifford algebra corresponding to $(\CE,Q)$. I.e., $\on{Cliff}(\CE,Q)$ is the universal enveloping algebra 
of the Lie super algebra object (in the symmetric monoidal category $\QCoh(S)$) 
$$\CO_S\oplus \CE,$$
with the only non-zero component of the Lie bracket given by $Q$. 

\medskip

Consider the category
$$\on{Cliff}(\CE,Q)\mod\in \QCoh(S)\mmod.$$

We are going to define a full subcategory
\begin{equation} \label{e:Spin subcat}
 \on{Cliff}(\CE,Q)\mod_0\subset \on{Cliff}(\CE,Q)\mod.
\end{equation} 

The role of this subcategory is to get rid of the ``extra directions" that have to do with $H^1(\CE)$, see the examples in
\secref{sss:examples Spin}. 

\sssec{} 

Choose a very good isotropic
\begin{equation} \label{e:sp isotrop}
\CE^1[-1]\to \CE,
\end{equation} 
where $\CE^1$ is a vector bundle (see \secref{sss:sp isotropic}). 

\medskip

In particular, \eqref{e:sp isotrop} gives rise to a map
of associative algebras
\begin{equation} \label{e:Lambda bullet}
\Lambda(\CE^1[-1]):=\underset{n}\oplus\, \Sym^n(\CE^1)[-n]\to \on{Cliff}(\CE,Q).
\end{equation} 

\sssec{} \label{sss:Spin subcat} 

We let \eqref{e:Spin subcat} be equal to
$$\on{Cliff}(\CE,Q)\mod\underset{\Lambda(\CE^1[-1])\mod}\times \Lambda(\CE^1[-1])\mod_0,$$
where:

\medskip

\begin{itemize}

\item  $\on{Cliff}(\CE,Q)\mod\to \Lambda(\CE^1[-1])\mod$ is given by restriction along \eqref{e:Lambda bullet};

\medskip

\item $\Lambda(\CE^1[-1])\mod_0\subset \Lambda(\CE^1[-1])\mod$ is the full subcategory consisting of modules on which 
the generators act locally nilpotently. Equivalently, this is full subcategory generated by the image of the functor
$$\QCoh(S)\to  \Lambda(\CE^1[-1])\mod,$$
given by the augmentation\footnote{Indeed, inclusion in one direction is obvious. For the inclusion in the opposite direction, we can (locally)
reduce to the case when $\CE^1\simeq \CO_S$ with generator $t$, and apply localization with respect to $t$.}. 

\end{itemize}

\bigskip

We will shortly see that this definition is independent of the choice of \eqref{e:sp isotrop}.

\sssec{Example} \label{sss:examples Spin}

Suppose that $\CE$ is an orthogonal vector bundle. Then the inclusion 
\eqref{e:Spin subcat} is an equality.

\medskip

Now let $\CE$ be as in \secref{sss:deg orth}. In this case, the functor
$$\QCoh(S)\to \on{Cliff}(\CE,Q)\mod_0, \quad \CO_S\mapsto \Lambda(\CV[1])
\simeq \on{Cliff}(\CE,Q)\underset{\Lambda(\CV^*[-1])}\otimes \CO_S$$
is an equivalence (by Kashiwara's theorem). 

\sssec{}

We note the following (see \cite[Lemma 21.4.6]{AGKRRV1}):  

\begin{lem} \label{l:test by pts}
Let $S$ be eventually coconnective and locally of almost finite type. Then an object of $\on{Cliff}(\CE,Q)\mod$ belongs to $ \on{Cliff}(\CE,Q)\mod_0$
if so does its pullback for every geometric point $\Spec(\sk')\to S$. 
\end{lem} 

\sssec{}

We now claim: 

\begin{prop} \label{p:ind 0}
The subcategory \eqref{e:Spin subcat} is independent of the choice of \eqref{e:sp isotrop}.
\end{prop}

\begin{proof}

By \propref{p:orth induced from q-smooth}, we can assume that $S$ is quasi-smooth. In particular, it is 
eventually coconnective and almost of finite type. Now \lemref{l:test by pts} allows us to assume that $S=\Spec(\sk')$, 
where $\sk'$ is a field. 

\medskip

In the latter case, the assertion follows from the analysis in \ref{sss:examples Spin}. 

\end{proof} 

\sssec{}

Recall (see \secref{sss:sp present}) that a choice of \eqref{e:sp isotrop} gives rise to a special 
presentation \eqref{e:present}. We claim:

\begin{prop} \label{p:Cliff 0 expl}
The functor
$$\on{Cliff}(\CE,Q)\mod_0\to \on{Cliff}(\CE^0,Q)\mod, \quad \CM\mapsto \Hom_{\Lambda(\CE^1[-1])}(\CO_S,\CM)$$
is an equivalence.
\end{prop} 

The proof is given in \secref{ss:Cliff 0 expl} below.

\sssec{Example} \label{sss:p:Cliff 0 expl}

Let us be given another very good isotropic $\CE'{}^1[-1]\to \CE$ that dominates $\CE^1[-1]\to \CE$:
$$0\to \CK\to \CE'{}^1\to \CE^1\to 0$$
see \secref{sss:domination}. 

\medskip

It is easy to see that the resulting equivalence
$$\on{Cliff}(\CE'{}^0,Q)\mod \simeq \on{Cliff}(\CE,Q)\mod_0 \simeq \on{Cliff}(\CE^0,Q)\mod$$
is given by
$$\CM\mapsto \Hom_{\Lambda(\CK)}(\CO_S,\CM).$$

\ssec{Proof of \propref{p:Cliff 0 expl}} \label{ss:Cliff 0 expl}

\sssec{} \label{sss:inv to E0} 

First, we claim that the functor in the proposition admits a left adjoint. Namely, it is given by 
\begin{equation} \label{e:Lagr functor}
\left(\on{Cliff}(\CE,Q)\underset{\on{Cliff}(\CE^{0,1},Q)}\otimes \on{Cliff}(\CE^0,Q)\right)\underset{\on{Cliff}(\CE^0,Q)}\otimes -,
\end{equation} 
where:

\medskip

\begin{itemize}

\item $\CE^{0,1}:=\on{Fib}(\CE\to \CE^{-1}[1])$; 

\medskip

\item $\on{Cliff}(\CE^{0,1},Q)$ is a Clifford algebra on $\CE^{0,1}$, which we view as a \emph{degenerate} 
generalized orthogonal vector bundle.

%\medskip
%
%\item The map 
%\begin{equation} \label{e:Cliff 01}
%\on{Cliff}(\CE^{0,1},Q)\to \on{Cliff}(\CE^0,Q)
%\end{equation} 
%is induced by the projection $\CE^{0,1}\to \CE^0$.

\end{itemize}

The adjunction follows from the isomorphism
$$\on{Cliff}(\CE^{0,1},Q)\underset{\Lambda(\CE^1[-1])}\otimes \CO_S\simeq \on{Cliff}(\CE^0,Q).$$

\sssec{}

Thus, we have to show that the unit and the counit of the adjunction are isomorphisms. 

\sssec{} \label{sss:isom via fib}

As in the proof of \propref{p:ind 0}, we reduce to the case when $S$ is eventually coconnective
and almost of finite type. In this case,
the property of a map to be an isomorphism can be tested by taking fibers at geometric
points. 

\medskip

This reduces the assertion to the case when $S=\Spec(\sk')$, where $\sk'$ is a field. Now, the assertion 
is obtained by combining the two examples from \secref{sss:examples Spin}.

\qed[\propref{p:Cliff 0 expl}]

\ssec{The spin gerbe}

In this subsection we will assume that $\CE$ is even dimensional.

\sssec{}

Let $\CL\to \CE$ be a good Lagrangian.  We claim:

\begin{prop} \label{p:Clliff good Lagr}
In the above notations, the functor
$$\on{Cliff}(\CE,Q)\mod_0\to \QCoh(S), \quad \CM\mapsto \Hom_{\Lambda(\CL)}(\CO_S,\CM)$$
is an equivalence with inverse
\begin{equation} \label{e:Spin module}
\CF\mapsto \on{Cliff}(\CE,Q)\underset{\Lambda(\CL)}\otimes \CF.
\end{equation} 
\end{prop} 

\begin{proof}

By Remark \ref{r:sp Lagr}, we can realize $\CL$ as a special Lagrangian corresponding to
$$\CE^1[-1]\to \CE$$  
as in \eqref{e:sp isotrop} and a Lagrangian $\CL^0\to \CE^0$. 

\medskip

By \propref{p:Cliff 0 expl}, the assertion reduces to the case when $\CE=\CE^0$ and $\CL=\CL^0$, 
in which case it is well-known. 

\end{proof} 

\sssec{}

Note that the equivalence of \propref{p:Clliff good Lagr} endows $\on{Cliff}(\CE,Q)\mod_0$ with a t-structure. This
t-structure is independent of the choice of a good Lagrangian by \secref{sss:p:Cliff 0 expl}. 

\sssec{} \label{sss:spin gerbe} 

Thus, we obtain that $\on{Cliff}(\CE,Q)\mod_0$
is \'etale-locally equivalent to $\QCoh(S)$ (moreover, in a way compatible with the t-structure).

\medskip

I.e., it corresponds to an \'etale $\BG_m$-gerbe on $S$, to be denoted $\CG^{\on{Spin}}_{\CE,Q}$:
\begin{equation} \label{e:Spin gerbe}
\on{Cliff}(\CE,Q)\mod_0\simeq \QCoh(S)_{\CG^{\on{Spin}}_{\CE,Q}}.
\end{equation} 
We will refer
to it as the \emph{spin gerbe} associated to $(\CE,Q)$. 

\medskip

As we shall see shortly (namely, in \secref{sss:Spin gerbe sq zero}), the square of $\CG^{\on{Spin}}_{\CE,Q}$ is canonically trivialized. Hence, $\CG^{\on{Spin}}_{\CE,Q}$
is in fact an \'etale $\mu_2$-gerbe. 

\sssec{} \label{sss:spin gerbe stack}

This discussion carries over to the case when an affine scheme $S$ is replaced by an arbitrary prestack $\CY$. I.e.,
to a generalized orthogonal vector bundle $(\CE,Q)$ on $\CY$ we can canonically associate an \'etale $\mu_2$-gerbe 
$\CG^{\on{Spin}}_{\CE,Q}$ on $\CY$, so that
\begin{equation} \label{e:Spin gerbe stack}
\on{Cliff}(\CE,Q)\mod_0 \simeq \QCoh(\CY)_{\CG^{\on{Spin}}_{\CE,Q}}.
\end{equation} 

\begin{rem}

The construction of the spin gerbe for generalized orthogonal bundles has been previously carried out
by N.~Kuhn in \cite{Ku}, using different methods.

\end{rem} 

\ssec{Self-duality and square-triviality} \label{ss:Cliff self-dual}

\sssec{}

Let $(S,\CE,Q)$ be as above. Note that the Clifford algebra $\on{Cliff}(\CE,Q)$ admits a canonical anti-involution
\begin{equation} \label{e:anti-inv Cliff}
\on{Cliff}(\CE,Q)^{\on{rev}}\simeq \on{Cliff}(\CE,Q)
\end{equation}
that acts as identity on the generators. 

\medskip

In particular, we can regard $\on{Cliff}(\CE,Q)$ as an object of 
$$\on{Cliff}(\CE,Q)\mod\otimes \on{Cliff}(\CE,Q)\mod.$$

When viewed as such, we will denote it by $\CR(\on{Cliff}(\CE,Q))$. Thus, we can view $\CR(\on{Cliff}(\CE,Q))$
as the unit of a duality 
$$\on{Cliff}(\CE,Q)\mod^\vee\simeq \on{Cliff}(\CE,Q)\mod,$$
the latter being the composition of the tautological duality
$$\on{Cliff}(\CE,Q)\mod^\vee\simeq \on{Cliff}(\CE,Q)^{\on{rev}}\mod$$
and \eqref{e:anti-inv Cliff}. 

\sssec{}

Next, recall the embedding
\begin{equation} \label{e:embed Spin subcat}
\on{Cliff}(\CE,Q)\mod_0\hookrightarrow \on{Cliff}(\CE,Q)\mod.
\end{equation} 

\begin{prop} \label{p:embed Spin subcat}
The functor \eqref{e:embed Spin subcat} admits a continuous (and hence $\QCoh(S)$-linear) right adjoint. 
\end{prop}

In what follows, for $\CM\in \on{Cliff}(\CE,Q)\mod$, we will denote by 
$$\CM_0\in \on{Cliff}(\CE,Q)\mod_0\subset \on{Cliff}(\CE,Q)\mod$$
its image under the right adjoint to \eqref{e:embed Spin subcat}. 

\begin{proof}[Proof of \propref{p:embed Spin subcat}]

Choose a special isotropic as in \eqref{e:sp isotrop}. 

\medskip

Using \propref{p:Cliff 0 expl}, we can interpret the functor \eqref{e:embed Spin subcat} as \eqref{e:Lagr functor}.
Its right adjoint is the composition
$$\on{Cliff}(\CE,Q)\mod \to \on{Cliff}(\CE^{0,1},Q)\mod \to \on{Cliff}(\CE^0,Q)\mod,$$
where the first arrow is given by restriction (and hence is continuous), and the second arrow is given by 
$$\Hom_{\Lambda(\CE^1[-1])}(\CO_S,-),$$
which is also continuous. 

\end{proof}

%Let 
%$$\CR(\on{Cliff}(\CE,Q))_{0,-}\in \on{Cliff}(\CE,Q)\mod\otimes \on{Cliff}(\CE,Q)\mod_0\subset \on{Cliff}(\CE,Q)\mod\otimes \on{Cliff}(\CE,Q)\mod,$$
%$$\CR(\on{Cliff}(\CE,Q))_{-,0}\in \on{Cliff}(\CE,Q)\mod_0\otimes \on{Cliff}(\CE,Q)\mod\subset \on{Cliff}(\CE,Q)\mod\otimes \on{Cliff}(\CE,Q)\mod,$$
%$$\CR(\on{Cliff}(\CE,Q))_{0,0}\in \on{Cliff}(\CE,Q)\mod_0\otimes \on{Cliff}(\CE,Q)\mod_0\subset \on{Cliff}(\CE,Q)\mod\otimes \on{Cliff}(\CE,Q)\mod$$
%be the objects obtained by applying the right adjoint to \eqref{e:embed Spin subcat} along the first, second or both factors. 
%
%\medskip
%
%We have the natural maps
%\begin{equation} \label{e:R maps}
%\CR(\on{Cliff}(\CE,Q))_{-,0} \leftarrow \CR(\on{Cliff}(\CE,Q))_{0,0}\to \CR(\on{Cliff}(\CE,Q))_{0,-}
%\end{equation}
%in $\on{Cliff}(\CE,Q)\mod\otimes \on{Cliff}(\CE,Q)\mod$.
%
%\medskip
%
%We claim:
%
%\begin{lem} 
%The maps \eqref{e:R maps} are isomorphisms.
%\end{lem}
%
%\begin{proof}
%
%By \secref{sss:orth pullback qsm}, we can assume that $S$ is eventually coconnective. In this case,
%the property of a map to be an isomorphism can be tested by taking fibers at geometric
%points. 
%
%\medskip
%
%This reduces the assertion to the case when $S=\on{pt}$. and in this case it is obtained by combining
%the two examples from \secref{sss:examples Spin}.
%
%\end{proof} 
%
%In what follows we will denote the resulting object of 
%$$\on{Cliff}(\CE,Q)\mod_0\otimes \on{Cliff}(\CE,Q)\mod_0\subset \on{Cliff}(\CE,Q)\mod\otimes \on{Cliff}(\CE,Q)\mod$$
%simply by $\CR(\on{Cliff}(\CE,Q))_0$.

\sssec{}

Consider the following general paradigm: let $\bC_i$, $i=1,2$ be dualizable categories, equipped with full subcategories 
$$\iota_i:\bC'_i\rightleftarrows \bC_i:\iota_i^R.$$

Let $\on{u}\in \bC_1\otimes \bC_2$ be an object that defines a duality between $\bC_1$ and $\bC_2$. We shall say that
it is \emph{compatible} with the embeddings $\iota_i$ if for every $\bc'_1\in \bC'_1$, the map
$$(\on{Id}\otimes \on{ev})\left((\iota_1\otimes \iota_2)\circ (\iota^R_1\otimes \iota^R_2)(\on{u})\otimes \iota_1(\bc'_1)\right)\to 
(\on{Id}\otimes \on{ev})\left(\on{u}\otimes \iota_1(\bc'_1)\right)\simeq \iota_1(\bc'_1)$$
is an isomorphism, where
$$\on{ev}:\bC_2\otimes \bC_1\to \Vect$$
is the counit of the duality. 

\medskip

If this happens, the object
$$\on{u}':=(\iota^R_1\otimes \iota^R_2)(\on{u})\in \bC'_1\otimes \bC'_2$$
is the unit of a duality between $\bC'_1$ and $\bC'_2$. 

\medskip

In this case, we have
$$\on{ev}':\simeq \on{ev}\circ (\iota_2\otimes \iota_1),$$
and under the identifications
$$\bC_1^\vee \simeq \bC_2 \text{ and } (\bC'_1)^\vee\simeq \bC'_2,$$
we have
$$\iota_1^\vee\simeq \iota_2^R \text{ and } \iota_2^\vee\simeq \iota_1^R.$$

\medskip 

Moreover, in this case, the maps
$$((\iota_1\circ \iota_1^R)\otimes \on{Id})(\on{u})\leftarrow 
(\iota_1\otimes \iota_2)\circ (\iota^R_1\otimes \iota^R_2)(\on{u})\to (\on{Id}\otimes (\iota_2\circ \iota_2^R))(\on{u})$$
are isomorphisms. 

\sssec{}

We claim: 

\begin{prop} \label{p:duality Cliff 0}
The object $\CR(\on{Cliff}(\CE,Q))$ is compatible with the embeddings \eqref{e:embed Spin subcat}.
\end{prop} 

\begin{proof}

Same argument as that in \secref{sss:isom via fib}.

\end{proof} 

\sssec{}

In what follows we will denote the resulting object of 
$$\on{Cliff}(\CE,Q)\mod_0\otimes \on{Cliff}(\CE,Q)\mod_0\subset \on{Cliff}(\CE,Q)\mod\otimes \on{Cliff}(\CE,Q)\mod$$
simply by $\CR(\on{Cliff}(\CE,Q))_0$.

\medskip

We obtain that it defines the unit for a self-duality on $\on{Cliff}(\CE,Q)\mod_0$. 

\sssec{}

Finally, we claim:

\begin{prop} \label{p:Spin gerbe sq zero}
Assume that $\CE$ is even-dimensional. Then the functor
$$\QCoh(S)\to \on{Cliff}(\CE,Q)\mod_0\otimes \on{Cliff}(\CE,Q)\mod_0, \quad \CO_S\mapsto \CR(\on{Cliff}(\CE,Q))_0$$
is an equivalence.
\end{prop}

\begin{proof}

The question of equivalence is local in the \'etale topology. Hence, by \propref{p:Clliff good Lagr}, we can 
identify (non-canonically) 
$$\on{Cliff}(\CE,Q)\mod_0\simeq \QCoh(S).$$

Under this identification, the object $\CR(\on{Cliff}(\CE,Q))_0$ corresponds to an object $\CF_0\in \QCoh(S)$.
The assertion of the proposition is equivalent to the fact that $\CF_0$ is a line bundle.

\medskip

As in the proof of \propref{p:ind 0}, we can assume that $S$ is eventually coconnective and almost of finite type. In this case,
the property of an object of $\QCoh(S)$ to be a line bundle can be tested by taking fibers at geometric
points. 

\medskip

This reduces the assertion to the case when $S=\Spec(\sk')$ for a field $\sk'$. Now, the assertion follows by combining
the two examples from \secref{sss:examples Spin}.

\end{proof}

\sssec{} \label{sss:Spin gerbe sq zero}

Assume that $\CE$ is even-dimensional, and recall the equivalence \eqref{e:Spin gerbe}.  From \propref{p:Spin gerbe sq zero} we obtain an equivalence
$$\QCoh(S)_{(\CG^{\on{Spin}}_{\CE,Q})^{\otimes 2}}\simeq \QCoh(S),$$
i.e., we obtain a canonical trivialization of $(\CG^{\on{Spin}}_{\CE,Q})^{\otimes 2}$, 
as promised in \secref{sss:spin gerbe}.

\ssec{The super setting}

In this subsection we will discuss a variant of Sects. \ref{ss:Cliff}-\ref{ss:Cliff self-dual}, where
we replace our base category $\Vect$ by the category $\sVect$ of super vector
spaces, equipped with the ``super commutativity" symmetric monoidal structure. 

\sssec{}

%Consider the tautological embedding
%$$\be:\Vect\to \sVect;$$
%it has a natural symmetric monoidal structure.
%
%\medskip

Let $$\on{oblv}_s:\sVect\to \Vect$$
be the forgetful functor. It has a natural monoidal structure, but it is \emph{incompatible} with the \emph{symmetric} 
monoidal structure. 

\medskip

Let $S$ be an affine scheme. Set
$$\sQCoh(S):=\sVect\underset{\Vect}\otimes \QCoh(S).$$

\medskip

%We have a symmetric monoidal functor
%$$\QCoh(S)\to \sQCoh(S),$$
The functor $\on{oblv}_s$ induces a \emph{monoidal} functor 
$$\on{oblv}_s:\sQCoh(S)\to \QCoh(S).$$

\sssec{}

Let $(S,\CE,Q)$ be as above.  Note that the object $\on{Cliff}(\CE,Q)\in \on{AssocAlg}(\QCoh(S))$
naturally lifts to an object
$$\on{Cliff}_{s}(\CE,Q)\in \on{AssocAlg}(\sQCoh(S)), \quad \on{oblv}_s(\on{Cliff}_{s}(\CE,Q))\simeq \on{Cliff}(\CE,Q),$$
where we declare the generators, i.e., $\CE$, to be odd. 

\medskip

Note also that for an odd complex $\CE'$,
$$\on{oblv}_s(\Sym(\CE'))\simeq \Lambda(\CE'),$$
where $\Sym(-)$ in the left-hand side is taken in $\sQCoh(S)$.

\medskip

We can consider the category $\on{Cliff}_{s}(\CE,Q)\mod$ of $\on{Cliff}_{s}(\CE,Q)$-modules in $\sQCoh(S)$. It is naturally tensored
over $\sQCoh(S)$, and we have
$$\on{Cliff}_{s}(\CE,Q)\mod\underset{\sQCoh(S)}\otimes \QCoh(S)\simeq \on{Cliff}(\CE,Q)\mod.$$ 

\sssec{}

We define a full subcategory
$$\on{Cliff}_{s}(\CE,Q)\mod_0\subset \on{Cliff}_{s}(\CE,Q)\mod$$
in a way parallel to \secref{sss:Spin subcat}. 

\sssec{} \label{sss:properties super}

Here are the main points of difference between the usual and the super settings:

\medskip

\begin{enumerate}

\item We have a canonical identification
$$\on{Cliff}_{s}(\CE,Q)^{\on{rev}}\simeq \on{Cliff}_{s}(\CE,-Q),$$
and the corresponding identifications
$$\on{Cliff}_{s}(\CE,Q)\mod^\vee\simeq \on{Cliff}_{s}(\CE,-Q)\mod \text{ and }
(\on{Cliff}_{s}(\CE,Q)\mod_0)^\vee\simeq \on{Cliff}_{s}(\CE,-Q)\mod_0.$$

\medskip

\item The unit of the duality 
$$\CR(\on{Cliff}_{s}(\CE,Q))_0\in \on{Cliff}_{s}(\CE,Q)\mod_0\otimes \on{Cliff}_{s}(\CE,-Q)\mod_0$$
defines an equivalence
$$\sQCoh(S)\to \on{Cliff}_{s}(\CE,Q)\mod_0\otimes \on{Cliff}_{s}(\CE,-Q)\mod_0$$
\emph{whether or not} $\CE$ is even.

\medskip

\item In particular, the object
$$\on{Cliff}_{s}(\CE,Q)\mod_0\in \sQCoh(S)\mmod$$ 
is invertible (with inverse $\on{Cliff}_{s}(\CE,-Q)\mod_0$). 

\medskip

\item If $\CE$ \emph{is} even-dimensional, the above object $\on{Cliff}_{s}(\CE,Q)\mod_0$ is \'etale-locally
isomorphic to $\sQCoh(S)$, and thus corresponds to a \emph{super} $\BG_m$-gerbe, to be denoted
$$\CG^{\on{Spin}}_{\CE,Q,s},$$
i.e., an \'etale torsor with respect to the \'etale sheaf of Picard groupoids $\on{Pic}_{/S,s}$
$$(S'\to S) \rightsquigarrow \on{Pic}_s(S'),$$
where $\on{Pic}_s(-)$ is the Picard groupoid of super line bundles.

\medskip

\item If $\CE$ is even-dimensional, the \emph{monoidal} functor 
$$\on{oblv}_s:\on{Pic}_{/S,s}\to \on{Pic}_{/S}$$
induces an identification
$$\on{oblv}_s(\CG^{\on{Spin}}_{\CE,Q,s}):=
\CG^{\on{Spin}}_{\CE,Q,s}\overset{\on{Pic}_{/S,s}}\times \on{Pic}_{/S}
\simeq \CG^{\on{Spin}}_{\CE,Q}.$$

\end{enumerate} 

\sssec{Example}

Take $S=\on{pt}$ and $\CE=\CE^0$ to be 1-dimensional. We identify
$$\on{Cliff}(\CE,Q)\simeq \sk[t]/t^2=1.$$
Hence, the category 
$$\on{Cliff}(\CE,Q)\mod_0\simeq \on{Cliff}(\CE,Q)\mod$$
identifies with $\Vect\oplus \Vect$, so it is \emph{not} invertible as an object of $\DGCat$.

\medskip

By contrast 
$$\on{Cliff}_s(\CE,Q)\mod_0\simeq \on{Cliff}_s(\CE,Q)\mod$$
consists of
$$(V^{\on{even}},V^{\on{odd}},V^{\on{even}}\overset{t}\simeq V^{\on{odd}}).$$

This category is invertible as an object of $\DGCat_s:=\Vect_s\mmod(\DGCat)$. 

\begin{rem} 

Note that we have a fiber sequence of \'etale sheaves of Picard groupoids on $S$:
$$\on{Pic}_{/S}\to \on{Pic}_{/S,s}\to \mu_2.$$

I.e., to every super $\BG_m$-gerbe we can attach a $\mu_2$-torsor, which is the obstruction to
our super gerbe to be obtained from a usual $\BG_m$-gerbe. 

\medskip

We will describe the $\mu_2$-torsor for the above super $\BG_m$-gerbe $\CG^{\on{Spin}}_{\CE,Q,s}$
(for $\CE$ even-dimensional) in Sects. \ref{sss:Z2 torsor pfaff-1}-\ref{sss:Z2 torsor pfaff-2} below. 

\end{rem} 

\begin{rem}

One can show that the super $\BG_m$-gerbe $\CG^{\on{Spin}}_{\CE,Q,s}$ also comes equipped with a trivialization
of its square, see \secref{sss:trivialize sq pfaff} below. 

\medskip

Note, however, that this is not in contradiction with \secref{sss:properties super}(2): we have
$$\on{oblv}_s(\CG^{\on{Spin}}_{\CE,Q,s})\simeq \CG^{\on{Spin}}_{\CE,Q},\,\, 
\on{oblv}_s(\CG^{\on{Spin}}_{\CE,-Q,s})\simeq \CG^{\on{Spin}}_{\CE,-Q},$$
$$\CG^{\on{Spin}}_{\CE,Q,s}\otimes \CG^{\on{Spin}}_{\CE,-Q,s}\simeq \on{triv}_s,\,\,
\CG^{\on{Spin}}_{\CE,Q}\otimes \CG^{\on{Spin}}_{\CE,Q}\simeq \on{triv},$$
however, the operation
$$\on{oblv}_s: (\on{Pic}_{/S,s})\on{-tors}\to (\on{Pic}_{/S})\on{-tors}$$
has no canonical monoidal structure. 

\end{rem} 

\sssec{}

The contents of this subsection carry over automatically to the case when an affine scheme $S$ is replaced 
by an arbitrary prestack $\CY$. 

\ssec{The Pfaffian gerbe} \label{ss:pfaff}

This subsection is included for the sake of completeness; its contents will not be used elsewhere in the paper.

\medskip

Let $(S,\CE,Q)$ be as above with $\CE$ even dimensional. Consider the corresponding super $\BG_m$-gerbe 
$\CG^{\on{Spin}}_{\CE,Q,s}$. In this subsection, we will describe it explicitly as an \'etale torsor over $\on{Pic}_{/S,s}$.

\sssec{}

Etale-locally, $(\CE,Q)$ admits a good Lagrangian $\CL$. For each such choice, $\CG^{\on{Spin}}_{\CE,Q,s}$
is trivialized thanks to (the super version of) \propref{p:Clliff good Lagr}. 

\medskip

Let 
\begin{equation} \label{e:pair Lagr}
\CL'\to \CE\leftarrow \CL''
\end{equation} 
be a pair of good Lagrangians. Each of them defines an equivalence  
$$\QCoh_s(S) \overset{\CL'}\simeq \on{Cliff}_{s}(\CE,Q)\mod \overset{\CL''}\simeq \QCoh_s(S) .$$

The composite auto-equivalence of $\QCoh_s(S)$ is a super line bundle on $S$, to be denoted $\on{Pfaff}_{\CE,Q}(\CL',\CL'')$. 

\sssec{}

We will prove:

\begin{prop} \label{p:pfaff sq is det}
There exists a canonical isomorphism of super line bundles
\begin{equation} \label{e:pfaff}
\on{Pfaff}_{\CE,Q}(\CL',\CL'')^{\otimes 2} \simeq \det(\CL'')\otimes \det(\CL')^{\otimes -1}.
\end{equation} 
\end{prop}

\sssec{} \label{sss:trivialize sq pfaff}

It will follow from the proof of \propref{p:pfaff sq is det} that the identifications \eqref{e:pfaff} are associative in the natural
sense. 

\medskip

Accepting \propref{p:pfaff sq is det} (and the above associativity), we obtain that once we correct the trivialization of $(\CG^{\on{Spin}}_{\CE,Q,s})^{\otimes 2}$
corresponding to a given $\CL$ by $\det(\CL)$, the resulting trivialization will be independent of $\CL$,
and would thus correspond to a global trivialization of the gerbe $(\CG^{\on{Spin}}_{\CE,Q,s})^{\otimes 2}$. 

\sssec{Proof of \propref{p:pfaff sq is det}}

Given a pair of good Lagrangians \eqref{e:pair Lagr}, consider the category, to be denoted $\CC$, whose objects are triples
\begin{equation} \label{e:obj of C}
(\CE^1,\beta',\beta'',\gamma),
\end{equation} 
where:

\medskip

\begin{itemize}

\item $\CE^1$ is a vector bundle;

\medskip

\item $\beta'$ is a map $\CE^1[-1]\to \CL'$ that is surjective on $H^1$, and similarly for $\beta''$;

\medskip

\item $\gamma$ is a homotopy between the compositions
$$\CE^1[-1]\overset{\beta'}\to \CL'\to \CE \text{ and } \CE^1[-1]\overset{\beta''}\to \CL''\to \CE.$$

\end{itemize}

Morphisms 
\begin{equation} \label{e:mor C}
(\wt\CE^1,\wt\beta',\wt\beta'',\wt\gamma)\to (\CE^1,\beta',\beta'',\gamma)
\end{equation}
are \emph{surjective} maps of vector bundles $\wt\CE^1\to \CE^1$ that are compatible
with the rest of the data. 

\medskip

Given an object \eqref{e:obj of C}, we obtain a special presentation \eqref{e:present} of $(\CE,Q)$. In particular, 
$\CL'$ and $\CL''$ correspond to Lagrangians $\CL'{}^0$ and $\CL''{}^0$ in $\CE^0$, respectively. It is easy to see that
$$\on{Pfaff}_{\CE,Q}(\CL',\CL'')\simeq \on{Pfaff}_{\CE^0,Q}(\CL'{}^0,\CL''{}^0)$$
and 
$$\det(\CL')\simeq \det(\CL'{}^0) \otimes \det(\CE^1)^{\otimes -1} \text{ and } 
\det(\CL'')\simeq \det(\CL''{}^0) \otimes \det(\CE^1)^{\otimes -1}.$$

\medskip

Now, it is a classical fact that there is a canonical isomorphism
\begin{equation} \label{e:pfaff 0}
\on{Pfaff}_{\CE^0,Q}(\CL'{}^0,\CL''{}^0)^{\otimes 2} \simeq \det(\CL''{}^0)\otimes \det(\CL'{}^0)^{\otimes -1}.
\end{equation} 

Hence, we obtain \emph{an} isomorphism \eqref{e:pfaff}, but one that depends on the choice of an object 
of $\CC$.

\medskip

For a morphism \eqref{e:mor C}, we have
$$\wt\CE^0\simeq (\wt\CE^1)^*\underset{(\CE^1)^*}\sqcup (\CE^0\underset{\CE^1}\times \wt\CE^1),$$
and under this identification, $\wt\CL'{}^0$ corresponds to
$$\CL'{}^0\underset{\CE^1}\times \wt\CE^1\to \CE^0\underset{\CE^1}\times \wt\CE^1\to
\wt\CE^0\simeq (\wt\CE^1)^*\underset{(\CE^1)^*}\sqcup (\CE^0\underset{\CE^1}\times \wt\CE^1),$$
and similarly for $\CL''$.

\medskip

It follows from the properties of the isomorphisms \eqref{e:pfaff 0} that the two isomorphisms \eqref{e:pfaff},
corresponding to $(\CE^1,\beta',\beta'',\gamma)$ and $(\wt\CE^1,\wt\beta',\wt\beta'',\wt\gamma)$
are canonically homotopic. Furthermore, these homotopies are compatible with compositions of morphisms in $\CC$.

\medskip

Now, the assertion of the proposition follows from the fact that $\CC$ is contractible (indeed, it is cofiltered). 

\qed[\propref{p:pfaff sq is det}]

\sssec{} \label{sss:Z2 torsor pfaff-1} 

We will now give an explicit description of the $\mu_2$-torsor, to be denoted $\CT_{\CE,Q}$, 
corresponding to the super $\BG_m$-gerbe $\CG^{\on{Spin}}_{\CE,Q,s}$. 

\medskip

By (the super version of) \propref{p:Clliff good Lagr}, for a choice of a good Lagrangian, $\CT_{\CE,Q}$
acquires a trivialization. Thus, we need to describe the sign $\pm 1$ for each pair \eqref{e:pair Lagr}. 

\sssec{} \label{sss:sign pair Lagr}

Note the datum of $Q$ gives rise to an identification
$$\det(\CE)\simeq \det(\CE^*)=\det(\CE)^{\otimes -1},$$
i.e., a trivialization 
\begin{equation} \label{e:det E}
\det(\CE)^{\otimes 2}\simeq \CO_S.
\end{equation}

A Lagrangian $\CL\to \CE$
gives rise to an identification
$$\det(\CE)\simeq \det(\CL)\otimes \det(\CL^*)\simeq \CO_S,$$
i.e., a trivialization of $\det(\CE)$, whose square equals \eqref{e:det E}. 

\medskip

Hence, a pair of Lagrangians gives rise to two trivializations of $\det(\CE)$
whose squares are the same. I.e., the discrepancy between these two trivializations
is an element of $\mu_2$. 

\sssec{} \label{sss:Z2 torsor pfaff-2} 

We claim that the sign from \secref{sss:sign pair Lagr} equals the sign from \secref{sss:Z2 torsor pfaff-1}.

\medskip

To prove this, we can assume that $S=\on{pt}$, in which case this becomes a well-known fact. 

\ssec{The \texorpdfstring{$\mu_2$}{mu2}-twisted setting}  \label{ss:mu 2}

\sssec{} \label{sss:stack mu2}

Let $\CY$ be a prestack equipped with an action of $\on{pt}/\mu_2$. In other words, the group $\mu_2$
acts on $\Maps(S,\CY)$ for any $S\in \affSch$, functorially in $S$.

\medskip

Note that in this case the identity endofunctor of the category $\QCoh(\CY)$ acquires an action of $\mu_2$
(i.e., a $\BZ/2\BZ$-grading) compatible with the symmetric monoidal structure.

\medskip

I.e., there is a notion of an object of $\QCoh(\CY)$ being even or odd. 

\sssec{}

The above grading allows us to modify the commutativity constraint on $\QCoh(\CY)$. We will denote
$\QCoh(\CY)$ equipped with this new \emph{symmetric} monoidal structure by $\mQCoh(\CY)$
(the subscript``t" stands for ``twisted"). 

\medskip

We have a monoidal (but not symmetric monoidal) equivalence
\begin{equation} \label{e:oblv t}
\on{oblv}_t:\mQCoh(\CY)\overset{\sim}\to \QCoh(\CY).
\end{equation}

In addition, we have a fully faithful symmetric monoidal functor
\begin{equation} \label{e:t to s}
\mQCoh(\CY)\hookrightarrow \QCoh_s(\CY),
\end{equation}
namely, we assign parity according to the $\BZ/2\BZ$-grading. 

\medskip

The induced functor 
$$\sVect\underset{\Vect}\otimes \mQCoh(\CY)\to \QCoh_s(\CY)$$
is an equivalence. 

\sssec{}

For example, when $\CY=\on{pt}/\mu_2$, 
$$\QCoh(\CY)=\Vect^{\BZ/2\BZ}$$
(with the usual symmetric monoidal structure), while 
$$\mQCoh(\CY)=\sVect$$
is the category of super vector spaces.

%\sssec{}
%
%The assignments 
%$$S\mapsto \QCoh(\CY\underset{\CY/\on{pt}/\mu_2}\times S) \text{ and } \CY\mapsto \mQCoh(\CY\underset{\CY/\on{pt}/\mu_2}\times S)$$
%as sheaves of symmetric monoidal categories over $\ol\CY:=\CY/\on{pt}/\mu_2$, to be denoted
%\begin{equation} \label{e:QCoh shv}
%\QCoh_{/\CY,\ol\CY} \text{ and } \QCoh_{/\CY,\ol\CY,t},
%\end{equation}
%respectively.
%
%\medskip
%
%These are reasonable notions, since the stack $\on{pt}/\mu_2$ is 1-affine. In particular, the 2-category
%\begin{equation} \label{e:QCoh mod}
%\QCoh_{/\CY,\ol\CY}\mmod(\on{ShvCat}(\ol\CY))\simeq \QCoh_{/\CY,\ol\CY,t}\mmod(\on{ShvCat}(\ol\CY))
%\end{equation}
%identifies canonically with
%$\on{ShvCat}(\CY)$. Note that under this identification, the objects \eqref{e:QCoh shv} correspond to the unit object
%$$\QCoh_{/\CY}\in \on{ShvCat}(\CY).$$
%
%\medskip
%
%Note, however, that \eqref{e:QCoh mod} has two \emph{different} (symmetric) monoidal structures, depending on whether we 
%realize it via $\QCoh_{/\CY,\ol\CY}$ or $\QCoh_{/\CY,\ol\CY,t}$; the former (symmetric) monoidal structure corresponds to the natural
%(symmetric) monoidal structure on $\on{ShvCat}(\CY)$.

\sssec{} \label{sss:orth mu2}

Let $(\CE,Q)$ be a generalized orthogonal vector bundle on $\CY$. In what follows we will assume that $\CE$ is \emph{odd}
as an object of $\QCoh(\CY)$. This implies that the object
$$\on{Cliff}_s(\CE,Q)\in \QCoh_s(\CY)$$
belongs to (the essential image of) $\QCoh_t(\CY)$, i.e., gives rise to an object
$$\on{Cliff}_t(\CE,Q)\in \on{AssocAlg}(\QCoh_t(\CY)).$$

\sssec{}

We can consider the category 
$$\on{Cliff}_t(\CE,Q)\mod$$
of $\on{Cliff}_t(\CE,Q)$-modules in $\QCoh_t(\CY)$
and its full subcategory
$$\on{Cliff}_t(\CE,Q)\mod_0\subset \on{Cliff}_t(\CE,Q)\mod.$$

\medskip

Note, however, that the monoidal equivalence $\on{oblv}_t$ identifies
$$\on{Cliff}_t(\CE,Q)\mod \simeq \on{Cliff}(\CE,Q)\mod$$
and 
\begin{equation} \label{e:twist go away}
\on{Cliff}_t(\CE,Q)\mod_0\simeq \on{Cliff}(\CE,Q)\mod_0.
\end{equation} 

\begin{rem}

Note that there is a canonical equivalence
$$\on{Cliff}_t(\CE,Q)\mod\simeq \on{Cliff}_t(\CE,-Q)\mod$$
(and similarly for the $\mod_0$ subcategories). 

\medskip

Indeed, a choice of $\sqrt -1$ defines an isomorphism of algebras
$$\on{Cliff}_t(\CE,Q)\to \on{Cliff}_t(\CE,-Q).$$

We claim that the resulting identification between the categories of modules is canonically independent of this choice.

\medskip

Namely, we claim that the automorphism of $\on{Cliff}_t(\CE,Q)\mod$, induced by the automorphism $-1$ of $\CE$
is canonically isomorphic to the identity functor. Indeed, for $\CM\in \on{Cliff}_t(\CE,Q)\mod$, the action of $-1$ on $\CE$
is intertwined with the automorphism of $\CM$ given by $-1$ on its odd part. 

\end{rem}

\section{Clifford modules and matrix factorizations} \label{s:mf}

In this section we will identify a certain subcategory of $\IndCoh_0(-)$ arising from a quadratic singularity 
with the category of Clifford modules. 

\ssec{The category of matrix factorizations}

In this subsection we will consider $\on{Sing}(-)$ and associated geometric objects as 
classical schemes/stacks, i.e., we will disregard the derived structure on them. 

\sssec{}

Let $(S,\CE,Q)$ be as in \secref{ss:orth}, but we assume that $S$ is a quasi-smooth affine scheme. 

\medskip

Consider the (derived) Artin stack $\on{Tot}(\CE)$, and note that the datum of $Q$ gives rise to a map
$$\on{Tot}(\CE)\to \BG_a.$$

Set
$$\on{Fib}(Q):=\on{Tot}(\CE)\underset{\BG_a}\times \{0\}.$$
We have the $0$-section
\begin{equation} \label{e:zero section ker}
S\to \on{Fib}(Q).
\end{equation}

Note that \eqref{e:zero section ker} is not necessarily a closed embedding because
$\on{Fib}(Q)$ has a stacky direction. 

\sssec{}

Note that the classical scheme underlying 
\begin{equation} \label{e:zero section ker Sing}
S\underset{\on{Fib}(Q)}\times \on{Sing}(\on{Fib}(Q))
\end{equation}
identifies with
$$\on{Tot}(H^{-1}(\CE^*))\underset{S}\times \on{Sing}(S)\times \BA^1,$$where in the right-hand side we also consider the classical schemes underlying
the corresponding derived schemes.

\medskip

Consider the resulting map
\begin{equation} \label{e:zero section ker Sing bis}
\on{Sing}(S)\times \BA^1 \to S\underset{\on{Fib}(Q)}\times \on{Sing}(\on{Fib}(Q)).
\end{equation}

Note also the fiber square
$$
\CD
\on{Fib}(Q) @>>> \on{Tot}(\CE) \\
@VVV @VV{Q}V  \\
\{0\} @>>> \BG_a
\endCD
$$
gives rise to a projection
\begin{equation} \label{e:Sing Q to A1}
\on{Sing}(\on{Fib}(Q)) \to \BA^1.
\end{equation}

A straightforward computation shows:

\begin{lem} \label{l:Sing Q}
The composition
$$\on{Sing}(S)\times (\BA^1-0) \hookrightarrow \on{Sing}(S)\times \BA^1
\overset{\text{\eqref{e:zero section ker Sing bis}}}\longrightarrow S\underset{\on{Fib}(Q)}\times \on{Sing}(\on{Fib}(Q))\to
\on{Sing}(\on{Fib}(Q))$$
is an isomorphism onto the open subset
$$\on{Sing}(\on{Fib}(Q))^\circ:=\on{Sing}(\on{Fib}(Q))\underset{\BA^1}\times (\BA^1-0)\subset \on{Sing}(\on{Fib}(Q)).$$
\end{lem}

\sssec{}

Consider the resulting locally closed subset 
\begin{equation} \label{e:S in Sing}
S\times (\BA^1-0) \hookrightarrow \on{Sing}(S)\times (\BA^1-0) \simeq \on{Sing}(\on{Fib}(Q))^\circ \hookrightarrow  
\on{Sing}(\on{Fib}(Q))
\end{equation}

We have a localization
\begin{equation} \label{e:loc IndCoh Q}
\IndCoh(\on{Fib}(Q))\rightleftarrows \IndCoh_{\on{Sing}(\on{Fib}(Q))^\circ}(\on{Fib}(Q))
\end{equation} 
and a colocalization
\begin{equation} \label{e:coloc IndCoh Q}
\IndCoh_{\on{Sing}(\on{Fib}(Q))^\circ}(\on{Fib}(Q)) \leftrightarrows \IndCoh_{S\times (\BA^1-0)}(\on{Fib}(Q)).
\end{equation} 

In particular, we can consider $\IndCoh_{S\times (\BA^1-0)}(\on{Fib}(Q))$ as a subcategory of
$\IndCoh(\on{Fib}(Q))$.

\sssec{}  \label{sss:cat of sing Gm one}

Consider the natural action of $\BG_m$ on $\on{Tot}(\CE)$ by dilations. Note that the map
$$Q:\on{Tot}(\CE)\to \BG_a$$
is $\BG_m$-equivariant, where we let $\BG_m$ act on $\BG_a$ by the \emph{square} of the standard character.
This action induces one on $\on{Fib}(Q)$.

\medskip

The subcategory 
$$\IndCoh_{S\times (\BA^1-0)}(\on{Fib}(Q))\subset \IndCoh(\on{Fib}(Q))$$
is invariant under the above action of $\BG_m$ on $\on{Fib}(Q)$. 

\medskip

Following \cite{Pre}, we will refer to the category
\begin{equation} \label{e:mf new}
\IndCoh_{S\times (\BA^1-0)}(\on{Fib}(Q))^{\BG_m}
\end{equation}
as the \emph{category of (graded) matrix factorizations} associated with $(S,\CE,Q)$ and denote it by
$$\on{MF}(S,\CE,Q).$$

\ssec{Matrix factorizations via the formal completion}

\sssec{}

Consider now the formal completion of $\on{Fib}(Q)$ along \eqref{e:zero section ker}
$$\on{Fib}(Q)^\wedge_S$$
and the corresponding category
$$\IndCoh_0(\on{Fib}(Q)^\wedge_S),$$
see \secref{sss:rel cryst}. 

\medskip

Objects of this category have singular support in
$$\on{ker}\left(\on{Sing}(\on{Fib}(Q))\underset{\on{Fib}(Q)}\times S\to  \on{Sing}(S)\right)=:\on{Sing}(S/\on{Fib}(Q))\simeq \on{Tot}(H^{-1}(\CE^*))\times \BA^1.$$

\sssec{}

Consider the closed embedding 
\begin{equation} \label{e:zero sect in Sing form}
S\times \BA^1\hookrightarrow \on{Sing}(S/\on{Fib}(Q)^\wedge_S),
\end{equation} 
and the corresponding colocalization
\begin{equation} \label{e:zero sect in Sing form coloca}
\IndCoh_0(\on{Fib}(Q)^\wedge_S)\leftrightarrows \IndCoh_{0,S\times \BA^1}(\on{Fib}(Q)^\wedge_S).
\end{equation} 

\sssec{} \label{sss:IndCoh 0 E1}

The full subcategory
$$\IndCoh_{0,S\times \BA^1}(\on{Fib}(Q)^\wedge_S)\subset \IndCoh_0(\on{Fib}(Q)^\wedge_S)\subset \IndCoh(\on{Fib}(Q)^\wedge_S)$$
can be also described as follows:

\medskip

Let $\CE^1[-1]\to \CE$ be as in \eqref{e:sp isotrop}. This map naturally
upgrades to a map
$$\on{Tot}(\CE^1[-1])\to \on{Fib}(Q),$$
so that the composition
$$S\overset{\text{zero sect.}}\to \on{Tot}(\CE^1[-1])\to \on{Fib}(Q)$$
is the map \eqref{e:zero section ker}, and the induced map
$$\on{Fib}(Q)^\wedge_S\to \on{Fib}(Q)^\wedge_{\on{Tot}(\CE^1[-1])}$$
is an isomorphism. 

\medskip

In terms of the resulting identification
$$\IndCoh(\on{Fib}(Q)^\wedge_S) \simeq \IndCoh(\on{Fib}(Q)^\wedge_{\on{Tot}(\CE^1[-1])}),$$
the subcategory
\begin{equation} \label{e:inside formal}
\IndCoh_{0,S\times \BA^1}(\on{Fib}(Q)^\wedge_S)\subset \IndCoh(\on{Fib}(Q)_S^\wedge) 
\end{equation} 
corresponds to
$$\IndCoh_0(\on{Fib}(Q)^\wedge_{\on{Tot}(\CE^1[-1])})\subset \IndCoh(\on{Fib}(Q)^\wedge_{\on{Tot}(\CE^1[-1])}).$$

\sssec{}

Consider the open embedding
$$S\times (\BA^1-0)\hookrightarrow S\times \BA^1$$
and the corresponding localization
\begin{equation} \label{e:loca formal}
\IndCoh_{0,S\times \BA^1}(\on{Fib}(Q)^\wedge_S)\rightleftarrows \IndCoh_{0,S\times (\BA^1-0)}(\on{Fib}(Q)^\wedge_S).
\end{equation} 

\sssec{}

The map
$$p:\on{Fib}(Q)^\wedge_S\to \on{Fib}(Q)$$
gives rise to a pair of functors
$$p^\IndCoh_*:\IndCoh(\on{Fib}(Q)^\wedge_S)\leftrightarrow \IndCoh(\on{Fib}(Q)):p^!.$$

Furthermore, composing with the colocalization
$$\IndCoh(\on{Fib}(Q))\leftrightarrows \IndCoh_0(\on{Fib}(Q)),$$we obtain a pair of functors
\begin{equation} \label{e:mf formal compl}
p^\IndCoh_*:\IndCoh(\on{Fib}(Q)^\wedge_S)\leftrightarrow \IndCoh_0(\on{Fib}(Q)):(p^!)_0.
\end{equation} 

Note, however, that these functors do \emph{not} form an adjoint pair, since the map $p$
is \emph{not} (ind)-proper.

\sssec{}

However, we claim:

\begin{prop} \label{p:mf form comp}
The functors \eqref{e:mf formal compl} send the subcategories
$$\IndCoh_{0,S\times (\BA^1-0)}(\on{Fib}(Q)^\wedge_S) \subset \IndCoh(\on{Fib}(Q)^\wedge_S)$$
and 
$$\IndCoh_{S\times (\BA^1-0)}(\on{Fib}(Q))\subset \IndCoh_0(\on{Fib}(Q))$$
to one another. Moreover, the resulting functors
$$p^\IndCoh_*:\IndCoh_{0,S\times (\BA^1-0)}(\on{Fib}(Q)^\wedge_S) \leftrightarrow \IndCoh_{S\times (\BA^1-0)}(\on{Fib}(Q)):(p^!)_0$$
are mutually inverse equivalences. 
\end{prop} 

\begin{rem}
In Sects. \ref{sss:degen example wedge}-\ref{sss:degen example wedge bis}
we will show how the equivalence of \propref{p:mf form comp} works in a particular example.
\end{rem} 

\begin{proof}

By \secref{sss:rel cryst}, we have
\begin{equation} \label{e:recall IndCoh 0}
\IndCoh_0(\on{Fib}(Q)^\wedge_S) \simeq \IndCoh(\on{Fib}(Q)) 
\underset{\Dmod(\on{Sing}(\on{Fib}(Q))^\Rightarrow)}\otimes \Dmod(\on{Sing}(S/\on{Fib}(Q))^\Rightarrow).
\end{equation}

Under this equivalence, the functors \eqref{e:mf formal compl} correspond to the functors
$$\Dmod(\on{Sing}(S/\on{Fib}(Q))^\Rightarrow)\leftrightarrow \Dmod(\on{Sing}(\on{Fib}(Q))^\Rightarrow)$$
given by the shearing of the (D-module) *-direct image and !-pullback along the morphism
\begin{equation} \label{e:Sing re proj}
\on{Sing}(S/\on{Fib}(Q))\to \on{Sing}(\on{Fib}(Q)).
\end{equation}

From \eqref{e:recall IndCoh 0} we obtain 
$$\IndCoh_{0,S\times (\BA^1-0)}(\on{Fib}(Q)^\wedge_S) \simeq 
\IndCoh(\on{Fib}(Q)) \underset{\Dmod(\on{Sing}(\on{Fib}(Q))^\Rightarrow)}\otimes \Dmod(S\times (\BA^1-0)^\Rightarrow),$$
where we view $S\times (\BA^1-0)$ as mapping to $\on{Sing}(S/\on{Fib}(Q))$ via \eqref{e:zero sect in Sing form}
and \eqref{e:Sing re proj}. 

\medskip 

Similarly,
$$\IndCoh_{S\times (\BA^1-0)}(\on{Fib}(Q)) \simeq 
\IndCoh(\on{Fib}(Q)) \underset{\Dmod(\on{Sing}(\on{Fib}(Q))^\Rightarrow)}\otimes \Dmod(S\times (\BA^1-0)^\Rightarrow),$$
where we view $S\times (\BA^1-0)$ as a locally closed subset of $\on{Sing}(S/\on{Fib}(Q))$ 
via \eqref{e:S in Sing}.

\medskip

Now, the assertion follows from the fact that the map $p$ induces the (identity) isomorphism between the 
above two copies of $S\times (\BA^1-0)$.

\end{proof}

\ssec{Matrix factorizations and Clifford modules}

\sssec{}  \label{sss:cat of sing Gm two}

Consider the $\BG_m$-action on $\on{Fib}(Q)$ as in \secref{sss:cat of sing Gm one}. It induces one on 
$\on{Fib}(Q)^\wedge_S$ and on the category $\IndCoh_{0,S\times \BA^1}(\on{Fib}(Q)^\wedge_S)$. 

\medskip

Consider the category
\begin{equation} \label{e:mf formal}
\IndCoh_{0,S\times (\BA^1-0)}(\on{Fib}(Q)^\wedge_S)^{\BG_m}. 
\end{equation} 

We will denote it by
$$\on{MF}(S,\CE,Q)^\wedge.$$

Thus, \propref{p:mf form comp} reads as an equivalence
\begin{equation} \label{e:mf form comp again}
\on{MF}(S,\CE,Q)^\wedge\simeq \on{MF}(S,\CE,Q).
\end{equation}

\sssec{}

Our current goal is to prove the following:

\begin{thm} \label{t:mf formal}
The category $\on{MF}(S,\CE,Q)^\wedge$, viewed as a $\QCoh(S)$-module category, identifies canonically 
with $\on{Cliff}_{s}(\CE,Q)\mod_0$.
\end{thm}

\sssec{}

Note that composing \eqref{e:mf form comp again} and \thmref{t:mf formal} we obtain:

\begin{cor} \label{c:mf}
There exists a canonical equivalence
\begin{equation} \label{e:mf statement}
\on{MF}(S,\CE,Q) \simeq \on{Cliff}_{s}(\CE,Q)\mod_0.%\overset{\text{super version of \eqref{e:Spin gerbe}}}\simeq 
%\QCoh_s(S)_{\CG^{\on{Spin}}_{\CE,Q,s}}. 
\end{equation} 
\end{cor}

%The rest of this subsection is devoted to the proof of \propref{p:mf formal}

\ssec{An example} \label{ss:degen example}

Before we prove \thmref{t:mf formal}, let us explain what it amounts to in a particular (degenerate) case.

\sssec{}

Let $S=\on{pt}$, and let $\CE=V^*[-1]\oplus V[1]$ be as in \secref{sss:deg orth}.

\medskip

Note that by the
second example in \secref{sss:examples Spin}, we have
$$\on{Cliff}_{s}(\CE,Q)\mod_0\simeq \sVect.$$

We will now calculate explicitly the category \eqref{e:mf formal} in this case, and show that it is also
equivalent to $\Vect_s$. 

\sssec{}

We have 
$$\on{Tot}(\CE)=V^*[-1]\times \on{pt}/V.$$

\medskip

The map
$$Q:\on{Tot}(\CE)\to \BG_a$$
amounts to a (non-trivial!) structure of $V$-equivariance for the trivial map
\begin{equation} \label{e:V to Ga}
V^*[-1]\to \BG_a
\end{equation} 
(and the trivial action of $V$ on both sides), defined as follows.

\sssec{}

The datum of equivariance for \eqref{e:V to Ga} amounts to that of a self-homotopy of the trivial map
$$V\times V^*[-1]\to \BG_a.$$

The latter amounts to a point in
\begin{equation} \label{e:V to Ga bis}
\Gamma(V\times V^*[-1],\CO_{V\times V^*[-1]})[-1].
\end{equation} 

We have
$$\Gamma(V\times V^*[-1],\CO_{V\times V^*[-1]})\simeq \Sym(V^*)\otimes \Sym(V[1]),$$
which contains 
$$V^*\otimes V[1]$$
as a direct summand. 

\medskip

The sought-for point in \eqref{e:V to Ga bis} comes from the canonical point in
$$V^*\otimes V.$$

\sssec{}

Consider the stack $\on{Fib}(Q)$. It can be identified with the quotient
$$(V^*\times \BG_a)[-1]/V$$
for the $V$-action on $(V^*\times \BG_a)[-1]$ 
given by the pairing
$$V\times V^*[-1]\to \BG_a[-1].$$

\sssec{}

Hence,
$$\IndCoh(\on{Fib}(Q)^\wedge_S)\simeq \IndCoh((V^*\times \BG_a)[-1])^{V^\wedge},$$
where $V^\wedge$ is the formal completion of $V$ at the origin.

\sssec{}

We will now perform three manipulations in order to calculate the category \eqref{e:mf formal}:

\smallskip

\begin{itemize}

\item Koszul duality;

\smallskip

\item Shearing;

\smallskip

\item Killing off $\BG_m$ equivariance. 

\end{itemize} 

\sssec{} \label{sss:shearing space}

By Koszul duality, the category
$$\IndCoh((V^*\times \BG_a)[-1])$$
identifies with
$$\QCoh((V\times \BG_a)^\Rightarrow),$$
where for a classical vector space $W$, we have
$$\QCoh(W^\Rightarrow):=\Sym(W^*[-2])\mod.$$

Note that for a conical locally-closed subset $Y\subset W$, it still makes sense to talk about the full subcategory
$$\QCoh(W^\Rightarrow)_Y\subset \QCoh(W^\Rightarrow).$$

\sssec{}

From the above, we obtain: 
$$\IndCoh(\on{Fib}(Q)^\wedge_S)\simeq \QCoh((V\times \BG_a)^\Rightarrow)^{V^\wedge}.$$

\medskip

Under this identification, the subcategory
$$\IndCoh_{0,S\times \BA^1}(\on{Fib}(Q)^\wedge_S)\simeq \IndCoh_0(\on{Fib}(Q)^\wedge_S)\subset \IndCoh(\on{Fib}(Q)^\wedge_S)$$
corresponds to
$$(\QCoh((V\times \BG_a)^\Rightarrow)_{\{0\}\times \BG_a})^{V^\wedge}\subset \QCoh((V\times \BG_a)^\Rightarrow)^{V^\wedge}.$$

\medskip

Hence, 
\begin{equation} \label{e:V to Ga bis bis}
\IndCoh_{0,S\times \BA^1}(\on{Fib}(Q)^\wedge_S)^{\BG_m}\simeq
(\QCoh((V\times \BG_a)^\Rightarrow)_{\{0\}\times \BG_a})^{\BG_m\ltimes V^\wedge}
\end{equation} 
and 
\begin{equation} \label{e:V to Ga bis bis open}
\IndCoh_{0,S\times (\BA^1-0)}(\on{Fib}(Q)^\wedge_S)^{\BG_m}\simeq
(\QCoh((V\times \BG_a)^\Rightarrow)_{\{0\}\times (\BG_a-0)})^{\BG_m\ltimes V^\wedge}
\end{equation} 

\sssec{}

Applying the (inverse) shearing auto-equivalence (see \secref{sss:shearing}), we can identify the right-hand side in \eqref{e:V to Ga bis bis}
with 
$$(\QCoh(V\times \BG_a)_{\{0\}\times \BG_a})^{\BG_m\ltimes V^\wedge},$$
and the right-hand side in \eqref{e:V to Ga bis bis open} (which, we remind, is equivalent to \eqref{e:mf formal} in our case) 
with 
\begin{equation} \label{e:V to Ga bis bis open shearing}
(\QCoh(V\times \BG_a)_{\{0\}\times (\BG_a-0)})^{\BG_m\ltimes V^\wedge}\simeq 
(\QCoh(V\times (\BG_a-0))_{\{0\}\times (\BG_a-0)})^{\BG_m\ltimes V^\wedge}.
\end{equation} 

\medskip

Note that the action of $\BG_m$ on $V\times \BG_a$ is given by the standard character on $V$ and \emph{its square} 
along $\BG_a$ (as it is the recipient of a quadratic form). 

\sssec{}

We recall the following general principle: 

\medskip

Let $\bC$ be a DG category tensored over $\QCoh(\BA^1)$ and equipped with an 
action of $\BG_m$, compatible with the $\BG_m$-action on $\BA^1$ via the $n$-th power
of the standard character.

\medskip

Then we have:
\begin{equation} \label{e:kill equiv}
(\bC\underset{\QCoh(\BA^1)}\otimes \QCoh(\BA^1-0))^{\BG_m}\simeq
(\bC_1)^{\mu_n},
\end{equation} 
where:

\medskip

\begin{itemize}

\item $\bC_1$ is the fiber of $\bC$ over $1\in \BA^1$;

\medskip

\item $\mu_n\subset \BG_m$ is the group of $n$-th roots of unity. 

\end{itemize} 

\sssec{}

Thus, we obtain that the category \eqref{e:V to Ga bis bis open shearing} 
identifies with
\begin{equation} \label{e:V to Ga bis bis open shearing kill}
(\QCoh(V)_{\{0\}})^{\mu_2\ltimes V^\wedge}\simeq ((\QCoh(V)_{\{0\}})^{V^\wedge})^{\mu_2}.
\end{equation} 

We identify
$$(\QCoh(V)_{\{0\}})^{V^\wedge}\simeq \Vect,$$
and hence the right-hand side of \eqref{e:V to Ga bis bis open shearing kill} with
$$\Vect^{\mu_2}\simeq \Vect_s,$$
as desired.

\sssec{}  \label{sss:degen example wedge}

For completeness, let us explain what \propref{p:mf form comp} amounts to in this example. Analysis similar to one above
shows that the category $\IndCoh(\on{Fib}(Q))$ identifies in our case with 
$$(\QCoh(V\times \BG_a)^\Rightarrow)^V\simeq \QCoh(\BG_a)^\Rightarrow.$$

Hence,
$$\IndCoh(\on{Fib}(Q))^{\BG_m}\simeq  \QCoh(\BG_a)^{\BG_m},$$
and further
$$\IndCoh_{0,S\times (\BA^1-0)}(\on{Fib}(Q))^{\BG_m}\simeq \QCoh(\BG_a-0)^{\BG_m}\simeq \Vect^{\mu_2}.$$

\sssec{} \label{sss:degen example wedge bis}

The equivalence of \propref{p:mf form comp} works as follows. After the shearing, the functor $(p^!)_0$ 
(see \eqref{e:mf formal compl}) corresponds 
to the composition
$$\QCoh(\BG_a)\simeq \QCoh(V\times \BG_a)^V \to \QCoh(V\times \BG_a)^{V^\wedge}\overset{\text{restriction}}\to 
(\QCoh(V\times \BG_a)_{\{0\}\times \BG_a})^{V^\wedge}\simeq \QCoh(\BG_a).$$

The functor $p^\IndCoh_*$ is given by averaging with respect to
$$V/V^\wedge\simeq V_\dr.$$

\ssec{Proof of \thmref{t:mf formal}}

\sssec{}

Note that $\on{Fib}(Q)^\wedge_S$ is an \emph{augmented inf-scheme} over $S$, hence the category
$\IndCoh(\on{Fib}(Q)^\wedge_S)$ can be described as 
$$L_{\CE,Q}\mod(\IndCoh(S)),$$
where $L_{\CE,Q}\in \on{Lie}(\QCoh(S))$ is the inertia Lie algebra of 
$$S\overset{\text{\eqref{e:zero section ker}}}\to \on{Fib}(Q)\to S,$$
see \cite[Chapter 6, Sect. 5]{GaRo2}.

\medskip 

Note that by \secref{sss:IndCoh 0 E1}, we have
$$\IndCoh_{0,S\times \BA^1}(\on{Fib}(Q)^\wedge_S)\subset L_{\CE,Q}\mod(\QCoh(S)).$$

\sssec{} \label{sss:identify Lie}

Let us describe explicitly the Lie algebra $L_{\CE,Q}$. 

\medskip

Namely, by \secref{e:poly map}, it equals
$$\on{Fib}(\CE[-1]\to \CO_S[-1]),$$where $\CE[-1]$ and $\CO_S[-1]$ are considered as abelian Lie algebras in $\QCoh(S)$, and 
the map is given by $Q$ in the sense of \secref{sss:maps of triv Lie}. 

\sssec{} \label{sss:cat of sing form again}

Using \secref{sss:IndCoh 0 E1} again, the full subcategory
$$\IndCoh_{0,S\times \BA^1}(\on{Fib}(Q)^\wedge_S) \subset \IndCoh_0(\on{Fib}(Q)^\wedge_S)$$
can be described as follows: 

\medskip

Let $\CE^1$ be as in \eqref{e:sp isotrop}. We have a natural map
$$\on{triv}_{\on{Lie}}(\CE^1[-2])\to L_{\CE,Q}.$$

\medskip

Then $\IndCoh_{0,S\times \BA^1}(\on{Fib}(Q)^\wedge_S)$ corresponds to the full subcategory 
$$L_{\CE,Q}\mod(\QCoh(S))\underset{\Sym(\CE^1[-2])\mod(\QCoh(S))}\times \Sym(\CE^1[-2])\mod(\QCoh(S))_0.$$

\sssec{}

The full subcategory 
$$\IndCoh_{0,S\times (\BA^1-0)}(\on{Fib}(Q)^\wedge_S)\subset \IndCoh_{0,S\times \BA^1}(\on{Fib}(Q)^\wedge_S)$$
equals 
$$L_{\CE,Q}\mod^\circ(\QCoh(S)) \underset{\Sym(\CE^1[-2])\mod(\QCoh(S))}\times \Sym(\CE^1[-2])\mod(\QCoh(S))_0,$$
%$$\IndCoh_{0,S\times \BA^1}(\on{Fib}(Q)^\wedge_S)\underset{L_{\CE,Q}\mod(\QCoh(S))}\times L_{\CE,Q}\mod^\circ(\QCoh(S)),$$
%where 
$$L_{\CE,Q}\mod^\circ(\QCoh(S)):=L_{\CE,Q}\mod(\QCoh(S))\underset{\Sym(\BG_a[-2])\mod}\times \Sym(\BG_a[-2])\mod^\circ,$$
where 
$$\Sym(\BG_a[-2])\mod^\circ\subset \Sym(\BG_a[-2])\mod$$
is the full subcategory, corresponding to the condition that the generator acts invertibly.

\sssec{} \label{sss:super shearing}

We will now use the following modification of the shearing equivalence \eqref{e:usual shearing}: there is a symmetric
monoidal equivalence
\begin{equation} \label{e:super shearing}
\on{shear}_s:\sVect^{\BG_m}\to \sVect^{\BG_m}, \quad \on{St}\mapsto \on{St}^{-}[-1],
\end{equation}
where $(-)^-$ indicates parity change.
 
\medskip

Under this equivalence, the essential image of  
$$\Vect^{\BG_m}\subset \sVect^{\BG_m}$$
is the full subcategory 
$$\Vect_t^{\BG_m}\subset \sVect^{\BG_m}$$
consisting of objects, whose parity equals the weight mod 2. 

\sssec{}

Thus, we can identify
\begin{equation} \label{e:before Shrs}
\IndCoh((\on{Fib}(Q)^\wedge_S)/\BG_m)\simeq (L_{\CE,Q}\mod(\QCoh(S)))^{\BG_m}
\end{equation} 
with the full subcategory of 
\begin{equation} \label{e:after Shrs}
\left(\on{Shr}_s(L_{\CE,Q})\mod(\QCoh_s(S))\right)^{\BG_m}\simeq 
\on{Shr}_s(L_{\CE,Q})\mod(\QCoh(S)\otimes \Vect_s^{\BG_m})
\end{equation} 
equal to the preimage of
$$\QCoh(S)\otimes \Vect_t^{\BG_m}\subset \QCoh(S)\otimes \Vect_s^{\BG_m}$$
under the forgetful functor. 

\medskip

Note that under the above equivalence, the full subcategory
$$(L_{\CE,Q}\mod^\circ(\QCoh(S)))^{\BG_m}\subset (L_{\CE,Q}\mod(\QCoh(S)))^{\BG_m}$$
goes over to the corresponding full subcategory in 
$$\left(\on{Shr}_s(L_{\CE,Q})\mod^\circ(\QCoh_s(S))\right)^{\BG_m}\subset \left(\on{Shr}_s(L_{\CE,Q})\mod(\QCoh_s(S))\right)^{\BG_m}.$$

\sssec{}

Let us regard $\on{Shr}_s(L_{\CE,Q})\mod(\QCoh_s(S))$ as tensored over
$\QCoh(\BA^1)$ via the map of $\on{triv}_{\on{Lie}}(\sk)$ to the center of $\on{Shr}_s(L_{\CE,Q})$.

\medskip

Note that by \secref{sss:identify Lie} the algebra
$$U(\on{Shr}_s(L_{\CE,Q}))\underset{\Sym(\sk)}\otimes \sk, \quad \Sym(\sk)\to \sk \Leftrightarrow 1\in \BA^1$$
in $\QCoh_s(S)$ identifies canonically  
with
$$\on{Cliff}_s(\CE,Q).$$

\medskip

Applying \eqref{e:kill equiv}, we obtain that the category 
$$\left(\on{Shr}_s(L_{\CE,Q})\mod^\circ(\QCoh_s(S))\right)^{\BG_m}$$
identifies with
\begin{equation} \label{e:after Shrs and kill}
\left(\on{Cliff}_s(\CE,Q)\mod(\QCoh_s(S))\right)^{\mu_2}.
\end{equation}

\sssec{}

Under this identification, the full subcategory 
$$(L_{\CE,Q}\mod^\circ(\QCoh(S)))^{\BG_m}$$
corresponds to the full subcategory of
\eqref{e:after Shrs and kill} equal to the preimage of
$$\QCoh(S)\otimes \Vect_t^{\mu_2}\subset \QCoh(S)\otimes \Vect_s^{\mu_2}\simeq \QCoh_s(S)^{\mu_2}$$
under the forgetful functor, where 
$$\Vect_t^{\mu_2}\subset \Vect_s^{\mu_2}$$
is the full subcategory consisting of objects whose parity equals the $\mu_2$-weight. 

\medskip

Note, however, that the functor
$$\Vect_t^{\mu_2}\hookrightarrow \Vect_s^{\mu_2}\to \Vect_s,$$
where the second arrow forgets the $\mu_2$-action, is an equivalence.

\medskip

Hence, we obtain an equivalence:
\begin{equation} \label{e:after Shrs and kill circ}
(L_{\CE,Q}\mod^\circ(\QCoh(S)))^{\BG_m} \simeq \on{Cliff}_s(\CE,Q)\mod(\QCoh_s(S))=:\on{Cliff}_s(\CE,Q)\mod.
\end{equation}

\sssec{}

Finally, we note that by \secref{sss:cat of sing form again}, the full subcategory 
$$\left(\IndCoh_{0,S\times (\BA^1-0)}(\on{Fib}(Q)^\wedge_S)\right)^{\BG_m}\subset (L_{\CE,Q}\mod^\circ(\QCoh(S)))^{\BG_m}$$
corresponds under \eqref{e:after Shrs and kill circ} to
$$\on{Cliff}_s(\CE,Q)\mod_0\subset \on{Cliff}_s(\CE,Q)\mod,$$
as desired. 

\qed[\thmref{t:mf formal}]

\ssec{Matrix factorizations: the \texorpdfstring{$\mu_2$}{mu2}-twisted setting}

In this subsection we will discuss a variant of \thmref{t:mf formal} in the setting of \secref{ss:mu 2}. 

\sssec{} \label{sss:mu2 triv}

Let $\CY$ be a quasi-smooth algebraic stack equipped with an action of $\on{pt}/\mu_2$ (as in \secref{sss:stack mu2}), and let $(\CE,Q)$ be as in \secref{sss:orth mu2}. 
Consider again the prestack $\on{Tot}(\CE)$, the map
$$\on{Tot}(\CE)\to \BG_a$$
and the fiber product
$$\on{Fib}(Q):=\on{Tot}(\CE)\underset{\BG_a}\times \{0\}.$$

\medskip

Consider the action of $\BG_m$ on the above data as in \secref{sss:cat of sing Gm one}. We claim, however, that the action of
$\mu_2\subset \BG_m$ can be canonically trivialized.

\medskip 

Namely, the action of $-1$ along the fibers of the projection $\on{Tot}(\CE)\to \CY$ is canonically isomorphic to the identity via the
action of $-1\in \mu_2$ by automorphisms of the identity map on $\CY$.

\sssec{} \label{sss:Gm prime}

In order to disambiguate the notations, denote by $\BG'_m$ a copy of the multiplicative group, obtained from the original $\BG_m$ 
by quotienting out $\mu_2$:
\begin{equation} \label{e:two Gm}
1\to \mu_2\to \BG_m\to \BG'_m\to 1.
\end{equation} 

A slight upgrade of the discussion in \secref{sss:mu2 triv} shows that the action of $\BG_m$ on 
the triple
$$(\on{Tot}(\CE),Q,\BG_a)$$factors through a canonically defined action of $\BG'_m$. Note that the action of 
$\BG'_m$ on $\BG_a$ is by the \emph{standard} character. 

\medskip

Hence, $\on{Fib}(Q)$ also acquires an action of $\BG'_m$.

\sssec{}

Consider the corresponding categories
\begin{equation} \label{e:mf mu 2}
\on{MF}(\CY,\CE,Q)_t:=\left(\IndCoh_{\CY\times (\BA^1-0)}(\on{Fib}(Q))\right)^{\BG'_m}
\end{equation} 
and 
\begin{equation} \label{e:mf formal mu 2}
\on{MF}(\CY,\CE,Q)^\wedge_t:=\left(\IndCoh_{0,\CY\times (\BA^1-0)}(\on{Fib}(Q)^\wedge_\CY)\right)^{\BG'_m},
\end{equation}
where the subscript ``t" stands for ``twisting".  

\medskip

We will prove the following:

\begin{thm} \label{t:mf formal mu 2}
There exists a canonical equivalence 
$$\on{MF}(\CY,\CE,Q)^\wedge_t\simeq 
\on{Cliff}(\CE,Q)\mod_0.$$
\end{thm}

Combining \thmref{t:mf formal mu 2} with \propref{p:mf form comp}, we obtain:

\begin{cor} \label{c:mf formal mu 2}
There exists a canonical equivalence 
$$\on{MF}(\CY,\CE,Q)_t\simeq \on{Cliff}(\CE,Q)\mod_0.$$
%\overset{\text{\eqref{e:Spin gerbe}}}.$$%simeq \QCoh(S)_{\CG^{\on{Spin}}_{\CE,Q}}. $$
\end{cor}

Combining with \eqref{e:Spin gerbe stack} and \eqref{e:twist go away}, we obtain:

\begin{cor} \label{c:mf formal mu 2 bis}
Suppose that $\CE$ is even-dimensional, and let $\CG^{\on{Spin}}_{\CE,Q}$ be the corresponding $\BG_m$-gerbe
on $\CY$, see \secref{sss:spin gerbe stack}. 

\smallskip

\noindent{\em(a)} There is a canonical equivalence
$$\on{MF}(\CY,\CE,Q)_t\simeq \QCoh(\CY)_{\CG^{\on{Spin}}_{\CE,Q}}.$$

\smallskip

\noindent{\em(b)} There is a canonical equivalence
$$\on{MF}(\CY,\CE,Q)^\wedge_t\simeq \QCoh(\CY)_{\CG^{\on{Spin}}_{\CE,Q}}.$$

\end{cor}

\begin{rem}

Let us compare the descriptions of the categories \eqref{e:mf formal} and \eqref{e:mf mu 2}. We obtain that 
the latter is ``half as small". This corresponds to replacing the $\BG_m$-equivariance condition by
one with respect to $\BG'_m$.

\end{rem}

\sssec{Proof of \thmref{t:mf formal mu 2}}

Since the action of $\BG_m$ on the category $\IndCoh_{0,\CY\times (\BA^1-0)}(\on{Fib}(Q)^\wedge_S)$ factors through
$$\BG_m\to \BG'_m,$$
we have
$$\left(\IndCoh_{0,\CY\times (\BA^1-0)}(\on{Fib}(Q)^\wedge_S)\right)^{\BG_m}\simeq 
\left(\IndCoh_{0,\CY\times (\BA^1-0)}(\on{Fib}(Q)^\wedge_S)\right)^{\BG'_m}\otimes \Vect^{\BZ/2\BZ},$$
and 
\begin{equation} \label{e:another mu 2}
\left(\IndCoh_{0,\CY\times (\BA^1-0)}(\on{Fib}(Q)^\wedge_S)\right)^{\BG'_m} \subset \left(\IndCoh_{0,\CY\times (\BA^1-0)}(\on{Fib}(Q)^\wedge_S)\right)^{\BG_m}
\end{equation} 
corresponds to the full subcategory of objects that have $\BZ/2\BZ$-degree $0$. 

\medskip

Now, by \thmref{t:mf formal}, the category
\begin{equation} \label{e:mf again}
\left(\IndCoh_{0,\CY\times (\BA^1-0)}(\on{Fib}(Q)^\wedge_S)\right)^{\BG_m}
\end{equation} 
identifies with
$$\on{Cliff}_s(\CE,Q)\mod_0.$$

Unwinding, we obtain that under this identification, the subcategory \eqref{e:another mu 2} corresponds to
$$\on{Cliff}_t(\CE,Q)\mod_0\subset \on{Cliff}_s(\CE,Q)\mod_0,$$
see \eqref{e:t to s}. 

\medskip

Finally, we apply the equivalence
$$\on{Cliff}_t(\CE,Q)\mod_0\simeq \on{Cliff}(\CE,Q)\mod_0$$
of \eqref{e:twist go away}. 

\qed[\thmref{t:mf formal mu 2}]

\ssec{An example} \label{ss:tw zero bundle}

In this subsection we will analyze what \thmref{t:mf formal mu 2} says in the particular case when $\CE=0$.

\sssec{}

For $\CE=0$, we have
$$\on{Fib}(Q)\simeq \CY\times \BG_a[-1],$$
with $\BG'_m$ acting as follows:

\medskip

\begin{itemize}

\item It acts by the standard character on $\BG_a[-1]$;

\medskip

\item It acts on $\CY$ via the map $\BG'_m \to \on{pt}/\mu_2$ coming from \eqref{e:two Gm}.

\end{itemize}

We rewrite 
$$\IndCoh_{0,\CY\times (\BA^1-0)}(\on{Fib}(Q)^\wedge_S)^{\BG'_m} \simeq
\left(\IndCoh_{0,\CY\times (\BA^1-0)}(\on{Fib}(Q)^\wedge_S)^{\BG_m}\right)^{\mu_2}.$$

\sssec{}

We first calculate
$$\left(\IndCoh_{0,\CY\times (\BA^1-0)}(\on{Fib}(Q)^\wedge_S)\right)^{\BG_m}\simeq
\QCoh(\CY)\otimes (\IndCoh_{\BA^1-0}(\BG_a[-1]))^{\BG_m},$$
where $\BG_m$ acts on $\BG_a[-1]$ by the square of the standard character.

\medskip

We identify 
$$\IndCoh_{\BA^1}(\BG_a[-1])\simeq \IndCoh(\BG_a[-1])\simeq \QCoh((\BA^1)^\Rightarrow)$$
by Koszul duality, and further 
$$(\QCoh((\BA^1)^\Rightarrow))^{\BG_m}\simeq \QCoh(\BA^1)^{\BG_m}$$
via \eqref{e:usual shearing}, where $\BG_m$ acts on $\BA^1$ by the square of the standard character.

\medskip

Under the resulting equivalence
$$\IndCoh_{\BA^1}(\BG_a[-1])^{\BG_m}\simeq \QCoh(\BA^1)^{\BG_m},$$
the localization
$$\IndCoh_{\BA^1}(\BG_a[-1])\twoheadrightarrow \IndCoh_{\BA^1-0}(\BG_a[-1])$$
corresponds to
$$\QCoh(\BA^1)^{\BG_m}\twoheadrightarrow \QCoh(\BA^1-0)^{\BG_m}.$$

\medskip

By (the trivial special case of) \eqref{e:kill equiv}, we identify 
$$\QCoh(\BA^1-0)^{\BG_m}\simeq \Vect^{\mu_2}\simeq \sVect.$$

\sssec{}

Thus, it remains to calculate 
$$(\QCoh(\CY)\otimes \sVect)^{\mu_2}.$$

Unwinding, we obtain this category identifies with what we denoted
$$\QCoh_t(\CY).$$

Applying \eqref{e:oblv t}, we identify it with $\QCoh(\CY)$. 
\section{Enhanced trace with respect to D-modules}  \label{s:corigid}

\ssec{Weakly corigid categories}

\sssec{} \label{sss:corigid}

Let $\bA$ be a monoidal category. We shall say that $\bA$ is \emph{weakly corigid} if the following conditions hold:

\medskip

\begin{itemize}

\item(i) The tensor product functor $\on{mult}:\bA\otimes \bA\to \bA$ admits a \emph{left} adjoint,
to be denoted $\on{mult}^L$, and the left-lax compatibility on $\on{mult}^L$ with the structure
of $\bA\otimes \bA^{\on{rev}}$-module is strict;

\medskip

\item(ii) The functor
$$\Vect\overset{\one_\bA}\to \bA\overset{\on{mult}^L}\to \bA\otimes \bA$$ 
is the unit of a self-duality on $\bA$.

%\medskip

%\item $\bA$ is dualizable as a $\bA\otimes \bA{\on{rev}}$-module category.

\end{itemize}

\sssec{Example}

Let $A$ be a Hopf algebra. Then the category 
$$\bA:=A\mod$$
is weakly corigid.  

\sssec{}

In what follows, we will denote by $\epsilon_\bA$ the functor
$$\bA\to \Vect$$
dual to $\Vect\overset{\one_\bA}\to \bA$ with respect to the self-duality of point (ii). 

\medskip

By diagram chase we obtain:

\begin{lem} \hfill

\smallskip

\noindent{\em(a)} The composition
$$\bA\overset{\on{mult}^L}\to \bA\otimes \bA \overset{\epsilon_\bA\otimes \on{Id}}\longrightarrow \bA$$
is canonically isomorphic to the identity functor;

\smallskip

\noindent{\em(b)} The counit of the self-duality on $\bA$ is given by
$$\bA\otimes \bA\overset{\on{mult}}\to \bA \overset{\epsilon_\bA}\to \Vect;$$

\smallskip

\noindent{\em(c)} With respect to the self-dualities of $\bA$ and $\bA\otimes \bA$, we have
$$\on{mult}^L\simeq \on{mult}^\vee.$$

\end{lem}

\sssec{}

We now claim:

\begin{lem}  \label{l:forget ambi}
The functor $\oblv_\bA:\bA\mmod\to \DGCat$
admits a \emph{right} adjoint given by tensoring with $\bA$. The unit of the adjunction is given,
as a map of $\bA$-bimodules, by $\on{mult}^L$, and the counit by $\epsilon_\bA$.
\end{lem}

\begin{proof}

This just expresses the fact that $\bA^\vee$ identifies with $\bA$ as an $\bA$-(bi)module.

\end{proof}

\sssec{}

Let $\bM$ be an object of $\bA\mmod$, which is totally $\bA$-compact (a.k.a., dualizable as an $\bA$-module).
Let $\bM^\vee_\bA\in \bA^{\on{rev}}\mmod$ be its dual, i.e., we have a functorial isomorphism
$$\bM^\vee_\bA\underset{\bA}\otimes \bN\simeq \on{Funct}_{\bA\mmod}(\bM,\bN), \quad \bN\in \bA\mmod.$$

We claim:

\begin{prop}  \label{p:underlier dualizable}
The DG category underlying $\bM$ is dualizable, and its dual identifies canonically with the 
DG category underlying $\bM^\vee_\bA$.
\end{prop}

\begin{proof}

By definition, we have a duality data
$$\Vect\to \bM^\vee_\bA\underset{\bA}\otimes \bM \text{ and } \bM\otimes \bM^\vee_\bA\to \bA.$$

We recover the duality data between $\bM$ and $\bM^\vee$ as plain DG categories as follows. The unit is given by
$$\Vect\to \bM^\vee_\bA\underset{\bA}\otimes\bM \simeq
(\bM^\vee_\bA\otimes  \bM)\underset{\bA\otimes \bA^{\on{rev}}}\otimes \bA\overset{\on{Id}\otimes \on{mult}^L}\longrightarrow
(\bM^\vee_\bA\otimes  \bM)\underset{\bA\otimes \bA^{\on{rev}}}\otimes (\bA\otimes \bA^{\on{rev}})\simeq \bM^\vee_\bA\otimes  \bM.$$

The counit is given by
$$\bM\otimes \bM^\vee_\bA\to \bA \overset{\epsilon_\bA}\to \Vect.$$

\end{proof}

\sssec{}

Unwinding, we obtain that under the identification of \propref{p:underlier dualizable}, the functor from $\bM^\vee_\bA$
to the dual $\bM^\vee$ of $\bM$ as a plain category is given by
$$\bM^\vee\simeq \on{Funct}_{\bA\mmod}(\bM,\bA)\to \on{Funct}_{\on{cont}}(\bM,\bA)\overset{\epsilon_\bA}\to \on{Funct}_{\on{cont}}(\bM,\Vect)=\bM^\vee.$$

\medskip

Moreover, this identification is $\bA$-linear, where $\bM^\vee$ is given the natural right $\bA$-module structure. 

\sssec{}

Finally, we claim: 

\begin{lem} \label{l:adj corigid}
Let $T:\bM_1\to \bM_2$ be a map in $\bA\mmod$. Then it admits a right (resp., left) adjoint in $\bA\mmod$ if and 
only if it does so as a functor of plain DG categories. 
\end{lem}

\begin{proof}

Parallel to \cite[Sect. C.5]{AGKRRV1} (with the ``left" and ``right" swapped).

\end{proof}

\ssec{Corigid categories}

\sssec{}

We shall say that $\bA$ is \emph{corigid} if it satisfies the following additional condition:

\medskip

\begin{itemize}

\item(iii) $\bA$ is dualizable as an $\bA\otimes \bA^{\on{rev}}$-module category.

\end{itemize}

\sssec{}

Note that if that happens, by \propref{p:underlier dualizable} (and the self-duality of $\bA$), the dual of $\bA$
as an $\bA\otimes \bA^{\on{rev}}$-module category identifies with $\bA$ itself.

\medskip

From here we obtain (cf. \cite[Proposition C.2.3]{AGKRRV1}):

\begin{lem} \label{l:HH vs HH}
Let $\bA$ be corigid. Then for $\bP\in (\bA\otimes \bA{\on{rev}})\mmod$, there is a canonical isomorphism
$$\bA\underset{\bA\otimes \bA^{\on{rev}}}\otimes \bP\simeq \on{Funct}_{(\bA\otimes \bA^{\on{rev}})\mmod}(\bA,\bP).$$
\end{lem}

\sssec{}

Finally, we claim: 

\begin{prop} \label{p:underlier dualizable bis}
Let $\bA$ be corigid. Then the assertion of \propref{p:underlier dualizable} is ``if and only if". 
\end{prop} 

\begin{proof}

Let $\bM$ be dualizable as a plain DG category with dual $\bM^\vee$, which we endow with a natural right
action of $\bA$. We claim that the resulting object $\bM^\vee\in \bA^{\on{rev}}\mmod$ is the dual of $\bM$ 
as an $\bA$-module. Namely, we claim that for $\bN\in \bA\mmod$, we have a canonical identification
$$\bM^\vee\underset{\bA}\otimes \bN\simeq \on{Funct}_{\bA\mmod}(\bM,\bN).$$

Indeed, we calculate
$$\on{Funct}_{\bA\mmod}(\bM,\bN)\simeq
\on{Funct}_{(\bA\otimes \bA^{\on{rev}})\mmod}(\bA,\bN\otimes \bM^\vee)\overset{\text{\lemref{l:HH vs HH}}}\simeq 
\bA\underset{\bA\otimes \bA^{\on{rev}}}\otimes (\bN\otimes \bM^\vee)\simeq \bM^\vee\underset{\bA}\otimes \bN,$$
as desired.

\end{proof} 

\sssec{} \label{sss:when adj}

Let $\bA'$ be an arbitrary monoidal category, and let
$$T:\bA'\mmod\to \bA\mmod$$
be a functor, given by
$$\bM\in (\bA\otimes \bA'{}^{\on{rev}})\mmod.$$

We obtain that $T$ admits a right adjoint if and only if $\bM$ is dualizable as a plain DG category, and in the latter
case, the right adjoint is given by $\bM^\vee$, equipped with a natural action of $\bA^{\on{rev}}\otimes \bA'$.

\ssec{Traces and duality} \label{ss:tr and dual}

\sssec{} \label{sss:2-dualizable and trace}

Let $\bO$ be a symmetric monoidal 2-category. Let $\bo\in \bO$ be a 2-dualizable object, equipped with an \emph{adjointable} endomorphism $\Phi$.

\medskip

Recall (see \cite[Lemma 1.3.5]{GRV}) that in this case $\Tr(\Phi,\bo)$ is dualizable as an object of $\End_\bO(\one_\bO)$, and its
dual identifies with $\Tr(\Phi^R,\bo)$. 

\sssec{}

Let $(\bo_1,\Phi_1)$, $(\bo_2,\Phi_2)$ be a pair of such objects. Let 
$$T:\bo_1\to \bo_2$$
be an adjointable 1-morphism, equipped with a natural transformation
$$T\circ \Phi_1\overset{\alpha}\to \Phi_2\circ T.$$

Recall that in this case, we obtain a well-defined map
\begin{equation}  \label{e:usual Trace map}
\Tr(\alpha,T):\Tr(\Phi_1,\bo_1)\to \Tr(\Phi_2,\bo_2).
\end{equation} 

\medskip

Assume now that $T^R$ also admits a right adjoint. Then from $\alpha$ we obtain a natural transformation
$$T^R\circ \Phi_2^R\overset{\alpha^R}\to \Phi_1^R\circ T^R.$$

\sssec{}

Unwinding the definitions, we obtain:

\begin{lem} \label{l:duality and trace}
The resulting map
$$\Tr(\alpha^R,T^R):\Tr(\Phi^R_2,\bo_2)\to \Tr(\Phi^R_1,\bo_1)$$
identifies under
$$\Tr(\Phi^R_i,\bo_i)\simeq \Tr(\Phi_i,\bo_i)^\vee$$ 
with the dual of \eqref{e:usual Trace map}.
\end{lem} 

\sssec{}  \label{sss:corigid is 2-dualizable}

We will apply the above lemma to $\bO=\tDGCat$. 

\medskip

Note that for any monoidal category $\bA$ that is either corigid or semi-rigid, the corresponding object 
$$\bA\mmod\in \tDGCat$$
is 2-dualizable with the dual being $\bA^{\on{rev}}\mmod$. 

\medskip

Indeed, the unit of the self-duality 
$$(\bA\mmod)^\vee\simeq \bA\mmod$$
is 
$$\bA\in (\bA\otimes \bA^{\on{rev}})\mmod,$$which is dualizable as an object of $(\bA\otimes \bA^{\on{rev}})\mmod$. This exactly means that unit admits a right adjoint.

\medskip

The counit is \emph{also} given by
$$\bA\in (\bA\otimes \bA^{\on{rev}})\mmod\simeq \Maps_{\tDGCat}(\bA\otimes \bA^{\on{rev}},\DGCat),$$which is dualizable as a plain category, which exactly means that the counit admits a right adjoint. 

\ssec{The case of \texorpdfstring{$\Dmod(\CY)\mmod$}{Dmod}} \label{ss:Tr enh dR 1} 

\sssec{}

Let $\CY$ be a scheme of finite type. Consider the (symmetric) monoidal
category $\Dmod(\CY)$. We claim:

\begin{prop} \label{p:D corigid}
The monoidal category $\Dmod(\CY)$ is corigid.
\end{prop}

\begin{proof}

The functor $\on{mult}$ for $\Dmod(\CY)$ is the functor $\Delta_\CY^!$. Since $\CY$ is a scheme, it admits a left adjoint, namely,
$(\Delta_\CY)_*$, which is manifestly bilinear. Thus, condition (i) from \secref{sss:corigid} holds. Condition (ii) expresses the fact that
$$(\Delta_\CY)_*(\omega_\CY)\in \Dmod(\CY\times \CY)\simeq  \Dmod(\CY)\otimes \Dmod(\CY)$$
is the unit of the Verdier self-duality of $\Dmod(\CY)$.

\medskip

To establish condition (iii), we will show that $\bC\in \Dmod(\CY)\mmod$ is dualizable if the underlying DG category 
is dualizable. Indeed, this follows from the fact that $\bC$ is a retract of $\Dmod(\CY)\otimes \bC$. Namely, the 
action functor 
$$\Dmod(\CY)\otimes \bC\to \bC$$
admits a fully-faithful left adjoint, given by
$$\bC\simeq \Dmod(\CY)\underset{\Dmod(\CY)}\otimes \bC \overset{\on{mult}^L\otimes \on{id}}\longrightarrow
(\Dmod(\CY)\otimes \Dmod(\CY))\underset{\Dmod(\CY)}\otimes \bC \simeq \Dmod(\CY)\otimes \bC.$$

\end{proof}

\sssec{}

Let $\CY$ be equipped with an endomorphism $\phi$. We consider $\phi^!$ as a (symmetric) monoidal 
endomorphism of $\Dmod(\CY)$. We let $\Phi$ denote the endomorphism of $\Dmod(\CY)\mmod$,
given by restriction along $\phi^!$.

\medskip

We claim:

\begin{lem} \label{l:HH Dmod}
There is a canonical identification 
\begin{equation} \label{e:HH Dmod}
\on{HH}(\Dmod(\CY),\Phi):=\Tr(\Phi,\Dmod(\CY)\mmod) \simeq \Dmod(\CY^\phi).
\end{equation} 
\end{lem}

\begin{proof}

Follows from the fact that for a pair of prestacks $\CZ_1,\CZ_2$ over $\CY$, such that for one of the indices the category
$\Dmod(\CZ_i)$ is dualizable, the naturally defined functor
\begin{equation} \label{e:ten prod over D}
\Dmod(\CZ_1)\underset{\Dmod(\CY)}\otimes \Dmod(\CZ_2) \to \Dmod(\CZ_1\underset{\CY}\times \CZ_2)
\end{equation}
is an equivalence.

\end{proof}

\sssec{}

Consider the functor 
$$\Dmod(\CY)\mmod \overset{\oblv_{\Dmod(\CY)}}\to \DGCat.$$

It admits a right adjoint (by \lemref{l:forget ambi}). Moreover, it commutes with the endofunctor
$\Phi$ of $\Dmod(\CY)\mmod$. Hence, it induces a functor
%$$\Tr(\on{id},\oblv_{\Dmod(\CY)}:
\begin{equation} \label{e:Tr map oblv}
\Tr(\Phi,\Dmod(\CY)\mmod )\to \Tr(\on{Id},\DGCat).
\end{equation}

\begin{prop} \label{p:dR cohomology as Tr}
With respect to the identification of \lemref{l:HH Dmod}, the functor \eqref{e:Tr map oblv}, viewed as a functor
$$\Dmod(\CY^\phi)\to \Vect,$$
is given by $\on{C}^\cdot_\dr(\CY^\phi,-)$.
\end{prop} 

Note that the assertion of \lemref{l:Tr enh express}(b) follows from \propref{p:dR cohomology as Tr}. 

\sssec{}

The rest of this subsection is devoted to the proof of \propref{p:dR cohomology as Tr}. 

\medskip

We identify 
$$(\Dmod(\CY)\mmod)^\vee\simeq \Dmod(\CY)\mmod$$
with the unit being
$$\Dmod(\CY)\in \Dmod(\CY)\mmod\otimes \Dmod(\CY)\mmod$$
and counit 
$$\Dmod(\CY)\mmod\otimes \Dmod(\CY)\mmod \overset{\Dmod(\CY)\underset{\Dmod(\CY)\otimes \Dmod(\CY)}\otimes (-)}\longrightarrow \DGCat.$$

\medskip

We have to compute the natural transformation from the composition of

\begin{enumerate}

\item $\DGCat\overset{\on{unit}}\to \Dmod(\CY)\mmod\otimes \Dmod(\CY)\mmod$;

\item $\Dmod(\CY)\mmod\otimes \Dmod(\CY)\mmod\overset{\Phi\otimes \on{Id}}\longrightarrow \Dmod(\CY)\mmod\otimes \Dmod(\CY)\mmod$;

\item $\Dmod(\CY)\mmod\otimes \Dmod(\CY)\mmod \overset{\on{counit}}\to \DGCat$,

\end{enumerate}
which identifies with $\Dmod(\CY^\phi)$, to $\Vect$, thought of as the identity endofunctor of $\DGCat$. 

\medskip

The natural transformation in question equals the composition of 
\begin{multline}  \label{e:Tr calc Dmod}
\on{counit}\circ (\Phi\otimes \on{Id})\circ \on{unit} \Rightarrow (\oblv_{\Dmod(\CY)}\otimes (\oblv_{\Dmod(\CY)}^R)^\vee)\circ (\Phi\otimes \on{Id})\circ \on{unit}  
\overset{\sim}\Rightarrow \\
\to (\oblv_{\Dmod(\CY)}\otimes (\oblv_{\Dmod(\CY)}^R)^\vee) \circ \on{unit}   \Rightarrow \on{Id},
\end{multline} 
where:

\medskip

\begin{itemize}

\item(a) The first arrow comes from a natural transformation
$$\on{counit} \Rightarrow \on{counit}\circ ((\oblv_{\Dmod(\CY)}^R\circ \oblv_{\Dmod(\CY)})\otimes \on{Id})\circ \on{counit}\simeq
(\oblv_{\Dmod(\CY)}\otimes (\oblv_{\Dmod(\CY)}^R)^\vee),$$
where the first arrow is the unit of the adjunction;

\medskip

\item(b) The second arrow comes from the isomorphism
$$\oblv_{\Dmod(\CY)}\circ \Phi\simeq \oblv_{\Dmod(\CY)};$$

\medskip

\item(c) The third arrow is the natural transformation
$$(\oblv_{\Dmod(\CY)}\otimes (\oblv_{\Dmod(\CY)}^R)^\vee)\circ \on{unit}\simeq
\oblv_{\Dmod(\CY)}\circ \oblv_{\Dmod(\CY)}^R\to \on{Id},$$
where the second arrow is the counit of the adjunction.

\end{itemize}

\sssec{}

By \lemref{l:forget ambi}, we identify $\oblv_{\Dmod(\CY)}^R$ with the functor of tensoring up by $\Dmod(\CY)$. 
In terms of the self-duality of $\Dmod(\CY)\mmod$, the functor $(\oblv_{\Dmod(\CY)}^R)^\vee$ identifies with 
$\oblv_{\Dmod(\CY)}$. 

\medskip

In terms of this identification, the natural transformation in (a) is given by
$$\Dmod(\CY)\underset{\Dmod(\CY)\otimes \Dmod(\CY)}\otimes (-) \overset{(\Delta_\CY)_*\otimes \on{Id}}\Rightarrow
(\Dmod(\CY)\otimes \Dmod(\CY)) \underset{\Dmod(\CY)\otimes \Dmod(\CY)}\otimes (-),$$ 
and the natural transformation in (c) is given by
$$\Dmod(\CY) \overset{\on{C}^\cdot_\dr(\CY,-)}\to \Vect.$$

\sssec{}

Thus, we obtain that the composition in \eqref{e:Tr calc Dmod} equals 
\begin{multline*}
\Dmod(\CY^\phi) =\Dmod(\CY\underset{\CY\times \CY,\on{Graph}_\phi}\times \CY)
\simeq \Dmod(\CY)\underset{\Dmod(\CY\times \CY),(\on{Graph}_\phi)^!}\otimes \Dmod(\CY) = \\ 
= \Dmod(\CY)\underset{\Dmod(\CY)\otimes \Dmod(\CY),\phi^!\otimes \on{Id}}\otimes \Dmod(\CY) 
\overset{(\Delta_\CY)_*\otimes \on{Id}}\longrightarrow \\
\to \Dmod(\CY\times \CY) \underset{\Dmod(\CY)\otimes \Dmod(\CY),\phi^!\otimes \on{Id}}\otimes \Dmod(\CY) \simeq
\Dmod(\CY) \overset{\on{C}^\cdot_\dr(\CY,-)}\to \Vect.
\end{multline*} 
which is the same as
$$\Dmod(\CY^\phi) \overset{\on{pushforward}}\to \Dmod(\CY) \overset{\on{C}^\cdot_\dr(\CY,-)}\to \Vect,$$
and the latter is $\on{C}^\cdot_\dr(\CY^\phi,-)$.

\qed[\propref{p:dR cohomology as Tr}]

\ssec{Trace and duality for D-modules} \label{ss:tr and dual D}

\sssec{}

Note that by \secref{sss:corigid is 2-dualizable} and \propref{p:D corigid}, the category $\Dmod(\CY)\mmod$ is 2-dualizable. 
Moreover, by \secref{sss:2-dualizable and trace}, we have a canonical identification 
\begin{equation} \label{e:duality Tr Dmod}
\Tr(\Phi,\Dmod(\CY)\mmod)^\vee \simeq \Tr(\Phi^R,\Dmod(\CY)\mmod).
\end{equation} 

\sssec{}

Note that we can view $\Phi$ as given by the $(\Dmod(\CY)\otimes \Dmod(\CY))$-module 
$\Dmod(\CY)$, on which:

\begin{itemize}

\item the right copy of $\Dmod(\CY)$ acts naturally;

\item the left copy of $\Dmod(\CY)$ acts via $\phi^!$.

\end{itemize}

By \secref{sss:when adj} and using the Verdier duality identification
$$\Dmod(\CY)^\vee \simeq \Dmod(\CY),$$
we obtain that the functor $\Phi^R$ is given by the $(\Dmod(\CY)\otimes \Dmod(\CY))$-module 
$\Dmod(\CY)$, on which:

\begin{itemize}

\item the left copy of $\Dmod(\CY)$ acts naturally;

\item the right copy of $\Dmod(\CY)$ acts via $\phi^!$.

\end{itemize}

Thus, we obtain that the functor $\Phi^R$ identifies with $\Phi^\vee$ with respect to the self-duality
$$\Dmod(\CY)\mmod^\vee\simeq \Dmod(\CY)\mmod.$$

In particular, we obtain
\begin{multline} \label{e:adj Tr Dmod}
\Tr(\Phi^R,\Dmod(\CY)\mmod)\simeq \Tr((\Phi)^\vee,\Dmod(\CY)\mmod^\vee)\overset{\text{trace is invariant under duality}}\simeq \\
\simeq \Tr(\Phi,\Dmod(\CY)\mmod) 
\overset{\text{\lemref{l:HH Dmod}}}\simeq \Dmod(\CY^\phi).
\end{multline} 

\sssec{}

We claim:

\begin{prop}  \label{p:duality Tr Dmod}
Under the identifications \eqref{e:adj Tr Dmod} and \eqref{e:HH Dmod}, the isomorphism \eqref{e:duality Tr Dmod}
corresponds to the Verdier duality identification on $\CY^\phi$:
$$\Dmod(\CY^\phi)^\vee\simeq \Dmod(\CY^\phi).$$
\end{prop}

\begin{proof}

Similar to that of \propref{p:dR cohomology as Tr}.

\end{proof} 

\ssec{Interaction with \texorpdfstring{$\QCoh(\CY)$}{QCoh}} \label{ss:Tr enh dR 2} 

\sssec{} \label{sss:duality QCoh formal}

In this subsection we let $\CY$ be a formal scheme locally almost of finite type
(see \cite[Sect. 7.1]{AGKRRV1} for what this means\footnote{The affineness assumption in {\it loc. cit.}
can be easily removed.}). 

\medskip

Recall that the category $\QCoh(\CY)$ carries a canonical self-duality, see \cite[Sect. 7.4-7.5]{AGKRRV1}.

\medskip

Recall also the functor
$$\Gamma_!:\QCoh(\CY)\to \Vect,$$
see \cite[Sect. 7.6 and 7.7]{AGKRRV1}.

\sssec{}

Let $\Phi_{\QCoh}$ denote the endomorphism of
$\QCoh(\CY)\mmod$ given by restriction along $\phi^*$. 

\medskip

We have the following standard computation:
\begin{equation} \label{e:HH QCoh}
\on{HH}(\QCoh(\CY),\phi^*)\simeq \Tr(\Phi_{\QCoh},\QCoh(\CY)\mmod)\simeq \QCoh(\CY^\phi),
\end{equation}
completely analogous to \lemref{l:HH Dmod}. 

\medskip

In addition, we have the following counterpart of Propositions \ref{p:dR cohomology as Tr} and \ref{p:duality Tr Dmod}:

\begin{prop} \label{p:Tr QCoh comp} \hfill

\smallskip

\noindent{\em(a)} The functor
$$\QCoh(\CY^\phi)\overset{\text{\eqref{e:HH QCoh}}}\simeq  \Tr(\Phi_{\QCoh},\QCoh(\CY)\mmod) \to \Tr(\on{Id},\DGCat)\simeq \Vect,$$
induced by the forgetful functor
$$\QCoh(\CY)\mmod\to \DGCat$$
identifies canonically with $\Gamma_!(\CY^\phi,-)$.

\smallskip

\noindent{\em(b)} 
Under the identification \eqref{e:HH QCoh} and
\begin{multline*}
\Tr(\Phi_{\QCoh}^R,\QCoh(\CY)\mmod) \simeq \Tr(\Phi_{\QCoh}^\vee,\QCoh(\CY)\mmod)\simeq \\
\simeq \Tr(\Phi_{\QCoh},\QCoh(\CY)\mmod) \overset{\text{\eqref{e:HH QCoh}}}\simeq \QCoh(\CY^\phi),
\end{multline*}
the isomorphism 
$$\Tr(\Phi_{\QCoh},\QCoh(\CY)\mmod)^\vee \simeq \Tr(\Phi_{\QCoh}^R,\QCoh(\CY)\mmod)$$
corresponds to the self-duality 
$$\QCoh(\CY^\phi)^\vee \simeq \QCoh(\CY^\phi).$$

\end{prop}

\sssec{}

Consider the forgetful (symmetric monoidal) functor
$$\oblv^l:\Dmod(\CY)\to \QCoh(\CY).$$

Consider the resulting restriction functor
$$\Res_{\oblv^l}:\QCoh(\CY)\mmod\to \Dmod(\CY)\mmod.$$

By \secref{sss:when adj}, the functor $\Res_{\oblv^l}$ admits a right adjoint, which is isomorphic to
$$\ind_{\oblv^l}:= \QCoh(\CY)\underset{\Dmod(\CY)}\otimes (-).$$

In particular, $\ind_{\oblv^l}$ also admits a right adjoint, which is the original functor $\Res_{\oblv^l}$
(i.e., the adjunction between $\Res_{\oblv^l}$ and $\ind_{\oblv^l}$ is ambidexterous).

\sssec{}

Note that we have a canonical isomorphism 
\begin{equation} \label{e:Phi and Res}
 \Res_{\oblv^l}\circ \Phi_{\QCoh}\simeq \Phi\circ \Res_{\oblv^l}.
\end{equation} 

Hence, the functor $\Res_{\oblv^l}$ induces a functor
\begin{equation} \label{e:Tr oblv}
\Tr(\Phi_{\QCoh},\QCoh(\CY)\mmod)\to \Tr(\Phi,\Dmod(\CY)\mmod).
\end{equation}

\sssec{}

We claim:

\begin{prop} \label{p:Tr oblv}
With respect to the identifications \eqref{e:HH QCoh} and \eqref{e:HH Dmod}, 
the functor \eqref{e:Tr oblv} corresponds to
$$(\oblv^l)^\vee: \QCoh(\CY^\phi)\to \Dmod(\CY^\phi).$$
\end{prop}

Note that the assertion of \propref{p:Tr oblv} implies that of \propref{p:Tr enh fib 0}. 

\sssec{}

The rest of this subsection is devoted to the proof of \propref{p:Tr oblv}. We will deduce it from 
\lemref{l:duality and trace}. 

\medskip

Namely, we take 
$$\bO:=\tDGCat, \,\,\bo_1:=\Dmod(\CY)\mmod, \,\, \bo_2:=\QCoh(\CY)\mmod,\,\, \Phi_1=\Phi^L,\,\, \Phi_2:=\Phi^L_{\QCoh},\,\, T:=\ind_{\oblv^l}.$$

We let $\alpha^R$ be the (iso)morphism \eqref{e:Phi and Res}, and we let $\alpha$ be the (iso)morphism
$$\ind_{\oblv^l}\circ \Phi^L\simeq \Phi_{\QCoh}^L\circ \ind_{\oblv^l}$$
obtained by passing to left adjoints.

\sssec{}

Note that $\Phi_{\QCoh}^L$ and $\Phi^L$ are the endomorphisms of $\QCoh(\CY)\mmod$ and $\Dmod(\CY)\mmod$,
respectively, obtained by tensoring up along $\phi^*$ (resp., $\phi^!$). 

\medskip

Combining \lemref{l:duality and trace} with Propositions \ref{p:duality Tr Dmod} and \ref{p:Tr QCoh comp}(b), we obtain that
in order to prove \propref{p:Tr oblv}, it suffices to show that the morphism
$$\Tr(\Phi^L,\Dmod(\CY)\mmod)\to \Tr(\Phi^L_{\QCoh(\CY)},\QCoh(\CY)\mmod),$$
induced by $\ind_{\oblv^l}$, corresponds under the identifications \eqref{e:HH QCoh} and \eqref{e:HH Dmod} to
the functor
$$\oblv^l:\Dmod(\CY^\phi)\to \QCoh(\CY^\phi).$$

However, this follows from the next general principle.

\sssec{}

Let $A_i$, $i=1,2$ be associative algebra objects in a symmetric monoidal category $\bO$. 
Let $\phi_i$ be an endomorphism of $A_i$. Let $t:A_1\to A_2$ be a homomorphism such that
$$t\circ \phi_1\simeq \phi_2\circ t.$$

We have
$$\ind_t\circ \ind_{\phi_1}\simeq \ind_{\phi_2}\circ \ind_t.$$

Hence, $\ind_t$ induces a map
\begin{equation} \label{e:ind T}
\Tr(\ind_{\phi_1},A_1\mod)\to \Tr(\ind_{\phi_2},A_2\mod).
\end{equation}

\begin{lem}
Under the identifications
$$\Tr(\ind_{\phi_i},A_i\mod)\simeq A_i\underset{\on{mult},A_i\otimes A_i^{\on{rev}},\on{mult}\circ (\on{id}\otimes \phi_i)}\otimes A_i,$$
the map \eqref{e:ind T} corresponds to the natural map
\begin{multline*} 
\Tr(\ind_{\phi_1},A_1\mod)\simeq A_1\underset{\on{mult},A_1\otimes A_1^{\on{rev}},\on{mult}\circ (\on{id}\otimes \phi_1)}\otimes A_1\to \\
\Tr(\ind_{\phi_2},A_2\mod)\simeq A_2\underset{\on{mult},A_2\otimes A_2^{\on{rev}},\on{mult}\circ (\on{id}\otimes \phi_2)}\otimes A_2,
\end{multline*} 
induced by $t$.
\end{lem} 

The lemma is proved by a straightforward calculation. 

\qed[\propref{p:Tr oblv}]

\section{An example for \texorpdfstring{$SO_5$}{SO5} in characteristic  \texorpdfstring{$7$}{7}}\label{s:so5}

We thank T.~Feng, S.~Lysenko, and W.T.~Gan for useful
communications regarding the Saito-Kurokawa construction. 
In particular, T.~Feng initially drew our attention to 
Saito-Kurokawa, and suggested an alternative, more conceptual 
strategy for constructing an example $(X,\sigma)$ 
with the properties used below.

\subsection{Saito-Kurokawa}  

\sssec{}

The following summarizes the Saito-Kurokawa construction,
see \cite{Wa,PS,Gan}, particularly \cite[Theorem 2.6 (1)]{PS}.

\begin{thm}\label{t:sk}

Let $F$ be a global field of characteristic $\neq 2$.
Suppose $\pi$ is a cuspidal automorphic representation
of $PGL_2$ unramified outside a finite set of places $S$. Suppose that:

\begin{itemize}

\item $L(\pi,\frac{1}{2}) = 0$.

\item $L(\pi\otimes \epsilon,\frac{1}{2}) \neq 0$ for some quadratic
character $\epsilon$.

\end{itemize}

Then there exists a cuspidal automorphic representation $\on{SK}(\pi)$
of $SO_5 (= PGSp_4)$ unramified outside $S$ that is not tempered
or generic.

\end{thm}

One can describe $\on{SK}(\pi)$ quite explicitly, but we do not
do so here. 

\begin{rem}

Note that \cite{Wa} and \cite{Gan} have a characteristic
$0$ assumption on $F$; \cite{PS} does not carry this assumption,
but cites \cite{Wa} on these matters. 
We understand from Gan that this is not a serious issue.

\end{rem}

\sssec{}

By \thmref{t:sk} and (function field) Langlands for $PGL_2$, 
it suffices to construct a prime power $q$, a 
curve $X/\BF_q$, and an irreducible rank $2$ Weil sheaf $\sigma$ on $X$
with $\Lambda^2 \sigma \simeq \on{triv}$ so that
$L(X,\sigma,\frac{1}{2}) = 0$, i.e., we need $\sqrt{q}$ to 
be an eigenvalue of Frobenius acting on 
$H_{\on{et}}^1(X_{\overline{\BF}_q},\sigma)$.
We will also provide some choices for the quadratic character $\epsilon$
at the end of the argument (probably the existence of such an
 $\epsilon$ is automatic, cf. \cite[Thm. 4]{Wa} for number fields).

\ssec{Input from computer algebra}

We have the following computational input:

\begin{prop}\label{p:sage}

Let $X$ be the projectivized hyperelliptic curve
$\{y^2 = x^5+3x^2+1\}$ over $\BF_7$. 
Let $\on{Jac}$ denote the Jacobian of $X$.
Then:

\begin{enumerate}

\item\label{i:jac-1} $3$ does not divide $|\on{Jac}(\BF_7)|$.

\item\label{i:jac-2} The $3$-primary subgroup of $\on{Jac}(\BF_{49})$ is 
isomorphic to $\bZ/3^r$ for $r>0$ (namely, $r = 2$).

\end{enumerate}

It follows from the above that there is a unique non-trivial 
character 
$\chi:\on{Jac}(\BF_{49}) \to \mu_3 \subset \ol{\BQ}_{\ell}^{\times}$ up to inversion.
Moreover, $\chi(\on{Fr}(\CL)) = \chi(\CL^{-1})$ for
$\on{Fr}$ the Frobenius (i.e., pullback under the geometric Frobenius).

\medskip 

Let 
$\on{AJ}:X \to \on{Jac}$ be the Abel-Jacobi map coming from the
canonical point at $\infty \in X(\BF_7)$.

\begin{enumerate}\setcounter{enumi}{2}

\item\label{i:jac-3} $\sum_{x \in X(\BF_{49})} \chi(\on{AJ}(x)) = 14$.

\item\label{i:jac-4} $\sum_{x \in X(\BF_{2401})} 
\chi(\on{Nm}\on{AJ}(x)) = -98$
for $\on{Nm}:\on{Jac}(\BF_{2401}) \to \on{Jac}(\BF_{49})$ the norm map.

\end{enumerate}

\end{prop}

We found this example using Sage, which can easily be used to 
verify its assertions. We used a freely available AI tool 
in order to do the relevant coding for the search.

\sssec{}

Let us translate the above to the language of \'etale cohomology. 

\medskip 

Using the
Lang isogeny, one obtains a rank 1 local system $\CF_{\chi}$
on the genus $2$ curve $X_{\BF_{49}}$ from $\chi$. 
By non-triviality, we see that 
$$H_{\on{et}}^0(X_{\overline{\BF}_7},\CF_{\chi}) = 
H_{\on{et}}^2(X_{\overline{\BF}_7},\CF_{\chi}) = 0.$$

As our $X$ has genus $2$, 
$H_{\on{et}}^1(X_{\overline{\BF}_7},\CF_{\chi})$
is $2$-dimensional.
Moreover, by \eqref{i:jac-3} (resp. \eqref{i:jac-4}), the
trace of $\on{Fr}_{49}$ (resp. $\on{Fr}_{2401} = \on{Fr}_{49}^2$) 
acting on $H_{\on{et}}^1(X_{\overline{\BF}_7},\CF_{\chi})$
is $-14$ (resp. $98$). It follows that the eigenvalues
of $\on{Fr}_{49}$ are both $-7$.

\ssec{Conclusion}

Now take $\sigma_0 = \pi_*(\CF_{\chi})$ to be the rank $2$ local system on 
$X_{\BF_7}$ obtained by pushforward along 
$\pi:X_{\BF_{49}} \to X_{\BF_7}$. Again, 
$H^0$ and $H^2$ vanish, and
the Frobenius eigenvalues acting on the $4$-dimensional 
$H_{\on{et}}^1(X_{\overline{\BF}_7},\sigma_0)$ are 
$\pm \sqrt{-7}$, each appearing with multiplicity $2$.
Therefore, set $\sigma$ as $\sigma_0$ tensored with the rank $1$
local system on $\BF_7$ where Frobenius acts as multiplication by
$\sqrt{-1}$: then $\pm\sqrt{7}$ are the eigenvalues 
on $H_{\on{et}}^1(\sigma)$.

\medskip 

%The restriction of $\sigma_0$ to 
%$X_{\BF_{49}}$ is $\chi$ direct sum with its Frobenius conjugate,
%i.e., $\CF_{\chi} \oplus \CF_{\chi^{-1}}$. As these sheaves are
%non-isomorphic and
%neither factor descends to $X_{\BF_7}$,
%$\sigma_0$ is irreducible, so $\sigma$ is as well.

Therefore, it remains to show that $\sigma$ is irreducible
and an $SL_2$-local system.
Regarding the latter point, 
we wish to show that $\Lambda^2(\sigma_0)$ is the rank $1$ local system
pulled back from $\Spec(\BF_7)$ where Frobenius acts as $\sqrt{-1}^2 = -1$. 
This follows
from the following elementary lemma, applied with 
$\Gamma$ the Weil group of $X_{\BF_7}$ and $\Gamma_0$ the 
Weil group of $X_{\BF_{49}}$.

\begin{lem}

Let $\Gamma$ be a group and let $\Gamma_0$ be an index $2$ subgroup. Suppose 
$\chi:\Gamma_0 \to \mu_n$ is a non-trivial finite order character with $n$ odd. Suppose that
$\chi(ghg^{-1}) = \chi(h)^{-1}$ for $h \in \Gamma_0$ and $g \not \in \Gamma_0$.

Then the induced representation $V = \on{Ind}(\chi)$ of $\Gamma$ 
is irreducible and has
$\Lambda^2(V)$ equaling the unique non-trivial order 2 character of $\Gamma$ trivial on $\Gamma_0$.

\end{lem}

\begin{proof}

Irreducibility is clear. Regarding the determinant, 
fix $g \not \in \Gamma_0$. An elementary calculation shows that
$\Lambda^2(V)$ is the character sending $h \in \Gamma_0$ to $\chi(h) \chi(g^{-1}hg) = 1$.
Similarly, our 
$g$ is sent to $-\chi(g^2)$, so we wish to show that $\chi(g^2) = 1$.
But $\chi(g^2) = \chi(g g^{2} g^{-1})^{-1} = \chi(g^2)^{-1}$, so as $n$ is odd, we obtain the claim.

\end{proof}

\sssec{The quadratic character}

Finally, per \thmref{t:sk}, 
we need to provide a quadratic character $\epsilon$ so that
$L(\sigma \otimes \epsilon,\frac{1}{2}) \neq 0$. We note that $\epsilon$
may be ramified.

\medskip 

First, one can see that $|\on{Jac}(\BF_7)|$ is odd, so there are no
unramified quadratic characters available besides the one pulled back
from $\Spec(\BF_7)$. 

\medskip 

Note that $\sigma$ remains irreducible when 
we base-change to any $\BF_{7^n}$ for $n$ odd, and of course still
has trivial determinant and vanishing central $L$-value. The
$2$-torsion in the Jacobian is defined over $\BF_{7^5}$. 
A Sage calculation shows that there are three Frobenius-orbits of
quadratic characters defined here, and as above, the resulting
$L$-functions are:
\begin{multline*}
L(X_{\BF_{7^5}},\sigma \otimes \epsilon,s) =
L(X_{\BF_{7^5}},\sigma_0 \otimes \epsilon,s-\log_{7^5}(\sqrt{-1})) =
L(X_{\BF_{7^{10}}},\chi \otimes \epsilon,s-\log_{7^5}(\sqrt{-1})) = \\
1+32590t+7^{10}t^2, 
1+33358t+7^{10}t^2, 
1-9650t+7^{10}t^2, \hspace{.25cm} t := 7^{-10(s-\log_{7^5}(\sqrt{-1}))} = -7^{-10s}.
\end{multline*}
\noindent Any one of
these is non-vanishing at $s = \frac{1}{2}$, so may be used to verify
the hypotheses for Saito-Kurokawa after base-changing to $\BF_{7^5}$.

\medskip 

Without extending the coefficients, 
one may use a ramified quadratic character. Because $\on{Jac}(\BF_7)$ 
has odd order, 
for any $x \neq \infty \in X(\BF_7)$, there is a 
unique quadratic character $\epsilon_x$ ramified at exactly $\{x,\infty\}$
up to tensoring by the quadratic character on $\Spec(\BF_7)$.
For example, if $x = (0,1)$, a Sage calculation gives 
the resulting $L$-function as:
\[
L(X_{\BF_7},\sigma \otimes \epsilon_x,s) = 
L(X_{\BF_{49}},\chi \otimes \epsilon_x,t = -7^{-2s}) =
1+2t-54t^2+98t^3+2401t^4.
\]

\noindent This $L$-function does not vanish at $s = \frac{1}{2}$, as required.

\sssec{}

The above provides a single counterexample, so is not very
robust. It would be of interest to understand something 
of the statistics of the problem: for large genus and large $q$,
what is the probability that a given unramified cuspidal eigenfunction is tempered 
for a particular semisimple group $G$ (say, $SO_5$)?

\end{document}